\documentclass[10pt,leqno,letterpaper]{amsart}
\usepackage{amsmath,amssymb,mathtools,geometry,xcolor,microtype}
\usepackage{bm}

\usepackage[unicode,colorlinks=true,linkcolor=black,citecolor=black,urlcolor=black,bookmarksnumbered=true]{hyperref}
\hypersetup{pdftitle={Hyperuniformity and number variance asymptotics for complex i.i.d. matrices},pdfsubject={The leading term of the number variance in a fixed bulk domain}}
\numberwithin{equation}{section}
\newtheorem{theorem}{Theorem}[section]
\newtheorem{lemma}[theorem]{Lemma}
\newtheorem{proposition}[theorem]{Proposition}

\newtheorem{remark}[theorem]{Remark}

\newif\ifshowchanges
\showchangestrue
\ifshowchanges
  
\else
  \colorlet{blue}{black}
  
\fi
\newcommand{\oldtext}{\color{black}\hypersetup{linkcolor=black,citecolor=black,urlcolor=black}}

\makeatletter
\newcommand{\authorcontact}[3]{%
  \makebox[\dimexpr\textwidth/3\relax]{%
    \begin{tabular}[t]{@{}c@{}}
      {\large\bfseries #1}\textsuperscript{#2}\\[1pt]
      {\small\href{mailto:#3}{\texttt{#3}}}
    \end{tabular}}}
\def\@setauthors{%
  \vspace{\baselineskip}%
  \begin{center}\let\and\relax{\authors}\end{center}}
\let\original@adminfootnotes\@adminfootnotes
\def\@adminfootnotes{%
  \begingroup
    \let\@keywords\@empty \let\@subjclass\@empty
    \original@adminfootnotes
  \endgroup}
\g@addto@macro\@setabstracta{%
  \par\medskip
  \begingroup\footnotesize\color{black}
    \leftskip3pc \rightskip3pc
    \noindent\textbf{Keywords:} \@keywords.\par
    \smallskip\noindent\textbf{\subjclassname:} \@subjclass.\par
  \endgroup}
\let\original@setthanks\@setthanks
\def\@setthanks{{\color{black}\original@setthanks}}
\def\@settitle{\begin{center}\large\bfseries\MakeUppercase{\@title}\end{center}}
\def\ps@paper{\def\@oddfoot{}\let\@evenfoot\@oddfoot
\def\@oddhead{\hfil\normalfont\small {PERIMETER LAW FOR EIGENVALUES OF COMPLEX I.I.D. MATRICES}\hfil\llap{\thepage}}
\def\@evenhead{\rlap{\normalfont\small\thepage}\hfil\normalfont\small {PERIMETER LAW FOR EIGENVALUES OF COMPLEX I.I.D. MATRICES}\hfil}}
\makeatother
\title{\protect{Perimeter law for eigenvalues of complex i.i.d. matrices}}
\author[Giorgio Cipolloni]{\authorcontact{Giorgio Cipolloni}{*}{cipolloni@axp.mat.uniroma2.it}}
\author[L\'aszl\'o Erd\H{o}s]{\authorcontact{L\'aszl\'o Erd\H{o}s}{\(\dagger\)}{lerdos@ist.ac.at}}
\author[Oleksii Kolupaiev]{\authorcontact{Oleksii Kolupaiev}{\(\dagger\)}{okolupaiev@ist.ac.at}}
\thanks{\textsuperscript{*}University of Rome Tor Vergata, Via della Ricerca Scientifica 1, 00133 Rome, Italy.}
\thanks{\textsuperscript{\(\dagger\)}Institute of Science and Technology Austria, Am Campus 1, 3400 Klosterneuburg, Austria.}
\hypersetup{pdfauthor={Giorgio Cipolloni, L\'aszl\'o Erd\H{o}s, Oleksii Kolupaiev}}
\begin{document}

\begin{abstract}
We consider an $N\times N$ matrix $X$ with independent, identically distributed complex entries {of mean zero and variance $1/N$.
Under the moment and density assumptions stated below, we prove that the number of eigenvalues in a fixed simply connected domain $\Omega$ with $C^2$ boundary and closure in the open unit disk has variance
$\frac{|\partial\Omega|}{2\pi^{3/2}}\sqrt N+o(1)$. The leading term is the same as in the complex Ginibre ensemble.
We compare the eigenvalue statistics near the boundary with those of the Ginibre ensemble and use a cancellation in Girko's formula to estimate the contribution of distant pairs of boundary points.}
\end{abstract}
\maketitle
\thispagestyle{plain}

\section[Introduction]{Introduction and main result}
Let $X=(x_{ab})_{a,b=1}^N$ be an $N\times N$ complex \emph{i.i.d. matrix}, i.e. a random matrix with independent, identically distributed (i.i.d.) complex entries. {We assume that the entries are centered and have variance $N^{-1}$.} Denote the eigenvalues of $X$ counted with algebraic multiplicity by $\sigma_1,\ldots,\sigma_N$. For any domain $\Omega\subset\mathbf{C}$, let
\begin{equation}
\mathcal N_\Omega\coloneqq\sum_{j=1}^N\bm{1}_\Omega(\sigma_j)
\label{eq:def_N}
\end{equation}
be the number of eigenvalues in $\Omega$. When $\Omega$ is fixed{, has $C^2$ boundary and is} strictly inside the open unit disk $\mathbf D$, the circular law \cite{Girko,TVK} gives
\begin{equation}\label{eq:circular-mean}
 \mathbf E\mathcal N_\Omega=\frac{N}{\pi}|\Omega|+o(N),\quad \text{as}\,\,\, N\to\infty.
\end{equation}
{How large are the fluctuations of $\mathcal N_\Omega$ around its mean?
For the complex Ginibre ensemble, i.e.\ when the entries of $\sqrt N X$
are standard complex Gaussians, it was proved in
\cite[Theorem~2.11]{LMO} (see also \cite{Lin}) that}
\begin{equation}\label{eq:ginibre-variance}
 \operatorname{Var}[\mathcal N_\Omega]
 =\frac{|\partial\Omega|}{2\pi^{3/2}}\sqrt N+o(\sqrt N).
\end{equation}
{The proof uses explicit correlation functions, which are unavailable
for general i.i.d.\ matrices.} As a consequence for general i.i.d.\ matrices much less was known.
{The single-resolvent local law readily gives the upper bound
$C_\varepsilon N^{1+\varepsilon}$ for the left-hand side of
\eqref{eq:ginibre-variance} (see the discussion below Proposition~3.2
in \cite{CEK}). In our recent work \cite{CEK} we improved this bound to
$C_\varepsilon N^{39/40+\varepsilon}$. Here we obtain the optimal
order $\sqrt N$ with the same leading constant as in
\eqref{eq:ginibre-variance} {for any single-entry distribution
satisfying the assumptions} in \eqref{eq:entry} below (see Theorem~\ref{thm:main}).}
In particular, the leading term depends on the domain only through the length of its boundary and is independent of the entry distribution.

{To interpret this result in terms of hyperuniformity, we rescale
the eigenvalues by $\sqrt N$, so that their typical spacing in the bulk
is of order one.} The fixed domain $\Omega$ becomes
a growing window $\sqrt N\,\Omega$,
with area $N|\Omega|$ and perimeter $\sqrt N\,|\partial\Omega|$.
{A point process is called \emph{hyperuniform} if the variance of the
number of points in a growing window is of smaller order than its
area \cite{TS}.} For comparison, if $N$ points are sampled
independently and uniformly in $\mathbf D$, their number in $\Omega$ has mean $Np$
and variance $Np(1-p)$, where $p\coloneqq|\Omega|/\pi$.
The ratio of variance to mean stays equal to $1-p>0$. {For the eigenvalues of $X$ this ratio tends to zero \cite{CEK}.
How fast does it vanish? In the terminology of Torquato
\cite[Section~5.3]{TorquatoReview}, {hyperuniformity classes~I, II and III
are defined by the growth of the number variance in a disk of radius
$R$. The respective growth rates are $R$, $R\log R$ and $R^{2-\gamma}$
with $0<\gamma<1$.} Since a fixed bulk
disk has radius $R\sim\sqrt N$ after rescaling, our result establishes
class~I hyperuniformity {for the eigenvalues of $X$. We prove a universal
\emph{perimeter law}: For every domain in Theorem~\ref{thm:main},
the variance per unit perimeter of $\sqrt N\,\Omega$ tends to
$1/(2\pi^{3/2})$ for every entry law satisfying \eqref{eq:entry}.}}


{In condensed matter physics, the suppression of large-scale density
fluctuations is of particular interest in systems without crystalline
order, such as disordered jammed sphere packings \cite{DST} and
disordered photonic materials with a complete band gap \cite{FTS}.
The perimeter dependence in \eqref{eq:ginibre-variance} also has a direct
interpretation in a system of noninteracting fermions. After rescaling,
the complex Ginibre eigenvalues have the same joint distribution as the
positions of fermions occupying the lowest Landau level in a rapidly
rotating planar harmonic trap \cite{LMS}. For a disk centered at the
origin with boundary in the bulk, both the particle number variance and
the R\'enyi entanglement entropy are asymptotically proportional to the
perimeter \cite{LMS}. For a class of random normal matrix models,
 \cite{MAD} obtained analogous perimeter
bounds for the number variance and a family of R\'enyi entropies
in convex bulk domains with $C^2$ boundary.}
For a more detailed overview of the literature on hyperuniform point processes we refer to the introduction of \cite{CEK}.

Throughout the paper we assume that the entries of $X$ satisfy
$x_{ab}\stackrel{\mathrm d}{=}N^{-1/2}\chi$. The law of
the complex random variable $\chi$ may depend on $N$. We further assume that $\chi$ has a density
$\rho_\chi$ with respect to planar Lebesgue measure $\mathrm{d}^2 z$ and that
\begin{equation}\label{eq:entry}
 \mathbf E\chi=\mathbf E\chi^2=0,\qquad \mathbf E|\chi|^2=1,\qquad
 \mathbf E|\chi|^p\le C_p\ (p\in\mathbf N),\qquad
 \|\rho_\chi\|_{1+\mathfrak{a}}\le N^{\mathfrak{b}},
\end{equation}
for some $\mathfrak{a},\mathfrak{b}>0$ and constants $C_p$ independent of $N$.\footnote{{We use the density bound {in $L^{1+\mathfrak{a}}$} to control the probability
that the least singular value of $X-z$ is smaller than $N^{-100}$.
The regularization argument in \cite{TV}, discussed in
\cite[Remark~2.2]{CEK}, suggests that this assumption could be relaxed
by estimating the contribution of small $\eta$ {in the integral form of Girko's formula \eqref{eq:intro-height}}
after integration in $z$. We do not pursue this extension here.}}
Our main result is as follows.

\begin{theorem}[Number variance in a fixed bulk domain]\label{thm:main}
Let $\Omega$ be a fixed simply connected open set with $C^2$ boundary and
$\overline{\Omega}\subset\mathbf D$. Assume \eqref{eq:entry} and recall the definition of $\mathcal{N}_\Omega$ from \eqref{eq:def_N}.
\oldtext
Then {there exists a constant $\mu>0$ such that,} as $N\to\infty$,
\begin{equation}\label{eq:main}
 \operatorname{Var}[\mathcal N_\Omega]
 =\frac{|\partial\Omega|}{2\pi^{3/2}}\sqrt N+{\mathcal O_\Omega(N^{1/2-\mu})}.
\end{equation}
\oldtext
The implicit constant in $\mathcal{O}_\Omega(\cdot)$ may also depend on the parameters in \eqref{eq:entry}.
\end{theorem}

\begin{remark}[Real entries]\label{rem:real}
\normalfont
Let $\chi$ be real, centered and of variance one, with the moment and
density bounds of \eqref{eq:entry} and $\rho_\chi$ defined on $\mathbf R$.
For $\Omega$ as in Theorem~\ref{thm:main}, assume that $\partial\Omega$
meets $\mathbf R$ transversely, if at all, and set
$\Omega^*\coloneqq\{\bar z:z\in\Omega\}$. The methods of this paper yield
$N^{-1/2}\operatorname{Var}[\mathcal N_\Omega]\to
\frac{1}{2\pi^{3/2}}\big(|\partial\Omega|+
\int_{\partial\Omega\cap\partial\Omega^*}
n_\Omega\cdot n_{\Omega^*}\,\mathrm{d}s\big)$,
where $n_\Omega,n_{\Omega^*}$ are the outward unit normals and $\mathrm{d}s$
denotes arclength. Note that $\mathcal N_\Omega$ includes the real eigenvalues as well.
If $\Omega=\Omega^*$, the integral equals $|\partial\Omega|$ and
thus doubles the leading coefficient in \eqref{eq:main}.
We omit the details of this extension for brevity.
To the best of our knowledge, the signed contribution
of a partial overlap of $\partial\Omega$ and $\partial\Omega^*$ is new
even for the real Ginibre ensemble.
\end{remark}

{The growth of the variance in \eqref{eq:main} is due to the jump of
$\bm 1_\Omega$ across $\partial\Omega$. For a fixed smooth test function
$f$ compactly supported in the bulk, the variance of the linear statistic
$\mathcal L_N(f)\coloneqq\sum_j f(\sigma_j)$ stays bounded as $N\to\infty$.
For complex i.i.d.\ matrices with a fixed law of $\chi$, the
{\emph{macroscopic central limit theorem}} in \cite{CESglobal}
gives the limiting variance}
\begin{equation}
\lim_{N\to\infty}\mathrm{Var}[\mathcal{L}_N(f)]=\frac{1}{4\pi}\int_{\mathbf D}|\nabla f|^2\,\mathrm{d}^2z +\frac{\kappa_4}{\pi^2}\left\vert\int_{\mathbf{D}}f(z)\mathrm{d}^2 z\right\vert^2{,}
\label{eq:Var_L_intro}
\end{equation}
{where} $\kappa_4$ is the fourth cumulant of $\sqrt{N}x_{11}$.
Thus the entry distribution may affect the leading term of the variance for a smooth test function {via its fourth cumulant}.
{In \eqref{eq:main} only the error term may depend on the entry law.}
{For complex Ginibre matrices, \eqref{eq:Var_L_intro} was first
proved for radial $f$ in \cite{Forrester} and then for general smooth
$f$ in \cite{RiderVirag}. See also \cite[Theorem~2.10]{LMO} for
compactly supported $H^1$ functions in the bulk. For i.i.d.\ matrices,
earlier results on the fluctuations of linear statistics concerned
analytic test functions \cite{RiderSilverstein} and smooth test functions
under the assumption that the first four moments of the entries match
those of a Gaussian \cite{Kopel}. In the latter case $\kappa_4=0$.} {Central limit theorems were also proved for real i.i.d.\ matrices
\cite{CESreal} and on mesoscopic scales for complex entries \cite{CESmeso}.
Joint central limit theorems hold at different times of the
non-Hermitian Ornstein--Uhlenbeck flow \cite[Theorems~2.2 and~2.3]{BCH}
and for principal minors of different sizes
\cite[Theorems~2.2 and~2.5]{CEKminor}.}

{The transition from smooth statistics to eigenvalue counts
can be studied explicitly for disks centered at the origin. For the
complex Ginibre ensemble, \cite{GinDisk} gives the full distribution of
the number of eigenvalues in such a disk. For the two-dimensional Coulomb
gas at inverse temperature $\beta=2$ with radial confinement, \cite{LDS}
studies how the fluctuations change when one smooths the indicator on
the scale of the particle spacing.}
{For general complex i.i.d.\ matrices, a central limit theorem for
the number of eigenvalues in a bulk disk of radius $R_N/\sqrt N$, with
$R_N\to\infty$ and $R_N=N^{o(1)}$, was proved in \cite[Corollary~10]{TV}
under additional tail and independence assumptions and four-moment
matching with the complex Gaussian.}

{For a fixed entry law, Lachi\`eze-Rey \cite[Theorem~3.1]{LachiezeRey}
obtained an averaged variance bound for bounded domains $\Omega$ satisfying
$|\widehat{\bm 1_\Omega}(\zeta)|\le C_\Omega(1+|\zeta|)^{-3/2}$.
For $r_N=N^{-1/2+a}$ and a bulk square $Q$ of side $N^{-\delta}$,
where $a,\delta>0$ and $4a+\delta<1/2$, the bound reads}
\begin{equation}\label{eq:lr-average}
 {\frac{1}{|Q|}\int_Q\operatorname{Var}[\mathcal N_{x+r_N\Omega}]\,\mathrm{d}^2x
 \le C_{\Omega,\varepsilon} N^\varepsilon\sqrt N\,r_N,\qquad \varepsilon>0.}
\end{equation}
{The Fourier decay condition on $\Omega$ holds for smooth convex
domains with everywhere positive curvature, including disks and ellipses.
For squares and other polygons the decay can be as slow as
$|\zeta|^{-1}$ in directions normal to a side, see \cite[Section~5]{LachiezeRey}.
The square $Q$ in \eqref{eq:lr-average} specifies the translations over
which one averages. Theorem~\ref{thm:main} gives the leading constant
for fixed domains without averaging.}

Rider's results on annuli and angular sectors for the complex
Ginibre ensemble \cite{RiderCounts} illustrate why it matters that
$\Omega$ is fixed in Theorem~\ref{thm:main}. For a fixed annulus $a<|z|<b$,
$0<a<b<1$, the leading term $(a+b)\sqrt{N/\pi}$ is exactly the one
predicted by \eqref{eq:ginibre-variance}, since the two boundary circles
have total length $2\pi(a+b)$. When their separation is of order
$N^{-1/2}$, the leading term also depends on the rescaled width
$\sqrt N(b-a)$. For fixed domains, the perimeter law extends to less
regular boundaries \cite{Lin} and, with a weight along the boundary,
to random normal matrix models \cite{MMO}. A similar formula holds
for the zeros of Gaussian random polynomials on the Riemann sphere,
where the relevant length is the spherical perimeter
\cite{ShiffmanZelditch}. The geometry of the domain also enters the study of large
deviations. For instance, \cite{ByunHalf} computed the large
deviation rate for the event that the half-plane $\{\Re z<a\}$ contains
no eigenvalues of a complex Ginibre matrix and described the equilibrium
measure under this constraint. Fixing the domain to be a disk centered at the origin,
 \cite{ABEvariance} studied how the number
variance depends on the choice of rotationally invariant complex
or symplectic ensemble. In the microscopic limit, all three Ginibre
ensembles exhibit linear growth of the number variance as the disk
radius tends to infinity \cite{ABES}. For the real Ginibre ensemble
see also \cite{BL,GoelLopattoXie}. The universality in
Theorem~\ref{thm:main} concerns the coefficient of the perimeter
in the number variance, which is independent of the complex entry
law under \eqref{eq:entry}.

{The analogous quantity for a Coulomb system is the variance of the
net charge in a large region. Under suitable clustering assumptions,
if the charge variance grows more slowly than the volume, then it grows
on the scale of the boundary \cite{MartinYalcin}. See also \cite{LebowitzCharge}
for joint charge fluctuations in neighboring regions. For the
two-dimensional one-component plasma at any fixed positive temperature,
the number variance in a bulk disk of radius $R$ is bounded by
$\mathcal O(R^2/(\log R)^{3/5})$ \cite[Corollary~1.1]{Leble}. This proves
hyperuniformity in finite volume, allowing $R$ to grow with the number
of particles as long as the disk stays in the bulk. If one first takes
an infinite-volume bulk limit and then lets $R$ tend to infinity,
\cite[Theorem~4.1]{LachiezeRey} gives the stronger bound $\mathcal O(R)$.
The translation invariance of the limit points used here was proved in
\cite{LebleDLR}.} For three-dimensional Coulomb gases {\cite[Theorem~4.1]{LachiezeRey}} bounds the number
variance in a ball of radius $R$ by $\mathcal O(R^2\log R)$ after averaging over its
center in an infinite-volume bulk limit. If the limit is stationary, this bound holds
at every center.

\subsection[Outline of the proof]{Outline of the proof}

\oldtext
The proof of \eqref{eq:main} combines a comparison of local eigenvalue
statistics with a covariance estimate obtained from Girko's formula.
We approximate $\bm 1_\Omega$ by smooth functions that agree with it
outside a narrow strip around $\partial\Omega$. Their Laplacians are
therefore supported in this strip.
{To see why a local comparison alone does not suffice, consider
a disk of radius $N^{-1/2}$ centered on $\partial\Omega$. By bulk
universality \cite[Theorem~2.2]{MO}, the rescaled correlation functions
in this disk converge to those of the Ginibre ensemble when tested
against smooth compactly supported functions. Covering the boundary
requires of order $\sqrt N$ such disks. The variance involves a sum
over pairs of disks, so that even an $o(1)$ error for each pair may
exceed the leading term in \eqref{eq:main} after summation.}
{We therefore distinguish two cases. We cover $\partial\Omega$
by disks of slightly larger radius $r_d=N^{-1/2+d_*}$, with $d_*>0$
fixed and small. For neighboring disks we compare the covariance of
the corresponding linear statistics with the Ginibre covariance.
Each disk has a bounded number of neighbors, so an error of
$o(r_d\sqrt N)$ per pair suffices. For the remaining pairs we estimate
the covariance directly, using its decay in the distance between the
disks to show that the sum of their contributions is~$o(\sqrt N)$.}
\oldtext

{We start as in \cite[Section~3]{CEK} by approximating the
indicator of $\Omega$ from above and below.} Let $f_h^-\le\bm 1_\Omega\le f_h^+$
be smooth functions which differ only in a boundary strip of width $\mathcal O(h)$.
The strip has area $\mathcal O_\Omega(h)$, and the expected difference
{$\mathbf E\sum_j(f_h^+-f_h^-)(\sigma_j)$} of the two statistics is at most $C_{\Omega,\xi}N^{1+\xi}h$ for every $\xi>0${ by \eqref{eq:front-gap}}.
{The standard deviation in \eqref{eq:main} is of order $N^{1/4}$.
We therefore choose $h=N^{-3/4-{\delta_h}}$, {where $\delta_h>0$ is fixed and sufficiently small,}
so that $N^{1+\xi}h=o(N^{1/4})$ for $\xi<{\delta_h}$. We will also estimate the variance of the difference
of the two statistics.}

Let $\lambda_1^z\le\cdots\le\lambda_N^z$ be the singular values of $X-z$.
For $f\in C_c^2(\mathbf C)$, Girko's formula expresses the linear statistic of non-Hermitian eigenvalues
in terms of their logarithmic potential $U_0$,
\[
 \sum_{j=1}^N f(\sigma_j)=\frac1{2\pi}\int_{\mathbf C}\Delta f(z)U_0(z)\,\mathrm{d}^2z,
 \qquad U_0(z)\coloneqq\log|\det(X-z)|=\sum_{j=1}^N\log\lambda_j^z .
\]
We regularize $U_0$ by replacing each $\log\lambda_j^z$ with
$\tfrac12\log((\lambda_j^z)^2+\eta^2)$ and denote the resulting sum by $U_\eta(z)${, i.e.}
{\[
 U_\eta(z)\coloneqq\frac12\sum_{j=1}^N\log\big((\lambda_j^z)^2+\eta^2\big),\qquad \eta>0 .
\]}
{We will estimate the increments of $U_\eta$ in different ranges
of $\eta$ by expressing $\partial_\eta U_\eta$ in terms of a resolvent.
Let $H^z$ be the Hermitization of $X-z$ and let $G^z(w)=(H^z-w)^{-1}$.
Since the eigenvalues of $H^z$ are $\pm\lambda_j^z$, we have}
{\oldtext
\begin{equation}\label{eq:intro-F}
 {\oldtext H^z=\begin{pmatrix}0&X-z\\(X-z)^*&0\end{pmatrix},\qquad
 \partial_\eta U_\eta(z)=\sum_{j=1}^N\frac{\eta}{(\lambda_j^z)^2+\eta^2}
 =\tfrac12\Im\operatorname{Tr}G^z(\mathrm{i}\eta)}
 \eqqcolon N F_\eta^z{\oldtext .}
\end{equation}}
Thus ${F_\eta^z={}}N^{-1}\partial_\eta U_\eta(z)$ is the imaginary part of the
normalized trace of the resolvent $(2N)^{-1}\operatorname{Tr}G^z(\mathrm{i}\eta)$.
Since $\int\Delta f=0$ and $U_\eta-N\log\eta\to0$ as $\eta\to\infty$,
we obtain the following integral in $\eta$,
\begin{equation}\label{eq:intro-height}
 \sum_{j=1}^N f(\sigma_j)=-\frac1{2\pi}\int_0^\infty
 \left(\int_{\mathbf C}\Delta f(z)\,\partial_\eta U_\eta(z)\,\mathrm{d}^2z\right)
 \,\mathrm{d}\eta .
\end{equation}
The spacing of the small singular values in the bulk is of order $N^{-1}$.
We split the {$\eta$-integral} at {$\eta_0=N^{-5/4-{2\delta_h}}$} and $\eta_c=N^{-1+\delta_c}$,
with $\delta_c>0$ small. {The corresponding decomposition of
the logarithmic potential is}
{\[
 U_0=U_{\eta_c}-(U_{\eta_c}-U_{\eta_0})-(U_{\eta_0}-U_0).
\]}
{The first and last terms each contribute $o(\sqrt N)$ to
the variance. It is the middle term that we treat differently for
the two types of pairs. For distant disks we split the interval
$[\eta_0,\eta_c]$ into shorter intervals and estimate the covariance
of the corresponding increments. {The key point is that the
increments at distant shifts are less correlated than the potentials
themselves. Indeed, for $\eta\le\eta'\le2\eta$ and $\lambda\gg\eta$,
the common term $\log\lambda$ cancels in $U_{\eta'}-U_\eta$, leaving
a contribution of order at most $\eta^2/\lambda^2$.} For neighboring disks we keep the
whole difference and use Girko's formula to recover the local
eigenvalue statistics, whose covariances we compare with those
of the complex Ginibre ensemble.}

We now explain how we treat each of the three ranges of $\eta$
in Girko's formula \eqref{eq:intro-height}.

\emph{The upper range $\eta\ge\eta_c$.}
{We write $U_{\eta_c}(z)=U_1(z)-Q(z)$, where
$Q(z)\coloneqq N\int_{\eta_c}^1 F_\eta^z\,\mathrm{d}\eta$
and $F_\eta^z$ is defined in \eqref{eq:intro-F}. This reduces the
covariance of $Q$ at two shifts to a double integral of the covariance
of two normalized resolvent traces.} {The error bound for the resolvent covariance in
\cite[Proposition~7.1]{CEK} assumes a Gaussian component in the entry law.
By \eqref{upper:comparison} below, passing to a matrix satisfying this hypothesis
changes the covariance of $U_1-U_{\eta_c}$ at two shifts by at most
$C_\varepsilon N^{-1/2+\varepsilon}$.}
{{To make this error negligible, we integrate by parts once in
each shift.} A direct estimate in the variance would
cost a factor $\|\Delta f\|_1^2=\mathcal O_\Omega(h^{-2})$ for
$f=f_h^\pm$. {Transferring one derivative from each copy of $f$
to the covariance error replaces this factor by
$\|\nabla f\|_1^2=\mathcal O_\Omega(1)$ and leaves us to estimate a
mixed derivative of the error, see \eqref{band:boundary}.}}
{Each derivative costs only $\eta_c^{-1/2}$ up to a factor $N^\xi$.
The trace formula for $\partial_e^k U_\eta$ in \eqref{band:log-shift}
contains $k$ resolvents separated by off-diagonal blocks. The general
trace bound in \cite[Proposition~4.8]{CEK} loses a factor $\eta^{-k}$.
Exploiting the block structure, we use \cite[Theorem~3.2]{Osman} to
obtain $\|(\partial_e^k U_\eta)^\circ\|_2\le
C_{k,\xi}N^{1+\xi}\eta^{-k/2}$ for $\eta_c\le\eta\le1$, see \eqref{upper:Unorms}.
By the finite difference argument of Lemma~\ref{meso:interpolate},
the uniform error in \eqref{meso:scalar} thus contributes at most}
{\[
 C_\xi N^{-1/2+\xi}\eta_c^{-1}=C_\xi N^{1/2-\delta_c+\xi}
\]}
{after both derivatives. The other term in \eqref{upper:mixed}
decays with the separation {of the shifts $z_1$ and $z_2$}
as $C_\xi N^\xi/(|z_1-z_2|^2+\eta_c)$.
Summing over annuli against $|\nabla f(z_2)|\,\mathrm{d}^2z_2$
gives $C_\xi N^\xi/\sqrt{\eta_c}=C_\xi N^{1/2-\delta_c/2+\xi}$,
see \eqref{upper:annuli}. Both contributions are $o(\sqrt N)$ for
$\xi<\delta_c/2$. At $\eta=1$ the averaged local law bounds the
centered statistic in $L^2$ by $C_\xi N^\xi$, see \eqref{upper:fixed}.
This gives the upper cutoff estimate \eqref{eq:varupper} of Section~\ref{sec:upper}.}

{\emph{The lower range $0<\eta\le\eta_0$.}
Each singular value $\lambda$ contributes}
$\tfrac12\log(1+\eta_0^2/\lambda^2)$ to $U_{\eta_0}-U_0$. This is of order one
for $\lambda\sim\eta_0$ and grows logarithmically for $\lambda\ll\eta_0$.
\oldtext
Put $v_0=N\eta_0$ and $D=N|z_1-z_2|^2$. For $|z_1-z_2|\ge {r_d}$ we use
the joint lower-tail estimate \eqref{joint:result} for the least singular
values of $X-z_1$ and $X-z_2$. Writing $\mathcal R_{v_0}=U_{\eta_0}-U_0$,
we obtain, for any $\xi>0$,
\[
 \mathbf E[\mathcal R_{v_0}(z_1)\mathcal R_{v_0}(z_2)]
 \le C_\xi N^\xi
 \begin{cases}
 v_0^4,& |z_1-z_2|\ge {r_d},\\
 v_0^2,& |z_1-z_2|<{r_d} .
 \end{cases}
\]
The second bound follows by Cauchy--Schwarz from the second moment at one
shift. In a disk of radius ${r_d}$, the strip of width $3h$ around $\partial\Omega$
has area $\mathcal O({r_d} h)$. Thus in the second case the spatial integration
gives an additional factor ${r_d}$. Since $\|\Delta f_h^\pm\|_1\lesssim h^{-1}$,
the resulting bound on the variance is
$C_\xi N^\xi h^{-2}(v_0^4+{r_d} v_0^2)=o(\sqrt N)$ for small enough $d_*,\xi$.
\oldtext

{\emph{The intermediate range $\eta_0\le\eta\le\eta_c$.}
This range gives the main contribution to the variance.}
At cutoffs $\eta_1,\eta_2$ of
order $N^{-1}$ and $D\gg1$, the pointwise covariance bound for the two
normalized resolvent traces
in \cite[Proposition~3.7, (3.47)]{CEK} decays
only as $D^{-1/20}$. This decay is too weak
to compensate {for the volume factor in the double integral over $z_1,z_2$
that arises when we take the variance in \eqref{eq:intro-height}.}
{We instead estimate the covariance of the increments of the
logarithmic potential. Taking the difference of the two potentials
before comparing the entry distributions yields a cancellation
when the cutoffs are below the typical spacing of the small singular
values.} For $v\coloneqq N\eta$ and $v\le b\le2v$, this increment is
\[
 B(z)\coloneqq U_{b/N}(z)-U_{v/N}(z)
 =\frac12\sum_{j=1}^N\log\frac{(N\lambda_j^z)^2+b^2}{(N\lambda_j^z)^2+v^2}.
\]
Each singular value contributes at most $\log 2$ to $B(z)$.
\oldtext
We use two such intervals, with endpoints $v_i/N,b_i/N$, $i=1,2$.
Denote the corresponding increments by $B^{(i)}$ and put $a_i=\min(v_i,1)$.
Our main estimate for separated shifts is
\begin{equation}\label{eq:intro-two}
 \big|\operatorname{Cov}\big(B^{(1)}(z_1),B^{(2)}(z_2)\big)\big|
 \le C_\xi N^{4\delta_c+\xi} a_1a_2
            \big(D^{-1}+N^{{-1/2-6\delta_h}}\big),\qquad D\ge N^{d_*} .
\end{equation}
We explain first {how we use} both factors $a_i$ and the decay $D^{-1}$.
\oldtext
For $f=f_h^+$ or $f_h^-$, a single increment enters Girko's formula through
{\[
 I_f(B)\coloneqq\frac{1}{2\pi}\int_{\mathbf C}\Delta f(z)B(z)\,\mathrm{d}^2z .
\]}
Since $\|\Delta f\|_1\le C_\Omega h^{-1}$ and $\|\nabla f\|_1\le C_\Omega${ by \eqref{eq:tube}},
we integrate by parts once in each shift to obtain
\[
 (2\pi)^2\operatorname{Var}[I_f(B)]=\sum_{i,j=1}^2\iint
 \partial_i f(z_1)\,\partial_j f(z_2)\,
 \operatorname{Cov}\big(\partial_i B(z_1),\partial_j B(z_2)\big)
 \,\mathrm{d}^2z_1\,\mathrm{d}^2z_2 .
\]
{A similar integration by parts in Girko's formula was first used for
sparse digraphs in \cite[(1.9)]{He}, and then in the proofs of the Gumbel law
for the spectral radius in \cite[Section~1.3]{CEX} and of a Wegner estimate in \cite[(3.14)]{EJ}.}
Both gradients of $f$ are supported in the boundary strip of $\Omega$.
\oldtext
For two increments we have the same formula with $B^{(1)}$ and $B^{(2)}$
in the two derivatives. As we show in Section~\ref{sec:bands}, differentiating
the covariance in $z_i$ costs a factor $\sqrt N/a_i$ up to $N^\xi$. Hence
the distance-dependent term in \eqref{eq:intro-two} gives
\[
  \frac{\sqrt N}{a_1}\frac{\sqrt N}{a_2}\,a_1a_2 D^{-1}
       =\frac{1}{|z_1-z_2|^2}.
\]
\oldtext
By \eqref{eq:tube}, the measure $|\nabla f(z)|\,\mathrm{d}^2z$ has bounded
total mass and gives mass at most $C_\Omega R$ to a disk of radius $R\ge h$.
\oldtext
For each fixed $z_1$ the integral of $|z_1-z_2|^{-2}$ against this
measure over $R\le |z_1-z_2|<2R$ is at most $C_\Omega/R$. Summing
over $R={r_d},2{r_d},4{r_d},\ldots$ and including the second term of
\eqref{eq:intro-two} gives, after summing also over both cutoff intervals,
\[
 C_\xi N^{4\delta_c+\xi}({r_d}^{-1}+N^{{1/2-6\delta_h}})=o(\sqrt N),
 \qquad 4\delta_c+\xi<d_*<{6\delta_h} .
\]
Here we absorbed the logarithmic number of intervals in each variable by
starting with a smaller $\xi$. {The same argument works with
$D^{-\alpha}$ in place of $D^{-1}$ in \eqref{eq:intro-two} for any
fixed $\alpha>1/2$ if $\delta_c/d_*$ is sufficiently small. At
$\alpha=1/2$ it gives no gain over $\sqrt N$.}

{We next explain the proof of \eqref{eq:intro-two}. In
Section~\ref{flow:section} we first estimate the covariance after adding
a small Gaussian matrix. At each shift the singular values evolve
according to the Dyson Brownian motion \eqref{flow:sde}. Since the
same matrix Brownian motion acts at both shifts, the scalar Brownian
motions driving the singular values are correlated. Their covariations
are given by the overlaps of the singular vectors in \eqref{flow:overlaps}.
{This was first observed in \cite[Section~7.2]{CESglobal}, which
used this relation to prove decorrelation of the small singular
values at different shifts (see also \cite{BCH,CEK,CESmeso,CEX}).}
The decomposition \eqref{flow:bracket} separates the contribution of
the initial matrix from that of the Brownian motion.}
{The first term in \eqref{flow:bracket} is the covariance of
the conditional means of the two increments given the initial matrix.
Relaxation of the Dyson Brownian motion \cite{BCH} reduces the $L^2$
fluctuations of each conditional mean by a factor $(Nt)^{-1/2}$, see
\eqref{flow:mean}. Cauchy--Schwarz then gives a factor $(Nt)^{-1}$
in the bound on their covariance.}

{{The integral in \eqref{flow:bracket} gives the covariance generated
by the common noise driving the two Dyson Brownian motions. The overlap
estimates of \cite{CEK} give decay in $D$ for this integral.}
To retain the factors $a_1a_2$, we condition
on the evolution up to time $r<t$. We show that, conditionally on
the matrix at time $r$,}
the probability that the smallest singular value at time $t$ is below $x/N$
is bounded, up to a factor $N^\xi$ and a negligible error, by
\[
 C_\xi x^2\left(1+\frac{1}{N(t-r)}\right),\qquad 0<x\le1 .
\]
We use this estimate before taking the second moment of the derivative
of the conditional expectation of each increment with respect to the
singular values at time $r$. In the time integral,
Cauchy--Schwarz gives one factor for each shift. By \eqref{flow:integrated}
the dependence of these factors on the lower cutoffs is
\[
  \prod_{i=1}^2\big((1+v_i^2)^2 a_i^2\big)^{1/2}
  \le 4N^{4\delta_c}a_1a_2,\qquad v_i\le N^{\delta_c}.
\]
We may then take
$t$ of order $N^{{-1/2+\delta_t}}$, {where $\delta_t\coloneqq 10\delta_h$.
Then $(Nt)^{-1}$ is of order $N^{-1/2-\delta_t}$ and
$(Nt)^{-1/2}\ll v_0$ since $\delta_t/2>2\delta_h$.}
\oldtext
{After Gaussian evolution the covariance of the two increments
is thus bounded in absolute value by}
{\[
 C_\xi N^{4\delta_c+\xi}a_1a_2\big(D^{-1}+(Nt)^{-1}+N^{-7/10}\big),
\]}
{see \eqref{flow:bound}. The last term comes from large singular
values. Both terms independent of $D$ are smaller than
$N^{-1/2-6\delta_h}$, as required in \eqref{eq:intro-two}.}

{To transfer {this covariance bound} to the original matrix we follow
the entry-by-entry comparison used in the Four Moment Theorem for
Wigner matrices \cite[Theorem~15]{TVFourMoment}. More precisely, we
adapt the Green function comparison theorem \cite[Theorem~2.3]{EYYCompare}.
For non-Hermitian matrices, a comparison of log absolute determinants
under four-moment matching was carried out in \cite[Theorem~23]{TV}.}
{Here Lemma~\ref{col:path} provides a continuous family of
entry distributions joining the original law to one with a Gaussian
component.} At every interpolation time,
the joint moments of the real and imaginary parts through degree three agree
with those of the original entry{ by \eqref{col:pathmoments}}. In a Taylor expansion in one entry, the
expectation of the polynomial of degree at most three is therefore constant
along the path. Only the {fourth-order} remainder contributes to the derivative.

\oldtext
Write $\mathcal C(s)$ for the covariance along this path, where $s$
is the variance of the Gaussian component of the unnormalized entry. 
{Our goal is to bound $\mathcal C(0)$, the covariance for the
original matrix. Put $s=N^{-1/2+\delta_t}$. {At both $s$ and $2s$
we can rescale the matrix and apply the covariance estimate
\eqref{flow:bound} for Gaussian evolution. Thus $\mathcal C(s)$ and
$\mathcal C(2s)$ satisfy \eqref{eq:intro-two}, see \eqref{band:positive}.}}
{Put $a=\min(a_1,a_2)$ and $\delta_a\coloneqq4\delta_t$.
Suppose first that $a\ge N^{-\delta_a}$. Integrating the first derivative
bound in \eqref{meso:derivatives} from $0$ to $s$ gives an error of order
$sN^\xi a^{-4}$. Even for $a=1$ this exceeds the error allowed in
\eqref{eq:intro-two} for shifts at distance of order one.
{The delicate step is an \emph{extrapolation}. Extending the line through
$(s,\mathcal C(s))$ and $(2s,\mathcal C(2s))$ back to zero cancels
the linear term, giving the identity}}
{\[
 \mathcal C(0)=2\mathcal C(s)-\mathcal C(2s)
       +\int_0^s\!\int_0^s\mathcal C''(u+w)\,\mathrm{d}u\,\mathrm{d}w .
\]}
{The double integral is the second finite difference
$\mathcal C(0)-2\mathcal C(s)+\mathcal C(2s)$. We now gain a factor
$s^2$ at the expense of four additional inverse powers of $a$.
Indeed, by \eqref{meso:derivatives} the absolute value of the integral
is bounded by}
\[
 C_\xi s^2N^\xi a^{-8}\le C_\xi N^{{-1+2\delta_t+10\delta_a}+\xi}a_1a_2,
 \qquad a\ge N^{{-\delta_a}},
\]
where we used $a_1a_2\ge a^2$. If $a<N^{{-\delta_a}}$,
\oldtext
we compare the increments column by column, retaining both {cutoffs}
$v/N$ and $b/N$ at each fixed shift $z$. Let $x$ be one column of $X-z$ and
let $Y$ consist of the remaining columns. By the matrix determinant lemma {applied to the rank-one perturbation
$YY^*+\eta^2 I+xx^*$ of $YY^*+\eta^2 I$},
the part of $B(z)$ depending on $x$ is
\[
 \frac12\log\frac{(b/N)^2+x^*T_{b/N}x}{(v/N)^2+x^*T_{v/N}x},
 \qquad T_\eta\coloneqq\eta^2(YY^*+\eta^2 I)^{-1}.
\]
Let $q$ be a unit vector spanning $\ker Y^*$ and write
$x=(q^*x)q+x_\perp$, where $x_\perp\perp q$. At either {cutoff} $T_\eta q=q$,
so the quadratic form is $x^*T_\eta x={}|q^*x|^2+x_\perp^*T_\eta x_\perp$. Subtracting
the two quadratic forms gives
\[
 x^*(T_{b/N}-T_{v/N})x=x_\perp^*(T_{b/N}-T_{v/N})x_\perp .
\]
{By \eqref{col:cancel} in Lemma~\ref{col:minor-lemma}, the coefficient of each left singular direction of $Y$ with positive singular value contains}
a factor $b^2-v^2=\mathcal O(v^2)$.
\oldtext
At the two shifts we delete the same column. We retain the difference
of the quadratic forms at \emph{both} shifts before averaging in this
column. By \eqref{col:compare} we obtain 
\[
 |\mathcal C'(u)|\le C N^{{d_*}}a_1^2 a_2^2,\qquad 0\le u\le s .
\]
Since $a_1a_2\le a<N^{{-\delta_a}}$, this gives
\[
 |\mathcal C(0)-\mathcal C(s)|\le C s N^{{d_*}}a_1^2a_2^2
       \le C N^{{-1/2+\delta_t-\delta_a}+{d_*}}a_1a_2 .
\]
Thus in both cases the comparison error is smaller than the second
term on the right-hand side of \eqref{eq:intro-two}.

{It remains to consider neighboring disks. At distances below
$r_d$,} a pointwise upper bound of order $N$ for the
covariance of two {spatial derivatives of the increments,
$\operatorname{Cov}(\partial_e B^{(1)}(z_1),\partial_{e'}B^{(2)}(z_2))$,} would give a bound of order
$N{r_d}=N^{1/2+d_*}$ after integration. To see the cancellation between
the different intervals of $\eta$, we first subtract from $f_h^\pm$
the function $f_0=\bm 1_\Omega*\omega_{{r_d}}$, where $\omega_{{r_d}}$ is a smooth
approximation of the delta function on scale ${r_d}$. We show that
$\operatorname{Var}[\mathcal L_N(f_0)]=o(\sqrt N)$. The difference
$f_h^\pm-f_0$ is supported within distance $\mathcal O({r_d})$ of
$\partial\Omega$. We write it as a sum of functions $g_i$ supported
in the disks introduced at the beginning of this subsection. In each
disk the sum over all the intermediate intervals equals
\[
 I_{g_i}(U_{\eta_c}-U_{\eta_0})
 =-\mathcal L_N(g_i)+I_{g_i}(U_{\eta_c})-I_{g_i}(\mathcal R_{v_0}).
\]
{Here $\mathcal R_{v_0}=U_{\eta_0}-U_0$, as in \eqref{eq:regimes}.} The last two terms have variance $o({r_d}\sqrt N)$, uniformly in $i$.
For neighboring disks, we show that
\[
 \operatorname{Cov}_X\big(\mathcal L_N(g_i),\mathcal L_N(g_j)\big)
 =\operatorname{Cov}_{\mathrm{Gin}}\big(\mathcal L_N(g_i),\mathcal L_N(g_j)\big)+o(1).
\]
To obtain this comparison we need the one- and two-point correlation
functions on disks of radius $\sqrt N {r_d}=N^{d_*}$ in units of the eigenvalue
spacing. Convergence on fixed disks in these units would not suffice.
For matrices with a Gaussian component we derive the required uniform
estimates from the integral formulas {in \cite{MO}.}
We compare with the original entry law after slightly increasing the
smoothing width inside each disk. The explicit Ginibre kernel gives
$\operatorname{Var}_{\mathrm{Gin}}[\mathcal L_N(g_i)]\lesssim {r_d}\sqrt N$.
Summing over the $\mathcal O({r_d}^{-1})$ neighboring pairs gives the desired
bound and, by the same comparison, the leading constant in \eqref{eq:main}.
\oldtext


\subsection*{Use of AI}
{We started working on the number variance after completing our preceding
work \cite{CEK}. {We pursued the idea of covering the boundary
by small disks, using decorrelation estimates for distant pairs and
adapting the argument in \cite{MO} to compare local
statistics with those of the Ginibre ensemble. We had not yet completed
the proof when} GPT-Astra 6.2 suggested the cancellation in Girko's formula
used in the proof {of \eqref{eq:main}. We then worked with GPT-Astra 6.2 and 6.3 to check the proof and write the manuscript.}}

\subsection*{Acknowledgements} The research of G. C. is supported by the Italian Ministry of University and Research (MUR) - Fondo Italiano per la Scienza (FIS3) - 2024 Call (FIS-2024-07468), project UBLOCO, CUP F53C25000940001, and also partially supported by the MUR Excellence Department Project MatMod@TOV awarded to the Department of Mathematics, University of Rome Tor Vergata, CUP E83C23000330006. Additionally, G.C. thanks UMI (Unione Matematica Italiana), INdAM (Istituto Nazionale di Alta Matematica “Francesco Severi”), and the group GNFM. The research of L. E. and O. K. are supported by the ERC Advanced Grant “RMTBeyond” No.\ 101020331.

\section[Reduction to covariance estimates]{Proof of Theorem~\ref{thm:main}}\label{sec:reduction}

{In this section we reduce the proof of Theorem~\ref{thm:main} to
estimates on the logarithmic potential and on linear statistics near
$\partial\Omega$. We first split the integral in Girko's formula
\eqref{eq:intro-height} into three parts. We then approximate
$\bm 1_\Omega$ by smooth functions and cover the boundary by disks of
radius of order $r_d$. For distant disks we estimate the covariance
of increments of the logarithmic potential. For neighboring disks we
compare the covariance of the linear statistics directly with that
for a complex Ginibre matrix. We state the required estimates in
Section~\ref{sec:estimates} and deduce Theorem~\ref{thm:main} in
Section~\ref{sec:mainproof}.}

\subsection{Girko's formula and the choice of cutoffs}\label{sec:reduction-cutoffs}
\leavevmode{Let $\lambda_1^z\le\cdots\le\lambda_N^z$ be the singular values of
$X-z$, where $z\in\mathbf C$ stands for the scalar matrix $zI$.
We define the regularized logarithmic potential $U_\eta$ and its
normalized derivative $F_\eta^z$ by}
\begin{equation}\label{eq:potential}
 \begin{aligned}
 U_\eta(z)&\coloneqq \tfrac12\sum_{j=1}^N\log\big((\lambda_j^z)^2+\eta^2\big),
 &U_0(z)&\coloneqq \log|\det(X-z)|,\\
 F_\eta^z&\coloneqq \frac1N\sum_{j=1}^N\frac{\eta}{(\lambda_j^z)^2+\eta^2},
 &\partial_\eta U_\eta(z)&=NF_\eta^z\quad(\eta>0).
 \end{aligned}
\end{equation}
Writing $U_0(z)=\sum_j\log|z-\sigma_j|$ and using
$\Delta\log|\cdot|=2\pi\delta_0$ in the sense of distributions, we obtain Girko's
formula \cite{Girko}. With $\Delta\coloneqq \partial_x^2+\partial_y^2$, for $f\in C_c^2(\mathbf C)${ and any locally integrable function $P$ of the shift $z$}, we have
\begin{equation}\label{eq:girko}
 I_f(P)\coloneqq \frac1{2\pi}\int_{\mathbf C}\Delta f(z)P(z)\,\mathrm{d}^2 z,\qquad
 \mathcal{L}_N(f)\coloneqq \sum_{j=1}^N f(\sigma_j)=I_f(U_0).
\end{equation}
{We use two length scales in the $z$-plane. We smooth
$\bm 1_\Omega$ on the scale $h$ and distinguish neighboring and distant
parts of the boundary on the larger scale $r_d$. At each fixed $z$,
$\eta$ regularizes the singular values of $X-z$. Throughout the proof we take}
\begin{equation}\label{eq:scales}
 \begin{gathered}
 0<\delta_c\ll d_*\ll\delta_h\ll1,\qquad
 \delta_t\coloneqq 10\delta_h,\qquad \delta_a\coloneqq 4\delta_t,\\
 r_d\coloneqq N^{-1/2+d_*},\quad
 h\coloneqq N^{-3/4-\delta_h},\quad
 v_0\coloneqq N^{-1/4-2\delta_h},\quad
 \eta_0\coloneqq v_0/N,\quad
 \eta_c\coloneqq N^{-1+\delta_c}.
 \end{gathered}
\end{equation}
\oldtext
{Here we first choose $\delta_h>0$ sufficiently small, then $d_*>0$
sufficiently small depending on $\delta_h$, and finally $\delta_c>0$
sufficiently small depending on $d_*$. All these exponents are independent
of $N$.} {One could choose these exponents explicitly and thereby
obtain an admissible value of $\mu$ in \eqref{eq:main}. We do not
carry out this computation.}
The exponent $\delta_h$ determines the smoothing width and the lower cutoff {in Girko's formula}.
We use $\delta_t$ to choose the time {$t\sim N^{-1/2+\delta_t}$}
of the Gaussian evolution in \eqref{flow:scales} and $\delta_a$ to
separate the two cases in the comparison of entry laws in
Section~\ref{sec:bands} {according to whether the smaller
of the two rescaled lower cutoffs is below $N^{-\delta_a}$}.
The exponents denoted by $\xi$ can be taken arbitrarily small after these choices.
\oldtext
{To explain the choice of the cutoffs, write $v=N\eta$, so that
$v$ measures $\eta$ in units of the singular value spacing near zero.
We choose $v_0=N\eta_0$ so that the contribution of $U_{\eta_0}-U_0$
in Girko's formula has variance $o(\sqrt N)$, see \eqref{eq:varlow}.
Indeed, by \eqref{joint:log} the expectation of the product of these
differences at $z_1,z_2$ is bounded by $C_\xi N^\xi v_0^4$ for
$|z_1-z_2|\ge r_d$ and by $C_\xi N^\xi v_0^2$ otherwise. Integrating
against $|\Delta f(z_1)||\Delta f(z_2)|$ costs a factor $h^{-2}$.
For $|z_1-z_2|<r_d$ we gain an additional factor $r_d$ from the
restriction on $z_2$, see \eqref{low:boundary-mass}. Thus, up to a
factor $C_\xi N^\xi$, the two bounds are
$h^{-2}v_0^4=N^{1/2-6\delta_h}$ and
$h^{-2}r_dv_0^2=N^{1/2-2\delta_h+d_*}$. Both exponents are strictly
smaller than $1/2$. At the other endpoint, $N\eta_c=N^{\delta_c}$ is
large enough to apply the covariance estimate for two resolvent traces
in \cite[Proposition~7.1]{CEK} after comparison with a matrix with a
Gaussian component.}

{We divide $[\eta_0,\eta_c]$ into dyadic intervals with endpoints
$v_k/N$, where $v_k\coloneqq\min(2^kv_0,N^{\delta_c})$.
Let $J$ be the first index with $v_J=N^{\delta_c}$, so that
$J=\mathcal O(\log N)$. We denote the logarithmic remainder at $v/N$
by $\mathcal R_v$ and the increment on the $k$th interval by $B_k$,}
\begin{equation}\label{eq:regimes}
 \begin{aligned}
 \mathcal R_v(z)&\coloneqq U_{v/N}(z)-U_0(z),\qquad v>0,\\
 B_k(z)&\coloneqq U_{v_{k+1}/N}(z)-U_{v_k/N}(z)
       =N\int_{v_k/N}^{v_{k+1}/N}F_\eta^z\,\mathrm{d}\eta,\qquad 0\le k<J .
 \end{aligned}
\end{equation}
Summing the increments recovers $U_{\eta_c}-U_{\eta_0}$. Thus \eqref{eq:girko} gives
\oldtext
\begin{equation}\label{eq:telescope}
 \mathcal L_N(f)=I_f(U_{\eta_c})-I_f(\mathcal B)-I_f(\mathcal R_{v_0}),\qquad
 \mathcal B\coloneqq\sum_{k=0}^{J-1} B_k=U_{\eta_c}-U_{\eta_0}.
\end{equation}
\oldtext
{The first and last terms on the right-hand side of \eqref{eq:telescope}
correspond to $\eta\ge\eta_c$ and $0<\eta\le\eta_0$, respectively. Indeed,}
$\mathcal R_{v_0}(z)=N\int_0^{\eta_0}F_\eta^z\,\mathrm{d}\eta$ for almost every $z$, and
$I_f(U_{\eta_c})=-N\int_{\eta_c}^\infty I_f(F_\eta^\cdot)\,\mathrm{d}\eta$.
For the latter identity, use $\int\Delta f=0$ and the fact that
$U_\eta-N\log\eta\to0$ uniformly on the support of $f$ as $\eta\to\infty$ {for each realization of $X$ at fixed $N$, since $\lambda_j^z\le\|X\|+|z|$.}

{In the variance of $I_f(\mathcal B)$, the summation over $k$ gives rise to
$J^2$ covariances, including those of increments on different intervals.}
For a general pair of cutoffs, set
\begin{equation}\label{eq:band}
 B(z){\equiv B_{v,b}(z)}\coloneqq U_{b/N}(z)-U_{v/N}(z),\qquad a\coloneqq \min(v,1),\qquad D\coloneqq N|z_1-z_2|^2,
\end{equation}
where $v_0\le v\le b\le\min(2v,N^{\delta_c})$. The distance between the shifts in
units of the typical eigenvalue spacing $N^{-1/2}$ is $\sqrt D$.
\oldtext
For two such intervals, we write $B^{(i)}=B_{v_i,b_i}$ and
$a_i=\min(v_i,1)$, $i=1,2$. When using this notation, the indices $i$
distinguish the two intervals, which need not be consecutive in the sum
in \eqref{eq:telescope}.
\oldtext

The function $F_\eta^z$ in \eqref{eq:potential} is a normalized resolvent trace.
In terms of the Hermitization $H^z$ of $X-z$ and its resolvent $G^z$, we have
\begin{equation}\label{eq:herm}
 H^z\coloneqq \begin{pmatrix}0&X-z\\(X-z)^*&0\end{pmatrix},\qquad
 G^z(w)\coloneqq (H^z-w)^{-1},\qquad F_\eta^z=\langle\Im G^z(\mathrm{i}\eta)\rangle
                =\frac{\langle G^z(\mathrm{i}\eta)\rangle}{\mathrm{i}}.
\end{equation}
Here $\langle R\rangle$ is the trace of a square matrix $R$ divided by its dimension.
The last two identities in \eqref{eq:herm} follow by pairing the eigenvalues
$\pm\lambda_j^z$ of $H^z$.

{For complex-valued random variables $\zeta_1$, $\zeta_2$, we write
$\zeta_1^\circ\coloneqq\zeta_1-\mathbf E\zeta_1$,
$\|\zeta_1\|_p\coloneqq(\mathbf E|\zeta_1|^p)^{1/p}$ and
$\operatorname{Cov}(\zeta_1,\zeta_2)\coloneqq
\mathbf E[\zeta_1^\circ\overline{\zeta_2^\circ}]$.} We say that an event \emph{holds with very high probability} if its complement has
probability $\mathcal O_L(N^{-L})$ for every $L>0$. For $B\ge0$, we say that $A$ is \emph{stochastically dominated}
by $B$, and write $A\prec B$ or $A=\mathcal
O_\prec(B)$ when $|A|\le N^\xi B$ with very high probability for every $\xi>0$, uniformly in the stated
deterministic parameters. The notation $A\lesssim B$ means $A\le CB$, and $A\sim B$ means that both
$A\lesssim B$ and $B\lesssim A$. Constants may depend on the entry bounds and the fixed compact subset of
$\mathbf D$ containing the shifts.
{All estimates below with an arbitrary exponent $\xi>0$ are uniform in
the indicated deterministic parameters. We may use a smaller exponent
in each factor of a product or before summing over $\mathcal O((\log N)^2)$
pairs of intervals.}

\oldtext
\subsection[Smooth approximation and localization near the boundary]{Smooth approximation and localization near the boundary}\label{sec:reduction-smoothing}
\leavevmode\oldtext
{We apply \eqref{eq:telescope} to two smooth functions $f_h^-$ and
$f_h^+$ which bound $\bm 1_\Omega$ from below and above, respectively.
For the moment we let $h$ vary. Following \cite[Section~3.1]{CEK},
take a nonnegative $\omega\in C_c^\infty(\mathbf D)$ with integral one,
put $\omega_h\coloneqq h^{-2}\omega(\cdot/h)$ and define}
\begin{equation}\label{eq:envelopes}
 \begin{aligned}
 \Omega_{+2h}&\coloneqq \{z:\operatorname{dist}(z,\Omega)<2h\},&
 \Omega_{-2h}&\coloneqq \{z\in\Omega:\operatorname{dist}(z,\Omega^c)>2h\},\\
 f_h^\pm&\coloneqq \bm{1}_{\Omega_{\pm2h}}*\omega_h,&
 \mathcal T_s&\coloneqq \{z:\operatorname{dist}(z,\partial\Omega)<s\}.
 \end{aligned}
\end{equation}
Choose $h_0=h_0(\Omega)>0$ so that the closed $4h_0$-neighborhood of $\overline\Omega$ lies in $\mathbf
D$ and every point within distance $4h_0$ of $\partial\Omega$ has a unique nearest boundary point. Such a
choice is possible since the boundary is compact and $C^2$. The derivatives of
$f_h^\pm$ are supported in $\overline{\mathcal T}_{3h}$. To record their mass in a disk, we use the measures
\begin{equation}\label{eq:measures}
 \mu_f(\mathrm{d}z)\coloneqq |\nabla f(z)|\,\mathrm{d}^2 z,\qquad
 \nu_f(\mathrm{d}z)\coloneqq h|\Delta f(z)|\,\mathrm{d}^2 z .
\end{equation}

To pass from the variance of either smooth statistic $\mathcal L_N(f_h^\pm)$ to
that of $\mathcal N_\Omega$, it suffices to control the difference
$\mathcal L_N(f_h^+)-\mathcal L_N(f_h^-)$ in $L^2$. The next lemma is
a consequence of the reverse triangle inequality for the centered
statistics and the pointwise bound
$|\mathcal N_\Omega-\mathcal L_N(f_h^\pm)|\le\mathcal L_N(f_h^+-f_h^-)$,
cf.~\cite[Lemma~3.3]{CEK}.

\begin{lemma}[Removing the smoothing]\label{lem:portmanteau}
Suppose that $f_h^-\le\bm 1_\Omega\le f_h^+$ and put $p_h\coloneqq f_h^+-f_h^-$.
Then, for either sign,
\[
 \left(\sqrt{\operatorname{Var}[\mathcal N_\Omega]}
       -\sqrt{\operatorname{Var}[\mathcal L_N(f_h^\pm)]}\right)^2
 \le \|\mathcal L_N(p_h)\|_2^2
 =\operatorname{Var}[\mathcal L_N(p_h)]+(\mathbf E\mathcal L_N(p_h))^2 .
\]
In particular, if $\operatorname{Var}[\mathcal L_N(f_h^\pm)]=\mathcal O(\sqrt N)$,
$\operatorname{Var}[\mathcal L_N(p_h)]=o(\sqrt N)$ and
$\mathbf E\mathcal L_N(p_h)=o(N^{1/4})$, then
\[
 \operatorname{Var}[\mathcal N_\Omega]
 =\operatorname{Var}[\mathcal L_N(f_h^\pm)]+o(\sqrt N).
\]
\end{lemma}
The next proposition gives the required bound on the expectation of
$\mathcal L_N(p_h)$.
\oldtext

\begin{proposition}[Smoothing the count]\label{prop:smoothing}
For $N^{-1}\le h\le h_0$, the functions $f_h^\pm$ are supported in a fixed compact subset of $\mathbf D$
and satisfy $0\le f_h^-\le\bm{1}_{\Omega}\le f_h^+\le1$. For $f=f_h^\pm$ and $h\le R\le1$,
\begin{equation}\label{eq:tube}
 \begin{gathered}
 \mu_f(\mathbf C)+\nu_f(\mathbf C)\le C_\Omega,\qquad
 \sup_z\big[\mu_f(B(z,R))+\nu_f(B(z,R))\big]\le C_\Omega R,\\
 \|f_h^+-f_h^-\|_1\le C_\Omega h .
 \end{gathered}
\end{equation}
Moreover, for every $\xi>0$,
\begin{equation}\label{eq:front-gap}
 \mathbf E \mathcal{L}_N(f_h^+-f_h^-)\le C_{\Omega,\xi}N^{1+\xi}h .
\end{equation}
\end{proposition}

Proposition~\ref{prop:smoothing} is proved in Section~\ref{sec:smoothing} below.
\oldtext
At the width $h$ in \eqref{eq:scales}, \eqref{eq:front-gap} gives
\begin{equation}\label{eq:gap}
 0\le \mathbf E\mathcal L_N(p_h)\le C_{\Omega,\xi}N^{1/4-\delta_h+\xi}=o(N^{1/4})
\end{equation}
for $\xi<\delta_h$. {To verify the two variance bounds in
Lemma~\ref{lem:portmanteau}, we show that replacing $X$ by a complex
Ginibre matrix changes $\operatorname{Var}[\mathcal L_N(f)]$ by $o(\sqrt N)$
for each of the three test functions $f=f_h^-,f_h^+,p_h$, see \eqref{eq:front-envelopes}.}

{Although the derivatives of $f_h^\pm$ are supported near $\partial\Omega$,
the functions themselves equal one in the interior away from the boundary.
Decomposing $f_h^\pm$ directly into pieces of diameter $\mathcal O(r_d)$
would therefore require order $r_d^{-2}$ pieces. We first subtract
$f_0=\bm 1_\Omega*\omega_{r_d}$. Since $f_0$ varies on the larger scale
$r_d$, we can keep both Laplacians on $f_0$ in Girko's formula and show
that $\operatorname{Var}[\mathcal L_N(f_0)]=o(\sqrt N)$, see
Section~\ref{sec:mainproof}. The difference $f_h^\pm-f_0$ is supported
in $\mathcal T_{3r_d}$, so $\mathcal O(r_d^{-1})$ pieces suffice.
For $p_h$ no subtraction is needed since it is already supported in
$\overline{\mathcal T}_{3h}$.}

More precisely, take a nonnegative smooth partition of unity $(\psi_i)$ on
the square grid of mesh $r_d$ with centers $x_i\in r_d\mathbf Z^2$. We choose
$\operatorname{supp}\psi_i\subset B(x_i,C_*r_d)$, with $C_*$ fixed, and
$|\nabla^k\psi_i|\le C_kr_d^{-k}$. Such a partition is obtained by translating
a smooth compactly supported function positive on $[-1,1]^2$ over
$\mathbf Z^2$, dividing each translate by their sum and rescaling by $r_d$.
Keep only the indices for which the support meets $\overline{\mathcal T}_{3r_d}$,
and denote their set by $\mathcal I$. For $f=f_h^\pm$ or $p_h$, define
\begin{equation}\label{eq:pieces}
 f_0\coloneqq
 \begin{cases}
 \bm 1_\Omega*\omega_{r_d},& f=f_h^\pm,\\
 0,& f=p_h ,
 \end{cases}
 \qquad
 g\coloneqq f-f_0,\qquad
 g_i\coloneqq\psi_i g,\qquad g=\sum_{i\in\mathcal I}g_i .
\end{equation}
We call an ordered pair $(i,j)$ \emph{near} if $|x_i-x_j|\le(2C_*+2)r_d$,
and \emph{far} otherwise. In particular $(i,i)$ is a near pair, and for
every far pair the distance between the supports is at least $2r_d$.
The grid squares centered at the $x_i$, $i\in\mathcal I$, are disjoint up
to their boundaries and lie in $\mathcal T_{(C_*+5)r_d}$. This strip has area
$\mathcal O(r_d)$ by Lemma~\ref{sm:geometry} below. Since each $x_i$ has at most
a constant number of grid points within distance $(2C_*+2)r_d$, we have
\begin{equation}\label{eq:pairnumber}
 |\mathcal I|\lesssim r_d^{-1},\qquad
 \#\{(i,j)\in\mathcal I^2:(i,j)\text{ is near}\}\lesssim r_d^{-1}.
\end{equation}

We record the bounds on the derivatives of the functions in \eqref{eq:pieces}.
For $q=f,f_0,g$, the measures in \eqref{eq:measures} satisfy
\begin{equation}\label{eq:massbounds}
 \mu_q(\mathbf C)+\nu_q(\mathbf C)\lesssim 1,\qquad
 \mu_q(B(z,r))+\nu_q(B(z,r))\lesssim r,\qquad r\ge h .
\end{equation}
For $f_0$ these bounds also hold with $r_d$ in place of $h$ in both the
definition of $\nu_{f_0}$ and the restriction on $r$. In addition,
\begin{equation}\label{eq:patch}
 \begin{aligned}
 \|g_i\|_\infty&\le1,\qquad
 \|\nabla g_i\|_1\lesssim r_d,\qquad
 \|\Delta g_i\|_1\lesssim r_d/h,\\
 \sum_{i\in\mathcal I}|\nabla g_i(z)|
 &\le |\nabla g(z)|+C r_d^{-1}\bm 1_{\mathcal T_{4r_d}}(z).
 \end{aligned}
\end{equation}
In particular the measure
$\mu(\mathrm{d}z)\coloneqq\sum_i|\nabla g_i(z)|\,\mathrm{d}^2z$
satisfies $\mu(\mathbf C)\lesssim1$ and $\mu(B(z,r))\lesssim r$ for $r\ge h$.

To check these assertions, recall that for $s=h,r_d$,
\[
 |\mathcal T_{3s}|\lesssim s,\qquad
 |\mathcal T_{3s}\cap B(z,r)|\lesssim \min\{r^2,rs\},
\]
by \eqref{sm:area} below and the area of the disk. The first and second
derivatives of $f_0$ vanish off $\mathcal T_{2r_d}$ and are bounded by $C/r_d$
and $C/r_d^2$, respectively. This proves \eqref{eq:massbounds} for $f_0$,
including the range $h\le r<r_d$. For $f$ use \eqref{eq:tube}, and then take
the difference to obtain the assertion for $g$. In a disk of radius $C_*r_d$
we have $\int |\nabla g|\lesssim r_d$ and $\int|\Delta g|\lesssim r_d/h$.
Using the product rule in this disk, we obtain
\[
 \|\nabla(\psi_i g)\|_1\lesssim r_d+r_d^{-1}r_d^2,\qquad
 \|\Delta(\psi_i g)\|_1\lesssim r_d/h+r_d^{-1}r_d+r_d^{-2}r_d^2.
\]
At each $z$ at most a bounded number of functions $\psi_i$ are nonzero.
Summing $|\nabla(\psi_i g)|\le \psi_i|\nabla g|+|g||\nabla\psi_i|$ gives the
last bound of \eqref{eq:patch}. The assertion on $\mu$ follows by integration.

\subsection[Estimates for the logarithmic potential and the local statistics]{Estimates for the logarithmic potential and the local statistics}\label{sec:estimates}
\leavevmode{We now state the estimates needed in the proof of Theorem~\ref{thm:main}.
The first three propositions concern the three terms in \eqref{eq:telescope}.
For $q=f,f_0,g$ they allow us to neglect the two endpoints and the
statistic $\mathcal L_N(f_0)$ when computing the leading term of the
variance. For $q=g_i$ we use the bounds on the endpoints to recover
$\mathcal L_N(g_i)$ on each disk.}
\oldtext

\begin{proposition}[Lower endpoint]\label{prop:low}
\oldtext
For every $\xi>0$ and the functions from \eqref{eq:pieces} we have
\begin{align}
 \mathbf E|I_q(\mathcal R_{v_0})|^2
 &\le C_{\Omega,\xi}N^\xi h^{-2}(v_0^4+r_d v_0^2),\qquad q=f,f_0,g,\label{eq:varlow}\\
 \|I_{g_i}(\mathcal R_{v_0})\|_2
 &\le C_{\Omega,\xi}N^\xi r_d v_0/h,\qquad i\in\mathcal I .\label{eq:lowpatch}
\end{align}
\end{proposition}

\oldtext
\begin{proposition}[Covariance at separated shifts]\label{prop:middle}
Let $z_1,z_2$ belong to a fixed compact subset of $\mathbf D$ and
$D=N|z_1-z_2|^2$. For every $\xi>0$ and any two increments as in
\eqref{eq:band}, we have
\begin{equation}\label{eq:varmiddle}
 \left|\operatorname{Cov}\big(B^{(1)}(z_1),B^{(2)}(z_2)\big)\right|
 \le C_\xi N^{4\delta_c+\xi}a_1a_2\big(D^{-1}+N^{-1/2-6\delta_h}\big),
 \qquad D\ge N^{d_*} .
\end{equation}
For {$e,e'\in\mathbf C$ with} $|e|=|e'|=1$ write $\partial_e$ for differentiation along the line
$z+xe$, $x\in\mathbf R$. For the sum $\mathcal B$ in \eqref{eq:telescope},
\begin{equation}\label{eq:gradfar}
 \left|\operatorname{Cov}\big(\partial_e\mathcal B(z_1),\partial_{e'}\mathcal B(z_2)\big)\right|
 \le C_\xi N^{4\delta_c+\xi}\big(|z_1-z_2|^{-2}+N^{1/2-6\delta_h}\big),
 \qquad |z_1-z_2|\ge r_d .
\end{equation}
\end{proposition}
\oldtext

\begin{proposition}[Upper endpoint]\label{meso:endpoint}
\oldtext
Let $q\in C_c^2(\mathbf C)$ be real valued with support in a fixed compact
subset of $\mathbf D$. Suppose that
$\mu_q(\mathbf C)\lesssim {1}$ and $\mu_q(B(z,r))\lesssim r$ for $r\ge h$.
Then for every $\xi>0$,
\begin{equation}\label{eq:varupper}
 \operatorname{Var}[I_q(U_{\eta_c})]\le C_\xi {\mu_q(\mathbf C)} N^{1/2-\delta_c/2+\xi}.
\end{equation}
The constant can depend on the constants in the two bounds on $\mu_q$.
\end{proposition}

\oldtext
For near pairs we compare the full statistics $\mathcal L_N(g_i)$ with
the corresponding statistics for a complex Ginibre matrix with entry
variance $1/N$. We use subscripts $X$ and $\mathrm{Gin}$ to distinguish
the two expectations, variances and covariances.
\begin{proposition}[Covariance for near pairs]\label{prop:local}
For the tests from \eqref{eq:pieces}, uniformly in $i\in\mathcal I$,
\begin{equation}\label{eq:ginpatch}
 \operatorname{Var}_{\mathrm{Gin}}[\mathcal L_N(g_i)]\le C_\Omega r_d\sqrt N .
\end{equation}
Uniformly in near pairs $(i,j)$, as $N\to\infty$,
\begin{equation}\label{eq:local}
 \operatorname{Cov}_X\big(\mathcal L_N(g_i),\mathcal L_N(g_j)\big)
 =\operatorname{Cov}_{\mathrm{Gin}}\big(\mathcal L_N(g_i),\mathcal L_N(g_j)\big)+o(1).
\end{equation}
\end{proposition}
\oldtext

{We prove Proposition~\ref{prop:low} in Section~\ref{joint:section} by
estimating the probability that the least singular values at two shifts
are simultaneously small. The proof of Proposition~\ref{prop:middle}
occupies Sections~\ref{flow:section}--\ref{sec:bands}. We first bound
the covariance after a short Gaussian evolution and then compare it
with the covariance for the original matrix. In Section~\ref{sec:bands}
we combine the two estimates and differentiate the covariance in both
shifts. To prove Proposition~\ref{meso:endpoint} in Section~\ref{sec:upper},
we integrate the covariance of two resolvent traces over $[\eta_c,1]^2$
and use the averaged local law at $\eta=1$. Finally, in
Section~\ref{sec:local} we deduce Proposition~\ref{prop:local} from
estimates on the one- and two-point functions of a matrix with a
Gaussian component. We prove these estimates in Section~\ref{sec:nearMO}.}

\subsection{Proof of Theorem~\ref{thm:main}}\label{sec:mainproof}

\leavevmode{We first show that for the smooth approximations $f_h^\pm$ and
their difference $p_h$ we have}
\begin{equation}\label{eq:front-envelopes}
 \operatorname{Var}_X[\mathcal L_N(f)]
 =\operatorname{Var}_{\mathrm{Gin}}[\mathcal L_N(f)]+o(\sqrt N),
 \qquad f=f_h^-,\ f_h^+,\ p_h .
\end{equation}
The estimates up to the comparison of the near pairs apply to both ensembles,
so we omit the subscripts on expectation and variance for the moment.
All the estimates with a little-$o$ below are uniform in the indicated
indices. We take $0<\xi<\delta_c/10$ in the final bounds.

{We start with the two endpoints in \eqref{eq:telescope}. For $q=f,f_0,g$,
we combine \eqref{eq:varlow} and \eqref{eq:varupper} with
$\mu_q(\mathbf C)\lesssim1$ from \eqref{eq:massbounds}.
With the choices in \eqref{eq:scales} this gives}
\begin{equation}\label{eq:ends}
 \begin{aligned}
 \mathbf E|I_q(\mathcal R_{v_0})|^2
   &\lesssim_\xi N^\xi(N^{1/2-6\delta_h}+N^{1/2-2\delta_h+d_*})=o(\sqrt N),\\
 \operatorname{Var}[I_q(U_{\eta_c})]
   &\lesssim_\xi N^{1/2-\delta_c/2+\xi}=o(\sqrt N).
 \end{aligned}
\end{equation}
For $q=g_i$ use \eqref{eq:lowpatch} and \eqref{eq:varupper} with {$\mu_{g_i}(\mathbf C)\lesssim r_d$}.
Indeed $\|\nabla g_i\|_1\lesssim r_d$ by \eqref{eq:patch} and $\mu_{g_i}\le\mu$.
It follows that
\begin{equation}\label{eq:ends-piece}
 \begin{aligned}
 \|I_{g_i}(\mathcal R_{v_0})\|_2
   &\lesssim_\xi N^\xi r_d v_0/h=N^{-\delta_h+d_*+\xi}=o(1),\\
 \operatorname{Var}[I_{g_i}(U_{\eta_c})]
   &\lesssim_\xi r_d N^{1/2-\delta_c/2+\xi}=o(r_d\sqrt N).
 \end{aligned}
\end{equation}

{Next we show that smoothing on the larger scale $r_d$ gives
$\operatorname{Var}[\mathcal L_N(f_0)]=o(\sqrt N)$.}
By \eqref{eq:telescope} and \eqref{eq:ends} it suffices to estimate
$\operatorname{Var}[I_{f_0}(\mathcal B)]$. In this case we can keep
both Laplacians on $f_0$. With $\nu(\mathrm{d}z)=r_d|\Delta f_0(z)|\,\mathrm{d}^2z$
we have
\[
 (2\pi)^2\operatorname{Var}[I_{f_0}(\mathcal B)]
 \le r_d^{-2}\iint
   |\operatorname{Cov}(\mathcal B(z_1),\mathcal B(z_2))|\,
   \nu(\mathrm{d}z_1)\nu(\mathrm{d}z_2).
\]
For $|z_1-z_2|\le r_d$, the covariance is bounded by $C_\xi N^\xi$.
Indeed, writing $\mathcal B=(U_{\eta_c}-U_1)-(U_{\eta_0}-U_1)$, we use
{the bound $\|(U_y(z)-U_1(z))^\circ\|_2\le C_\xi N^{\xi/2}$ for
$y=\eta_c,\eta_0$, see \eqref{eq:center}, and apply Cauchy--Schwarz.}
For $|z_1-z_2|>r_d$
we sum \eqref{eq:varmiddle} over the $J^2$ pairs, using $a_i\le1$.
For any measure $\tau$ with $\tau(B(z,r))\lesssim r$ for $r\ge r_d$ we have
\begin{equation}\label{eq:annuli}
 \int_{|z-w|\ge r_d}\frac{\tau(\mathrm{d}w)}{|z-w|^2}
 \le\sum_{k\ge0}\frac{\tau(B(z,2^{k+1}r_d))}{(2^kr_d)^2}
 \lesssim r_d^{-1}.
\end{equation}
Since $\nu(\mathbf C)\lesssim1$ and $\nu(B(z,r))\lesssim r$ for $r\ge r_d$
by \eqref{eq:massbounds} with $h$ replaced by $r_d$, we obtain
\begin{align*}
 \operatorname{Var}[I_{f_0}(\mathcal B)]
 &\lesssim_\xi N^{4\delta_c+\xi}r_d^{-2}
      \left(r_d+\frac1{Nr_d}+N^{-1/2-6\delta_h}\right)\\
 &= N^{4\delta_c+\xi}
       \big(N^{1/2-d_*}+N^{1/2-3d_*}+N^{1/2-6\delta_h-2d_*}\big)
 =o(\sqrt N).
\end{align*}
In the last step we used $4\delta_c+\xi<d_*$.

{It remains to compare the variances of $I_g(\mathcal B)$ in the two
ensembles. Indeed, writing $f=f_0+g$ and applying \eqref{eq:telescope}
to $g$ gives}
\begin{equation}\label{eq:reduced}
 \big\|\mathcal L_N(f)^\circ+I_g(\mathcal B)^\circ\big\|_2
 \le \|\mathcal L_N(f_0)^\circ\|_2+\|I_g(U_{\eta_c})^\circ\|_2
      +\|I_g(\mathcal R_{v_0})^\circ\|_2=o(N^{1/4}).
\end{equation}
Set ${\mathcal J_i}=I_{g_i}(\mathcal B)$, so that $I_g(\mathcal B)=\sum_{i\in\mathcal I} {\mathcal J_i}$.
{We first sum the covariances over far pairs. For each such pair
$(i,j)$, one integration by parts in each variable gives}
\begin{equation}\label{eq:parts}
 (2\pi)^2\operatorname{Cov}({\mathcal J_i},{\mathcal J_j})=
 \sum_{a,b=1}^2\iint
 \partial_a g_i(z)\partial_b g_j(w)
 \operatorname{Cov}\big(\partial_a\mathcal B(z),\partial_b\mathcal B(w)\big)
 \,\mathrm{d}^2z\,\mathrm{d}^2w .
\end{equation}
Here we use the two real coordinate derivatives. The cutoffs in $\mathcal B$
are positive, so each derivative is deterministically bounded for fixed $N$,
as follows also from the resolvent formula in Section~\ref{sec:bands}.
Throughout the integral $|z-w|\ge 2r_d$. With
$\mu(\mathrm{d}z)=\sum_i|\nabla g_i(z)|\,\mathrm{d}^2z$ as in
\eqref{eq:patch}, we use \eqref{eq:gradfar} and \eqref{eq:annuli} to conclude
\begin{align}
 \sum_{(i,j)\,\mathrm{far}}|\operatorname{Cov}({\mathcal J_i},{\mathcal J_j})|
 &\lesssim_\xi N^{4\delta_c+\xi}
  \iint_{|z-w|\ge r_d}\big(|z-w|^{-2}+N^{1/2-6\delta_h}\big)\,\mu(\mathrm{d}z)\mu(\mathrm{d}w)
       \nonumber\\
 &\lesssim_\xi N^{4\delta_c+\xi}\big(r_d^{-1}+N^{1/2-6\delta_h}\big)
 =o(\sqrt N).
 \label{eq:farsum}
\end{align}

{Thus only near pairs contribute to the leading term. For each such pair
we replace $\mathcal J_i$ by $-\mathcal L_N(g_i)$ in the covariance.
By \eqref{eq:telescope} and \eqref{eq:ends-piece},}
\[
 \big\|{\mathcal J_i}^\circ+\mathcal L_N(g_i)^\circ\big\|_2
 =\big\|I_{g_i}(U_{\eta_c})^\circ-I_{g_i}(\mathcal R_{v_0})^\circ\big\|_2
 =o\big((r_d\sqrt N)^{1/2}\big).
\]
Taking $i=j$ in Proposition~\ref{prop:local}, we get
$\operatorname{Var}[\mathcal L_N(g_i)]\lesssim r_d\sqrt N$ under both laws.
In particular $\|{\mathcal J_i}^\circ\|_2\lesssim (r_d\sqrt N)^{1/2}$.
Cauchy--Schwarz and then \eqref{eq:local} give, for every near pair and
under either law,
\begin{align}
 \operatorname{Cov}({\mathcal J_i},{\mathcal J_j})
 &=\operatorname{Cov}\big(\mathcal L_N(g_i),\mathcal L_N(g_j)\big)
            +o(r_d\sqrt N)\nonumber\\
 &=\operatorname{Cov}_{\mathrm{Gin}}\big(\mathcal L_N(g_i),\mathcal L_N(g_j)\big)
            +o(r_d\sqrt N).
 \label{eq:replace-pair}
\end{align}
There are $\mathcal O(r_d^{-1})$ near pairs by \eqref{eq:pairnumber}. Thus
the errors sum to $o(\sqrt N)$. Moreover, \eqref{eq:ginpatch} gives
\[
 \sum_{(i,j)\,\mathrm{near}}
 \left|\operatorname{Cov}_{\mathrm{Gin}}\big(\mathcal L_N(g_i),\mathcal L_N(g_j)\big)\right|
 \le C_\Omega r_d^{-1}\cdot r_d\sqrt N=C_\Omega\sqrt N .
\]
Combining \eqref{eq:farsum} and \eqref{eq:replace-pair}, we conclude
that $\operatorname{Var}[I_g(\mathcal B)]\lesssim\sqrt N$ in both ensembles
and that the two variances differ by $o(\sqrt N)$. For any square
integrable real $V,W$,
\begin{equation}\label{eq:change-var}
 |\operatorname{Var}[V]-\operatorname{Var}[W]|
 \le \|(V-W)^\circ\|_2\,\big(\|V^\circ\|_2+\|W^\circ\|_2\big).
\end{equation}
Use this with $V=\mathcal L_N(f)$ and $W=-I_g(\mathcal B)$. By
\eqref{eq:reduced} the first factor is $o(N^{1/4})$, and the second is
$\mathcal O(N^{1/4})$. This proves \eqref{eq:front-envelopes}.

{To return to the count $\mathcal N_\Omega$, we apply
Lemma~\ref{lem:portmanteau} to both ensembles.
By \eqref{eq:reduced} and the bound on $\operatorname{Var}[I_g(\mathcal B)]$,
we have $\operatorname{Var}[\mathcal L_N(f_h^\pm)]=\mathcal O(\sqrt N)$.
In view of \eqref{eq:gap}, it remains to estimate the variance of
$\mathcal L_N(p_h)$.} For Ginibre, the
projection identity \eqref{local:gin-projection} proved in
Section~\ref{sec:local} below gives
\[
 \operatorname{Var}_{\mathrm{Gin}}[\mathcal L_N(p_h)]
 \le \mathbf E_{\mathrm{Gin}}\mathcal L_N(p_h^2)
 \le \mathbf E_{\mathrm{Gin}}\mathcal L_N(p_h)=o(N^{1/4}).
\]
Indeed $0\le p_h\le1$, so the mixed product $-2p_h(z)p_h(w)$ in that
identity is nonpositive. By \eqref{eq:front-envelopes} with $f=p_h$,
the variance of $\mathcal L_N(p_h)$ is $o(\sqrt N)$ also for $X$.
Thus Lemma~\ref{lem:portmanteau} and \eqref{eq:front-envelopes} give
\begin{equation}\label{eq:front-sharp}
 \operatorname{Var}_X[\mathcal N_\Omega]
 =\operatorname{Var}_X[\mathcal L_N(f_h^-)]+o(\sqrt N)
 =\operatorname{Var}_{\mathrm{Gin}}[\mathcal L_N(f_h^-)]+o(\sqrt N)
 =\operatorname{Var}_{\mathrm{Gin}}[\mathcal N_\Omega]+o(\sqrt N).
\end{equation}
\oldtext

It remains to check the error bound in \eqref{eq:main}. We retain the
powers of $N$ in the preceding estimates. Choose $\gamma>0$ so small
that $4\gamma<\delta_c/2-\xi$.
By \eqref{eq:ends}, \eqref{eq:ends-piece} and the bound on
$\operatorname{Var}[I_{f_0}(\mathcal B)]$ above, we have
\[
 \big\|\mathcal L_N(f)^\circ+I_g(\mathcal B)^\circ\big\|_2
 \lesssim N^{1/4-2\gamma},\qquad
 \big\|\mathcal J_i^\circ+\mathcal L_N(g_i)^\circ\big\|_2
 \lesssim (r_d\sqrt N)^{1/2}N^{-2\gamma}.
\]
Thus the Cauchy--Schwarz errors in \eqref{eq:replace-pair} sum to
$\mathcal O(N^{1/2-2\gamma})$. The $o(1)$ errors in \eqref{eq:local}
sum to $o(r_d^{-1})=o(N^{1/2-d_*})$ by \eqref{eq:pairnumber}.
Together with \eqref{eq:farsum} and \eqref{eq:change-var} this gives
an error of order at most $N^{1/2-2\gamma}$ in \eqref{eq:front-envelopes}.
Applying this estimate to $p_h$ and using \eqref{eq:gap} and the Ginibre
variance bound for $\mathcal L_N(p_h)$ above, we obtain
$\|\mathcal L_N(p_h)\|_2\lesssim N^{1/4-\gamma}$ under both laws.
Lemma~\ref{lem:portmanteau} then gives an error of order at most
$N^{1/2-\gamma}$ in \eqref{eq:front-sharp}. {Finally, let $J(u)$
be the area of the symmetric difference of $\Omega$ and $\Omega-u$.
The Ginibre variance formula \eqref{local:sharp-Gin} integrates
$N J(w/\sqrt N)$ against a Gaussian weight. Hence the $\mathcal O(|u|^2)$
remainder in the expansion of $J(u)$ in Remark~\ref{local:constant}
contributes only $\mathcal O_\Omega(1)$ to the variance.} This proves
\eqref{eq:main} with $\mu=\gamma$.
\oldtext
\qed
\oldtext

\section[Small singular values at two shifts]{Small singular values at two shifts}\label{joint:section}

{In this section we prove Proposition~\ref{prop:low}. Recall from
\eqref{eq:regimes} that the error in regularizing the logarithmic
potential at $v/N$, $0<v\le1$, is}
\begin{equation}\label{low:notation}
 \mathcal R_v(z)\mathrel{=} U_{v/N}(z)-U_0(z)
     =\frac12\sum_{j=1}^N
          \log\left(1+\frac{v^2}{(N\lambda_j^z)^2}\right).
\end{equation}
Since $\mathcal R_{v_0}(z)\ge0$, the {second moment} in Proposition~\ref{prop:low} is bounded by
$(2\pi)^{-2}$ times the integral of
$\mathbf E[\mathcal R_{v_0}(z_1)\mathcal R_{v_0}(z_2)]$ against
$|\Delta {q}(z_1)|\,|\Delta {q}(z_2)|\,\mathrm{d}^2z_1\,\mathrm{d}^2z_2$,
{for $q=f,f_0$ or $g$ as in \eqref{eq:pieces},}
{by \eqref{eq:girko}. The summands in \eqref{low:notation} are
largest when $N\lambda_j^z$ is small. For $|z_1-z_2|\ge r_d$, the joint
lower-tail bound \eqref{joint:result} for the least singular values
gives a factor $v_0^2+N^{-1}$ at each shift, see \eqref{joint:log}
with $d=2d_*$. For closer shifts we obtain just one such factor by
Cauchy--Schwarz and the second moment bound \eqref{eq:logmoment},
but we gain a factor $r_d$ upon integration by \eqref{eq:massbounds}.
For a single $g_i$ the support of $\Delta g_i$ lies in a disk of
radius $Cr_d$, so the bound at one shift suffices.}

\subsection[Moments of the logarithmic remainder]{Moments of the logarithmic remainder}\label{low:moment-proof}
Throughout the section the shifts $z,z_1,z_2$ belong to a fixed compact subset of
$\mathbf D$. Write $T_z\coloneqq N\lambda_1^z$ and recall $D$ from \eqref{eq:band}.
We first state the lower-tail estimates. Their proof, by conditioning
on all but one column of $X$, is given in Section~\ref{low:tail-proof}.

\begin{lemma}[Lower tails at one and two shifts]\label{joint:tail}\label{lem:onepoint}
Let $p_N(x)\coloneqq \min\{1,x^2+N^{-1}\}$ for $x\ge0$. For $d,\xi>0$ and $x,y\ge0$,
\begin{align}
 \mathbf P(T_z\le x)&\le C_\xi N^\xi p_N(x),\label{eq:onepoint}\\
 \mathbf P(T_{z_1}\le x,\ T_{z_2}\le y)
 &\le C_{d,\xi}N^\xi p_N(x)p_N(y),\qquad D\ge N^d .\label{joint:result}
\end{align}
Under the density assumption in \eqref{eq:entry}, \cite[(5.6)]{CEK} also gives
\begin{equation}\label{eq:polytail}
 \mathbf P(T_z\le x)\le C N^B x^{2\mathfrak{a}/(1+\mathfrak{a})},\qquad 0<x\le1,
\end{equation}
for a constant $B$ depending only on the density parameters.{\renewcommand{\thefootnote}{\textcolor{black}{\arabic{footnote}}}{\footnote{{Here $\mathfrak{a}>0$ is the exponent in the density bound $\|\rho_\chi\|_{1+\mathfrak{a}}\le N^{\mathfrak{b}}$ for the rescaled entry $\chi$ in \eqref{eq:entry}.}}}}
\end{lemma}

{Integrating these tail estimates gives the following moment bounds.
We use the moment bounds for $\mathcal R_v$ at one and two shifts
in \eqref{eq:logmoment} and \eqref{joint:log} to prove
Proposition~\ref{prop:low}. The second moment bound for $F_\eta^z$
in \eqref{eq:Fmoment} allows us to estimate $\mathbf E\Delta U_\eta$
in the proof of Lemma~\ref{lem:mean}.
We prove Lemma~\ref{joint:remainder} after Proposition~\ref{prop:low}.}

\begin{lemma}[Moments of the logarithmic remainder and trace]\label{joint:remainder}\label{lem:one-moments}
For $N^{-K}\le v\le1$, fixed $p\ge1$, and $K,d,\xi>0$,
\begin{align}
 \mathbf E[\mathcal R_v(z)^p] &\le C_{p,K,\xi}N^\xi(v^2+N^{-1}),\label{eq:logmoment}\\
 \mathbf E[\mathcal R_v(z_1)\mathcal R_v(z_2)] &\le C_{K,d,\xi}N^\xi
 \begin{cases}
 (v^2+N^{-1})^2,&D\ge N^d,\\
 v^2+N^{-1},&\text{all }z_1,z_2 .
 \end{cases}\label{joint:log}
\end{align}
At $\eta=N^{-3/2}$ we also have
\begin{equation}\label{eq:Fmoment}
 \mathbf E (F^z_\eta)^2\le C_\xi N^\xi .
\end{equation}
\end{lemma}

\begin{proof}[Proof of Proposition~\ref{prop:low}]
Take $v=v_0=N^{{-1/4-2\delta_h}}$ in \eqref{low:notation}. Since $\eta_0=v_0/N$,
\eqref{eq:regimes} gives $\mathcal R_{v_0}(z)=U_{\eta_0}(z)-U_0(z)$.
At this cutoff $v_0^2=N^{{-1/2-4\delta_h}}$ dominates the $N^{-1}$ error
in the lower-tail estimate{ \eqref{joint:result}}. Thus \eqref{joint:log} {with $d=2d_*$} gives
\begin{equation}\label{low:split-scales}
 \mathbf E[\mathcal R_{v_0}(z_1)\mathcal R_{v_0}(z_2)]\le C_{\xi}N^\xi
 \begin{cases}
 v_0^4,& |z_1-z_2|\ge r_d,\\
 v_0^2,& |z_1-z_2|<r_d.
 \end{cases}
\end{equation}
\oldtext
Since $\mathcal R_{v_0}(z)\ge0$, we {may} take
absolute values of the two factors $\Delta {q}$ in \eqref{eq:girko}.
With the measure $\nu_{{q}}$ from \eqref{eq:measures}, we obtain
\begin{equation}\label{low:variance-integral}
 (2\pi)^2\mathbf E|I_q(\mathcal R_{v_0})|^2
 \le h^{-2}\iint \mathbf E[\mathcal R_{v_0}(z_1)\mathcal R_{v_0}(z_2)]\,\nu_q(\mathrm{d}z_1)\nu_q(\mathrm{d}z_2).
\end{equation}
\oldtext
For $|z_1-z_2|\ge {r_d}$, the mass of the region of integration is at most
$\nu_{{q}}(\mathbf C)^2\le C_\Omega$. For $|z_1-z_2|<{r_d}$ we integrate first
over $z_2$. Since $h\le {r_d}\le1$, {\eqref{eq:massbounds}} gives
\begin{equation}\label{low:boundary-mass}
 \int \nu_q(B(z_1,r_d))\,\nu_q(\mathrm{d}z_1)
 \le C_\Omega r_d\nu_q(\mathbf C)\le C_\Omega r_d.
\end{equation}
\oldtext
Applying the two lines of \eqref{low:split-scales}{ in \eqref{low:variance-integral}} on the respective
regions and using {\eqref{low:boundary-mass} and} $h^{-2}=N^{{3/2+2\delta_h}}$ now gives
\begin{equation}\label{low:variance-final}
 \mathbf E|I_q(\mathcal R_{v_0})|^2\le C_{\Omega,\xi}N^\xi h^{-2}
       (v_0^4+r_d v_0^2)
 = C_{\Omega,\xi}N^\xi\big(N^{1/2-6\delta_h}+N^{1/2-2\delta_h+d_*}\big).
\end{equation}
This proves \eqref{eq:varlow}.

To prove \eqref{eq:lowpatch}, we use \eqref{eq:logmoment} with $p=2$, which gives
$\|\mathcal R_{v_0}(z)\|_2\le C_\xi N^\xi v_0$. By the triangle inequality
and \eqref{eq:patch} we obtain
\[
 \|I_{g_i}(\mathcal R_{v_0})\|_2
 \le \frac{1}{2\pi}\int |\Delta g_i(z)|\,\|\mathcal R_{v_0}(z)\|_2\,\mathrm{d}^2z
 \le C_{\Omega,\xi}N^\xi\frac{r_d v_0}{h}.
\]
\oldtext
\end{proof}

To deduce Lemma~\ref{joint:remainder} from the lower-tail estimates of
Lemma~\ref{joint:tail}, we also need bounds on the higher singular values in
\eqref{low:notation}. We use the local law and the rigidity estimates of
\cite[Proposition~4.1 and (4.3)--(4.5)]{CEK}.
Recall from \eqref{eq:herm} that $G^z(w)=(H^z-w)^{-1}$.
For $\eta\coloneqq N^{-1+\kappa}$, $0<\kappa<1$, with very high probability
\begin{equation}\label{eq:one-local}
 \max_{a,b}|G^z_{ab}(\mathrm{i}\eta)|\le C,\qquad
 \min_a\Im G^z_{aa}(\mathrm{i}\eta)\ge c,\qquad
 \lambda_j^z\ge cj/N\quad(N^\kappa\le j\le N).
\end{equation}
Indeed, rigidity gives $\lambda_j^z\sim j/N$ for
$N^\kappa\le j\le c_1N$ with $c_1>0$ small, and monotonicity extends
the lower bound to $j>c_1N$. {Given Lemma~\ref{joint:tail} and the rigidity bound in
\eqref{eq:one-local}, the proof below uses only elementary tail integration and summation.}

\begin{proof}[Proof of Lemma~\ref{joint:remainder}]
Put $L_z\coloneqq \log(1+v^2/T_z^2)$. In \eqref{low:notation} each of the first
$\lfloor N^\kappa\rfloor$ summands is bounded by $L_z$ because $\lambda_j^z\ge\lambda_1^z$ and the logarithm in \eqref{low:notation} decreases with $\lambda_j^z$. For the
remaining summands, \eqref{eq:one-local} and $\log(1+x)\le x$ give a
total bound of at most $Cv^2\sum_{j>N^\kappa}j^{-2}$. Thus
\begin{equation}\label{low:split-log}
 0\le \mathcal R_v(z)\le N^\kappa L_z+C v^2
 \quad\text{with very high probability},\qquad
 \mathcal R_v(z)\le N L_z\quad\text{{deterministically}}.
\end{equation}
For $s\ge1$ the event $L_z>s$ implies
$T_z<v/\sqrt{e^s-1}\le C e^{-s/2}$. By \eqref{eq:polytail}{, for fixed $q\ge1$ we have}
{\begin{equation}\label{low:exponential-tail}
 {\mathbf P(L_z>s)\le CN^B e^{-cs}\quad(s\ge1),\qquad}
 \mathbf E L_z^q=q\int_0^\infty s^{q-1}\mathbf P(L_z>s)\,\mathrm{d}s .
\end{equation}}
The contribution from $0\le s\le C_0\log N$ is at most $(C_0\log N)^q$.
Above $C_0\log N$ the bound {in \eqref{low:exponential-tail}} gives a bounded contribution for $C_0$
sufficiently large. {Hence}
{\begin{equation}\label{low:log-moment-rough}
 \mathbf E L_z^q\le C_q(1+\log N)^q\qquad{(q\ge1).}
\end{equation}}
Given $A>0$, choose ${s_N}\coloneqq C_A\log N$ so large that the contribution of
$L_z>{s_N}$ to each moment under consideration is $\mathcal O(N^{-A})$,
even after multiplication by the powers of $N$ in \eqref{low:split-log}.
The same error bound holds on the complement of the rigidity event by
Cauchy--Schwarz, using {\eqref{low:log-moment-rough}}.
{Indeed, on an event $\mathcal A$, the deterministic bound in \eqref{low:split-log} gives
{\begin{equation}\label{low:bad-event}
 \mathbf E[\mathcal R_v(z)^p\bm 1_{\mathcal A}]
 \le N^p(\mathbf E L_z^{2p})^{1/2}\mathbf P(\mathcal A)^{1/2}.
\end{equation}}
For the exceptional event, $\mathbf P(\mathcal A)=\mathcal O_D(N^{-D})$ for every $D>0$,
which absorbs the factor $N^p(1+\log N)^p${ in \eqref{low:bad-event}}. For the product at two shifts, apply
$2xy\le x^2+y^2$ and take $\mathcal A$ to be the union of the two exceptional events.}

It remains to estimate $L_z\wedge {s_N}$. For $s>0$ set
$g(s)\coloneqq p_N(v/\sqrt{e^s-1})$. Lemma~\ref{joint:tail} gives
\begin{equation}\label{low:log-tails}
 \begin{aligned}
 \mathbf P(L_z>s)&\le C N^\epsilon g(s),\\
 \mathbf P(L_{z_1}>s,L_{z_2}>t)&\le C_d N^\epsilon g(s)g(t)
 \qquad(D\ge N^d).
 \end{aligned}
\end{equation}
To integrate {the tail bounds \eqref{low:log-tails}}, use $g(s)\le1$ for $s\le v^2$,
$g(s)\le v^2/s+N^{-1}$ for $v^2<s\le1$, and
$g(s)\le Cv^2e^{-s}+N^{-1}$ for $s>1$. Since $v\ge N^{-K}$, it follows that
{\begin{equation}\label{low:tail-mass}
 \int_0^{s_N} g(s)\,\mathrm{d}s\le C_{A,K}(v^2+N^{-1})(1+\log N).
\end{equation}}
Integrating the first tail in \eqref{low:log-tails} against
$ps^{p-1}\,\mathrm{d}s$ on $[0,{s_N}]$ and the second against
$\mathrm{d}s\,\mathrm{d}t$ on $[0,{s_N}]^2$, we obtain
\begin{equation}\label{low:log-layer}
 \begin{aligned}
 \mathbf E(L_z\wedge {s_N})^p
 &\le C N^\epsilon p{s_N}^{p-1}\int_0^{s_N} g(s)\,\mathrm{d}s,\\
 \mathbf E[(L_{z_1}\wedge {s_N})(L_{z_2}\wedge {s_N})]
 &\le C_d N^\epsilon\bigg(\int_0^{s_N} g(s)\,\mathrm{d}s\bigg)^2
 \qquad(D\ge N^d).
 \end{aligned}
\end{equation}
Insert \eqref{low:log-layer}{ together with \eqref{low:tail-mass}} in \eqref{low:split-log}. In the one-shift bound
the deterministic term is at most $C_pv^{2p}\le C_pv^2$.
For the product, each cross term is bounded by
$C v^2 N^\kappa\mathbf E L_{z_i}$ and the deterministic term by $Cv^4$.
Choosing $\epsilon$ and $\kappa$ small compared with $\xi/(p+2)$
proves \eqref{eq:logmoment} and the first line of \eqref{joint:log}.
For arbitrary shifts the second line follows by Cauchy--Schwarz and
\eqref{eq:logmoment} with $p=2$.

For the trace estimate \eqref{eq:Fmoment}, choose $v=N^{-1/2}$, so that $\eta=v/N=N^{-3/2}$. On the
rigidity event{ in \eqref{eq:one-local}} the same splitting gives
\begin{equation}\label{low:trace-scale}
 F^z_\eta=\sum_{j=1}^N\frac v{(N\lambda_j^z)^2+v^2}
 \le N^\kappa\frac v{T_z^2+v^2}+Cv.
\end{equation}
On $T_z\le v$, the square of $v/(T_z^2+v^2)$ is at most $v^{-2}$,
and \eqref{eq:onepoint} bounds the probability by $CN^\epsilon v^2$,
since $N^{-1}=v^2$. On $2^jv<T_z\le2^{j+1}v$, $j\ge0$, the
corresponding bounds are $2^{-4j}v^{-2}$ and
$CN^\epsilon 2^{2j}v^2$. The resulting geometric series gives
$\mathbf E[v^2/(T_z^2+v^2)^2]\le CN^\epsilon$. On the complement
of the rigidity event use the deterministic bound $F^z_\eta\le N/v$.
Taking $2\kappa+\epsilon<\xi${ in \eqref{low:trace-scale}} proves \eqref{eq:Fmoment}.
\end{proof}

We conclude by bounding the covariance of $\mathcal B(z_1)$ and
$\mathcal B(z_2)$ for nearby shifts in the estimate of
$\operatorname{Var}[I_{f_0}(\mathcal B)]$ preceding \eqref{eq:reduced}.
For $|z_1-z_2|\le r_d$ the integration in $z_2$ gives a factor $r_d$,
so a bound of order $N^\xi$ on the covariance suffices. Writing
$\mathcal B=(U_{\eta_c}-U_1)-(U_{\eta_0}-U_1)$, we obtain this bound by
Cauchy--Schwarz from the following estimate with $p=2$ and exponent
$\xi/2$. For any fixed $p\ge1$ and $\xi>0$, uniformly in $z$ in a
fixed compact subset of $\mathbf D$, we have
\begin{equation}\label{eq:center}
 \big\|(U_y(z)-U_1(z))^\circ\big\|_p\le C_{p,\xi}N^\xi,\qquad 0\le y\le1.
\end{equation}
We also use \eqref{eq:center} for the centered increments in
\eqref{col:two-segments} and to bound the moments of the number of
eigenvalues in a disk, see \eqref{local:disk-count}.

To prove \eqref{eq:center}, first let $N^{-1}\le u\le1$. The averaged
local law \cite[Proposition~4.1, (4.1)]{CEK} gives
$Nu(F_u^z-\Im m^z(\mathrm{i}u))=\mathcal O_\prec(1)$, where $m^z$
is the normalized trace of the deterministic approximation to $G^z$.
Let $\widetilde F_u^z$ denote the same trace as $F_u^z$ for an
independent copy of $X$, and let $\widetilde{\mathbf E}$ denote
expectation over this copy alone. Subtracting the two estimates
cancels the deterministic term, so that
$Nu(F_u^z-\widetilde F_u^z)=\mathcal O_\prec(1)$. Since both $NuF_u^z$
and $Nu\widetilde F_u^z$ lie in $[0,N]$, the contribution of the
exceptional event to any fixed moment is negligible. Moreover, for
fixed $X$ we have $\widetilde{\mathbf E}\widetilde F_u^z=\mathbf E F_u^z$.
Applying Jensen's inequality to this conditional expectation gives
\[
 \mathbf E|Nu(F_u^z)^\circ|^p
 =\mathbf E\big|\widetilde{\mathbf E}\big[Nu(F_u^z-\widetilde F_u^z)\big]\big|^p
 \le\mathbf E\widetilde{\mathbf E}\big|Nu(F_u^z-\widetilde F_u^z)\big|^p
 \le C_{p,\xi}N^{p\xi/2}.
\]
For $1/N\le y\le1$, \eqref{eq:potential} and the triangle inequality yield
\[
 \big\|(U_y(z)-U_1(z))^\circ\big\|_p
 \le\int_y^1\|Nu(F_u^z)^\circ\|_p\,\frac{\mathrm{d}u}{u}
 \le C_{p,\xi}N^{\xi/2}\log N .
\]
For $0\le y<1/N$ we split the difference at $1/N$. Since
$0\le U_{1/N}(z)-U_y(z)\le\mathcal R_1(z)$,
\eqref{eq:logmoment} with $v=1$ gives
$\|(U_{1/N}(z)-U_y(z))^\circ\|_p\le 2\|\mathcal R_1(z)\|_p
\le C_{p,\xi}N^{\xi/2}$. This proves \eqref{eq:center}.
\oldtext

\subsection[Joint lower tail of the least singular values]{Joint lower tail of the least singular values}\label{low:tail-proof}
\leavevmode{We now prove Lemma~\ref{joint:tail}. The key is to
project the same column at both shifts. To see the reduction at a single
shift, write $\mathbf c_i$ for the columns of $X-z$, let $\mathbf v$
be a unit right singular vector corresponding to $\lambda_1^z$, and
denote by $\mathcal H_j$ the span of all columns except $\mathbf c_j$.}
Projecting $(X-z)\mathbf v=\sum_i\mathbf v(i)\mathbf c_i$ onto ${\mathcal H}_j^\perp$ gives
{\begin{equation}\label{low:distance-reduction}
 |\mathbf v(j)|\,\operatorname{dist}(\mathbf c_j,{\mathcal H}_j)
 \le \|(X-z)\mathbf v\|_2=\lambda_1^z.
\end{equation}}
{Thus a small $\lambda_1^z$ forces $\mathbf c_j$ to be close to
$\mathcal H_j$ whenever $|\mathbf v(j)|$ is sufficiently large.
This reduction was used at one shift in \cite[Lemma~3.5]{RVdistance}
and at two shifts, with the same column, in \cite[Corollary~3.2 and
Proposition~4.3]{Han}. Here the two thresholds $x,y$ in
\eqref{joint:result} may differ, the real and imaginary parts of each
entry may be dependent, and the shifts may be as close as $N^{-1/2+d/2}$.}

{{Fix $j$ and condition on all columns of $X$ except the $j$th,
denoted by $\mathbf x_j$. At each shift $z_i$, the retained columns
of $X-z_i$ span a hyperplane $\mathcal H_j(z_i)$ almost surely.}
Choose a unit {vector $\mathbf q_i$ orthogonal to the retained columns and determined by them.} If
$\mathbf e_j$ is the $j$th coordinate vector, then
{\begin{equation}\label{low:fixed-normal}
 \operatorname{dist}\bigl(\mathbf x_j-z_i\mathbf e_j,{\mathcal H}_j(z_i)\bigr)
   =\bigl|\mathbf q_i^*(\mathbf x_j-z_i\mathbf e_j)\bigr|,
 \qquad i=1,2.
\end{equation}}
Thus both distances{ in \eqref{low:fixed-normal}} depend on the same random column $\mathbf x_j$, while the
two normals are fixed under the conditioning. Lemma~\ref{lem:concentration}
bounds the probability that both distances are small when {all} the coordinates of
the normals are small and their Gram matrix, the matrix of scalar products
$(\mathbf q_i^*\mathbf q_h)_{i,h=1}^2$, has smallest eigenvalue at least $1/2$.} We verify these conditions in
Lemma~\ref{joint:angle} using the local law and the singular vector overlap
bound {from} \cite[(4.23)]{CEK}.

\begin{lemma}[Concentration of one or two projections]\label{lem:concentration}
Let $m\in\{1,2\}$ and let $\mathbf{q}_1,\ldots,\mathbf{q}_m\in\mathbf C^N$
be unit vectors whose Gram matrix is bounded below by $I_m/2${, where $I_m$ is the $m\times m$ identity matrix}. Write
$b\coloneqq \max_\ell\|\mathbf{q}_\ell\|_\infty$ and let $\boldsymbol\chi$
have independent coordinates {distributed as the rescaled entry $\chi$
in \eqref{eq:entry}}. For $r_\ell\ge0$,
\begin{equation}\label{joint:conditional}
 \sup_{a\in\mathbf C^m}
 \mathbf P\bigl(|\mathbf{q}_\ell^*\boldsymbol\chi-a_\ell|\le r_\ell,\ 1\le\ell\le m\bigr)
 \le C\prod_{\ell=1}^m\min\{1,r_\ell^2+b^2\}.
\end{equation}
\end{lemma}

\begin{proof}
For $\phi(k)\coloneqq \mathbf E\exp(\mathrm{i} \Re (\bar k\chi))$,
\eqref{eq:entry} gives $\mathbf E(\Re(\bar k\chi))^2=|k|^2/2$.
The third moment bound{ in \eqref{eq:entry}} then yields
$|\phi(k)|^2=1-|k|^2/2+\mathcal O(|k|^3)$. In particular{, for some $c,c_0>0$,}
{\begin{equation}\label{low:single-fourier}
 |\phi(k)|\le e^{-c|k|^2}\qquad {(|k|\le c_0).}
\end{equation}}
For $Z\coloneqq (\mathbf{q}_\ell^*\boldsymbol\chi)_{\ell=1}^m$, the arguments
of the characteristic functions in the product for $\phi_Z(t)$ are
the coordinates of $\sum_\ell t_\ell\mathbf{q}_\ell$.
If $\max_\ell|t_\ell|\le c_0/(mb)$, independence{, \eqref{low:single-fourier}} and the Gram bound give
\begin{equation}\label{low:joint-fourier}
 |\phi_Z(t)|\le \exp\!\left(-c\Big\|\sum_\ell t_\ell \mathbf{q}_\ell\Big\|_2^2\right)
 \le \exp\!\left(-\tfrac c2\sum_\ell|t_\ell|^2\right).
\end{equation}
{To use \eqref{low:joint-fourier}, we bound each disk indicator by a
function with Fourier support in the range of that estimate.} The function $K(x)\coloneqq \prod_{j=1}^2(\sin x_j/x_j)^2$ on $\mathbf R^2$
is nonnegative, is bounded below on the unit disk, and has bounded,
compactly supported Fourier transform. Put $h_\ell\coloneqq \max(r_\ell,C_0 b)$.
{Identifying $\mathbf C$ with $\mathbf R^2$, write $K_h(x)\coloneqq K(x/h)$.
Since $r_\ell\le h_\ell$, the lower bound on $K$ gives
{\begin{equation}\label{low:majorant}
 \prod_{\ell=1}^m\bm{1}_{\{|Z_\ell-a_\ell|\le r_\ell\}}
 \le C\prod_{\ell=1}^m K_{h_\ell}(Z_\ell-a_\ell).
\end{equation}}
Fix $A$ such that $\widehat K$ is supported in $\{|t|\le A\}$.
Taking $C_0\ge mA/c_0$ gives
{\begin{equation}\label{low:support}
 \widehat{K_h}(t)=h^2\widehat K(ht),\qquad
 \operatorname{supp}\widehat{K_{h_\ell}}
 \subset\{|t|\le A/h_\ell\}\subset\{|t|\le c_0/(mb)\}.
\end{equation}}}
{Applying Fourier inversion to \eqref{low:majorant} and using \eqref{low:support} and \eqref{low:joint-fourier}, we obtain}
\begin{equation}\label{low:fourier-ball}
 \mathbf P\bigl(|Z_\ell-a_\ell|\le r_\ell,\ 1\le\ell\le m\bigr)
 \le C\prod_\ell h_\ell^2
       \int_{\max |t_\ell|\le c_0/(mb)}|\phi_Z(t)|\,\mathrm{d}t
 \le C'\prod_\ell h_\ell^2 .
\end{equation}
{Let $J\coloneqq\{\ell:r_\ell^2+b^2<1\}$. The event in
\eqref{joint:conditional} is contained in the event that
$|Z_\ell-a_\ell|\le r_\ell$ for every $\ell\in J$. Set $t_\ell=0$ for $\ell\notin J$ in
\eqref{low:joint-fourier} and apply \eqref{low:fourier-ball} to the projections indexed by $J$.
Since $h_\ell^2\le C(r_\ell^2+b^2)$, this yields
\[
 \mathbf P\bigl(|Z_\ell-a_\ell|\le r_\ell,\ \ell\in J\bigr)
 \le C\prod_{\ell\in J}(r_\ell^2+b^2)
 = C\prod_{\ell=1}^m\min\{1,r_\ell^2+b^2\}.
\]
For $J=\varnothing$ the product is one and the bound is immediate.}
\end{proof}

{For Lemma~\ref{joint:tail} we need only the unit normal to the retained
columns at each shift. It is the left singular vector with singular value zero.
In Section~\ref{sec:column}, the Gram matrix in \eqref{col:low-projection}
involves the first $m$ left singular vectors at each shift. We therefore
estimate the norm of the product of the orthogonal projections onto their
two spans. This norm is the largest absolute scalar product between unit
vectors from the respective spans.}

\begin{lemma}[Singular vectors after deleting one column]\label{joint:angle} {Fix $j\in[N]$.}
For ${\zeta}\in\{z_1,z_2\}$ let $Y_{{\zeta}}$ be the matrix obtained by deleting
column $j$ of $X-{\zeta}$. {Write
$s_1(\zeta)\le\cdots\le s_{N-1}(\zeta)$ for its singular values and
$\mathbf h_1^\zeta,\ldots,\mathbf h_{N-1}^\zeta$ for corresponding
orthonormal left singular vectors. Set $s_0(\zeta)=0$ and let
$\mathbf h_0^\zeta$ be a unit vector spanning $\ker Y_\zeta^*$.}
There is a {sufficiently small} constant $c>0${, independent of $N$,} such that, uniformly in $j$,
\begin{equation}\label{low:delocalization}
 {\max_{0\le i\le N-1:\,s_i(\zeta)\le c}
           \|\mathbf h_i^\zeta\|_\infty}\prec N^{-1/2}{.}
\end{equation}
Let $P_{{\zeta}}$ {denote the orthogonal projection onto the span of the
$m\coloneqq\lfloor N^a\rfloor$ left singular vectors with the smallest singular
values, counting the null vector first.} If $D\ge N^d${, where $D=N|z_1-z_2|^2$ as in \eqref{eq:band},} and
$0<a<b<\min(d/2,1)$, then, with $k\coloneqq \lfloor N^b\rfloor$,
\begin{equation}\label{joint:rectangleangle}
 \|P_{z_1}P_{z_2}\|\prec \sqrt{m/k}+k/\sqrt D .
\end{equation}
In particular $\|P_{z_1}P_{z_2}\|\le 1/2$ with very high probability.
\end{lemma}

\begin{proof}
The Hermitization of $Y_{{\zeta}}$ is obtained from $H^{{\zeta}}$ by deleting
row and column $p\coloneqq N+j$. {Denote this minor by $H^{\zeta,(p)}$.} Write {$G^{(p)}(w)$ for the resolvent of this minor at spectral
parameter $w$. At $w=E+\mathrm{i}\eta$,} with
$\eta\coloneqq N^{-1+\epsilon}$ and $|E|\le 2c$, the entrywise local law
\cite[Proposition~4.1]{CEK} gives $\max_{u,v}|G^{{\zeta}}_{uv}|\le C$ and
$\Im G^{{\zeta}}_{pp}\ge c'$ with very high probability. Here $c$ is chosen
so that the limiting density is bounded below throughout $[-2c,2c]$
for {both shifts $z_1,z_2$.} The resolvent identity gives
\begin{equation}\label{low:minor-resolvent}
 G^{(p)}_{ii}=G^{{\zeta}}_{ii}-G^{{\zeta}}_{ip}G^{{\zeta}}_{pi}/G^{{\zeta}}_{pp}=\mathcal O(1),\qquad i\ne p.
\end{equation}
To obtain \eqref{low:minor-resolvent} for all $|E|\le c$, take a grid of mesh $N^{-4}$.
A union bound gives the estimates{ in \eqref{low:minor-resolvent}} on the grid. Between grid points each
resolvent varies in norm by at most $N^{-4}\eta^{-2}$. {We suppress the shift superscript $\zeta$ on the singular vectors in this paragraph.}
If $\mathbf h$ and $\mathbf v$ are corresponding unit left and right
singular vectors of $Y_{{\zeta}}$ {with singular value $s>0$}, then
$2^{-1/2}(\mathbf h,\pm\mathbf v)$ are unit eigenvectors of its Hermitization
at $\pm s$. For a unit $\mathbf h\in\ker Y_{{\zeta}}^*$, the vector $(\mathbf h,0)$
is a unit eigenvector {of $H^{\zeta,(p)}$} at zero.
At a positive singular value $s\le c$, the spectral expansion of
$\Im G^{(p)}_{ii}(s+\mathrm{i}\eta)$ bounds
$|\mathbf h(i)|^2/(2\eta)$ from above. At $s=0$ the same expansion
bounds $|\mathbf h(i)|^2/\eta$ from above. Since $\epsilon>0$ can be
arbitrarily small, {\eqref{low:minor-resolvent} proves} \eqref{low:delocalization}.

We next compare vectors in $\operatorname{Ran}P_{{\zeta}}$ to {left singular
vectors of $B-\zeta$, where $B\coloneqq X_{-j,-j}$ is the $(N-1)\times(N-1)$
matrix obtained by deleting row and column $j$ of $X$. For $t=1,2$ let
$\mathbf u_i^{z_t}$ be the unit left singular vector corresponding to the
$i$th smallest singular value of $B-z_t$. {Multiplying $B$ and
both shifts by $\sqrt{N/(N-1)}$ normalizes the entry variance to
$1/(N-1)$ and leaves both the singular vectors and $D$ unchanged.
We may therefore apply \cite[(4.23)]{CEK} to obtain}}
{
\begin{equation}\label{low:square-minor-overlap}
 {\big|\langle\mathbf u_i^{z_1},\mathbf u_h^{z_2}\rangle\big|^2
       \prec \frac1{D+|i-h|},\qquad 1\le i,h\le k.}
\end{equation}}
For a unit
$\mathbf p\in\operatorname{Ran}P_{{\zeta}}$, remove coordinate $j$ and
write the resulting vector as $\mathbf p_{-j}$.
{The first $m$ singular values of $Y_\zeta$, counting zero first,
are $0,s_1(\zeta),\ldots,s_{m-1}(\zeta)$. Since $Y_\zeta^*Y_\zeta$
is a principal minor of $(X-\zeta)^*(X-\zeta)$, interlacing and
rigidity give $s_{m-1}(\zeta)\le\lambda_m^\zeta\prec m/N$.
Thus $\|Y_\zeta^*\mathbf p\|\prec m/N$ and, with very high probability,
all $m$ singular values lie in $[0,c]$.}
By Cauchy--Schwarz and \eqref{low:delocalization}, $|\mathbf p(j)|\prec\sqrt{m/N}$.
{Let $\mathbf r\in\mathbf C^{N-1}$ be the column vector whose adjoint
is the $j$th row of $X$ with its $j$th entry removed. Expanding $Y_\zeta^*\mathbf p$
by rows gives}
\begin{equation}\label{low:block-vector}
 (B-{\zeta})^*\mathbf p_{-j}=Y_{{\zeta}}^*\mathbf p-{\mathbf p(j)\mathbf r}.
\end{equation}
Let $s_i$, $\mathbf u_i$ and $\mathbf v_i$ be the singular values,
in increasing order, and the corresponding left and right singular
vectors of $B-{\zeta}$. {Both $\mathbf u_i$ and $\mathbf v_i$ are column vectors.
Let $Q_\zeta$ denote the orthogonal projection onto the span of}
$\mathbf u_1,\ldots,\mathbf u_k$. Conditionally on $B$, the entries
of $\mathbf r$ are independent and centered. {With this conditioning,
each $\mathbf v_i$ is fixed. For every integer $p\ge1$ we have{, uniformly in $1\le i\le N-1$,}
{\begin{equation}\label{low:row-moment}
 \mathbf E\!\left[\left|\sum_{a=1}^{N-1}
 \overline{\mathbf r(a)}\,\mathbf v_i(a)\right|^{2p}\,\middle|\,B\right]
 \le C_p N^{-p}.
\end{equation}}
Indeed, in the moment expansion any index that occurs only once gives zero.
For the remaining terms, \eqref{eq:entry} supplies the factor $N^{-p}$,
and the sums of products of coefficients are bounded using
$\sum_a|\mathbf v_i(a)|^2=1$. For any $\delta>0$, Markov's inequality{ applied to \eqref{low:row-moment}} and a union bound over
$i$ give a probability at most $C_pN^{1-2p\delta}$ that any of these
linear forms exceeds $N^{-1/2+\delta}$ in absolute value. Since $p$ is
arbitrary, we obtain} $\max_i|{\langle\mathbf r,\mathbf v_i\rangle}|\prec N^{-1/2}${,
where $\langle\mathbf r,\mathbf v_i\rangle=\mathbf r^*\mathbf v_i$}.
Rigidity gives $s_i\gtrsim i/N$ for $i>k$ with very high probability.
Expanding \eqref{low:block-vector} in the right singular vectors and
dividing the $i$-th coefficient by $s_i$ for $i>k$, we find
\begin{equation}\label{low:complement}
 \|(I-Q_{{\zeta}})\mathbf p_{-j}\|
 \le s_{k+1}^{-1}\|Y_{{\zeta}}^*\mathbf p\|
   + |\mathbf p(j)|\bigg(\sum_{i>k}
          |{\langle\mathbf r,\mathbf v_i\rangle}|^2 s_i^{-2}\bigg)^{1/2}
 \prec m/k+\sqrt{m/k}.
\end{equation}
In the second term{ of \eqref{low:complement}} the sum over $i>k$ is bounded using
$\sum_{i>k}i^{-2}\le 1/k$.

{To pass from scalar products to projections, let $R_t$ be an orthogonal
projection and let the columns $\mathbf e_{t,i}$ of $U_t$ form an orthonormal
basis of its range, for $t=1,2$. Since $R_t=U_tU_t^*$, we have
{
\begin{equation}\label{low:projection-product}
\begin{aligned}
 \|R_1R_2\|
 &=\sup_{\substack{\mathbf h_t\in\operatorname{Ran}R_t,\ \|\mathbf h_t\|=1\\t=1,2}}
       |\langle\mathbf h_1,\mathbf h_2\rangle|=\|U_1^*U_2\| \\
 &\le\|U_1^*U_2\|_{\mathrm{HS}}
   =\bigg(\sum_{i,j}|\langle\mathbf e_{1,i},\mathbf e_{2,j}\rangle|^2\bigg)^{1/2}.
\end{aligned}
\end{equation}}
{Taking $R_t=Q_{z_t}$, we use \eqref{low:square-minor-overlap}
to bound each of the $k^2$ scalar products by
$\mathcal O_\prec(D^{-1/2})$. Hence}}
$\|Q_{z_1}Q_{z_2}\|\prec k/\sqrt D$. For any unit
$\mathbf p_{{\zeta}}\in\operatorname{Ran}P_{{\zeta}}$ we may thus bound
{\begin{equation}\label{low:unit-projection}
 |\langle\mathbf p_{z_1},\mathbf p_{z_2}\rangle|
 \le |\mathbf p_{z_1}(j)\mathbf p_{z_2}(j)|+\|Q_{z_1}Q_{z_2}\|
       +\sum_{{\zeta}\in\{z_1,z_2\}}\|(I-Q_{{\zeta}})\mathbf p_{{\zeta},-j}\|.
\end{equation}}
{The bounds in \eqref{low:complement} and \eqref{low:unit-projection} are uniform} in the two unit vectors. Applying the supremum
formula {\eqref{low:projection-product}} with $R_t=P_{z_t}$ and using $m/N\le m/k\le\sqrt{m/k}$ proves \eqref{joint:rectangleangle}.
\end{proof}

\begin{proof}[Proof of Lemma~\ref{joint:tail}]
We consider {either a single shift $z_1$ ($m=1$) or a pair of shifts
$z_1,z_2$ ($m=2$)} with $D\ge N^d$.
{If $x_i\ge1$, the factor $p_N(x_i)$ equals one and dropping
the condition $T_{z_i}\le x_i$ only increases the probability on the left.
This reduces the two-shift bound to the one-shift bound when just one
threshold is below one. If both thresholds are at least one, the bound is
immediate. We may therefore take $x_i<1$ at every retained shift.}
Fix $0<\theta<1/4$ and $0<{{\varepsilon}}<\theta/8$ with $4\theta+4{{\varepsilon}}<\xi$,
and put $b\coloneqq N^{-\theta}$. To use the same column at all shifts, we need
a common set of coordinates on which the corresponding right singular
vectors are large. On the {joint event $\bigcap_{i=1}^m\{T_{z_i}\le1\}$}, we show that,
up to an event of negligible probability, at least $N/3$ coordinates have
modulus at least $b/\sqrt N$ in every vector under consideration.

Fix one shift ${\zeta}$ and {choose} an orthonormal basis of right
singular vectors $\mathbf v_1,\ldots,\mathbf v_N$ of $X-\zeta$, ordered by increasing
singular value. {Write $\mathbf v_\zeta\coloneqq\mathbf v_1$ for the least
right singular vector at this shift.} {{At $\eta=N^{-1+{{\varepsilon}}}$,}
the spectral decomposition of $H^\zeta$ gives, for each $j\in[N]$,
{\begin{equation}\label{low:right-expansion}
 \Im G^\zeta_{N+j,N+j}(\mathrm{i}\eta)
 =\sum_{k=1}^N \frac{\eta\,|\mathbf v_k(j)|^2}{(\lambda_k^\zeta)^2+\eta^2}.
\end{equation}}
On $T_\zeta\le1$ we have $\lambda_1^\zeta\le N^{-1}\le\eta$. Keeping the $k=1$ term{ in \eqref{low:right-expansion}}
and using \eqref{eq:one-local} thus gives $|\mathbf v_\zeta(j)|^2\le 2C\eta$
for all $j$, whence}
$\|\mathbf v_{{\zeta}}\|_\infty\le N^{-1/2+{{\varepsilon}}}$ with very high probability.
{We next show that, except on an event of negligible probability,
$T_\zeta\le1$ implies that fewer than $\lceil N/4\rceil$ coordinates
of $\mathbf v_\zeta$ have modulus below $b/\sqrt N$. Following
\cite[Proposition~4.1]{RVnogaps}, we argue by deleting small
coordinates.}
If at least $\lceil N/4\rceil$
coordinates have modulus below $b/\sqrt N$, delete this many and
normalize the remaining vector. The deleted part has norm at most $b$.
The normalized vector is therefore within distance $3b$ of
$\mathbf v_{{\zeta}}$, has support of size at most $3N/4$, and has sup
norm at most $2N^{-1/2+{{\varepsilon}}}$.

{Fix a support $S\subset[N]$ with $|S|\le3N/4$. Among the unit vectors
supported on $S$ with sup norm at most $2N^{-1/2+{{\varepsilon}}}$, choose a maximal family
$\mathcal H_S$ whose members have pairwise Euclidean distances greater than $b$.
We call the members of $\mathcal H_S$ centers. By maximality, every such unit
vector is within distance $b$ of a center, so $\mathcal H_S$ is a $b$-net.}
{In the coordinate subspace $\mathbf C^S$, the balls of radius $b/2$
about the centers are disjoint and lie in the ball of radius $1+b/2$ about the
origin. Comparing their $2|S|$-dimensional volumes gives
{\begin{equation}\label{low:net-size}
 |\mathcal H_S|\le (1+2/b)^{2|S|}\le (C/b)^{3N/2}.
\end{equation}}} By the trace
moment bound $\mathbf E\operatorname{Tr}(XX^*)^p\le C_pN$ and
Markov's inequality, $\|X-{\zeta}\|\le N^{{\varepsilon}}$ with very high probability.
{If the proposed deletion is possible, some center $\mathbf h$ is within
distance $3b+b=4b$ of $\mathbf v_\zeta$. On the event $\|X-\zeta\|\le N^{{\varepsilon}}$,
the triangle inequality and $\|(X-\zeta)\mathbf v_\zeta\|=\lambda_1^\zeta\le N^{-1}$ give}
$\|(X-{\zeta})\mathbf h\|\le N^{-1}+4bN^{{\varepsilon}}\le u$, where $u\coloneqq 6bN^{{\varepsilon}}$.
{For each fixed center $\mathbf h$, the variables
$W_i\coloneqq\sqrt N((X-\zeta)\mathbf h)_i$ are independent since they
depend on different rows of $X$. Applying \eqref{joint:conditional}
to one projection gives}
$\mathbf P(|W_i|\le s)\le C(s^2+4N^{-1+2{{\varepsilon}}})$ uniformly in the
deterministic shift of the linear form. Hence,
\begin{equation}\label{low:net-moment}
 \mathbf E e^{-|W_i|^2/u^2}
 \le\int_0^\infty 2s u^{-2}e^{-s^2/u^2}C(s^2+4N^{-1+2{{\varepsilon}}})\,\mathrm{d}s
 \le C'u^2 .
\end{equation}
{If $\|(X-\zeta)\mathbf h\|\le u$, then $\sum_i|W_i|^2/u^2\le N$.
By Markov's inequality and \eqref{low:net-moment}, the probability of
this event is at most $(eC'u^2)^N$ for each $\mathbf h$.
Summing over the centers in \eqref{low:net-size} and at most $2^N$
supports, we obtain the upper bound}
\begin{equation}\label{low:net-prob}
 2^N(C/b)^{3N/2}(e C'u^2)^N
 \le \big[C''N^{-\theta/2+2{{\varepsilon}}}\big]^N .
\end{equation}
Consequently{, by \eqref{low:net-prob}}, except on an event of probability $\mathcal O_A(N^{-A})$
for every $A>0$, fewer than $\lceil N/4\rceil$ coordinates can be
small at each shift with $T_{z_i}\le1$. On $\bigcap_i\{T_{z_i}\le1\}$,
\begin{equation}\label{low:shared-coords}
 J\coloneqq \{j:\min_{1\le i\le m}|\mathbf v_{z_i}(j)|\ge b/\sqrt N\}
 \quad\text{satisfies}\quad |J|\ge N-m\lceil N/4\rceil\ge N/3
\end{equation}
for all sufficiently large $N$. {Indeed, outside the exceptional event each singular vector excludes
at most $\lceil N/4\rceil$ indices from $J$. Every remaining index gives a
column that we can use at all $m$ shifts.}

Let $\mathbf c_j({\zeta})$ be the $j$-th column of $X-{\zeta}$ and
$\mathbf q_{{\zeta}}$ a unit vector spanning $\ker Y_{{\zeta}}^*$. {Indeed, deleting row $j$ from $Y_\zeta$ gives a square minor
whose determinant is a nonzero polynomial in entries with a joint density.
Hence $Y_\zeta$ has rank $N-1$ almost surely, and $\ker Y_\zeta^*$ is
one-dimensional. To fix the phase of $\mathbf q_\zeta$, project the
standard basis vectors onto {$\ker Y_\zeta^*$} in their natural order and normalize
the first nonzero projection. This choice depends measurably on the
retained columns alone.} Since $\mathbf q_{{\zeta}}$ is
orthogonal to every retained column, we have
\begin{equation}\label{low:distance-column}
 |\mathbf v_{{\zeta}}(j)|\,|\mathbf q_{{\zeta}}^*\mathbf c_j({\zeta})|
   = |\mathbf q_{{\zeta}}^*(X-{\zeta})\mathbf v_{{\zeta}}|
   \le T_{{\zeta}}/N.
\end{equation}
Thus{, by \eqref{low:distance-column} and \eqref{low:shared-coords},} on $\bigcap_i\{T_{z_i}\le x_i\}$ every $j\in J$ satisfies
$|S_j(z_i)|\le x_i/b$ for all $i$, where
$S_j({\zeta})\coloneqq \sqrt N\mathbf q_{{\zeta}}^*\mathbf c_j({\zeta})$.
{On the joint lower-tail event, every $j\in J$ therefore contributes
one to the sum below. Outside the exceptional event in \eqref{low:shared-coords},
{\begin{equation}\label{low:distance-count}
 \sum_{j=1}^N \prod_{i=1}^m \bm{1}_{\{|S_j(z_i)|\le x_i/b\}}
 \ \ge\ |J|\ \ge\ N/3
 \qquad\text{on }\bigcap_{i=1}^m\{T_{z_i}\le x_i\}.
\end{equation}}} Taking expectations {in \eqref{low:distance-count}} and using
\eqref{low:shared-coords}, we obtain
\begin{equation}\label{joint:dist}
 \mathbf P\Big(\bigcap_{i=1}^m\{T_{z_i}\le x_i\}\Big)
 \le \frac3N\sum_{j=1}^N
 \mathbf P\Big(\bigcap_{i=1}^m\{|S_j(z_i)|\le x_i/b\}\Big)+\mathcal O_A(N^{-A}).
\end{equation}
For each fixed $j$ condition on the retained columns. Then
$S_j({\zeta})=\mathbf q_{{\zeta}}^*(\boldsymbol\chi-\sqrt N{\zeta}\mathbf e_j)$,
with the same independent column $\boldsymbol\chi$ at both shifts.
By Lemma~\ref{joint:angle}{, specifically \eqref{low:delocalization}}, except on an event of probability
$\mathcal O_A(N^{-A})$, each {unit normal $\mathbf q_{z_i}$ to the span of the columns of $Y_{z_i}$} has sup norm at most
$N^{-1/2+{{\varepsilon}}}$. For two shifts {\eqref{joint:rectangleangle}} also gives
$|\mathbf q_{z_1}^*\mathbf q_{z_2}|\le1/2$, so their Gram matrix is
bounded below by $I_2/2$. {These bounds on the normals depend only on the retained
columns. Given those columns, the vectors $\mathbf q_{z_i}$ are fixed and the
entries of $\boldsymbol\chi$ are still independent copies of $\chi$.
On the event that the bounds hold, we can thus apply {\eqref{joint:conditional}}
with radii $r_i=x_i/b$ and centers $a_i=\sqrt N\,z_i\,\mathbf q_{z_i}^*\mathbf e_j$.
Averaging over the retained columns and adding the probability of the
exceptional event bounds each summand in \eqref{joint:dist} by}
\begin{equation}\label{low:condition-bound}
 C\prod_{i=1}^m \min\{1,b^{-2}x_i^2+N^{-1+2{{\varepsilon}}}\}
       +\mathcal O_A(N^{-A})
 \le C' N^\xi\prod_{i=1}^m p_N(x_i).
\end{equation}
Here $m\le2$, $4\theta+4{{\varepsilon}}<\xi$, and the bound $p_N(x_i)\ge N^{-1}$ allows
us to absorb the error with $A>2$. {Inserting \eqref{low:condition-bound} into \eqref{joint:dist} proves} \eqref{eq:onepoint}
and \eqref{joint:result}. The remaining estimate \eqref{eq:polytail}
is \cite[(5.6)]{CEK}.
\end{proof}

\section[Smoothing the eigenvalue count]{Smoothing the eigenvalue count}\label{sec:smoothing}

{In this section we prove Proposition~\ref{prop:smoothing}.
The derivatives of the smooth approximations $f_h^\pm$ and the difference
$p_h=f_h^+-f_h^-$ are supported within distance $3h$ of $\partial\Omega$.
We first estimate the area of this strip inside a disk. This will give
the bounds on $\mu_f$ and $\nu_f$ in \eqref{eq:tube}. We then use
Girko's formula to estimate the expected number of eigenvalues in the
strip, with the smooth weight $p_h$.}

\begin{lemma}[Area near the boundary]\label{sm:geometry}
Let $h_0=h_0(\Omega)$ be as {chosen immediately after \eqref{eq:envelopes} in Section~\ref{sec:reduction-smoothing}}.
For $0<h\le h_0$, {let $B(z,R)$ be the disk with center $z\in\mathbf C$ and radius $h\le R\le1$. Then}
\begin{equation}\label{sm:area}
 |\mathcal T_{3h}|\le C_\Omega h,\qquad |B(z,R)\cap \mathcal T_{3h}|\le C_\Omega hR .
\end{equation}
The difference ${p_h=} f_h^+-f_h^-$ and the derivatives of $f_h^\pm$ are supported in $\overline{\mathcal T}_{3h}$, and for every $k\ge1$, we have
\begin{equation}\label{sm:derivatives}
 0\le {p_h}\le1,\qquad \|D^kf_h^\pm\|_\infty\le C_k h^{-k} .
\end{equation}
\end{lemma}

\begin{proof}
 Write each point of $\mathcal T_{3h}$ as $p+s{\bf n}(p)$, where $p\in\partial\Omega$, ${\bf n}(p)$ is the outer
unit normal vector and $|s|<3h$. By the choice of $h_0$ these coordinates have bounded Jacobian. If the point
belongs to $B(z,R)$, then $p\in B(z,R+3h)$. Covering the compact $C^2$ boundary by finitely many graph
charts with bounded slope, we see that its length in this latter disk is bounded by $C_\Omega(R+3h)$.
Integration in $s$ gives both estimates in \eqref{sm:area} since $R\ge h$.

{Since $\omega_h$ is supported in $B(0,h)$, \eqref{eq:envelopes}
gives $f_h^-=0$ outside $\Omega$ and $f_h^+=1$ on $\Omega$. Outside
$\overline{\mathcal T}_{3h}$ both functions agree with $\bm 1_\Omega$.
The pointwise bounds in Proposition~\ref{prop:smoothing} now follow
from $\omega_h\ge0$ and $\int\omega_h=1$.}
Finally, differentiating the convolution and using $\|D^k\omega_h\|_1=h^{-k}\|D^k\omega\|_1$ gives
\eqref{sm:derivatives}.
\end{proof}
 
{To estimate $\mathbf E\mathcal L_N(p_h)$, we need a bound
that takes into account both the area of the support of $p_h$ and
the size of its second derivatives. We state the bound for a general
nonnegative test function since we will also use it in
Section~\ref{sec:local-width}.}
 
\begin{lemma}[Expected bulk linear statistic]\label{lem:mean}
Let $K\subset\mathbf D$ be compact. For every $\xi>0$ and every nonnegative $g\in C_c^2(\mathbf C)$ supported in $K$,
\begin{equation}\label{eq:mean}
 \mathbf E\mathcal{L}_N(g)\le C_{K,\xi}N^\xi
       \big(N\|g\|_1+N^{-1}\|\Delta g\|_1\big) .
\end{equation}
\end{lemma}

\begin{proof}
Following \cite[Section~3]{EJ}, we regularize Girko's formula \eqref{eq:girko} at $\eta=N^{-3/2}$.
{Adding and subtracting $U_\eta$ and integrating by parts in the regularized term, we obtain}
{\begin{equation}\label{sm:meangirko}
 2\pi\,\mathbf E\mathcal L_N(g)=\int g\,\mathbf E\Delta U_\eta\,\mathrm{d}^2z
       -\int\Delta g\,\mathbf E(U_\eta-U_0)\,\mathrm{d}^2z .
\end{equation}}
{Since $g\ge0$, it suffices to prove}
\begin{equation}\label{sm:regularized}
 \sup_{z\in K}\mathbf E\Delta U_\eta(z)\le C_{K,\xi}N^{1+\xi},\qquad
 0\le\mathbf E(U_\eta-U_0)(z)\le C_{K,\xi}N^{-1+\xi}\quad(z\in K) .
\end{equation}
The second inequality {in \eqref{sm:regularized}} follows from \eqref{eq:logmoment} with $p=1$ and
$v=N\eta=N^{-1/2}$. To prove the first, write $A\coloneqq X-z$, $Q\coloneqq A^*A+\eta^2I$ and $\widetilde Q\coloneqq AA^*+\eta^2I$.
With $U_\eta=\tfrac12\log\det Q$ and $\Delta=4\partial_{\bar z}\partial_z$, we have
\begin{equation}\label{sm:wirtinger}
 \partial_z U_\eta=-\tfrac12\operatorname{Tr}(Q^{-1}A^*),\qquad
 I-AQ^{-1}A^*=\eta^2\widetilde Q^{-1} .
\end{equation}
Differentiate the trace with respect to $\bar z$ and use the second identity in \eqref{sm:wirtinger}. Expanding in the unit left
and right singular vectors $\mathbf u_i,\mathbf v_j$ of $A$ gives
\begin{equation}\label{eq:lap-pot}
 \tfrac12\Delta U_\eta=\eta^2\operatorname{Tr}(Q^{-1}\widetilde Q^{-1})
 =\sum_{i,j} b_i b_j|\langle\mathbf u_i,\mathbf v_j\rangle|^2,\qquad
 b_i\coloneqq \frac{\eta}{(\lambda_i^z)^2+\eta^2} .
\end{equation}
Set $m\coloneqq \lceil\sqrt N\rceil$. For $i,j\le cN$, with a sufficiently small fixed $c>0$, the overlap
estimate \cite[Theorem~2.2, (2.8c)]{CEHS} and the deterministic term computed in \cite[(3.7)--(3.10)]{EJ}
give
$|\langle\mathbf u_i,\mathbf v_j\rangle|\le\mathcal O_\prec(N^{-1/2})+C\bm{1}_{i=j}i/N$. For $i,j\le m$
both terms are bounded by $N^{-1/2}$ up to arbitrarily small powers of $N$. For $i>m$, rigidity in
\eqref{eq:one-local} gives $b_i\le C\eta(N/m)^2$. Thus, for every $\theta>0$, with very high probability,
\begin{equation}\label{sm:overlaps}
 \max_{i,j\le m}|\langle\mathbf u_i,\mathbf v_j\rangle|^2\le N^{-1+\theta},
 \qquad \max_{i>m}b_i\le C N^{-1/2} .
\end{equation}
For $i,j\le m$ we sum the first estimate in \eqref{sm:overlaps} against $b_i b_j${ in \eqref{eq:lap-pot}}. For $i>m$ we bound $b_i$ by the second
estimate {in \eqref{sm:overlaps}} and use $\sum_i|\langle\mathbf u_i,\mathbf v_j\rangle|^2=1$ for every $j$. The same argument
with the two bases exchanged treats $j>m$. Since $\sum_i b_i=NF_\eta^z$, we obtain
\begin{equation}\label{sm:lapbound}
 \tfrac12\Delta U_\eta\le N^{-1+\theta}(NF_\eta^z)^2+2C N^{-1/2}NF_\eta^z .
\end{equation}
{On the exceptional event we use the deterministic bound
$\tfrac12\Delta U_\eta\le N\eta^{-2}$ from \eqref{eq:lap-pot}.
Taking expectations in \eqref{sm:lapbound} and using \eqref{eq:Fmoment}
with exponent $\xi/2$ and $\theta<\xi/2$ proves the first inequality
in \eqref{sm:regularized}.}

{Applying \eqref{sm:regularized} in \eqref{sm:meangirko}, we bound the first integral by
$C_{K,\xi}N^{1+\xi}\|g\|_1$ and the absolute value of the second by
$C_{K,\xi}N^{-1+\xi}\|\Delta g\|_1$. This proves \eqref{eq:mean}.}
\end{proof}

\begin{proof}[Proof of Proposition~\ref{prop:smoothing}]
The support and pointwise bounds follow from the choice of $h_0$ and Lemma~\ref{sm:geometry}. By
\eqref{sm:derivatives} the densities of both $\mu_f$ and $\nu_f$ are at most $C h^{-1}\bm{1}_{\overline{\mathcal T}_{3h}}$. Integrating over the plane and over $B(z,R)$ gives the mass estimates in \eqref{eq:tube} by
\eqref{sm:area}. Combining \eqref{sm:area} and \eqref{sm:derivatives} also gives
\begin{equation}\label{sm:stripnorms}
 \|{p_h}\|_1\le C_\Omega h,\qquad
 \|\Delta {p_h}\|_1\le\|\Delta f_h^+\|_1+\|\Delta f_h^-\|_1\le C_\Omega h^{-1} .
\end{equation}
{Combining \eqref{eq:mean} with \eqref{sm:stripnorms} yields} $\mathbf E\mathcal L_N({p_h})\le C_{\Omega,\xi}N^\xi(Nh+(Nh)^{-1})$. Since
$Nh\ge1$, this proves \eqref{eq:front-gap}.
\end{proof}

\section[Covariance estimates for matrix Brownian motion]{Covariance estimates for matrix Brownian motion}\label{flow:section}\label{sec:flow}

{We first estimate the covariance in \eqref{eq:varmiddle} after adding a small
Gaussian matrix to $X$. To this end we run a matrix Brownian motion up to time
$t$. The two increments in \eqref{eq:varmiddle} are correlated for two reasons.
They depend on the same initial matrix and they are driven by the same Brownian
motion. As $t$ increases, the small singular values depend less on the initial
matrix, while the Brownian motion contributes to the covariance throughout
$[0,t]$. We separate these two contributions in \eqref{flow:bracket} below.}

{For the first contribution we compare the singular values at each shift with
those of a shifted Ginibre matrix, using the same Brownian motions in the two
evolutions. For the second we estimate the overlaps of the singular vectors
at the two shifts. We use a single time $t$ for all shifts and all intervals
in the decomposition \eqref{eq:regimes}. The estimate must therefore hold
even when the two increments correspond to different intervals, one or both
of which may lie below the singular value spacing $N^{-1}$.

In Section~\ref{sec:column} we compare the entry distributions to remove the
Gaussian component. This procedure of adding and removing a Gaussian component
was used in \cite[Section~4]{CEHZigzag} and \cite[Section~1, before Remark~1.1]{CESmeso}.
For short Gaussian evolutions in the present setting see also
\cite[Section~6]{CEK} and \cite[Appendix~C]{CEX}.}

Let $X_r\coloneqq X_0+N^{-1/2}W_r$, where $X_0$ satisfies \eqref{eq:entry} and the
entries of $W$ are independent complex Brownian motions, independent of
$X_0$, with $\mathbf E|(W_r)_{ij}|^2=r$. {We run the evolution up to time $t$.} Write
$\boldsymbol{\lambda}^{{\zeta}}(r)$ for the {vector of singular values of $X_r-{\zeta}$ arranged} in
increasing order. {For an interval $[v/N,b/N]$ with $v\le b\le 2v$ as in
\eqref{eq:band}, set}
\begin{equation}\label{flow:band-def}
 p(y)\coloneqq\frac12\log\frac{y^2+b^2}{y^2+v^2},\qquad
 B(\boldsymbol{\lambda})\coloneqq\sum_{j=1}^N p(N\lambda_j),\qquad
 B_{{\zeta}}(r)\coloneqq B(\boldsymbol{\lambda}^{{\zeta}}(r)).
\end{equation}
Thus $B_{{\zeta}}(r)$ is the increment {$U_{b/N}(\zeta)-U_{v/N}(\zeta)$
in \eqref{eq:band}, evaluated for $X_r$. For $(v,b)=(v_k,v_{k+1})$ it is
the term $B_k(\zeta)$ in \eqref{eq:regimes}--\eqref{eq:telescope} for this matrix.}
{At $z_\ell$ we choose the interval $[v_\ell/N,b_\ell/N]$ and denote the
corresponding increment by $B_{z_\ell}^{(\ell)}(r)$, $\ell=1,2$.
The two intervals can be chosen independently of each other and of the shifts.}

\begin{lemma}[Covariance after Gaussian evolution]\label{flow:cov}
Let $z_1,z_2$ belong to a fixed compact subset of $\mathbf D${.
Recall $d_*,\delta_c$ and $v_0$ from \eqref{eq:scales}. For $\ell=1,2$ let
$c v_0\le v_\ell\le C N^{\delta_c}$, $v_\ell\le b_\ell\le 2v_\ell$, and put
$a_\ell\coloneqq\min(v_\ell,1)$. Assume that}
\begin{equation}\label{flow:scales}
 D\coloneqq N|z_1-z_2|^2\ge N^{d_*},\qquad
 t\sim N^{-1/2+\delta_t},\qquad T_0\coloneqq Nt\sim N^{1/2+\delta_t}.
\end{equation}
\oldtext
Then for every $\xi>0$,
\begin{equation}\label{flow:bound}
 \big|\operatorname{Cov}\big(B_{z_1}^{(1)}(t),B_{z_2}^{(2)}(t)\big)\big|
 \le C_\xi N^{4\delta_c+\xi}a_1a_2
       \big(T_0^{-1}+D^{-1}+N^{-7/10}\big).
\end{equation}
The constant may depend on the fixed constants in the bounds on $v_\ell$ and $t$.
\oldtext
\end{lemma}

The term $T_0^{-1}$ in \eqref{flow:bound} measures the dependence on the
initial matrix. In fact, for each shift the $L^2$ estimate in
Lemma~\ref{flow:mean-lemma} gives a factor $T_0^{-1/2}$. The choice of $t$
ensures that $T_0^{-1/2}\sim N^{-1/4-\delta_t/2}\ll v_0=N^{-1/4-2\delta_h}$,
which allows us to use this estimate even at the smallest cutoff.

The terms $D^{-1}$ and $N^{-7/10}$ come from the Brownian motion. The first
comes from the overlaps of singular vectors associated with small singular
values, while the second bounds the contribution of the large singular
values. In both cases the overlaps are multiplied by derivatives of the
conditional means of the increments, see \eqref{flow:bracket}. We bound
these derivatives at a fixed time in Lemma~\ref{flow:gradient-lemma}.
To obtain the factor $a_1a_2$ in front of $D^{-1}$, we estimate the
probability of a small singular value at time $t$ given the evolution up to
time $r<t$. This estimate improves as $t-r$ increases and yields the
required dependence on the two cutoffs after integration in $r$, see
Lemmas~\ref{flow:conditional-lemma} and~\ref{flow:integrated-lemma}.
\oldtext

{For brevity we henceforth write $B_{z_\ell}$ for $B_{z_\ell}^{(\ell)}$.
When treating either shift separately we write $\zeta=z_\ell$,
$v=v_\ell$, $b=b_\ell$ and $a=\min(v,1)$. In particular, the function
$p$ in \eqref{flow:band-def} always uses the endpoints of the interval
chosen at the shift under consideration.}

\subsection[The contribution of the initial matrix]{The contribution of the initial matrix}
{Let $\mathcal F_r$ be the filtration generated by $X_0$ and $W$.
For each fixed $\zeta$ the singular values $\lambda_i=\lambda_i^\zeta(r)$
follow the Dyson Brownian motion of \cite[(S1.2)]{CEK}. Writing
$\beta_i=\beta_i^\zeta$ for the independent standard real Brownian motions
at this shift, we have}
\begin{equation}\label{flow:sde}
 \mathrm{d}\lambda_i=\frac{\mathrm{d}\beta_i}{\sqrt{2N}}+
 \frac{1}{2N}\left(\frac{1}{2\lambda_i}+\sum_{j\ne i}
       \left[\frac{1}{\lambda_i-\lambda_j}+\frac{1}{\lambda_i+\lambda_j}\right]\right)\mathrm{d}r .
\end{equation}
{Here $\mathrm d\beta_i^\zeta=\sqrt2\,\Re((\mathbf u_i^\zeta)^*
\mathrm dW_r\,\mathbf v_i^\zeta)$, where $\mathbf u_i^\zeta,\mathbf v_i^\zeta$
are unit left and right singular vectors of $X_r-\zeta$. In particular,
the $\beta_i^\zeta$ are Brownian motions with respect to $\mathcal F_r$.
The initial singular values are positive and distinct almost surely by
absolute continuity. With $\lambda_{-i}=-\lambda_i$ and
$\beta_{-i}=-\beta_i$, \eqref{flow:sde} is precisely \cite[(4.5)]{BCH}.
By \cite[Proposition~B.1 and its proof]{BCH} the strong solution is unique
and the singular values remain positive and distinct.}

{In \cite[(6.50)]{CEK} the normalized resolvent traces at two given {cutoffs} are
compared with two independent Ginibre statistics. {Here, at each shift $\zeta$, we take the difference
of the regularized log determinants at the two endpoints $v/N$ and $b/N$ of the same interval.
Writing $U_\eta^{(t)}$ for the potential \eqref{eq:potential} of $X_t$, we have}
{
\begin{equation}\label{flow:increment-heights}
 B_\zeta(t)=U_{b/N}^{(t)}(\zeta)-U_{v/N}^{(t)}(\zeta)
 =\sum_{j=1}^N p\big(N\lambda_j^\zeta(t)\big),\qquad
 p(y)=\tfrac12\log(y^2+b^2)-\tfrac12\log(y^2+v^2).
\end{equation}}
{Keeping both cutoffs in \eqref{flow:increment-heights} is essential. The
two terms in $p'(y)=y/(y^2+b^2)-y/(y^2+v^2)$ have the same leading term
$1/y$ for large $y$. Thus $|p'(y)|\lesssim v^2/y^3$, see \eqref{flow:pprime}.
We now separate the two contributions to the covariance by conditioning
on the matrix evolution up to an intermediate time $r$.}}

{More precisely, let $\boldsymbol\Lambda(u;\boldsymbol x)$ be the solution of
\eqref{flow:sde} after time $u$ with initial values $0<x_1<\cdots<x_N$, and write}
{{\begin{equation}\label{flow:conditional-function}
 P_uB(\boldsymbol x)\coloneqq \mathbf E B(\boldsymbol\Lambda(u;\boldsymbol x))
 =\mathbf E\sum_{j=1}^N p\big(N\Lambda_j(u;\boldsymbol x)\big).
\end{equation}}}
{By \eqref{flow:conditional-function} and independence of the future
Brownian increments, the conditional mean of $B_\zeta(t)$ given $\mathcal F_r$
and its derivative with respect to the $i$-th singular value at time $r$ are}
\begin{equation}\label{flow:objects}
 \begin{aligned}
 M_{{\zeta}}(r)&\coloneqq\mathbf E[B_{{\zeta}}(t)\mid\mathcal F_r]
 =P_{t-r}B(\boldsymbol{\lambda}^{{\zeta}}(r)),\\
 g_i^{{\zeta}}(r)&\coloneqq{\left.\frac{\partial}{\partial x_i}
 P_{t-r}B(\boldsymbol x)\right|_{\boldsymbol x=\boldsymbol\lambda^\zeta(r)}},
 \qquad {0\le r\le t.}
 \end{aligned}
\end{equation}
{For $r<t$, the function $P_{t-r}B$ is smooth since it is obtained by adding a
Gaussian matrix to $\operatorname{diag}(\boldsymbol x)$ and averaging the increment.
Applying It\^o's formula in \eqref{flow:objects}, the drift vanishes since
$M_\zeta$ is a martingale. Thus, by \eqref{flow:sde},}
{
\begin{equation}\label{flow:martingale-differential}
 {\mathrm dM_\zeta(r)=\frac{1}{\sqrt{2N}}
 \sum_{i=1}^N g_i^\zeta(r)\,\mathrm d\beta_i^\zeta(r).}
\end{equation}}
{At different shifts the Brownian motions are correlated. The formula
for $\mathrm d\beta_i^\zeta$ gives $\mathrm{d}[\beta_i^{z_1},\beta_j^{z_2}]_r
=A_{ij}(r)\,\mathrm{d}r$, where, with all singular vectors evaluated at time $r$,}
\begin{equation}\label{flow:overlaps}
 A_{ij}(r)\coloneqq\Re\bigl(
 \langle\mathbf u_i^{z_1},\mathbf u_j^{z_2}\rangle
 \langle\mathbf v_j^{z_2},\mathbf v_i^{z_1}\rangle\bigr).
\end{equation}
{This agrees with \cite[(S1.3)]{CEK}, where each block of a normalized
eigenvector of the Hermitization has norm $1/\sqrt2$. Applying the
martingale product formula to \eqref{flow:martingale-differential} at the two
shifts, we obtain}
\begin{equation}
 \operatorname{Cov}(B_{z_1}(t),B_{z_2}(t))=\operatorname{Cov}(M_{z_1}(0),M_{z_2}(0))+\frac1{2N}\int_0^t\mathbf E\sum_{i,j}
 A_{ij}(r)g_i^{z_1}(r)g_j^{z_2}(r)\,\mathrm{d}r .
 \label{flow:bracket}
\end{equation}

{At time zero, $M_\zeta(0)=\mathbf E[B_\zeta(t)\mid X_0]$ depends only on
the initial matrix. We compare it with the deterministic mean $\mathfrak m_\zeta$
of the same increment for a shifted Ginibre matrix with entry variance
$(1+t)/N$. By Cauchy--Schwarz the first term in \eqref{flow:bracket} is
bounded in absolute value by the product of the two $L^2$ errors in
\eqref{flow:mean}. We estimate the integral at the end of the section.
For a matrix $Y$, write $s_j(Y)$ for its $j$-th smallest singular value.}

\begin{lemma}[Conditional mean at one shift]\label{flow:mean-lemma}
Let $X_{\mathrm{Gin}}$ be a normalized complex Ginibre matrix. {For $p$ as in
\eqref{flow:band-def}, $\zeta\in\{z_1,z_2\}$ and every $\xi>0$, we have}
\begin{equation}\label{flow:mean}
 \|M_{{\zeta}}(0)-{\mathfrak{m}_{\zeta}}\|_2\le {C_\xi}N^\xi(1+v^2)a{T_0^{-1/2}},
 \qquad {\mathfrak{m}_{\zeta}}\coloneqq\mathbf E\sum_{j=1}^N p\big(Ns_j(\sqrt{1+t}\,X_{\mathrm{Gin}}-{\zeta})\big).
\end{equation}
\end{lemma}

\begin{proof}
We first record two consequences of the least singular value estimate
\eqref{eq:onepoint}. For $0\le r\le t$, set $T\coloneqq N\lambda_1^{{\zeta}}(r)$. Then
\begin{equation}\label{flow:tail}
 \|(T+v)^{-1}\|_2\le C_\xi N^\xi,\qquad\quad
 \mathbf E\frac{v^2}{(T+v)^3}\le C_\xi N^\xi a .
\end{equation}
Indeed, {the entries of $X_r/\sqrt{1+r}$ have the same moment bounds
as in \eqref{eq:entry}, uniformly in $r$. To check the density bound,
let $\rho_r$ be the density of a rescaled entry
$\sqrt N(X_r)_{ij}/\sqrt{1+r}$ and let $\varphi_r$ be the complex Gaussian
density of variance $r>0$. By a change of variables and Young's inequality,}
{\[
 \rho_r(z)=(1+r)(\rho_\chi*\varphi_r)(\sqrt{1+r}\,z),\qquad
 \|\rho_r\|_{1+\mathfrak a}
 \le (1+r)^{\mathfrak a/(1+\mathfrak a)}\|\rho_\chi\|_{1+\mathfrak a}
 \lesssim N^{\mathfrak b}.
\]}
{Thus \eqref{eq:entry} holds uniformly in $0\le r\le t$, upon increasing
$\mathfrak b$ if necessary.} For $0<v\le1$, {write $F_r(s)\coloneqq\mathbf P(T\le s)$.
Applying \eqref{eq:onepoint} to $X_r/\sqrt{1+r}$ at the shift $\zeta/\sqrt{1+r}$
gives}
{{\begin{equation}\label{flow:tail-cdf}
 F_r(s)\le C_\xi N^\xi(s^2+N^{-1}),\qquad 0\le s\le1.
\end{equation}}}
For $q=2,3$, integrating the derivative of $(s+v)^{-q}$ from $T\wedge1$ to $1$ yields
{
\begin{equation}\label{flow:tail-integral}
 {\mathbf E(T+v)^{-q}\le(1+v)^{-q}
       +q\int_0^1\frac{F_r(s)}{(s+v)^{q+1}}\,\mathrm{d}s .}
\end{equation}}
{Inserting \eqref{flow:tail-cdf} into \eqref{flow:tail-integral} and splitting
the integral at $s=v$, we obtain for $q=2$ and $q=3$, respectively,}
{{\begin{equation}\label{flow:tail-evaluated}
 \begin{aligned}
 \|(T+v)^{-1}\|_2^2
 &\le C_\xi N^\xi\left(1+\int_v^1\frac{\mathrm ds}{s}+\frac1{Nv^2}\right)
 = C_\xi N^\xi\left(1+|\log v|+\frac1{Nv^2}\right),\\
 \mathbf E\frac{v^2}{(T+v)^3}
 &\le C_\xi N^\xi\left(v+v^2\int_v^1\frac{\mathrm ds}{s^2}+\frac1{Nv}\right)
 \le C_\xi' N^\xi\left(v+\frac1{Nv}\right).
 \end{aligned}
\end{equation}}}
{{As $v\gtrsim v_0=N^{-1/4-2\delta_h}$, we have
$(Nv^2)^{-1}\lesssim N^{-1/2+4\delta_h}$ and $(Nv)^{-1}\lesssim vN^{-1/2+4\delta_h}$.}
Taking a smaller exponent in \eqref{flow:tail-evaluated} to absorb $|\log v|$
proves \eqref{flow:tail} for $v\le1$.} For $v\ge1$ {the two estimates in \eqref{flow:tail} follow from
$(T+v)^{-1}\le v^{-1}\le1$ and $v^2(T+v)^{-3}\le v^{-1}\le1=a$.} The same estimates hold for a Ginibre initial matrix.

{To compare the two means in \eqref{flow:mean}, let $X_{\mathrm{Gin}}$ be
independent of $X_0$ and $W$. We start a second solution $\boldsymbol\mu$
of \eqref{flow:sde} from the singular values of $X_{\mathrm{Gin}}-\zeta$,
using the same Brownian motions $\beta_i^\zeta$. Thus}
{{\begin{equation}\label{flow:ginibre-sde}
 \mathrm d\mu_i=\frac{\mathrm d\beta_i^\zeta}{\sqrt{2N}}+
 \frac{1}{2N}\left(\frac{1}{2\mu_i}+\sum_{j\ne i}
 \left[\frac1{\mu_i-\mu_j}+\frac1{\mu_i+\mu_j}\right]\right)\mathrm dr,
 \qquad \mu_i(0)=s_i(X_{\mathrm{Gin}}-\zeta).
\end{equation}}}
{At this fixed shift the Brownian motions $\beta_i^\zeta$ are independent
of $X_0$, hence so is $\boldsymbol\mu$. Moreover, adding an independent
Gaussian matrix of entry variance $t/N$ to $X_{\mathrm{Gin}}$ gives
$\sqrt{1+t}\,X_{\mathrm{Gin}}$ in distribution. By uniqueness in law,
$\mu_j(t)$ are jointly distributed as $s_j(\sqrt{1+t}\,X_{\mathrm{Gin}}-\zeta)$,
so $\mathbf E B(\boldsymbol\mu(t))=\mathfrak m_\zeta$.}

{For fixed $\zeta$, the symmetrized empirical singular value measures
of $X_0-\zeta$ and $X_{\mathrm{Gin}}-\zeta$ have the same limiting density
$\rho^\zeta$ as $N\to\infty$, with
$\rho^\zeta(0)=\pi^{-1}\sqrt{1-|\zeta|^2}$. Write
$m^\zeta(w)=\int_{\mathbf R}(x-w)^{-1}\rho^\zeta(x)\,\mathrm{d}x$
{for its Stieltjes transform. For $\Im w>0$, $m=m^\zeta(w)$ is
uniquely determined by the scalar equation (see e.g. \cite[(3.31)--(3.32)]{CEK})
{\begin{equation}\label{flow:dyson}
 -\frac1m=w+m-\frac{|\zeta|^2}{w+m},\qquad \Im m>0 .
\end{equation}}
At $w=0$ the boundary value is $m^\zeta(0)=\mathrm{i}\sqrt{1-|\zeta|^2}$.
{Differentiating the difference of the two sides of \eqref{flow:dyson} gives}
{{\begin{equation}\label{flow:dyson-derivative}
 \left.\partial_m\left(-\frac1m-w-m+\frac{|\zeta|^2}{w+m}\right)
 \right|_{w=0,\,m=m^\zeta(0)}
 =\frac{1-|\zeta|^2}{m^\zeta(0)^2}-1=-2.
\end{equation}}}}
{By \eqref{flow:dyson-derivative} and the implicit function theorem,}
for some $R,c>0$, uniformly for $\zeta$ in the fixed bulk compact set and
for $|w|\le R$ with $\Im w>0$, we have
{\begin{equation}\label{flow:stieltjes}
 |m^\zeta(w)|+|\partial_w m^\zeta(w)|\le c^{-1},
 \qquad \Im m^\zeta(w)\ge c .
\end{equation}}
{The estimate \eqref{flow:stieltjes} is also used in
\cite[(4.8) and the proof of Theorem~4.1, just before (4.14)]{BCH}.}
For either initial vector $\mathbf s=\boldsymbol\lambda^\zeta(0)$ or
$\boldsymbol\mu(0)$, the averaged local law \cite[Proposition~4.1]{CEK}
gives, for any fixed $0<\nu<1$, with very high probability,
{\begin{equation}\label{flow:initial-local}
 \left|\frac1{2N}\sum_{j=1}^N\sum_{\sigma=\pm1}
       \frac1{\sigma s_j-w}-m^\zeta(w)\right|
 \le\frac{N^\nu}{\sqrt{N\Im w}},\qquad |w|\le R,\quad \Im w\ge N^{-1+\nu}.
\end{equation}}
{For uniformity in $w$, use a grid of mesh $N^{-4}$ with the local law
on the grid and the bound $(\Im w)^{-2}$ on the derivative of the empirical
Stieltjes transform between grid points.}
{The bounds \eqref{flow:stieltjes} and \eqref{flow:initial-local}} are precisely the $(\nu,R)$-regularity conditions in
\cite[Assumption~4.3, (4.8)--(4.9)]{BCH}.}
{For indices of order $N$, the initial comparison in the proof of
\cite[Proposition~4.6, (4.64)]{BCH} follows from a simple norm bound.}
The operator norms of the starting matrices are bounded with very high
probability by \cite[Theorem~2.10]{BEKYY} and the triangle inequality.
{Hence, for any fixed $c_1>0$ and $j\ge c_1N$, we have
$|\lambda_j^\zeta(0)-\mu_j(0)|\lesssim 1\lesssim_{c_1}j^2/N^2$.}
{Choose a fixed $\omega_t\in{(0,1/2+\delta_t)}$ and then $0<\nu\ll\omega_t$
as required by \cite[Proposition~4.6]{BCH}. Since {$Nt\sim N^{1/2+\delta_t}$}, we
have $t\ge N^{-1+\omega_t}$ for sufficiently large $N$. The two initial
densities agree at zero, so the proposition applies to our coupling.} It gives, for $j\le N/2$,
\begin{equation}\label{flow:relax}
 \Delta_j\coloneqq|N\lambda_j^{{\zeta}}(t)-N\mu_j(t)|
 \prec j\bigl((Nt)^{-1/2}+t+j/N\bigr)
 \lesssim j{T_0^{-1/2}}+j^2/N .
\end{equation}
{In the last inequality we used $t\le T_0^{-1/2}$ for sufficiently
large $N$ by \eqref{flow:scales}.}

{It remains to pass from the comparison \eqref{flow:relax} of the singular
values to a comparison of the increments. We treat the first
$m\coloneqq\lceil N^\kappa\rceil$ singular values separately, with $\kappa>0$
sufficiently small.}
For each index let $E_j\coloneqq|p(N\lambda_j^{{\zeta}}(t))-p(N\mu_j(t))|$.
The derivative of the function $p$ in \eqref{flow:band-def} satisfies
\begin{equation}\label{flow:pprime}
 |p'(y)|=\frac{(b^2-v^2)y}{(y^2+v^2)(y^2+b^2)}
 \le C\frac{v^2}{(y+v)^3},\qquad y\ge0 .
\end{equation}
{We use \eqref{flow:relax} to compare the arguments of $p$ and rigidity to
bound them from below. More precisely, let $\mathcal E$ be the event on which}
{{\begin{align}
 \Delta_j &\le N^\kappa\bigl(j{T_0^{-1/2}}+j^2/N\bigr)
             &&(1\le j\le N/2),\label{flow:coupling-event}\\
 N\min\{\lambda_j^\zeta(t),\mu_j(t)\}&\ge cj
             &&(m<j\le N).\label{flow:rigid-event}
\end{align}}}
{By \eqref{flow:relax}, \eqref{flow:coupling-event} holds with very high probability.
For a sufficiently small fixed $c>0$, rigidity \cite[(4.3)--(4.5)]{CEK}
gives \eqref{flow:rigid-event} up to $N/2$, and monotonicity extends it to $N$ after
decreasing $c$.} Thus $\mathbf P(\mathcal E^c)\le C_A N^{-A}$ for every
$A>0$. {On $\mathcal E$, for $j\le m$, \eqref{flow:coupling-event} and
\eqref{flow:scales} give} $\Delta_j\le CN^{3\kappa}{T_0^{-1/2}}$ and
$\Delta_j/v\le CN^{3\kappa}${, since
$T_0^{-1/2}/v\lesssim N^{-3\delta_h}$.} For any intermediate point $y$ between
the two arguments of $p$, we have
$N\mu_1(t)+v\le y+v+\Delta_j\le (y+v)(1+\Delta_j/v)$.
The mean value theorem {and \eqref{flow:pprime}} therefore give
\begin{equation}\label{flow:mean-low}
 \sum_{j\le m} E_j\le CN^{C\kappa}{T_0^{-1/2}}\frac{v^2}{(N\mu_1(t)+v)^3}.
\end{equation}
For $m<j\le N/2$, both arguments of $p$ are at least $cj$ {on $\mathcal E$}
{by \eqref{flow:rigid-event}}. Using \eqref{flow:pprime} {and
\eqref{flow:coupling-event}} gives
\begin{equation}\label{flow:mean-mid}
 \sum_{m<j\le N/2}E_j
 \le CN^\kappa v^2\sum_{m<j\le N/2}
       \frac{j{T_0^{-1/2}}+j^2/N}{j^3}
 \le CN^{2\kappa}(1+v^2)a{T_0^{-1/2}}.
\end{equation}
For $j>N/2$ the singular values exceed a fixed positive constant on the
same event {by \eqref{flow:rigid-event}}. Since $p(y)\le Cv^2/y^2$ for $y>0$, we have
\begin{equation}\label{flow:mean-high}
 \sum_{j>N/2} E_j\le Cv^2/N .
\end{equation}
Condition on $X_0$ and sum \eqref{flow:mean-low}--\eqref{flow:mean-high}.
{Since $\boldsymbol\mu(t)$ is independent of $X_0$,
{\begin{equation}\label{flow:conditional-difference}
 |M_\zeta(0)-{\mathfrak{m}_{\zeta}}|\le\mathbf E\!\left[\sum_{j=1}^N E_j\,\middle|\,X_0\right].
\end{equation}}
For the low indices, positivity, \eqref{flow:mean-low} and \eqref{flow:tail} give
{\begin{equation}\label{flow:conditional-low}
 \begin{aligned}
 \mathbf E\!\left[\bm 1_{\mathcal E}\sum_{j\le m} E_j\,\middle|\,X_0\right]
 &\le C N^{C\kappa}{T_0^{-1/2}}
   \mathbf E\!\left[\frac{v^2}{(N\mu_1(t)+v)^3}\,\middle|\,X_0\right]\\
 &= C N^{C\kappa}{T_0^{-1/2}}\,
   \mathbf E\frac{v^2}{(N\mu_1(t)+v)^3}
 \le C_\xi N^{C\kappa+\xi}a{T_0^{-1/2}}.
 \end{aligned}
\end{equation}}
The contribution from $\mathcal E^c$ is at most}
$2N\log 2\,\mathbf P(\mathcal E^c\mid X_0)$, since $0\le p\le\log2$.
The $L^2$ norm of this contribution is bounded by
$2N\log2\,\mathbf P(\mathcal E^c)^{1/2}$. {Inserting
\eqref{flow:conditional-low}, \eqref{flow:mean-mid} and \eqref{flow:mean-high}
into \eqref{flow:conditional-difference} and taking $\kappa$ and the exponent
in \eqref{flow:conditional-low} sufficiently small proves \eqref{flow:mean}.}
\end{proof}

\subsection[Derivatives of the conditional mean]{Derivatives of the conditional mean}
{We turn to the integral in \eqref{flow:bracket}. For $i,j\le N/2$
we use $|A_{ij}|\prec D^{-1}$, see \eqref{flow:overlap-sums}. By
Cauchy--Schwarz in expectation and in $r$, it then suffices to bound
\[
 \int_0^t\left\|\sum_i |g_i^\zeta(r)|\right\|_2^2\,\mathrm dr
\]
at each shift. We first estimate the sum at a fixed time in
\eqref{flow:grad}. For $v<1$, squaring this bound and integrating over $r$
would lose a factor $v^2$. We recover this factor in
Section~\ref{flow:conditional-section} by first estimating the conditional mean.
For $i>N/2$ we use $\sum_i|A_{ij}|\le1$ and bound the maximum of
$|g_i^{z_1}(r)|$ over these indices by \eqref{flow:high}. The case
$j>N/2$ is analogous.}

\begin{lemma}[Derivatives at one shift]\label{flow:gradient-lemma}\label{flow:large-lemma}
For each deterministic $r\in[0,t]$, put $u\coloneqq t-r$. Then
\begin{align}
 \left\|\sum_{i=1}^N |g_i^{{\zeta}}(r)|\right\|_2
 &\le \frac{C_\xi N^{1+\xi}(1+v^2)}{\sqrt{1+Nu}},
 \label{flow:grad}\\
 \left\|\max_{i>N/2}|g_i^{{\zeta}}(r)|\right\|_2
 &\le C_\xi N^\xi(1+v^2)(u+N^{-1}).
 \label{flow:high}
\end{align}
\end{lemma}

\begin{proof}
{Fix the shift $\zeta$ and the time $r$. For {any initial condition $\boldsymbol x$ with} $0<x_1<\cdots<x_N$,
let $\boldsymbol\Lambda(s;\boldsymbol x)$ solve \eqref{flow:sde} starting from
$\boldsymbol x$ at time $r$, with the same Brownian increments on $[r,r+s]$
for every starting point {$\boldsymbol x$.} Define
\[
 K_{ji}(s)\coloneqq
 \left.\frac{\partial\Lambda_j(s;\boldsymbol x)}{\partial x_i}
 \right|_{\boldsymbol x=\boldsymbol\lambda^\zeta(r)},\qquad 0\le s\le u.
\]
Write $b_j(\boldsymbol\lambda)$ for the coefficient of $\mathrm{d}r$ in the
$j$-th equation of \eqref{flow:sde} and $\mathbf b=(b_1,\ldots,b_N)$.
Differentiating $b_j$ in its $i$-th argument, with the other arguments fixed, gives}
\begin{equation}\label{flow:drift-jacobian}
\begin{gathered}
 2N\partial_i {b_j}=(\lambda_j-\lambda_i)^{-2}-(\lambda_j+\lambda_i)^{-2}\ge0\quad(i\ne j),\\
 2N\sum_i\partial_i {b_j}=-2\sum_{i\ne j}(\lambda_j+\lambda_i)^{-2}-(2\lambda_j^2)^{-1}{{}\le 0}.
\end{gathered}
\end{equation}
{Differentiating the integral form of \eqref{flow:sde} with the
Brownian increments fixed gives}
{
\begin{equation}\label{flow:linearized}
 {K'(s)=D\mathbf b(\boldsymbol\lambda^\zeta(r+s))K(s),\qquad
 K(0)=I,\qquad (D\mathbf b)_{ji}=\partial_i b_j.}
\end{equation}}

{To justify the differentiation, we first stop the flow upon exit
from a compact subset of $\{0<x_1<\cdots<x_N\}$, where the drift is smooth.
Almost surely the singular values stay positive and strictly ordered by
noncollision, see \cite[Appendix~B]{BCH}. By continuity, the path on
$[r,r+u]$ is therefore contained in a compact subset of this open set.
Thus the sign conditions in \eqref{flow:drift-jacobian} hold along
the whole trajectory and $K$ satisfies \eqref{flow:linearized} on $[0,u]$.}
{Since $\partial_i b_j\ge0$ for $i\ne j$ and $D\mathbf b\,\mathbf1\le0$
by \eqref{flow:drift-jacobian}, the comparison principle applied to
\eqref{flow:linearized} gives}
{
\begin{equation}\label{flow:positive-kernel}
 {K_{ji}(s)\ge0,\qquad
 \sum_{i=1}^N K_{ji}(s)=(K(s)\mathbf1)_j\le1,\qquad 0\le s\le u.}
\end{equation}}

{We next justify differentiating the expectation in \eqref{flow:conditional-function}.
Consider two solutions driven by the same Brownian motions and put
$\boldsymbol d(s)\coloneqq\boldsymbol\Lambda(s;\boldsymbol x)-\boldsymbol\Lambda(s;\boldsymbol y)$.
Subtracting the two equations in \eqref{flow:sde} gives}
{
\begin{equation}\label{flow:difference-equation}
 {\boldsymbol d'(s)=Q(s)\boldsymbol d(s),\qquad
 Q(s)\coloneqq\int_0^1D\mathbf b\big(\boldsymbol\Lambda(s;\boldsymbol y)
                       +\theta\boldsymbol d(s)\big)\,\mathrm d\theta.}
\end{equation}}
{Since the set $\{0<x_1<\cdots<x_N\}$ is convex, \eqref{flow:drift-jacobian}
applies along the entire segment in \eqref{flow:difference-equation}. Thus
$Q_{ji}(s)\ge0$ for $i\ne j$ and $Q(s)\mathbf1\le0$. Comparing
$\pm\boldsymbol d(s)$ with $\|\boldsymbol x-\boldsymbol y\|_\infty\mathbf1$ yields}
{
\begin{equation}\label{flow:flow-contraction}
 {\|\boldsymbol\Lambda(s;\boldsymbol x)-\boldsymbol\Lambda(s;\boldsymbol y)\|_\infty
 \le\|\boldsymbol x-\boldsymbol y\|_\infty.}
\end{equation}}
{For $h\ne0$ small enough that $\boldsymbol x+h\mathbf e_i$ is still
positive and strictly ordered, \eqref{flow:band-def} and \eqref{flow:flow-contraction} imply}
{
\begin{equation}\label{flow:difference-quotient}
 {\left|\frac{B(\boldsymbol\Lambda(u;\boldsymbol x+h\mathbf e_i))
             -B(\boldsymbol\Lambda(u;\boldsymbol x))}{h}\right|
 \le N^2\|p'\|_\infty.}
\end{equation}}
Conditional on $\mathcal F_r$, the
starting configuration is fixed and we average over the future Brownian
increments. {The bound \eqref{flow:difference-quotient} allows us to
pass to the limit $h\to0$ inside this conditional expectation by dominated
convergence. Applying the chain rule in \eqref{flow:objects} gives}
{
\begin{equation}\label{flow:gradient-chain}
 {g_i^\zeta(r)=
 \mathbf E\!\left[\sum_{j=1}^N Np'(N\lambda_j^\zeta(t))K_{ji}(u)
                  \,\middle|\,\mathcal F_r\right].}
\end{equation}}
{Summing absolute values in \eqref{flow:gradient-chain} and using
\eqref{flow:positive-kernel} and conditional Jensen's inequality gives}
\begin{equation}\label{flow:jensen}
 \left\|\sum_i |g_i^{{\zeta}}(r)|\right\|_2
 \le \left\|\sum_j N|p'(N\lambda_j^{{\zeta}}(t))|(K(u)\mathbf1)_j\right\|_2 .
\end{equation}

{The largest terms on the right-hand side of \eqref{flow:jensen} correspond
to small $j$. For these indices we need a sharper bound on the row sums
than \eqref{flow:positive-kernel}. We claim that}
\begin{equation}\label{flow:rows}
 (K(u)\mathbf1)_j\prec \frac{j}{\sqrt{1+Nu}}.
\end{equation}
To see this, take the positive solution $h(s)\coloneqq K(s)h(0)$ with initial
data $h_j(0)\coloneqq\sqrt j/N$. {Extend $h$ and the singular values to negative indices by
$h_{-j}(s)=-h_j(s)$ and $\lambda_{-j}^\zeta=-\lambda_j^\zeta$.
Then \eqref{flow:linearized} becomes the linear equation
\cite[(4.19)--(4.20)]{BCH}, namely}
{
\begin{equation}\label{flow:signed-linearized}
 {\frac{\mathrm{d}h_j(s)}{\mathrm{d}s}
 =\frac{1}{2N}\sum_{\substack{1\le |k|\le N\\ k\ne j}}
 \frac{h_k(s)-h_j(s)}
      {(\lambda_j^\zeta(r+s)-\lambda_k^\zeta(r+s))^2},
 \qquad 1\le |j|\le N.}
\end{equation}}
{For related equations obtained by differentiating Dyson Brownian motion
with respect to its initial data, see \cite[(1.9)--(1.10)]{BourgadeGaps}
for Wigner matrices and \cite[(14)]{WangSmall} for the singular values of
real matrices. In the latter case the sum omits the reflected index $k=-j$.}

{In the interpolation of \cite[(4.65)]{BCH}} we take both starting configurations equal to
$\boldsymbol\lambda^{{\zeta}}(r)$, so the coefficients are those of the present flow.
The last display in the proof of \cite[Corollary~4.24]{BCH} bounds the
sum of two positive solutions, one of which is precisely $h$.
{Indeed, the first of these solutions, denoted by $v^{(1)}$ in
\cite[immediately after (4.67)]{BCH}, starts from $\sqrt j/N$ for $j>0$
and satisfies \eqref{flow:signed-linearized}. The estimate on the sum applies
also when the two starting configurations coincide.} With
regularity exponent $\nu>0$ it yields
{
\begin{equation}\label{flow:h-bound}
 h_j(u)\le CN^{C\nu}\frac{j}{N}
 \left((Nu)^{-1/2}+\max(j/N,u)\right),
 \qquad N^{100\nu}\le Nu,\quad u\le N^{-2\nu},\quad j<N .
\end{equation}}
{To apply \cite[Corollary~4.24]{BCH} with starting time $r$, we need
the symmetrized empirical measure of $\boldsymbol\lambda^\zeta(r)$ to be
$(\nu,R)$-regular in the sense of \cite[Assumption~4.3]{BCH}.
Put $q_r\coloneqq\sqrt{1+r}$. As in the proof of Lemma~\ref{flow:mean-lemma},
we apply the averaged local law \cite[Proposition~4.1]{CEK} to $X_r/q_r$
at shift $\zeta/q_r$ and spectral parameter $w/q_r$. Rescaling gives}
{
\begin{equation}\label{flow:shifted-local}
 {\left|\frac1{2N}\sum_{j=1}^N\sum_{\sigma=\pm1}
 \frac1{\sigma\lambda_j^\zeta(r)-w}
 -\frac1{q_r}m^{\zeta/q_r}(w/q_r)\right|
 \prec \frac1{N\Im w},\qquad |w|\le R,\quad \Im w\ge N^{-1+\nu}.}
\end{equation}}
{Since $q_r\sim1$ and $\zeta/q_r$ stays in the bulk, the bounds
in \eqref{flow:stieltjes} apply uniformly to the rescaled transform.
Together with \eqref{flow:shifted-local} this verifies
\cite[(4.8)--(4.9)]{BCH}.}
{By \eqref{flow:positive-kernel} and $Nh_j(0)=\sqrt j\ge1$ we have}
$K(u)\mathbf1\le Nh(u)$. For $j\le\sqrt{Nu}$ one has
$j/N\le(Nu)^{-1/2}$ and $u\le(Nu)^{-1/2}$, {since $Nu\le T_0\lesssim N^{1/2+\delta_t}$ and $Nu^3\le Nt^3\lesssim N^{-1/2+3\delta_t}$.}
{Hence \eqref{flow:h-bound} gives the desired bound for these $j$
when $Nu\ge N^{100\nu}$ and $\nu$ is sufficiently small.}
For $j>\sqrt{Nu}$, {we simply use \eqref{flow:positive-kernel}. It also}
suffices for $Nu<N^{100\nu}$ at a cost $CN^{50\nu}$. As $\nu$ may be
chosen arbitrarily small, this proves \eqref{flow:rows}.

{We now insert \eqref{flow:rows} into \eqref{flow:jensen}. As in the
proof of Lemma~\ref{flow:mean-lemma}, put $m\coloneqq\lceil N^\kappa\rceil$.}
{For $j\le m$ we use $|p'(y)|\le C/(y+v)$ from \eqref{flow:pprime}.
For $j>m$, \eqref{flow:rigid-event} gives $N\lambda_j^\zeta(t)\ge cj$,
so \eqref{flow:pprime} yields
$|p'(N\lambda_j^\zeta(t))|\le Cv^2j^{-3}$. Thus}
{
\begin{equation}\label{flow:weighted-derivative}
 \sum_j j|p'(N\lambda_j^{{\zeta}}(t))|
 \le \frac{Cm^2}{N\lambda_1^{{\zeta}}(t)+v}
       +Cv^2\sum_{j>m}j^{-2}
\end{equation}}
with very high probability. {The bound \eqref{flow:tail} controls the
$L^2$ norm of the first term on the right.}
On the exceptional event, {\eqref{flow:positive-kernel} and
$|p'|\le C/v$ from \eqref{flow:pprime}} give a deterministic polynomial bound. Taking $\kappa$
and the losses in the probability estimates sufficiently small proves
\eqref{flow:grad}.

{To prove \eqref{flow:high} we represent the evolution from $r$ to $t$
by adding a Gaussian matrix to the diagonal matrix of singular values at time $r$.}
Conditional on
$\boldsymbol\lambda^{{\zeta}}(r)$, unitary invariance of a normalized Ginibre
matrix $X_{\mathrm{Gin}}$ gives
{
\begin{equation}\label{flow:gaussian-representation}
 P_u B(\boldsymbol\lambda^{{\zeta}}(r))
 =\mathbf E_{X_{\mathrm{Gin}}}\sum_j p(Ns_j(Y)),\qquad
 Y\coloneqq\operatorname{diag}(\boldsymbol\lambda^{{\zeta}}(r))+\sqrt u\,X_{\mathrm{Gin}} .
\end{equation}}
 {Write $F(Y)\coloneqq\sum_j p(Ns_j(Y))$ and
$D_iF(Y)\coloneqq\frac{\mathrm d}{\mathrm dh}F(Y+h\mathbf e_i\mathbf e_i^*)|_{h=0}$.
Varying the $i$-th starting singular value changes only the $i$-th diagonal entry
of $Y$. {Thus \eqref{flow:objects} and \eqref{flow:gaussian-representation} give}}
{
\begin{equation}\label{flow:diagonal-gradient}
 {g_i^\zeta(r)=\mathbf E_{X_{\mathrm{Gin}}}\big[D_i F(Y)\big],\qquad
 D_i F(Y)=\sum_{j=1}^N Np'(Ns_j(Y))\,D_i s_j(Y).}
\end{equation}}
{Here the Gaussian expectation holds the starting singular values
$\boldsymbol\lambda^\zeta(r)$ fixed. Each singular value is $1$-Lipschitz in $h$,}
{since the perturbation $h\mathbf e_i\mathbf e_i^*$ has norm $|h|$.
The difference quotient of $F$ is thus bounded by $N^2\|p'\|_\infty$.
Since the singular values are almost surely positive and simple, we may
differentiate inside the expectation in \eqref{flow:gaussian-representation}
by dominated convergence.}
Let $\mathbf u_j,\mathbf v_j$ be the unit left and right singular vectors of $Y$
at $s_j(Y)$. {Differentiating $Y\mathbf v_j=s_j\mathbf u_j$
and taking the real part of the scalar product with $\mathbf u_j$, we use
$Y^*\mathbf u_j=s_j\mathbf v_j$ and
$\Re\langle\mathbf u_j,D_i\mathbf u_j\rangle
=\Re\langle\mathbf v_j,D_i\mathbf v_j\rangle=0$ to obtain}
{
\begin{equation}\label{flow:singular-derivative}
 {D_i s_j(Y)=\Re\big(\overline{\mathbf u_j(i)}\mathbf v_j(i)\big),
 \qquad |D_i s_j(Y)|\le\tfrac12\big(|\mathbf u_j(i)|^2+|\mathbf v_j(i)|^2\big).}
\end{equation}}
{To sum these squared coordinates in \eqref{flow:diagonal-gradient},
we use the} Hermitized resolvent
\[
 R\coloneqq\left(\begin{pmatrix}0&Y\\Y^*&0\end{pmatrix}
            -\mathrm{i}N^{-1}\right)^{-1},\qquad I_i\coloneqq\{i,N+i\}.
\]
{Its spectral decomposition gives}
{
\begin{equation}\label{flow:block-weight}
 {\operatorname{Tr}\Im R_{I_iI_i}
 =\sum_{j=1}^N\frac{N^{-1}}{s_j(Y)^2+N^{-2}}
   \bigl(|\mathbf u_j(i)|^2+|\mathbf v_j(i)|^2\bigr).}
\end{equation}}
Let $T\coloneqq Ns_1(Y)$. Since $y^2|p'(y)|\le Cv$ by \eqref{flow:pprime}, for
each singular value $s$ of $Y$ we have
\begin{equation}\label{flow:majorization}
 N|p'(Ns)|\le C\left(v+\frac1{T+v}\right)
                  \frac{N^{-1}}{s^2+N^{-2}} .
\end{equation}
Indeed, multiplication by $(1+(Ns)^2)/N$ reduces this to
$|p'(Ns)|\le C/(T+v)$ and $(Ns)^2|p'(Ns)|\le Cv$.
{Combining \eqref{flow:diagonal-gradient}, {\eqref{flow:singular-derivative},} \eqref{flow:block-weight}
and \eqref{flow:majorization} yields}
{
\begin{equation}\label{flow:high-derivative-bound}
 {|D_iF(Y)|\le} C\left(v+(T+v)^{-1}\right)\operatorname{Tr}\Im R_{I_i I_i}.
\end{equation}}

{In view of
\eqref{flow:high-derivative-bound}, it remains to control the diagonal
blocks {$\Im R_{I_i I_i}$} for $i>N/2$. We claim that under the joint law of
$\boldsymbol\lambda^\zeta(r)$ and $X_{\mathrm{Gin}}$,}
\begin{equation}\label{flow:block}
 \max_{i>N/2}\|\Im R_{I_i I_i}\|\prec u+N^{-1}.
\end{equation}
We prove \eqref{flow:block} now by estimating the Schur complement of
the minor obtained by deleting the indices $I_i$. We give the estimate
also for smaller $i$, since we will use it in the proof of
Lemma~\ref{flow:conditional-lemma}. More precisely, for any fixed
$0<\kappa<1/4$ we show that
\begin{equation}\label{flow:weighted-block}
 \|\Im R_{I_i I_i}\|\prec \left(\frac Ni\right)^2(u+N^{-1}),
 \qquad i>m_u\coloneqq\lceil N^\kappa(1+Nu)\rceil .
\end{equation}
Since $Nu\le T_0$, we have $m_u<N/2$ for sufficiently large $N$,
so \eqref{flow:weighted-block} implies \eqref{flow:block}.
\oldtext

{By unitary invariance of the Gaussian increment $X_t-X_r$,
the singular values of $Y$ in \eqref{flow:gaussian-representation} have
the same joint law as those of $X_t-\zeta$.} Hence
the averaged local law {\cite[Proposition~4.1, (4.1)]{CEK}},
{applied to $X_t/\sqrt{1+t}$ at shift $\zeta/\sqrt{1+t}$ and
{$\eta=1/(N\sqrt{1+t})$},} implies
$N^{-1}\Im\operatorname{Tr}R\prec1$.
{For $J_i\coloneqq[2N]\setminus I_i$, define the Hermitization $H$
of $Y$, the minor resolvent $R^{(i)}$ and the block $C_i$ by
\[
 H\coloneqq\begin{pmatrix}0&Y\\Y^*&0\end{pmatrix},\qquad
 R^{(i)}\coloneqq(H_{J_i J_i}-\mathrm{i}N^{-1})^{-1},\qquad
 C_i\coloneqq H_{I_i J_i}.
\]}
{By interlacing, the eigenvalue counts of $H$ and $H_{J_i J_i}$ in
$(-\infty,x]$ differ by at most two for every $x$. To compare the imaginary
parts of the traces, integrate $f_\eta(x)\coloneqq\eta/(x^2+\eta^2)$
against the two counting measures. Integration by parts bounds the difference
by $2\int_{\mathbf R}|f_\eta'(x)|\,\mathrm dx=4/\eta$.
Taking $\eta=N^{-1}$ and dividing by $N$ yields}
{
\begin{equation}\label{flow:minor-trace}
 {\max_i\frac1N\Im\operatorname{Tr}R^{(i)}
 \le \frac1N\Im\operatorname{Tr}R+4\prec1.}
\end{equation}}
Conditional on the starting singular values and the minor,
{the two rows of $C_i$} are independent centered Gaussian vectors of entry variance
$u/N$ on disjoint blocks. Set $\Sigma_i\coloneqq C_iR^{(i)}C_i^*$ and write
$\mathbf E_i$ for the expectation over those rows. The two diagonal
blocks of $R^{(i)}$ have equal, purely imaginary traces, as seen by
singular value decomposition. Thus
\begin{equation}\label{flow:selfenergy}
 \|\mathbf E_i\Sigma_i\|
 =\frac{u}{2N}\Im\operatorname{Tr}R^{(i)}\prec u,\qquad
 \|\Sigma_i-\mathbf E_i\Sigma_i\|
 \prec \frac{u}{N}\big(\operatorname{Tr}|R^{(i)}|^2\big)^{1/2}\prec u .
\end{equation}
{To prove the second estimate in \eqref{flow:selfenergy}, apply the
Gaussian moment bounds to each entry of $\Sigma_i-\mathbf E_i\Sigma_i$.
For any fixed $p\ge2$, the conditional $L^p$ norm of each centered
quadratic form is at most $C_p(u/N)(\operatorname{Tr}|R^{(i)}|^2)^{1/2}$.
Taking $p$ sufficiently large and applying Markov's inequality gives the
first stochastic bound on the centered term.} The last inequality follows from {\eqref{flow:minor-trace} and} $\operatorname{Tr}|R^{(i)}|^2=N\Im\operatorname{Tr}R^{(i)}$.
All these estimates hold simultaneously for {$1\le i\le N$} by a union bound.

Fix $0<\delta<\kappa/2$ and let $\mathcal A_\delta$ be the event that
\[
 \lambda_i^\zeta(r)\ge c\,i/N,\qquad
 \sqrt u\,|(X_{\mathrm{Gin}})_{ii}|\le N^\delta\sqrt{u/N},\qquad
 \|\Sigma_i\|\le N^\delta u\qquad(i>m_u).
\]
\oldtext
For a sufficiently small fixed $c>0$, these bounds hold with very high
probability by rigidity \cite[(4.3)--(4.5)]{CEK}, the Gaussian tail bound
and \eqref{flow:selfenergy}, respectively.
The diagonal block $H_i$ of the Hermitization of $Y$ has eigenvalues
$\pm|\lambda_i^{{\zeta}}(r)+\sqrt u\,(X_{\mathrm{Gin}})_{ii}|$.
On $\mathcal A_\delta$ the first summand has size at least $c\,i/N$,
whereas for every $i>m_u$
\[
 \sqrt u\,|(X_{\mathrm{Gin}})_{ii}|+\|\Sigma_i\|+N^{-1}
 \le C N^\delta(u+N^{-1})\le C N^{\delta-\kappa}\frac iN .
\]
Thus $\|H_i^{-1}\|\le 2N/(ci)$ for sufficiently large $N$.
\oldtext
{Taking the Schur complement and then its imaginary part gives}
\begin{equation}\label{flow:schur}
 R_{I_iI_i}=(H_i-\mathrm{i}N^{-1}-\Sigma_i)^{-1},\qquad
 \Im R_{I_iI_i}
 =R_{I_iI_i}^*(N^{-1}I+\Im\Sigma_i)R_{I_iI_i}.
\end{equation}
The first identity in \eqref{flow:schur} now gives $\|R_{I_i I_i}\|\le 4N/(ci)$
on $\mathcal A_\delta$. The second gives
$\|\Im R_{I_i I_i}\|\le C(N/i)^2(N^{-1}+N^\delta u)$.
Since $\delta$ can be arbitrarily small, this proves \eqref{flow:weighted-block}
and thus \eqref{flow:block}.
\oldtext

{To conclude the proof of \eqref{flow:high}, we apply conditional
Jensen's inequality to \eqref{flow:diagonal-gradient} and use
\eqref{flow:high-derivative-bound}. This gives}
{
\begin{equation}\label{flow:high-jensen}
{\begin{aligned}
 \mathbf E\max_{i>N/2}|g_i^\zeta(r)|^2
 &\le \mathbf E\!\left[\mathbf E_{X_{\mathrm{Gin}}}
              \max_{i>N/2}|D_iF(Y)|^2\right]\\
 &\le C\,\mathbf E\!\left[\left(v+(T+v)^{-1}\right)^2
            \left(\max_{i>N/2}\operatorname{Tr}\Im R_{I_i I_i}\right)^2\right].
\end{aligned}}
\end{equation}}
{For any $\delta>0$, let $\mathcal B_\delta$ be the event that
$\max_{i>N/2}\|\Im R_{I_i I_i}\|\le N^\delta(u+N^{-1})$.
By \eqref{flow:block} it holds with very high probability. On
$\mathcal B_\delta$ the maximum trace in \eqref{flow:high-jensen} is at most
$2N^\delta(u+N^{-1})$, and \eqref{flow:tail} bounds
$\|v+(T+v)^{-1}\|_2$ since $T$ has the law of $N\lambda_1^\zeta(t)$.
On $\mathcal B_\delta^c$ the right-hand side of
\eqref{flow:high-derivative-bound}} is
bounded by $C(v+v^{-1})N$. This proves \eqref{flow:high}, including
$u=0$, for which the same resolvent is simply block diagonal.
\end{proof}

\subsection[The contribution of the Brownian increments]{The contribution of the Brownian increments}\label{flow:conditional-section}
By \eqref{flow:grad}, integrating $N^2/(1+N(t-r))$ over $0\le r\le t$
would give
\[
 \int_0^t\left\|\sum_i |g_i^\zeta(r)|\right\|_2^2\,\mathrm dr
 \le C_\xi N^{1+\xi}(1+v^2)^2.
\]
To obtain the factor $a_1a_2$ in \eqref{flow:bound}, we need the additional
factor $v^2$ on the right for $v<1$. For this purpose we return to
\eqref{flow:gradient-chain} and estimate the conditional expectation
before taking the $L^2$ norm. Indeed, for $T=N\lambda_1^\zeta(t)$ we have
$\mathbf E|p'(T)|\le C_\xi N^\xi v$ by \eqref{flow:pprime} and \eqref{flow:tail}.
To obtain a similar estimate conditionally on $\mathcal F_r$, we first
bound the conditional probability that $T$ is small.

\begin{lemma}[Conditional probability for the least singular value]\label{flow:conditional-lemma}
Let $0\le r<t$ be deterministic, $u=t-r$ and $0<\kappa<1/4$.
For the matrix $Y$ in \eqref{flow:gaussian-representation}, with
$X_{\mathrm{Gin}}$ independent of $\mathcal F_r$, write $T=Ns_1(Y)$ and let
$\mathbf v_1$ be a unit right singular vector corresponding to $s_1(Y)$.
With $m_u=\lceil N^\kappa(1+Nu)\rceil$ as in \eqref{flow:weighted-block}, set
\[
 e_r\coloneqq\mathbf P\left(T\le1,\
     \sum_{i>m_u}|\mathbf v_1(i)|^2>\tfrac12\,\middle|\,\mathcal F_r\right).
\]
Then $\mathbf E e_r\le C_A N^{-A}$ for each $A>0$ and
\begin{equation}\label{flow:conditional-tail}
 \mathbf P\big(N\lambda_1^\zeta(t)\le x\mid\mathcal F_r\big)
 \le C N^\kappa\left(1+\frac1{Nu}\right)x^2+e_r,
 \qquad 0\le x\le1.
\end{equation}
The constants are uniform in $r$.
\end{lemma}

\begin{proof}
Conditionally on $\mathcal F_r$, $N\lambda_1^\zeta(t)$ has the same law
as $T$. We first show that for $T\le1$ at least half the squared norm
of $\mathbf v_1$ lies in its first $m_u$ coordinates, except on an event
of very small probability. Indeed, for $T\le1$ the first coefficient in \eqref{flow:block-weight}
is at least $N/2$. Consequently, under the joint law of the starting matrix
at time $r$ and the independent Gaussian matrix, \eqref{flow:weighted-block}
gives
\[
 \bm 1_{\{T\le1\}}\sum_{i>m_u}|\mathbf v_1(i)|^2
 \le \frac2N\sum_{i>m_u}\operatorname{Tr}\Im R_{I_i I_i}
 \prec (1+Nu)\sum_{i>m_u}\frac1{i^2}
 \le C N^{-\kappa}.
\]
Taking expectations in the definition of $e_r$ gives the probability of
the exceptional event, which is at most $C_A N^{-A}$ for every $A>0$.

To estimate the probability of $T\le x$ on the remaining event, let
$\mathbf q$ be a uniform random unit vector in the span of the first
$m_u$ coordinate vectors, independently of $Y$ and $\mathcal F_r$.
For fixed $Y$, put $b_0=\sum_{i\le m_u}|\mathbf v_1(i)|^2$.
The first two moments of the squared projection are
\[
 \mathbf E_{\mathbf q}|\langle\mathbf q,\mathbf v_1\rangle|^2
 =\frac{b_0}{m_u},\qquad
 \mathbf E_{\mathbf q}|\langle\mathbf q,\mathbf v_1\rangle|^4
 =\frac{2b_0^2}{m_u(m_u+1)}.
\]
These identities follow by unitary invariance from the moments of the first
coordinate of a uniform unit vector in $\mathbf C^{m_u}$. For $b_0\ge1/2$,
the Paley--Zygmund inequality gives
\[
 \mathbf P_{\mathbf q}\left(|\langle\mathbf q,\mathbf v_1\rangle|
                    \ge\frac1{2\sqrt{m_u}}\right)\ge\frac18.
\]
Projecting $Y\mathbf v_1$ onto the orthogonal complement of
$Y(\mathbf q^\perp)$ gives
\[
 |\langle\mathbf q,\mathbf v_1\rangle|\,
 \operatorname{dist}\big(Y\mathbf q,Y(\mathbf q^\perp)\big)
 \le \|Y\mathbf v_1\|=\frac TN.
\]
Thus, on $\{T\le x,\,b_0\ge1/2\}$, the distance above is at most
$2\sqrt{m_u}\,x/N$ with probability at least $1/8$ in $\mathbf q$.
Averaging first in $\mathbf q$ and then in $Y$ given $\mathcal F_r$ yields
\begin{equation}\label{flow:direction}
 \mathbf P(T\le x\mid\mathcal F_r)
 \le e_r+8\,\mathbf P\left(
       \operatorname{dist}\big(Y\mathbf q,Y(\mathbf q^\perp)\big)
       \le\frac{2\sqrt{m_u}\,x}{N}\,\middle|\,\mathcal F_r\right).
\end{equation}

Now fix $\mathbf q$ and condition also on the restriction of $Y$ to
$\mathbf q^\perp$. By right unitary invariance of $X_{\mathrm{Gin}}$,
the Gaussian part of $Y\mathbf q$ is independent of this restriction.
Its projection onto a unit normal to $Y(\mathbf q^\perp)$ is a circular
complex Gaussian of variance $u/N$. Adding the conditional mean does
not change the upper bound $N/(\pi u)$ on its density. Thus the
probability on the right of \eqref{flow:direction} is bounded by
\[
 \frac N{\pi u}\,\pi\left(\frac{2\sqrt{m_u}\,x}N\right)^2
 \le C N^\kappa\left(1+\frac1{Nu}\right)x^2 .
\]
This proves \eqref{flow:conditional-tail}.
\end{proof}

\begin{lemma}[Integral of the derivatives at one shift]\label{flow:integrated-lemma}
For $\zeta\in\{z_1,z_2\}$ and every $\xi>0$, we have
\begin{equation}\label{flow:integrated}
 \int_0^t\left\|\sum_i |g_i^\zeta(r)|\right\|_2^2\,\mathrm dr
 \le C_\xi N^{1+\xi}(1+v^2)^2 a^2 .
\end{equation}
\end{lemma}

\begin{proof}
To apply the conditional probability bound \eqref{flow:conditional-tail}
in \eqref{flow:gradient-chain}, put $u=t-r$ and define
\[
 S\coloneqq\sum_{j=1}^N j|p'(N\lambda_j^\zeta(t))|,\qquad
 Z_r\coloneqq\mathbf E[S\mid\mathcal F_r].
\]
The right-hand side of \eqref{flow:weighted-derivative} and \eqref{flow:tail}
give $\|S\|_2\le C_\xi N^\xi(1+v^2)$. We will also use
\begin{align}
 \mathbf E S&\le C_\xi N^\xi(1+v^2)a,\label{flow:unconditional-first}\\
 Z_r&\le C_\xi N^\xi(1+v^2)a\left(1+\frac1{Nu}\right)+e'_r,
 \qquad r<t,\label{flow:conditional-first}
\end{align}
where $\|e'_r\|_2\le C_A N^{-A}$ for every $A>0$.

To prove these bounds we retain the numerator $v^2$ in \eqref{flow:pprime}
also for the first $m=\lceil N^\kappa\rceil$ singular values. Thus, with
$T=N\lambda_1^\zeta(t)$, on the rigidity event \eqref{flow:rigid-event}
for the singular values of $X_t-\zeta$,
\begin{equation}\label{flow:sharp-weight}
 S\le C m^2\frac{v^2}{(T+v)^3}+C v^2\sum_{j>m}j^{-2}.
\end{equation}
Using \eqref{flow:tail} and $v^2\le(1+v^2)a$ gives
\eqref{flow:unconditional-first}. For \eqref{flow:conditional-first} we
use \eqref{flow:conditional-tail} in the conditional version of
\eqref{flow:tail-integral} with $q=3$. For $v\le1$ this gives
\begin{align*}
 \mathbf E\!\left[\frac{v^2}{(T+v)^3}\,\middle|\,\mathcal F_r\right]
 &\le v^2+C N^\kappa\left(1+\frac1{Nu}\right)
              \int_0^1\frac{v^2x^2}{(x+v)^4}\,\mathrm dx
       +3 e_r\int_0^1\frac{v^2}{(x+v)^4}\,\mathrm dx\\
 &\le C N^\kappa\left(1+\frac1{Nu}\right)v+\frac{e_r}{v}.
\end{align*}
For $v>1$ the fraction in the expectation is bounded by $1/v\le1=a$.
Since $\|e_r\|_2\le(\mathbf E e_r)^{1/2}$ and $1/v\lesssim N^{1/4+2\delta_h}$,
the term $C m^2 e_r/v$ can be included in $e'_r$. The contribution from
the complement of the rigidity event in \eqref{flow:sharp-weight} has
the same bound in $L^2$ by conditional Jensen's inequality, since
$S\le CN^2/v$ deterministically. Choosing $\kappa$ sufficiently small
relative to $\xi$ proves \eqref{flow:unconditional-first}--\eqref{flow:conditional-first}.

To bound $\mathbf E Z_r^2$ we apply \eqref{flow:conditional-first} to
just one factor of $Z_r$. This ensures that $1+(Nu)^{-1}$ enters the
estimate only to the first power. Indeed, multiplying
\eqref{flow:conditional-first} by $Z_r\ge0$ and taking expectation gives
\[
 \mathbf E Z_r^2
 \le C_\xi N^\xi(1+v^2)a\left(1+\frac1{Nu}\right)\mathbf E S
       +\|e'_r\|_2\|S\|_2 .
\]
We used $\mathbf E Z_r=\mathbf E S$ and $\|Z_r\|_2\le\|S\|_2$.
Combining this estimate with \eqref{flow:unconditional-first} and the
bound on $\|S\|_2$, with smaller exponents in these estimates, yields
\begin{equation}\label{flow:conditional-second}
 \mathbf E Z_r^2\le C_\xi N^\xi(1+v^2)^2
       \min\left\{1,a^2\left(1+\frac1{Nu}\right)\right\}.
\end{equation}
Here and below we take the minimum to be one at $u=0$.

We now use \eqref{flow:conditional-second} to estimate the integral in
\eqref{flow:integrated}. By \eqref{flow:gradient-chain} and \eqref{flow:positive-kernel},
\[
 \sum_i|g_i^\zeta(r)|\le
 N\mathbf E\!\left[\sum_j|p'(N\lambda_j^\zeta(t))|
                      (K(u)\mathbf1)_j\,\middle|\,\mathcal F_r\right].
\]
For each $\epsilon>0$, by \eqref{flow:rows} the expression inside
the expectation is bounded by $N^\epsilon S/\sqrt{1+Nu}$ with very high
probability. On the exceptional event it is at most $CN/v$ by
\eqref{flow:positive-kernel}. Thus by conditional Jensen's inequality
\[
 \left\|\sum_i|g_i^\zeta(r)|\right\|_2
 \le \frac{N^{1+\epsilon}}{\sqrt{1+Nu}}\|Z_r\|_2+C_A N^{-A}
\]
for every $A>0$. These bounds are uniform in deterministic $r$, which
suffices since we integrate the expectations. Inserting
\eqref{flow:conditional-second}, changing variables to $L=Nu$ and splitting
at $L=a^2$ gives, for any $\xi>0$,
\[
 \int_0^t \left\|\sum_i|g_i^\zeta(r)|\right\|_2^2\,\mathrm dr
 \le C_\xi N^{1+\xi/2}(1+v^2)^2
   \left(\int_0^{a^2}\frac{\mathrm dL}{1+L}
   +a^2\int_{a^2}^{T_0}\frac{\mathrm dL}{L}\right).
\]
We chose $\epsilon$ and the exponent in \eqref{flow:conditional-second}
sufficiently small compared with $\xi$. As $a\gtrsim N^{-1/4-2\delta_h}$
and $T_0\sim N^{1/2+\delta_t}$, the expression in parentheses is bounded by
$C a^2(1+\log N)$. This proves \eqref{flow:integrated}.
\end{proof}
\oldtext

\begin{proof}[Proof of Lemma~\ref{flow:cov}]
By Cauchy--Schwarz and \eqref{flow:mean}, the first term in
\eqref{flow:bracket} is bounded by
{$C_\xi N^{4\delta_c+\xi}a_1a_2 T_0^{-1}$, since
$(1+v_1^2)(1+v_2^2)\le C N^{4\delta_c}$.} For the second term,
orthonormality of the two sets of left singular vectors and of the two
sets of right singular vectors gives
\begin{equation}\label{flow:overlap-sums}
 \max_i\sum_j|A_{ij}|\le1,\qquad
 \max_j\sum_i|A_{ij}|\le1,\qquad
 \max_{i,j\le N/2}|A_{ij}|\prec D^{-1}.
\end{equation}
Indeed, the first two inequalities follow by Cauchy--Schwarz in
\eqref{flow:overlaps}. The third follows from
\cite[Proposition~4.6]{CEK} applied to $X_r/\sqrt{1+r}$ at
$z_1/\sqrt{1+r}$ and $z_2/\sqrt{1+r}$, whose separation parameter
is $D/(1+r)\sim D$.

For $i,j\le N/2$, use the last bound in \eqref{flow:overlap-sums}
and then apply Cauchy--Schwarz {in expectation and in time to the two sums
of derivatives, using \eqref{flow:integrated}.} The exceptional event contributes less than any fixed
negative power of $N$, since {\eqref{flow:gradient-chain} and {\eqref{flow:positive-kernel}} give}
$\sum_i|g_i^{{\zeta}}|\le CN^2/v$.
More precisely, put $G_\ell(r)=\sum_i|g_i^{z_\ell}(r)|$. Then, for
$\epsilon>0$ sufficiently small compared with $\xi$,
\begin{equation}\label{flow:bulk-integral}
 \begin{aligned}
 \frac1{2N}\int_0^t\mathbf E\sum_{i,j\le N/2}
       |A_{ij}(r)g_i^{z_1}(r)g_j^{z_2}(r)|\,\mathrm dr
 &\le\frac{C N^\epsilon}{ND}
   \prod_{\ell=1}^2\left(\int_0^t\|G_\ell(r)\|_2^2\,\mathrm dr\right)^{1/2}
   +O(N^{-10})\\
 &\le C_\xi N^{4\delta_c+\xi}a_1a_2 D^{-1}.
 \end{aligned}
\end{equation}
\oldtext
For $i>N/2$, first bound $|g_i^{z_1}|$ by its maximum over these
indices and use $\sum_i|A_{ij}|\le1$ {by \eqref{flow:overlap-sums}}. The expectation is now bounded
by the product of the norms in \eqref{flow:high} at $z_1$ and
\eqref{flow:grad} at $z_2$. Interchanging the shifts deals with
$j>N/2$. After division by {$C_\xi N^{4\delta_c+\xi}$},
their combined contribution is bounded by
\begin{equation}\label{flow:large-integral}
 C\int_0^t\frac{u+N^{-1}}{\sqrt{1+Nu}}\,\mathrm{d}u
 \le C\frac{(1+T_0)^{3/2}}{N^2}
 \lesssim N^{-5/4+3\delta_t/2}\lesssim a_1a_2 N^{-7/10}.
\end{equation}
Here we used $T_0\sim N^{1/2+\delta_t}$ and $a_1a_2\gtrsim N^{-1/2-4\delta_h}$.
Combining \eqref{flow:bulk-integral} and \eqref{flow:large-integral}
with the estimate of the initial covariance proves \eqref{flow:bound}.
\oldtext
\end{proof}

\section[Removing the Gaussian component]{Removing the Gaussian component}\label{sec:column}\label{col:section}

{In Section~\ref{sec:flow} we proved \eqref{flow:bound} for matrices
with a Gaussian component. To transfer this estimate to the original
matrix, we interpolate between entry distributions with the same first
three moments. The parameter $s$ is the variance of the Gaussian
component of each unnormalized entry. Differentiating the covariance
in $s$ eliminates the terms of degree at most three in the Taylor
expansion in any one entry. Thus we need to estimate the fourth-order
remainder.}

{For cutoffs above the singular value spacing $N^{-1}$, the local
law bounds the first four derivatives of the logarithmic potential
in each matrix entry by $\mathcal O_\prec(1)$. Since
$\mathbf E|x_{ij}|^4=N^{-2}\mathbf E|\chi|^4$, the factor $N^{-2}$
in the remainder compensates for the sum over the $N^2$ entries.}
For the increments in Section~\ref{sec:bands} we must also consider
cutoffs below $N^{-1}$. Suppose first that the
lower endpoints $v_1/N,v_2/N$ of the two intervals in \eqref{eq:band}
are both at least $N^{-1-\delta_a}$. In Lemma~\ref{meso:compare} we
estimate the first two derivatives of the covariance in $s$. This
allows us to recover its value at zero from its values at $s$ and
$2s$, up to an error of second order in $s$, see \eqref{band:return}.

If $\min(v_1,v_2)<N^{-\delta_a}$, the bounds on the entry derivatives
are too large. In this case we estimate only the first derivative in $s$,
grouping together the terms from the same column. In this way we gain
a factor $v_i^2$ for each $v_i\le1$, see Lemma~\ref{col:comparison}.
\oldtext
{To see how this factor arises, fix all but one column of $X-z$.
In the determinant formula \eqref{col:det-identity}, the component
of the remaining column orthogonal to the others contributes the same
squared length at both cutoffs. It thus cancels in the difference of the
two quadratic forms, see \eqref{col:cancel}. An integral representation
of the logarithm allows us to take this difference before averaging
over the remaining column.}

We first construct the interpolation. For $0\le s\le1/10$, put $r\coloneqq 1-s$. Let $g_0,g$ be independent
standard complex Gaussians of variance one and
let $U$ be uniform on $[0,1]$. {We take $\chi,U,g_0,g$ mutually independent.}
{We want to add $\sqrt s\,g$ to a random variable $W_s$ of variance $r$
whose third moments agree with those of $\chi$. To this end we take
$r^{-2}\chi$ with probability $r^6$. Its contribution to each third moment
is the desired one, since $r^6(r^{-2})^3=1$, but it contributes only $r^2$
to the variance. We choose $d_s$ so that $(1-r^6)d_s^2=r-r^2$.} Set
\begin{equation}\label{col:mixture}
 W_s\coloneqq \begin{cases}
 r^{-2}\chi,&U\le r^6,\\
 d_s g_0,&U>r^6,
 \end{cases}
 \qquad
 d_s^2\coloneqq \frac{r}{1+r+r^2+r^3+r^4+r^5},
 \qquad \chi_s\coloneqq r^{-1/2}W_s.
\end{equation}
Define $Y_s\coloneqq \sqrt{1-s}\,\chi_s+\sqrt s\,g$.
For $s=t/(1+t)$ we have
\begin{equation}\label{col:law}
 Y_s=\frac{\chi_s+\sqrt t\,g}{\sqrt{1+t}}.
\end{equation}
\oldtext
{{Thus} the matrix with entries distributed as $N^{-1/2}Y_s$ is obtained
by running the flow of Section~\ref{sec:flow} from a matrix with entries
distributed as $N^{-1/2}\chi_s$ up to time $t$ and dividing by $\sqrt{1+t}$.
The cancellation of the first terms in the Taylor expansion is standard in
moment comparison, see e.g.\ \cite[(1.6)--(1.8)]{KYAnisotropic}. Here we
construct the comparison law for each $s$ so that it has a Gaussian
component of prescribed variance and the first three moments stay fixed
throughout the interpolation.}{\footnote{{In general one cannot also match
the fourth moments for fixed $s>0$. Indeed, if $W$ is independent of $g$
and $\mathbf E|W|^2=1-s$, then
$\mathbf E|W+\sqrt s\,g|^4=\mathbf E|W|^4+4s(1-s)+2s^2\ge 1+2s-s^2$.
On the other hand, taking $\chi$ uniform on the annulus
$1-N^{-\alpha}\le |z|^2\le 1+N^{-\alpha}$, for fixed $\alpha>0$, gives
$\mathbf E|\chi|^4=1+N^{-2\alpha}/3$ and satisfies \eqref{eq:entry}
for suitable $\mathfrak a,\mathfrak b$.}}}

\begin{lemma}[A Gaussian component with three matching moments]\label{col:path}
We have $Y_0=\chi$, and the first three moments agree along the path,
\begin{equation}\label{col:pathmoments}
 \mathbf E Y_s^{\otimes j}=\mathbf E\chi^{\otimes j},\qquad 1\le j\le3 .
\end{equation}
{Here \eqref{col:pathmoments} means that
$\mathbf E(\Re Y_s)^k(\Im Y_s)^\ell=\mathbf E(\Re\chi)^k(\Im\chi)^\ell$
for all integers $k,\ell\ge0$ with $k+\ell\le3$.} Both $\chi_s$ and $Y_s$
satisfy \eqref{eq:entry} uniformly in the interpolation parameter. For smooth $H$ with polynomially
bounded derivatives put $K_sH\coloneqq \partial_s\mathbf E H(Y_s)$, using the
right derivative at zero. Then $K_s$ {vanishes on} all polynomials of degree
at most three. {In particular, when we expand $H(N^{-1/2}x)$ at $x=0$,
only the remainder after the cubic term contributes to $K_s[H(N^{-1/2}\,\cdot)]$.
This remainder and its first two derivatives contain the factor
$(N^{-1/2})^4=N^{-2}$, as made precise in \eqref{col:taylor} below.}
\end{lemma}

\begin{proof}[Proof of Lemma~\ref{col:path}]
{For $s=0$ the first alternative in \eqref{col:mixture} holds with
probability one, hence $Y_0=\chi$. For general $s$, conditioning on
$U$ we compute the variance and the third moments of $W_s$ using}
\begin{equation}\label{col:match-calculation}
 r^6r^{-4}+(1-r^6)d_s^2=r,\qquad
 r^6r^{-6}=1,\qquad \mathbf E g_0^{\otimes3}=0.
\end{equation}
{Both alternatives in \eqref{col:mixture} are centered and have
vanishing complex second moment. By \eqref{col:match-calculation},
$\mathbf E|Y_s|^2=r+s=1$ and $\mathbf E Y_s^2=0$. In the expansion of
$\mathbf E(W_s+\sqrt s\,g)^{\otimes3}$ all mixed terms vanish by independence
and centering, and the term with three factors of $g$ vanishes by symmetry.
This proves \eqref{col:pathmoments}.}

{Since $9/10\le r\le1$, both $r^{-2}$ and $d_s$ are bounded above
and away from zero. The moment bounds in \eqref{eq:entry} thus hold uniformly
for $\chi_s$ and $Y_s$. For the density bound,
if $Z$ has density $\rho_Z$,
then $\|\rho_{aZ}\|_p=|a|^{2/p-2}\|\rho_Z\|_p$ for $a\ne0$. Taking
$p=1+\mathfrak a$ and using the triangle inequality for the mixture in
\eqref{col:mixture} gives the bound for $W_s$ and $\chi_s$, up to a constant.
Convolution with the law of $\sqrt s\,g$ cannot increase the $L^p$ norm,
which yields the same bound for $Y_s$. {In particular, the density $\rho_{Y_s}$ of $Y_s$ satisfies
$\sup_{0\le s\le1/10}\|\rho_{Y_s}\|_{1+\mathfrak a}\le C N^{\mathfrak b}$.}}

{We next compute $K_sH$. Conditioning on the two alternatives in
\eqref{col:mixture} gives}
{
\begin{equation}\label{col:mixture-derivative}
 \mathbf E H(Y_s)=r^6\mathbf E H(Z_1)+(1-r^6)\mathbf E H(Z_2),\qquad
 Z_1\coloneqq r^{-2}\chi+\sqrt s\,g,\quad Z_2\coloneqq\sqrt{s+d_s^2}\,g.
\end{equation}}
{Both $Z_1$ and $Z_2$ are of the form $Z=c(s)\chi+\sqrt{u(s)}g$, with $(c,u)=(r^{-2},s)$ and $(0,s+d_s^2)$, respectively.
Differentiating and integrating by parts in the real and imaginary parts
of $g$, each of variance $1/2$, we obtain}
\begin{equation}\label{col:heat}
 \partial_s\mathbf E H(Z)=c'(s)\mathbf E[\chi\cdot\nabla H(Z)]
              +\tfrac14 u'(s)\mathbf E\Delta H(Z).
\end{equation}
Here the gradient and the Laplacian act on the two real coordinates.
{The right hand side of \eqref{col:heat} is continuous down to
$u=0$ by the moment bounds, so the formula also gives the right derivative
at $s=0$. Differentiating \eqref{col:mixture-derivative} yields}
{
\begin{equation}\label{col:mixture-k}
 K_sH=6r^5\mathbf E[H(Z_2)-H(Z_1)]
       +r^6\partial_s\mathbf E H(Z_1)+(1-r^6)\partial_s\mathbf E H(Z_2).
\end{equation}}
{The coefficients in \eqref{col:heat} are bounded uniformly in
$s$ for both choices of $Z$. Thus each fixed higher moment changes by
$\mathcal O(s)$, while \eqref{col:pathmoments} gives $K_sP=0$ for every
polynomial $P$ of degree at most three.}

{For a function $H$ of one normalized matrix entry, put
$\delta\coloneqq N^{-1/2}$ and let $R(x)$ be the difference between
$H(\delta x)$ and its cubic Taylor polynomial at zero. Taylor's formula
applied also to its first two derivatives gives, for $j=0,1,2$,}
\begin{equation}\label{col:taylor}
 |D^jR(x)|\le C\delta^4 |x|^{4-j}
                \sup_{0\le a\le1}|D^4H(a\delta x)|.
\end{equation}
{To see this, apply Taylor's formula with integral remainder to $D^jH$ at zero, up to degree $3-j$.
For $j=0,1,2$ this gives}
{
\begin{equation}\label{col:taylor-integral}
 D^jR(x)[h_1,\ldots,h_j]=\frac{\delta^4}{(3-j)!}\int_0^1(1-a)^{3-j}
 D^4H(a\delta x)[\underbrace{x,\ldots,x}_{4-j},h_1,\ldots,h_j]\,\mathrm{d}a .
\end{equation}}
{Taking absolute values in \eqref{col:taylor-integral} and, for $j=1,2$, the supremum
over unit vectors $h_1,\ldots,h_j$ gives \eqref{col:taylor}.}
{We have $K_s[H(\delta\,\cdot)]=K_sR$. In \eqref{col:mixture-k}
the first term involves only the values of $R$ at $Z_1,Z_2$, while
\eqref{col:heat} expresses the other two in terms of $\nabla R$ and
$\Delta R$. Thus every term has the factor $\delta^4$ in \eqref{col:taylor}.}
\end{proof}

We denote by $\mathbf E_s$ and $\operatorname{Cov}_s$ the expectation and
covariance for the matrix whose unnormalized entries are independent copies
of $Y_s$ from Lemma~\ref{col:path}.
{For a smooth function $F$ of the matrix, let $F_{ij}(w)$ be its value
when the entry $x_{ij}$ is replaced by $w$, and write $\mathbf E_s^{(ij)}$
for the expectation over the other entries. Differentiating the product
of the $N^2$ entry laws, one factor at a time, gives}
{
\begin{equation}\label{col:entry-product}
 \partial_s\mathbf E_s F(X)=\sum_{i,j=1}^N
 \mathbf E_s^{(ij)}K_s\big[F_{ij}(N^{-1/2}\,\cdot)\big].
\end{equation}}
{In each summand of \eqref{col:entry-product} we keep the other
entries fixed while applying $K_s$. For $F$ with polynomially bounded
derivatives the moment bounds justify the differentiation by \eqref{col:heat}.}

\subsection[Comparison by individual entries]{Comparison by individual entries}\label{col:above}
\leavevmode
\oldtext
{We start with two increments of $U_\eta$ over the same interval
$[y,y']$, with $y\ge c/N$. In this case the local law controls the fourth
derivatives in \eqref{col:taylor} at both endpoints. With
$(y,y')=(\eta_c,1)$ and $s=N^{-1/2}$, the comparison estimate
\eqref{meso:comparison} below shows that adding the Gaussian component
changes the covariance of $U_1-U_{\eta_c}$ at two shifts by at most
$C_\xi N^{-1/2+\xi}$, see \eqref{upper:comparison}.}
For the comparison in Section~\ref{sec:bands} we also estimate the second
derivative in $s$ and allow the two increments to have different
endpoints, down to $N^{-1-\delta_a}$. Neither estimate requires any
separation between the shifts.

\begin{lemma}[Comparison by individual entries]\label{meso:compare}
Let $0\le s\le1/10$ and $\xi>0$. For $c>0$, $c/N\le y\le y'\le1$
and $B(z)\coloneqq U_{y'}(z)-U_y(z)$, we have, uniformly in the
two bulk shifts $z_1,z_2$,
\oldtext
\begin{equation}\label{meso:comparison}
 |\operatorname{Cov}_s({B}(z_1),{B}(z_2))-\operatorname{Cov}_0({B}(z_1),{B}(z_2))|
 \le C_{c,\xi}sN^\xi .
\end{equation}
We also allow the two intervals to be different. For $i=1,2$ choose
$u_i\in[N^{-\delta_a},N^{\delta_c}]$ and
$u_i'\in[u_i,N^{\delta_c}]\cup\{N\}$. For the interval
$[u_i/N,u_i'/N]$ set
\[
 F_i\coloneqq U_{u_i/N}(z_i)-U_{u_i'/N}(z_i),\qquad
 a\coloneqq\min(1,u_1,u_2).
\]
Uniformly in these endpoints and in the two bulk shifts, we have
\begin{equation}\label{meso:derivatives}
 \big|\partial_s^k\operatorname{Cov}_s(F_1,F_2)\big|
   \le C_\xi N^\xi a^{-4k}\quad(k=1,2),\qquad
 \big|\partial_s\mathbf E_s F_i\big|\le C_\xi N^\xi a^{-4}.
\end{equation}
We take right derivatives at $s=0$.
\end{lemma}
\oldtext

\begin{proof}
Let $m^z$ be the normalized trace of the deterministic approximation
to $G^z$. The averaged local law \cite[Proposition~4.1, (4.1)]{CEK} gives
\begin{equation}\label{band:loc-res}
 F_u^z-\Im m^z(\mathrm{i}u)=\mathcal O_\prec((Nu)^{-1}),\qquad c/N\le u\le1 .
\end{equation}
{Since $F_u^z\le u^{-1}$, \eqref{band:loc-res} gives
$\|Nu(F_u^z-\mathbf E_sF_u^z)\|_p\le C_{p,c,\xi}N^\xi$ for any fixed $p\ge1$.
By \eqref{eq:potential},}
{
\begin{equation}\label{band:centered-integral}
 B(z)-\mathbf E_s B(z)
 =\int_y^{y'} Nu\big(F_u^z-\mathbf E_s F_u^z\big)\,\frac{\mathrm{d}u}{u}.
\end{equation}}
Applying H\"older's inequality to {\eqref{band:centered-integral}} and taking expectation gives
\begin{equation}\label{band:loc-int}
 \|{B}(z)-\mathbf E_s {B}(z)\|_p\le C_{p,c,\xi}N^\xi
                    \int_y^{y'}\frac{\mathrm{d}u}{u},\qquad p\ge1.
\end{equation}
{Fix an entry $x_{ij}$ of $X$. By \eqref{eq:herm} it occurs in
$H^z$ at position $(i,N+j)$ and its conjugate at $(N+j,i)$. We write
$\mathrm{a}=\{i,N+j\}$ and denote by $G_{\rm a}(\mathrm i u)$ the principal
$2\times2$ submatrix of $G^z(\mathrm i u)$ indexed by $\mathrm{a}$.
Since the deterministic approximation is bounded in the bulk, the
isotropic local law \cite[Proposition~4.1, (4.2)]{CEK} gives}
{
\begin{equation}\label{band:loc-block}
 \|G_{\rm a}(\mathrm i u)\|\prec 1+(Nu)^{-1/2}+(Nu)^{-1}\lesssim_c 1,
 \qquad c/N\le u\le1 .
\end{equation}}

{For $h\in\mathbf C$ with $|h|=1$ let $\partial$ denote the derivative
along $x_{ij}\mapsto x_{ij}+\theta h$ at $\theta=0$, with $\theta$ real.
The only change in $H^z$ is the addition of $\theta D$ to the block
indexed by $\mathrm{a}$, where $D=\bigl(\begin{smallmatrix}0&h\\ \bar h&0\end{smallmatrix}\bigr)$.
Since $(-1)^N\det(H^z-\mathrm i u)=\exp(2U_u(z))$ by \eqref{eq:potential},
differentiating its logarithm and using \eqref{band:loc-block} yields,
for $u=y,y'$,}
\begin{equation}\label{band:entry-der}
 \partial^kU_u(z)=\tfrac12(-1)^{k-1}(k-1)!
       \operatorname{Tr}[(G_{\rm a}(\mathrm{i}u)D)^k]
       =\mathcal O_\prec(1),\qquad 1\le k\le4 .
\end{equation}
Polarization gives the same estimate {as in \eqref{band:entry-der}} for mixed real and imaginary entry
derivatives. For the undifferentiated factors we use \eqref{band:loc-int},
which gives $\|{B}-\mathbf E_s{B}\|_p\le C_{p,c,\xi}N^\xi$ for each
fixed $p$. We have absorbed $\log(y'/y)\le C_c+\log N$ into $N^\xi$.

{In \eqref{col:taylor} we need {the bounds \eqref{band:loc-int} and
\eqref{band:entry-der}} with $x_{ij}$ replaced by $aN^{-1/2}Z_\ell$,
uniformly in $0\le a\le1$ and $\ell=1,2$,
where $Z_\ell$ is as in \eqref{col:mixture-derivative}.}
{Let $\mathcal B_z(w)$ denote the increment $B(z)$ evaluated at $x_{ij}=w$
minus the original mean $\mathbf E_sB(z)$. Writing $D_w^k$ for the $k$th derivative
in the two real coordinates of $w$ and $D_w^0\mathcal B_z=\mathcal B_z$, we claim that}
{
\begin{equation}\label{band:segment-bounds}
 \left\|\sup_{0\le a\le1}
 \big|D_w^k\mathcal B_z(aN^{-1/2}Z_\ell)\big|\right\|_p
 \le C_{p,c,\xi}N^\xi,\qquad 0\le k\le4,\quad \ell=1,2,\quad p\ge1 .
\end{equation}}
{To apply the local
law we first fill this position with an independent copy of $N^{-1/2}Y_s$.
The resulting matrix has i.i.d.\ entries of law $N^{-1/2}Y_s$. Replacing this
entry by $aN^{-1/2}Z_\ell$ changes its Hermitization only in the block
$\mathrm{a}$, by a matrix $E$ with
$\|E\|=N^{-1/2}|aZ_\ell-Y_s|\prec N^{-1/2}$ uniformly in $a$.
The resolvent identity restricted to this block reads}
\begin{equation}\label{band:block}
 G_{{\rm a},E}=(I+G_{\rm a}E)^{-1}G_{\rm a}.
\end{equation}
{By \eqref{band:loc-block}, $\|G_{\rm a}E\|\prec N^{-1/2}$.
Hence \eqref{band:block} gives $\|G_{{\rm a},E}\|\prec1$ and
\eqref{band:entry-der} holds throughout the segment {$w=aN^{-1/2}Z_\ell$,
$0\le a\le1$.} The same argument applies along the segment joining the
independent entry to its replacement{, i.e.\
$w=N^{-1/2}((1-\theta)Y_s+\theta aZ_\ell)$, $0\le\theta\le1$}.
Integrating the first derivative along this segment shows that the change
in ${B}$ is $\mathcal O_\prec(N^{-1/2})$. On the exceptional event we use
$\|G^z(\mathrm i u)\|\le u^{-1}$ and the moment bounds on the entries.
{Together with \eqref{band:loc-int} for the original increment, these
bounds prove \eqref{band:segment-bounds}.}}

{Finally, set ${B}_\ell^\circ={B}(z_\ell)-\mathbf E_s{B}(z_\ell)$,
$\ell=1,2$. When differentiating $\mathbf E_s[{B}_1^\circ {B}_2^\circ]$,
the derivative of either mean is multiplied by the expectation of the
other centered factor, which is zero. We may therefore apply
\eqref{col:entry-product} to $F={B}_1^\circ {B}_2^\circ$ with both means fixed.
In each summand the terms through degree three vanish by \eqref{col:pathmoments}.
By the product rule, each fourth derivative of $F_{ij}$ is a sum of
products of two derivatives of total order four. {By \eqref{band:segment-bounds}
both factors are controlled in every fixed $L^p$ norm, including when one of the
two derivatives is of order zero.}
H\"older's inequality then bounds the expectation of each product, including
the powers of $\chi$ and $Z_\ell$ in \eqref{col:heat} and \eqref{col:taylor},
by $C_{c,\xi}N^\xi$. Inserting the factor $N^{-2}$ from \eqref{col:taylor}
into \eqref{col:entry-product}, we conclude that}
\begin{equation}\label{band:comp-sum}
 \big|\partial_s\operatorname{Cov}_s({B}(z_1),{B}(z_2))\big|
 \le \sum_{i,j=1}^N C_{c,\xi}N^{-2+\xi}\le C_{c,\xi}N^\xi .
\end{equation}
Integrating {\eqref{band:comp-sum}} from $0$ to $s$ proves \eqref{meso:comparison}.

To prove \eqref{meso:derivatives} we extend the preceding argument
to cutoffs as small as $N^{-1-\delta_a}$. We also have to differentiate
\eqref{col:entry-product} once more in $s$. The two derivatives may
act on the laws of two distinct entries, so we need the analogue of
\eqref{band:segment-bounds} when both entries vary.

We first compare the resolvent at $0<y\le 1/N$ with that at $1/N$.
By the spectral decomposition,
\begin{equation}\label{col:res-small}
 \big|G^z_{ij}(\mathrm i y)-G^z_{ij}(\mathrm i/N)\big|
 \le \frac{1}{Ny}\sqrt{\Im G^z_{ii}(\mathrm i/N)\Im G^z_{jj}(\mathrm i/N)} .
\end{equation}
Indeed, for each eigenvalue $x$ of $H^z$,
\[
 \left|\frac{1}{x-\mathrm i y}-\frac{1}{x-\mathrm i/N}\right|
 \le \frac1{Ny}\frac{N^{-1}}{x^2+N^{-2}},
\]
and Cauchy--Schwarz in the sum over eigenvectors gives \eqref{col:res-small}.
For two distinct entries let $\mathrm a$ be the union of their index
sets in the Hermitization, so $|\mathrm a|\le4$. Recall that
$a=\min(1,u_1,u_2)$. At each of the four endpoints $y=u_i/N,u_i'/N$,
the isotropic local law used in \eqref{band:loc-block} and
\eqref{col:res-small} give
\[
 \|G_{\rm a}(\mathrm i y)\|\prec 1+(Ny)^{-1}\lesssim a^{-1}.
\]
As in the proof of \eqref{band:segment-bounds}, we first fill the two
positions with independent copies of $N^{-1/2}Y_s$. Replacing both
entries changes the Hermitization by a matrix $E$ supported on
$\mathrm a$ with $\|E\|\prec N^{-1/2}$. Since
$\|G_{\rm a}E\|\prec N^{-1/2}a^{-1}\le N^{-1/2+\delta_a}$,
\eqref{band:block} gives the same bound on the resolvent throughout
both segments.

Let $\mathbf w$ denote the two replacement entries and
$\mathcal F_i(\mathbf w)$ the corresponding value of $F_i$ minus
its original mean $\mathbf E_s F_i$. Each derivative in the trace
formula \eqref{band:entry-der} contributes one resolvent. Applying
this formula to linear combinations of entry directions and using
polarization, we obtain for every fixed $p\ge1$
\begin{equation}\label{col:two-segments}
 \left\|\sup_{\mathbf w}
       |D_{\mathbf w}^l\mathcal F_i(\mathbf w)|\right\|_p
 \le C_{p,\xi}N^\xi a^{-l},\qquad 0\le l\le8 ,
\end{equation}
where each component of $\mathbf w$ varies from zero to an independent
copy of $N^{-1/2}Z_1$ or $N^{-1/2}Z_2$. For $l=0$, \eqref{eq:center}
bounds the original centered increment in $L^p$ by $C_{p,\xi}N^\xi$.
Integrating the first derivative from the original entries to their
replacements changes the increment by $\mathcal O_\prec(N^{-1/2}a^{-1})$.
On the exceptional event we use $\|G^z(\mathrm i y)\|\le y^{-1}$
and $|F_i|\le N\log(u_i'/u_i)$. The same bounds hold if we vary
only one entry.

We next consider the terms in which both $s$-derivatives act on the
same entry law. Write $K_s^{(2)}H\coloneqq\partial_s^2\mathbf E H(Y_s)$
with $H$ held fixed.
In the notation of \eqref{col:heat}, set
$\mathcal D_s\coloneqq c'(s)\chi\cdot\nabla+\frac14 u'(s)\Delta$.
Conditioning on $\chi$ and applying \eqref{col:heat} twice gives
\[
 \partial_s^2\mathbf E H(Z)=
 \mathbf E\big[(\mathcal D_s^2+\partial_s\mathcal D_s)H(Z)\big],
 \qquad
 \partial_s\mathcal D_s=c''(s)\chi\cdot\nabla+\tfrac14 u''(s)\Delta.
\]
The right hand side is continuous at $s=0$. Thus $K_s^{(2)}H$ involves
at most four derivatives of $H$, with coefficients bounded in every
fixed $L^p$ by \eqref{col:mixture-derivative}. By \eqref{col:pathmoments},
both $K_s$ and $K_s^{(2)}$ vanish on polynomials of degree at most
three. The remainder bound \eqref{col:taylor} holds also for $j=3$
by the same integral formula, and for $j=4$ since the fourth derivative
of the cubic polynomial vanishes. Hence either operator gives a factor
$N^{-2}$ when applied to a function of one normalized entry.

It remains to sum over the entries. Write $P_sF=\mathbf E_sF$ and
let $P_s',P_s''$ denote derivatives with $F$ fixed. Differentiating
$P_s(F_1F_2)-(P_sF_1)(P_sF_2)$ gives
\begin{align}
 \partial_s\operatorname{Cov}_s(F_1,F_2)
 &=P_s'\big[(F_1-P_sF_1)(F_2-P_sF_2)\big],\notag\\
 \partial_s^2\operatorname{Cov}_s(F_1,F_2)
 &=P_s''\big[(F_1-P_sF_1)(F_2-P_sF_2)\big]
       -2(P_s'F_1)(P_s'F_2).\label{col:second}
\end{align}
Each term of $P_s'$ and each term of $P_s''$ in which both derivatives
act on the same entry is bounded by $C_\xi N^{-2+\xi}a^{-4}$. Indeed,
as in \eqref{band:comp-sum}, we use \eqref{col:two-segments} for the
fourth derivatives of the test function, which is either $F_i$ or
the product of the two centered increments. Summing over the $N^2$
entries gives \eqref{meso:derivatives} for the first derivatives.

For each ordered pair of distinct entries in $P_s''$, we apply $K_s$
in both variables. Subtracting the cubic Taylor polynomial in each
variable and applying \eqref{col:taylor-integral} twice gives the
factor $N^{-4}$ and a mixed derivative of order four in each entry.
By the product rule, H\"older's inequality and \eqref{col:two-segments},
the contribution of each pair is at most $C_\xi N^{-4+\xi}a^{-8}$.
Using the first derivative bound for the means in \eqref{col:second}
with exponent $\xi/2$, we conclude that
\[
 |\partial_s^2\operatorname{Cov}_s(F_1,F_2)|
 \le C_\xi\big(N^2N^{-2+\xi}a^{-4}
       +N^4N^{-4+\xi}a^{-8}+(N^{\xi/2}a^{-4})^2\big)
 \lesssim_\xi N^\xi a^{-8}.
\]
This proves \eqref{meso:derivatives}.
\oldtext
\end{proof}

\subsection[Comparison by columns]{Comparison by columns}\label{col:below}

As $a=\min(1,v_1,v_2)$ tends to zero, the bound for the first
derivative in \eqref{meso:derivatives} grows like $a^{-4}$. For
separated shifts we now prove a bound proportional to $a_1^2a_2^2$,
where $a_i=\min(1,v_i)$. This dependence on both cutoffs will allow us
to sum over the two intervals in Section~\ref{sec:bands}.
\oldtext
\begin{lemma}[Comparison of entry laws]\label{col:comparison}
Let $B^{(i)}=B_{v_i,b_i}$, $i=1,2$, be any two increments as in
\eqref{eq:band}, and put $a_i=\min(v_i,1)$. Uniformly for $0\le s\le1/10$
and bulk shifts satisfying $D=N|z_1-z_2|^2\ge N^{d_*}$ we have
\begin{equation}\label{col:compare}
 \big|\partial_s\operatorname{Cov}_s(B^{(1)}(z_1),B^{(2)}(z_2))\big|
 \le C N^{d_*}a_1^2 a_2^2 .
\end{equation}
\oldtext
\end{lemma}

{To obtain the factor $a_1^2a_2^2$ we condition on all the columns
of $X$ except the $j$th. We write $X_{\ne j}$ for the matrix of the
$N-1$ fixed columns and average over the same column at both shifts.
At each shift,
the dependence of the determinant on the remaining column is given by
a quadratic polynomial. In the difference of these polynomials at
the two cutoffs, every term contains the factor $b^2-v^2\le3v^2$.}

{A similar cancellation occurred in Section~\ref{sec:flow}, where
the leading terms of the two derivatives in \eqref{flow:pprime} canceled.
Here it is the projection onto the orthogonal complement of the fixed
shifted columns that cancels, see \eqref{col:cancel} below.}

We first consider a single shift $z$ and write $B(z)=B_{v,b}(z)$.
At $z=z_i$ we always take $(v,b)=(v_i,b_i)$, so that
$B(z_i)=B^{(i)}(z_i)$.
\oldtext
Deleting column $j$ from $X-z$ gives the minor $Y_z$, which has full
column rank almost surely. We denote its unit left null vector by $\mathbf{q}_z$ and
its remaining left singular vectors and singular values by $\mathbf{u}_l,\tau_l/N$,
respectively, in increasing order of the singular values. With $\boldsymbol{\zeta}\coloneqq \sqrt N
X\mathbf{e}_j$, $\mathbf{m}_z\coloneqq \sqrt N z \mathbf{e}_j$ and
$\mathbf{y}_z\coloneqq \boldsymbol{\zeta}-\mathbf{m}_z$, define {the matrix $T_\gamma^z$ and the
corresponding quadratic polynomial $W_\gamma^z$ in the shifted column} at each cutoff $\gamma\in\{v,b\}$ by
\begin{equation}\label{col:form}
 T_{\gamma}^z\coloneqq \mathbf{q}_z\mathbf{q}_z^*+\sum_{l=1}^{N-1}\frac{\gamma^2}{\tau_l^2+\gamma^2}\mathbf{u}_l\mathbf{u}_l^*,
 \qquad W_{\gamma}^z\coloneqq \frac{\gamma^2}{N}+\mathbf{y}_z^*T_{\gamma}^z\mathbf{y}_z .
\end{equation}

\begin{lemma}[Minor contribution and cancellation on the null space]\label{col:minor-lemma}
{{Let $v,b$ be as in \eqref{eq:band}.} For each bulk shift $z$,
the increment $B(z)$ is the sum of a term $M_z$ determined by $X_{\ne j}$
and a term $J_z$ depending on column $j$ through \eqref{col:form},}
\begin{equation}\label{col:split}
 B(z)=M_z+J_z,\qquad
 M_z\coloneqq \tfrac12\sum_{l=1}^{N-1}\log\frac{\tau_l^2+b^2}{\tau_l^2+v^2},
 \qquad J_z\coloneqq \tfrac12\log\frac{W_b^z}{W_v^z}.
\end{equation}
{We have} $0\le M_z\le B(z)$ and $0\le J_z\le\log2$.
{The term $|\mathbf q_z^*\mathbf y_z|^2$ cancels in the difference}
\begin{align}
 W_b^z-W_v^z&=\frac{b^2-v^2}{N}+\sum_l\alpha_l|\mathbf{u}_l^*\mathbf{y}_z|^2,
 &\alpha_l&\coloneqq \frac{(b^2-v^2)\tau_l^2}
                   {(\tau_l^2+b^2)(\tau_l^2+v^2)}
          \le \frac{Cv^2}{(\tau_l+v)^2}.\label{col:cancel}
\end{align}
Set $L_z\coloneqq 1+(\tau_1+v)^{-2}$. {For every $\xi>0$, uniformly in $s$,}
\begin{equation}\label{col:moments}
 \mathbf E_s L_z\le C_\xi N^\xi,\qquad
 \mathbf E_s B(z)\le C_\xi N^\xi v^2,\qquad
 \sum_l\alpha_l(1+|\mathbf{u}_l^*\mathbf{m}_z|^2)\prec v^2 L_z .
\end{equation}
\end{lemma}

\begin{proof}[Proof of Lemma~\ref{col:minor-lemma}]
{Put $A_\gamma\coloneqq Y_zY_z^*+(\gamma/N)^2 I$. Restoring the deleted
column gives $(X-z)(X-z)^*+(\gamma/N)^2 I=A_\gamma+N^{-1}\mathbf y_z\mathbf y_z^*$.
The spectral decomposition of $Y_zY_z^*$ and \eqref{col:form} give}
{
\begin{equation}\label{col:conditioned-inverse}
 A_\gamma^{-1}=\frac{N^2}{\gamma^2}T_\gamma^z,\qquad
 \det A_\gamma=\frac{\gamma^2}{N^2}\prod_{l=1}^{N-1}\frac{\tau_l^2+\gamma^2}{N^2}.
\end{equation}}%
{By the matrix determinant lemma and \eqref{col:conditioned-inverse},}
\begin{equation}\label{col:det-identity}
 \det\big((X-z)(X-z)^*+(\gamma/N)^2 I\big)
 =\prod_{l=1}^{N-1}\frac{\tau_l^2+\gamma^2}{N^2}\,
   \frac{\gamma^2}{N^2}\left(1+\frac{N}{\gamma^2}\mathbf{y}_z^*T_{\gamma}^z\mathbf{y}_z\right).
\end{equation}
{In \eqref{col:det-identity} the factor multiplying the product over $l$ is
$\gamma^2/N^2+\mathbf y_z^*T_\gamma^z\mathbf y_z/N=W_\gamma^z/N$.}
Taking half the logarithmic ratio
at $\gamma=b,v$ in \eqref{col:det-identity} gives \eqref{col:split}.
{Each summand in $M_z$ is nonnegative. Comparing the coefficients in
\eqref{col:form} gives} $W_v^z\le W_b^z\le(b/v)^2W_v^z$, so $0\le J_z\le\log2$.
Subtracting the two spectral expansions \eqref{col:form} gives
\eqref{col:cancel} since $T_v^z\mathbf{q}_z=T_b^z\mathbf{q}_z=\mathbf{q}_z$.

For the first two bounds in \eqref{col:moments}, recall that $T_{z}\mathrel{=}N \lambda_1^z$ for the full matrix.
{Interlacing gives $N\lambda_l^z\le\tau_l\le N\lambda_{l+1}^z$, in particular
$\tau_1\ge T_z$. By Lemma~\ref{col:path} we may apply \eqref{eq:onepoint}
to the law at each $s$. Thus, for any $\kappa>0$,}
\begin{equation}\label{col:least-moment}
 \mathbf E_s(T_{z}+v)^{-2}{=2\int_0^\infty
 \frac{\mathbf P_s(T_z\le x)}{(x+v)^3}\,\mathrm{d}x}
 \le C_\kappa N^\kappa
 (1+|\log v|+N^{-1}v^{-2}).
\end{equation}
{Here $\mathbf P_s$ denotes probability under the entry law at $s$.}
On $[0,1]$ the $x^2$ term in
\eqref{eq:onepoint} gives $\mathcal O(1+|\log v|)$ and the $N^{-1}$ term
gives $\mathcal O(N^{-1}v^{-2})$. {On $[1,\infty)$ we bound the probability by one.
For $B(z)$, we use $\log(1+x)\le x$ in \eqref{eq:potential} and \eqref{eq:band}.
Splitting the sum at $N^\kappa$ and using \eqref{eq:one-local} for the larger indices,
we obtain with very high probability}
{
\begin{equation}\label{col:sum-B}
 0\le B(z)\le\frac12\sum_{l=1}^N\frac{b^2-v^2}{(N\lambda_l^z)^2+v^2}
 \le Cv^2\bigg(\frac{N^\kappa}{(T_z+v)^2}+\sum_{l>N^\kappa}\frac1{l^2}\bigg).
\end{equation}}%
On the exceptional event we use $B(z)\le N\log 2$.
{Since {$v\ge v_0=N^{-1/4-2\delta_h}$}, we may take $2\kappa<\xi$ in
\eqref{col:least-moment} and \eqref{col:sum-B} to obtain the first two estimates
in \eqref{col:moments}.}

For the last bound in \eqref{col:moments}, {let $c_1>0$ be the constant
in \eqref{low:delocalization}. For the left singular vectors $\mathbf u_l$
of $Y_z$ with $\tau_l/N\le c_1$, this estimate gives
$|\mathbf u_l^*\mathbf m_z|=\sqrt N|z|\,|\mathbf u_l(j)|\prec 1$.
By interlacing, \eqref{eq:one-local} and \eqref{col:cancel}, for any fixed
$\kappa>0$ we have with very high probability}
{
\begin{equation}\label{col:proj-coefs}
 \sum_{\tau_l\le c_1 N}\alpha_l\le
 Cv^2\bigg(\frac{N^\kappa}{(\tau_1+v)^2}+\sum_{l>N^\kappa}\frac1{l^2}\bigg)
 \le C N^\kappa v^2 L_z .
\end{equation}}%
{For $\tau_l>c_1 N$ each $\alpha_l$ is at most $Cv^2/N^2$ by
\eqref{col:cancel}. As $\sum_l|\mathbf u_l^*\mathbf m_z|^2\le\|\mathbf m_z\|^2
=\mathcal O(N)$, these indices contribute at most $Cv^2/N$.
Together with \eqref{col:proj-coefs} and the arbitrariness of $\kappa$ this proves
\eqref{col:moments}.}
\end{proof}

In order to apply these estimates at both shifts, set
\[
 L_{z_i}^{\mathrm{full}}\coloneqq 1+(T_{z_i}+v_i)^{-2},\qquad i=1,2 .
\]
Interlacing gives $L_{z_i}\le L_{z_i}^{\mathrm{full}}$. We claim that for
any $\xi>0$, whenever $D\ge N^{d_*}$,
\begin{equation}\label{col:joint-moments}
 \mathbf E_s L_{z_1}^{\mathrm{full}} L_{z_2}^{\mathrm{full}}
 \le C_\xi N^\xi .
\end{equation}
Indeed, using \eqref{joint:result} with $d=d_*$ and
$p_N(x)=\min(1,x^2+N^{-1})$ in the integral representation
of \eqref{col:least-moment} at each shift, we obtain
\[
 \mathbf E_s\prod_{i=1}^2(T_{z_i}+v_i)^{-2}
 =4\int_0^\infty\!\int_0^\infty
 \frac{\mathbf P_s(T_{z_1}\le x_1,T_{z_2}\le x_2)}
 {(x_1+v_1)^3(x_2+v_2)^3}\,\mathrm{d}x_1\,\mathrm{d}x_2
 \le C_\xi N^{\xi/2}\prod_{i=1}^2
  \int_0^\infty\frac{p_N(x)}{(x+v_i)^3}\,\mathrm{d}x .
\]
As in \eqref{col:least-moment}, the two integrals are each bounded
by $C(1+\log N)$ since $Nv_i^2\ge Nv_0^2\ge 1$. This and the
one-shift estimate give \eqref{col:joint-moments}.
\oldtext
{We now group the terms of \eqref{col:entry-product} by columns.
Let $\mu_s$ be the law of $Y_s$. By independence, conditionally on
$X_{\ne j}$ the rescaled column $\boldsymbol\zeta=\sqrt N X\mathbf e_j$
has law $\mu_s^{\otimes N}$. We denote its derivative in $s$ by $K_j$,
keeping the test function and $X_{\ne j}$ fixed. The product rule gives}
\begin{equation}\label{col:differential}
 K_j\coloneqq \partial_s(\mu_s^{\otimes N})
 =\sum_{i=1}^N\mu_s^{\otimes(i-1)}\otimes(\partial_s\mu_s)
                         \otimes\mu_s^{\otimes(N-i)}.
\end{equation}
{In the $i$th summand we apply $(\partial_s\mu_s)[H]=K_sH$ from
Lemma~\ref{col:path} to the function of $\zeta_i$ obtained by fixing
the other entries. We then average over these entries. In particular,
\eqref{col:mixture-k} and \eqref{col:heat} express $K_j$ in terms of
expectations of the test function and its first two derivatives,
also at $s=0$ with right derivatives.}

To prove \eqref{col:compare} we need a bound of order $v_1^2v_2^2/N$
for the contribution of each column, up to a small power of $N$.
By \eqref{col:split}, only $J_{z_i}$ depends on column $j$. When we
expand the product of the centered increments, $K_j$ therefore acts
either on a single $J_{z_i}$ or on $J_{z_1}J_{z_2}$. In the first case
we need the factor $v_i^2$ from \eqref{col:cancel} at one shift, since
the factor involving $M_z$ at the other shift supplies the remaining
factor after averaging over $X_{\ne j}$, see \eqref{col:column-mean}.
In the second case we use \eqref{col:cancel} at both shifts.
\oldtext
\begin{lemma}[{Conditional estimates for the contribution of one column}]\label{col:conditional-lemma}
Assume the hypotheses of Lemma~\ref{col:comparison} and let $X_{\ne j}$
be the matrix obtained by deleting column $j$ from $X$. For $i=1,2$,
with very high probability in $X_{\ne j}$, we have
\begin{equation}\label{col:target}
 |K_jJ_{z_i}|\le C N^{-1+3d_*/4}v_i^2 L_{z_i},\qquad
 |K_j(J_{z_1}J_{z_2})|\le C N^{-1+3d_*/4}v_1^2v_2^2 L_{z_1} L_{z_2}.
\end{equation}
\oldtext
{Here $K_j$ includes the average over column $j$ with $X_{\ne j}$ fixed.}
\end{lemma}

\begin{proof}[Proof of Lemma~\ref{col:comparison}]
{As in \eqref{col:second}, we may keep both means fixed when
differentiating the covariance. By \eqref{col:differential}, the
contribution of column $j$ is the expectation over $X_{\ne j}$ of
$K_j$ applied to the product of the centered increments. Since
$M_{z_i}$ depends only on $X_{\ne j}$ and $K_j$ vanishes on constants,
\eqref{col:split} gives}
\begin{equation}\label{col:cov-column}
 D_j\coloneqq\mathbf E_s\big[
 (M_{z_1}-\mathbf E_s B(z_1))K_j J_{z_2}
 +(M_{z_2}-\mathbf E_s B(z_2))K_j J_{z_1}
 +K_j(J_{z_1}J_{z_2})\big].
\end{equation}
\oldtext
Recall that $B(z_i)=B^{(i)}(z_i)$ and that
$L_{z_i}=1+(\tau_1+v_i)^{-2}$, where $\tau_1/N$ is the least singular
value of the minor $Y_{z_i}$. Its counterpart for the full matrix is
$L_{z_i}^{\mathrm{full}}=1+(N\lambda_1^{z_i}+v_i)^{-2}$. By interlacing
$L_{z_i}\le L_{z_i}^{\mathrm{full}}$. Applying \eqref{col:target} to
$K_jJ_{z_2}$ in the first term of \eqref{col:cov-column} leaves us
with the estimate
\begin{equation}\label{col:column-mean}
 \mathbf E_s\big[|M_{z_1}-\mathbf E_s B^{(1)}(z_1)|L_{z_2}\big]
 \le C_\xi N^\xi v_1^2 .
\end{equation}
Indeed, we may restore column $j$ with its original law at $s$, since
$M_{z_1},L_{z_2}$ do not depend on this column. Now $M_{z_1}\le B^{(1)}(z_1)$
and by \eqref{col:sum-B}, with very high probability,
\[
 B^{(1)}(z_1)L_{z_2}
 \le C N^{\xi/2}v_1^2 L_{z_1}^{\mathrm{full}}L_{z_2}^{\mathrm{full}} .
\]
Taking expectations, we apply \eqref{col:joint-moments} with exponent
$\xi/2$. On the exceptional event we use the deterministic bounds
$B^{(1)}(z_1)\le N\log2$ and $L_{z_2}\le1+v_0^{-2}$. The term
$\mathbf E_s B^{(1)}(z_1)\mathbf E_s L_{z_2}$ is bounded by
\eqref{col:moments} at each shift with exponent $\xi/2$. This proves
\eqref{col:column-mean}.
\oldtext
{Let $\mathcal G_j$ be the event on which \eqref{col:target} holds for
both orderings of the shifts. Applying \eqref{col:target} on $\mathcal G_j$,
then \eqref{col:column-mean} and {\eqref{col:joint-moments}}, we get}
\begin{equation}\label{col:column-errors}
 \mathbf E_s\big[\bm 1_{\mathcal G_j}\big(
 |M_{z_1}-\mathbf E_s B(z_1)|\,|K_j J_{z_2}|+|K_j(J_{z_1}J_{z_2})|\big)\big]
 \le C_\xi N^{-1+3d_*/4+\xi} v_1^2 v_2^2 .
\end{equation}
\oldtext
{Interchanging $z_1$ and $z_2$ {in the first summand} bounds the second term
of \eqref{col:cov-column}. To estimate the contribution of $\mathcal G_j^c$,
recall from \eqref{col:form} that $W_\gamma^z\ge v^2/N$ and $0\le T_\gamma^z\le I$.
Thus $J_z$ and its first two derivatives in any entry of $\boldsymbol\zeta$
are bounded by a polynomial in $N$ and $\|\boldsymbol\zeta\|$. By \eqref{col:heat},
\eqref{col:differential} and the uniform moment bounds of Lemma~\ref{col:path},
the integrand in \eqref{col:cov-column} is polynomially bounded in $N$,
uniformly in $X_{\ne j}$, since also $M_z\le N\log 2$. The probability of
$\mathcal G_j^c$ decays faster than any power of $N^{-1}$, so its contribution
is $\mathcal O_A(N^{-A})$ for every $A>0$.}

Summing \eqref{col:cov-column} over $j$, we conclude that
\begin{equation}\label{col:column-total}
 \big|\partial_s\operatorname{Cov}_s(B^{(1)}(z_1),B^{(2)}(z_2))\big|
 \le\sum_{j=1}^N |D_j|\le C_\xi N^{3d_*/4+\xi}v_1^2v_2^2 .
\end{equation}
Since $v_i^2\le N^{2\delta_c}a_i^2$, taking $\xi=\delta_c$ gives
\eqref{col:compare} by $3d_*/4+5\delta_c<d_*$.
\oldtext
\end{proof}

{It remains to prove \eqref{col:target}. In the next subsection we express
$J_z$ as an integral of a difference of two exponentials. This allows us to
use \eqref{col:cancel} before estimating the two terms separately. In the last
subsection we introduce auxiliary Gaussian vectors to express the resulting
integrals in terms of the characteristic function of $\boldsymbol\zeta$.
This function factors over the entries, so we can use the three matching
moments in \eqref{col:pathmoments} for each entry separately.}

\subsection[Conditional expectations of the logarithmic increments]{Conditional expectations of the logarithmic increments}

\leavevmode{We work under the assumptions of Lemma~\ref{col:conditional-lemma}. For each complex shift
${z}\in\{z_1,z_2\}$, the contribution of column $j$ to $B({z})$ is
$J_{{z}}=\tfrac12\log(W_b^{{z}}/W_v^{{z}})$, see \eqref{col:split}. Since $0<W_v^{{z}}\le W_b^{{z}}$,
we may write $1/w=\int_0^\infty e^{-tw}\,\mathrm{d}t$ {in the integral representing
the logarithm and interchange the two integrals by positivity.} Integrating first in $w$ gives}
\begin{equation}\label{col:frullani}
 2J_{{z}}={\int_{W_v^z}^{W_b^z}\frac{\mathrm{d}w}{w}
 =\int_0^\infty\!\int_{W_v^z}^{W_b^z} e^{-tw}\,\mathrm{d}w\,\mathrm{d}t={}}
 \int_0^\infty (e^{-tW_v^{{z}}}-e^{-tW_b^{{z}}})\,\frac{\mathrm{d}t}{t}.
\end{equation}
The first step is to restrict the {integration variable $t$} to a finite
interval with an error that remains negligible after application of
$K_j$. {In the proof of the next lemma we use interlacing and the rigidity
estimate recalled after \eqref{eq:one-local} to control the smallest singular
values of $Y_{{z}}$. We then fix the columns $X_{\ne j}$ and estimate the
integral in \eqref{col:frullani} with respect to the remaining column.}
\begin{lemma}[Truncation of logarithmic integrals]\label{col:truncate-lemma}
Fix $A>0$. For $L$ sufficiently large depending on $A$, put
\oldtext
\begin{equation}\label{col:truncated}
 I\coloneqq [N^{-L},{N^{8\delta_c}}/v^2],\qquad J_{{z}}^I\coloneqq \tfrac12\int_I
       (e^{-tW_v^{{z}}}-e^{-tW_b^{{z}}})\,\frac{\mathrm{d}t}{t},\quad {z}\in\{z_1,z_2\} .
\end{equation}
Here $I$ depends on $v$, and we use $I_i=[N^{-L},N^{8\delta_c}/v_i^2]$
in the definition of $J_{z_i}^I$.
\oldtext
With very high probability {in $X_{\ne j}$},
{
\begin{equation}\label{col:truncation-errors}
 K_j(J_{z_1}-J_{z_1}^I)=\mathcal O(N^{-A}){,\qquad}
 K_j(J_{z_1}J_{z_2}-J_{z_1}^I J_{z_2}^I)=\mathcal O(N^{-A}).
\end{equation}}
\end{lemma}

\begin{proof}
{{Recall from \eqref{col:form} that $\boldsymbol\zeta=\sqrt N X\mathbf e_j$
is the rescaled $j$th column of $X$ and $\mathbf y_z=\boldsymbol\zeta-\sqrt N z\mathbf e_j$.}
By \eqref{col:differential}{, \eqref{col:mixture-k}} and \eqref{col:heat}, in each summand of $K_j$
we need at most two derivatives in a real coordinate of the $i$th entry
of $\boldsymbol\zeta$. Denote such a derivative by $\partial$. For
$W=W_\gamma^{{z}}$, $\gamma\in\{v,b\}$, we have $|\partial W|\le 2\|\mathbf y_{{z}}\|$
and $|\partial^2 W|\le 2$, since $0\le T_\gamma^{{z}}\le I$ by \eqref{col:form}. Thus}
{
\begin{equation}\label{col:exponential-derivatives}
 \partial e^{-tW}=-t(\partial W)e^{-tW},\qquad
 \partial^2 e^{-tW}=\big(t^2(\partial W)^2-t\partial^2 W\big)e^{-tW}.
\end{equation}}
{For $k=0$ we use {the mean value theorem and \eqref{col:form} to obtain}
{
\begin{equation}\label{col:zero-derivative}
 0\le e^{-tW_v^{{z}}}-e^{-tW_b^{{z}}}
 \le t(W_b^{{z}}-W_v^{{z}})
 {{}\le t\big(b^2/N+\|\mathbf y_z\|^2\big).}
\end{equation}}
{Using \eqref{col:zero-derivative} for $k=0$ and \eqref{col:exponential-derivatives}
for $k=1,2$, we obtain}}
{
\begin{equation}\label{col:small-t-tail}
 \max_{0\le k\le2}\int_0^{N^{-L}}
 \big|\partial^k(e^{-tW_v^{{z}}}-e^{-tW_b^{{z}}})\big|\,\frac{\mathrm{d}t}{t}
 \lesssim N^{-L}(1+\|\mathbf y_{{z}}\|^2).
\end{equation}}
{The right hand side of \eqref{col:small-t-tail} has conditional $L^p$ norm
at most $C_pN^{1-L}$ for each fixed $p\ge1$, also if we replace the $i$th
entry {$\zeta_i$ of $\boldsymbol\zeta$} by either $Z_1$ or $Z_2$ from \eqref{col:mixture-derivative}.}

For the other tail, let $P_0$ be the projection onto the first
$m_0\coloneqq \lfloor {N^{2\delta_c}}\rfloor$ left singular vectors at ${z}$, including
the null vector. {Recall that $\tau_l/N$ is the $l$th smallest positive
singular value of $Y_z$.} {By interlacing, $\tau_{m_0-1}\le N\lambda_{m_0}^{{z}}\le Cm_0$
with very high probability, where we used rigidity as recalled after
\eqref{eq:one-local}. Fix $X_{\ne j}$ for which $\tau_{m_0-1}\le Cm_0$ at both shifts.
{Since $v\le N^{\delta_c}\ll m_0$, }\eqref{col:form} gives $T_v^{{z}}\ge c(v/m_0)^2P_0$.} Conditionally on the minor,
the linear and quadratic form estimates of \cite[Lemma~3.1]{BEKYY} give
\begin{equation}\label{col:frullani-lower}
 \|P_0\mathbf{y}_{{z}}\|^2=m_0+\|P_0\mathbf{m}_{{z}}\|^2+
 \mathcal O_\prec(\sqrt{m_0}+\|P_0\mathbf{m}_{{z}}\|).
\end{equation}
{In particular, $\|P_0\mathbf y_{{z}}\|\ge c\sqrt{m_0}$ with very high probability
conditional on $X_{\ne j}$. To apply \eqref{col:heat} we also need this estimate
when $\zeta_i$ is replaced by a copy $Z_{a,i}$ of $Z_a$, $a=1,2$.
Writing $\mathbf y_{{z}}^{(i,a)}$ for the resulting vector, we have}
{
\begin{equation}\label{col:projection-change}
 \max_{i,a}\|P_0(\mathbf y_{{z}}^{(i,a)}-\mathbf y_{{z}})\|
 \le \max_{i,a}|Z_{a,i}-\zeta_i|\prec 1.
\end{equation}}
{Here we used the uniform moment bounds {for $\zeta_i$ from Lemma~\ref{col:path}
and for $Z_{1,i},Z_{2,i}$ from \eqref{col:mixture-derivative} and \eqref{eq:entry}.}
Since $m_0$ grows as a positive power of $N$, \eqref{col:frullani-lower}
and \eqref{col:projection-change} imply that, with very high probability
conditional on $X_{\ne j}$, at all these evaluations we have}
{
\begin{equation}\label{col:large-t-lower}
 W_b^{{z}}\ge W_v^{{z}}\ge c\frac{v^2}{m_0},\qquad
 \sup_{t\ge {N^{8\delta_c}}/v^2}e^{-tW_v^{{z}}/2}\le e^{-c{N^{6\delta_c}}}.
\end{equation}}

{We apply \eqref{col:heat} before splitting the expectation according to the
event in \eqref{col:large-t-lower}. Indeed, by \eqref{col:exponential-derivatives},
for $R\coloneqq {N^{8\delta_c}}/v^2\ge1$ and $0\le k\le2$,}
{
\begin{equation}\label{col:large-t-tail}
 \int_R^\infty |\partial^k e^{-tW}|\,\frac{\mathrm{d}t}{t}
 \lesssim (1+\|\mathbf y_{{z}}\|^2)e^{-RW/2}\int_0^\infty t e^{-tW/2}\,\mathrm{d}t
 \lesssim (1+\|\mathbf y_{{z}}\|^2)(N/v^2)^2 e^{-RW/2}.
\end{equation}}
{In the last step we used the deterministic bound $W\ge v^2/N$.
On the event in \eqref{col:large-t-lower} the exponential {$e^{-RW/2}$} in
\eqref{col:large-t-tail} is smaller than any power of $N^{-1}$.
On its complement we bound the exponential by one and use H\"older's
inequality, since the remaining factors have moments bounded by a fixed
power of $N$ for each fixed moment order. Thus by \eqref{col:small-t-tail}
and \eqref{col:large-t-tail}, for every fixed $p\ge1$ and $B>0$, {choosing
$L$ sufficiently large, we obtain}
{
\begin{equation}\label{col:truncation-lp}
 \max_{z\in\{z_1,z_2\}}\max_{0\le k\le2}
 \left(\mathbf E_s\!\left[|\partial^k(J_z-J_z^I)|^p\,\middle|\,X_{\ne j}\right]\right)^{1/p}
 \le C_{p,B}N^{-B}.
\end{equation}}
{Estimate \eqref{col:truncation-lp} is uniform in the differentiated coordinate
and also holds after each of the replacements in \eqref{col:projection-change}.}}

{For the product we write}
{
\begin{equation}\label{col:product-tails}
 J_{z_1}J_{z_2}-J_{z_1}^I J_{z_2}^I
 =(J_{z_1}-J_{z_1}^I)J_{z_2}+J_{z_1}^I(J_{z_2}-J_{z_2}^I).
\end{equation}}
{By \eqref{col:split} and $W_\gamma^{{z}}\ge v^2/N$, the first two derivatives
of $J_{{z}}$ have polynomially bounded moments. The same holds for $J_{{z}}^I$
by {\eqref{col:truncation-lp}}. In each term obtained by differentiating
\eqref{col:product-tails}, one factor is a difference $J_{{z}}-J_{{z}}^I$ or one of
its derivatives. Applying H\"older's inequality in \eqref{col:heat}{ and
\eqref{col:mixture-k}, using \eqref{col:truncation-lp} for this factor} and choosing
$B$ large enough to sum over $i$ in \eqref{col:differential} proves {\eqref{col:truncation-errors}.}}
\end{proof}

{By Lemma~\ref{col:truncate-lemma} it suffices to prove
\eqref{col:target} with $J_z$ replaced by $J_z^I$. To use the
cancellation in \eqref{col:cancel}, we write the difference of the
two exponentials in \eqref{col:truncated} as an integral along the
segment joining $W_v^z$ and $W_b^z$. This gives a factor $W_b^z-W_v^z$
at each shift.}
For $i=1,2$ and $0\le\theta_i\le1$ let
\begin{equation}\label{col:both-interpolate}
 \widetilde T^{z_i}\coloneqq(1-\theta_i)T_{v_i}^{z_i}+\theta_i T_{b_i}^{z_i},
 \qquad
 \widetilde W^{z_i}\coloneqq(1-\theta_i)W_{v_i}^{z_i}+\theta_i W_{b_i}^{z_i},
 \qquad
 \Delta W_i\coloneqq W_{b_i}^{z_i}-W_{v_i}^{z_i}.
\end{equation}
Denote the integration variables in \eqref{col:truncated} by $t,u$ at
$z_1,z_2$, respectively. Put
\begin{equation}\label{col:cov-def}
 \Psi\coloneqq e^{-t\widetilde W^{z_1}-u\widetilde W^{z_2}},\qquad
 \Sigma\coloneqq4(t\widetilde T^{z_1}+u\widetilde T^{z_2}).
\end{equation}
\oldtext

\begin{lemma}[{Conditional Laplace transforms}]\label{col:laplace-lemma}
{Let $K_j$ differentiate the law of the $j$th column as in \eqref{col:differential},
and let ${\Psi}$ be the exponential in \eqref{col:cov-def}. Recall that
{$\mathbf y_{z_i}=\boldsymbol\zeta-\mathbf m_{z_i}$}, where
$\boldsymbol\zeta=\sqrt N X\mathbf e_j$ and {$\mathbf m_{z_i}=\sqrt N z_i\mathbf e_j$}.}
Let $S\subset\{1,2\}$, and for each $i\in S$ let $\mathbf h_i\in\mathbf C^N$
be a unit vector. Define
\begin{equation}\label{col:weight-case}
 \Lambda_S\coloneqq
 \begin{cases}
 N^{-1+d_*/2},&
 \|\mathbf h_i\|_\infty\le N^{(-1+\delta_c)/2}\ \text{for all }i\in S,\\
 1,&\text{otherwise}.
 \end{cases}
\end{equation}
For $S=\emptyset$ we use the first case and the empty product equals one.
For any $A>0$, with very high probability in $X_{\ne j}$, uniformly in
$t\in I_1\cup\{0\}$, $u\in I_2\cup\{0\}$, $\theta_1,\theta_2\in[0,1]$
and the above vectors,
\begin{equation}\label{col:fourier}
 \left|K_j\left(\Psi\prod_{i\in S}|\mathbf h_i^*\mathbf y_{z_i}|^2\right)\right|
 \le \frac{C\Lambda_S}{(1+t)(1+u)}
       \prod_{i\in S}(1+|\mathbf h_i^*\mathbf m_{z_i}|^2)+\mathcal O_A(N^{-A}).
\end{equation}
\oldtext
\end{lemma}

{We first use \eqref{col:fourier} to prove Lemma~\ref{col:conditional-lemma}.
In the next subsection we prove \eqref{col:fourier} by writing $\Psi$
as a Gaussian average of complex exponentials and using the independence
of the entries of $\boldsymbol\zeta$.}
\begin{proof}[Proof of Lemma~\ref{col:conditional-lemma}]
We start with the product $J_{z_1}^I J_{z_2}^I$. At each shift $z$,
integrating the derivative of $e^{-t\widetilde W^z}$ in $\theta$ gives
\begin{equation}\label{col:small-t-diff}
 e^{-tW_v^z}-e^{-tW_b^z}
 =t\int_0^1 (W_b^z-W_v^z)e^{-t\widetilde W^z}\,\mathrm{d}\theta .
\end{equation}
This cancels the factor $1/t$ in \eqref{col:truncated}. Applying
\eqref{col:small-t-diff} at both shifts gives
\begin{equation}\label{col:both-diff}
 4J_{z_1}^I J_{z_2}^I
 =\int_{I_1}\int_{I_2}\int_0^1\int_0^1
 \Delta W_1 \Delta W_2 \Psi\,\mathrm{d}\theta_1\,\mathrm{d}\theta_2\,\mathrm{d}u\,\mathrm{d}t .
\end{equation}
The intervals are bounded and the derivatives in \eqref{col:heat}
are polynomially bounded in the entries. We may thus apply $K_j$ under
the integral. To estimate the resulting integrand we use \eqref{col:cancel}
at both shifts. Writing $\mathbf u_{i,l},\tau_{i,l},\alpha_{i,l}$ for
$\mathbf u_l,\tau_l,\alpha_l$ at $z_i$, we have
\[
 \Delta W_i=\frac{b_i^2-v_i^2}{N}+
 \sum_{l=1}^{N-1}\alpha_{i,l}|\mathbf u_{i,l}^*\mathbf y_{z_i}|^2 .
\]
Each term in the expansion of $\Delta W_1\Delta W_2\Psi$ is therefore
of the form estimated in \eqref{col:fourier}, multiplied by the
corresponding coefficients. Here $i\in S$ precisely when we use
a quadratic term of $\Delta W_i$ in the expansion.

The following two bounds allow us to sum over the singular vectors.
With very high probability,
\begin{equation}\label{col:weight-sums}
 \begin{aligned}
 \frac{b_i^2-v_i^2}{N}+\sum_l\alpha_{i,l}
             (1+|\mathbf u_{i,l}^*\mathbf m_{z_i}|^2)
  &\le C N^{2\delta_c} v_i^2 L_{z_i},\\
 \sum_{\tau_{i,l}>c_1 N}\alpha_{i,l}
             (1+|\mathbf u_{i,l}^*\mathbf m_{z_i}|^2)
  &\le C v_i^2/N .
 \end{aligned}
\end{equation}
The first bound follows from \eqref{col:moments}. For the second,
recall from \eqref{col:cancel} that $\alpha_{i,l}\le C v_i^2/N^2$
when $\tau_{i,l}>c_1N$, and use
$\sum_l|\mathbf u_{i,l}^*\mathbf m_{z_i}|^2\le\|\mathbf m_{z_i}\|^2
\lesssim N$.

We now explain how the factor $N^{-1}$ in \eqref{col:target} arises.
If every selected vector satisfies $\tau_{i,l}\le c_1N$, then
\eqref{low:delocalization} gives $\Lambda_S=N^{-1+d_*/2}$ in
\eqref{col:fourier} with very high probability. The first bound in
\eqref{col:weight-sums} at both shifts gives a further factor
$CN^{4\delta_c}v_1^2v_2^2L_{z_1}L_{z_2}$. If $\tau_{i,l}>c_1N$
for some selected vector, we only use $\Lambda_S\le1$.
Then the second bound in \eqref{col:weight-sums} supplies the
factor $N^{-1}$ at that shift, and we use the first bound at the
other shift. Adding the two contributions gives
\begin{equation}\label{col:laplace-difference}
 |K_j(\Delta W_1\Delta W_2\Psi)|\le C N^{-1+d_*/2+4\delta_c}
    \frac{v_1^2 v_2^2 L_{z_1}L_{z_2}}{(1+t)(1+u)}
             +\mathcal O_A(N^{2-A}) .
\end{equation}
The error term comes from summing the error in \eqref{col:fourier}
over at most $N^2$ terms with bounded coefficients. Since the lengths
of $I_1,I_2$ grow at most polynomially in $N$, we may make its integral
smaller than any prescribed power of $N^{-1}$ by choosing $A$ sufficiently
large. For the main term we use
\[
 \int_{I_i}\frac{\mathrm{d}t}{1+t}
 \le\log(1+N^{8\delta_c}/v_i^2)\lesssim\log N .
\]
Thus \eqref{col:both-diff} and \eqref{col:laplace-difference} give
\[
 |K_j(J_{z_1}^I J_{z_2}^I)|
 \lesssim N^{-1+d_*/2+4\delta_c}(\log N)^2 v_1^2v_2^2L_{z_1}L_{z_2}.
\]
Here we used $v_i\ge v_0$ and $L_{z_i}\ge1$ to absorb the integrated error.

For a single increment at $z_1$ we use \eqref{col:small-t-diff}
once and apply \eqref{col:fourier} with $u=0$ and $S\subset\{1\}$.
The same summation gives
\[
 |K_j(\Delta W_1 e^{-t\widetilde W^{z_1}})|
 \le C N^{-1+d_*/2+2\delta_c}\frac{v_1^2 L_{z_1}}{1+t}
       +\mathcal O_A(N^{1-A}).
\]
Integration gives the corresponding bound for $K_jJ_{z_1}^I$ with
one factor $\log N$. Interchanging the shifts treats $K_jJ_{z_2}^I$.
As $(\log N)^2\le N^{d_*/4-4\delta_c}$ for large $N$, the three
estimates and Lemma~\ref{col:truncate-lemma} prove \eqref{col:target}.
\oldtext
\end{proof}

\subsection[Proof of the conditional Laplace transform estimates]{Proof of the conditional Laplace transform estimates}

{The entries of $\boldsymbol\zeta$ are independent, but the quadratic
forms in $\Psi$ involve products of different entries. To use
independence we first write $\Psi$ as an average of exponentials
whose exponents are linear in $\boldsymbol\zeta$. For $t\ge0$ and
$T\ge0$ let $\mathbf k$ be a centered circular complex Gaussian vector
with covariance $4tT$. For any fixed $\mathbf y$, the real and imaginary
parts of $\mathbf k^*\mathbf y$ have the same variance,
$2t\mathbf y^*T\mathbf y$. Hence}
{
\begin{equation}\label{col:single-frequency}
 e^{-t\mathbf y^*T\mathbf y}
 =\mathbf E_{\mathbf k}\,e^{\mathrm i\Re(\mathbf k^*\mathbf y)}.
\end{equation}}
{Applying \eqref{col:single-frequency} at both shifts and averaging
first over the column gives a product of characteristic functions,
one for each entry. By \eqref{col:pathmoments}, the $s$-derivative
of the $i$th factor is of order $|k_i|^4$ near the origin. We first
estimate the derivative of the product. We then show that, in the first
case of \eqref{col:weight-case}, the Gaussian average of this derivative
is of order at most $N^{-1+d_*/2}/((1+t)(1+u))$, even after summing
over the $N$ choices of $i$.}

For $\ell\in\mathbf C$ write
\begin{equation}\label{col:entry-fourier}
 \phi_s(\ell)\coloneqq \mathbf E_s e^{\mathrm{i} \Re (\bar\ell Y_s)},\qquad
 \psi_s(\ell)\coloneqq \partial_s\phi_s(\ell).
\end{equation}

All frequency derivatives below are taken in real coordinates.
{Recall that $X_{\ne j}$ consists of all columns of $X$ except the $j$th.
Conditioning on $X_{\ne j}$ and using the independence of the entries of
$\boldsymbol\zeta=\sqrt N X\mathbf e_j$, we get, for $\mathbf k\in\mathbf C^N$,}
\begin{equation}\label{col:product}
 \begin{aligned}
 \Phi_s(\mathbf{k})&\coloneqq \mathbf E_s[e^{\mathrm{i} \Re (\mathbf{k}^*\boldsymbol{\zeta})}{\mid X_{\ne j}}]
            =\prod_{i=1}^N\phi_s(k_i),\\
 \dot\Phi_s(\mathbf{k})&\coloneqq \partial_s\Phi_s(\mathbf{k})
            =\sum_{i=1}^N\psi_s(k_i)\prod_{\nu\ne i}\phi_s(k_\nu).
 \end{aligned}
\end{equation}
The product on the left hand side of \eqref{col:fourier} contains
at most two quadratic factors.
\oldtext
{Multiplication by the real and imaginary
parts of $\mathbf h^*\boldsymbol\zeta$ amounts, up to a factor $\mathrm i$,
to differentiation in the directions $\mathbf h$ and $\mathrm i\mathbf h$,
respectively. We therefore estimate {up to four} such derivatives of $\dot\Phi_s$.}

\begin{lemma}[Derivatives of the Fourier factors]\label{col:fourier-lemma}
Uniformly in $s$, on $|\ell|\le c_0$ the functions in \eqref{col:entry-fourier} satisfy
\begin{equation}\label{col:entry-bds}
 \begin{gathered}
 |\phi_s(\ell)|\le e^{-c|\ell|^2},\qquad
 \|D\phi_s(\ell)\|\le C|\ell|,\qquad {\|D^j\phi_s(\ell)\|\le C\quad (2\le j\le4)},\\
 \|D^p\psi_s(\ell)\|\le C|\ell|^{4-p}\qquad {(0\le p\le4)}.
 \end{gathered}
\end{equation}

For $0\le q\le 4$ let
$\boldsymbol\omega_1,\ldots,\boldsymbol\omega_q$ be unit vectors in
$\mathbf C^N$. Put $[q]\coloneqq\{1,\ldots,q\}$, with $[0]=\emptyset$,
and define
\begin{equation}\label{col:frequency-weight}
 H_{\boldsymbol\omega}(\mathbf k)\coloneqq
 \sum_{J\subset[q]}\sum_{i=1}^N |k_i|^{4-|J|}
       \prod_{l\in J}|\boldsymbol\omega_l(i)| .
\end{equation}
If $\max_i|k_i|\le c_0$, then
\begin{equation}\label{col:phi}
 |D_{\boldsymbol\omega_1}\cdots D_{\boldsymbol\omega_q}\dot\Phi_s(\mathbf k)|
 \le C e^{-c'\|\mathbf k\|^2}H_{\boldsymbol\omega}(\mathbf k).
\end{equation}
\oldtext
The derivative with $q=0$ denotes $\dot\Phi_s$ itself.
\end{lemma}

\begin{proof}
Write $L_\ell\coloneqq \Re(\bar\ell Y_s)$. From \eqref{col:pathmoments},
$\mathbf E_s L_\ell=0$ and $\mathbf E_sL_\ell^2=|\ell|^2/2$.
Together with the uniform third moment these identities give
\begin{equation}\label{col:char-expansion}
 \phi_s(\ell)=1-\tfrac14|\ell|^2+\mathcal O(|\ell|^3).
\end{equation}
Choosing $c_0$ small gives the first bound of \eqref{col:entry-bds}.
The second derivatives are bounded by $\mathbf E_s|Y_s|^2$, and
integration from $D\phi_s(0)=0$ gives the gradient bound.
{The third and fourth derivatives are bounded by the corresponding absolute moments of $Y_s$.}

For $\psi_s$, the mixture \eqref{col:mixture} gives
\begin{equation}\label{col:char-mixture}
 \phi_s(\ell)=r^6 e^{-s|\ell|^2/4}\phi_0(r^{-2}\ell)
             +(1-r^6)e^{-(s+d_s^2)|\ell|^2/4}.
\end{equation}
Bounded fifth moments give five bounded derivatives of $\phi_0$.
Consequently the first four frequency derivatives on $|\ell|\le c_0$
commute with $\partial_s$ in \eqref{col:char-mixture} and $D^4\psi_s$
is uniformly bounded there. {Moreover, \eqref{col:pathmoments} implies
$D^p\psi_s(0)=\partial_s D^p\phi_s(0)=0$ for $0\le p\le3$. Taylor expansion of
$D^p\psi_s$ at zero now gives the last bound in \eqref{col:entry-bds}.}

We next prove \eqref{col:phi}. Fix $i$ in the sum in \eqref{col:product}.
If the derivatives indexed by $J\subset[q]$ act on $\psi_s(k_i)$,
their contribution is bounded by
\[
 C|k_i|^{4-|J|}\prod_{l\in J}|\boldsymbol\omega_l(i)|
\]
by \eqref{col:entry-bds}. We group the remaining derivatives according
to the factor $\phi_s(k_\nu)$ on which they act. For a single derivative
and a group indexed by $J'$ with $|J'|\ge2$, respectively, we have
\begin{equation}\label{col:frequency-sums}
 \begin{aligned}
 \sum_{\nu\ne i}|\boldsymbol\omega_l(\nu)|\,\|D\phi_s(k_\nu)\|
 &\lesssim\sum_\nu|\boldsymbol\omega_l(\nu)||k_\nu|\le\|\mathbf k\|,\\
 \sum_{\nu\ne i}\|D^{|J'|}\phi_s(k_\nu)\|
          \prod_{l\in J'}|\boldsymbol\omega_l(\nu)|
 &\lesssim\sum_\nu\prod_{l\in J'}|\boldsymbol\omega_l(\nu)|\le1 .
 \end{aligned}
\end{equation}
In the last inequality we use Cauchy--Schwarz on two of the vectors
and bound the remaining coordinates by one. The derivatives in $s$
and $\mathbf k$ act on at most five factors. The product of the
other factors is bounded by $\exp[-c(\|\mathbf k\|^2-5c_0^2)]$.
We may therefore absorb the factor $(1+\|\mathbf k\|)^4$ from
\eqref{col:frequency-sums} into this exponential by decreasing
$c$ to $c'>0$. Summing over $i$ and $J$ gives \eqref{col:phi}.
\oldtext
\end{proof}
{It remains to average \eqref{col:phi} over $\mathbf k$. In \eqref{col:single-frequency}
we use independent Gaussian vectors for the two shifts. Their sum has covariance
${\Sigma}$ from \eqref{col:cov-def}. We write $\mathbf E_{{\Sigma}}$ for expectation with
respect to this sum. The restriction $\max_i|k_i|\le c_0$ in \eqref{col:phi}
will be removed by estimating the complementary event separately.}
\begin{lemma}[Gaussian integration of the Fourier bound]\label{col:gaussian-lemma}
Use the parameters of Lemma~\ref{col:laplace-lemma}. Conditionally on
the minors let $\mathbf{k}$ be circular Gaussian with covariance ${\Sigma}$ from \eqref{col:cov-def}.
Put ${\varrho}\coloneqq c'$ from \eqref{col:phi} and $\mathcal G\coloneqq \{\max_i|k_i|\le c_0\}$.
Let $\Lambda_{\boldsymbol\omega}$ be $N^{-1+d_*/2}$ if
$\|\boldsymbol\omega_l\|_\infty^2\le N^{-1+\delta_c}$ for all
$l\in[q]$, and one otherwise.
\oldtext
{With very high probability in $X_{\ne j}$, uniformly in
$q$ and the directions $\boldsymbol\omega_1,\ldots,\boldsymbol\omega_q$ in \eqref{col:phi}, we have}
\begin{align}
 \mathbf E_{{\Sigma}}[e^{-{\varrho}\|\mathbf{k}\|^2}H_{{\boldsymbol\omega}}(\mathbf{k})]
 &\le {\frac{C\Lambda_{\boldsymbol\omega}}{(1+t)(1+u)}},\label{col:gaussian-target}\\
 \mathbf E_{{\Sigma}}[\bm{1}_{\mathcal G^c}|D_{\boldsymbol{\omega}_1}\cdots D_{\boldsymbol{\omega}_q}\dot\Phi_s(\mathbf{k})|]
 &=\mathcal O_A(N^{-A}).\label{col:gaussian-error}
\end{align}
\end{lemma}

\begin{proof}
{We fix $X_{\ne j}$.} In an eigenbasis of ${\Sigma}$, the Gaussian
coordinates are independent with variances $\lambda_\nu({\Sigma})$. Multiplying
their densities by $e^{-{\varrho}\|\mathbf k\|^2}$ changes these variances to
$\lambda_\nu({\Sigma})/(1+{\varrho}\lambda_\nu({\Sigma}))$ and multiplies the total mass by
$\prod_\nu(1+{\varrho}\lambda_\nu({\Sigma}))^{-1}$. The same formula applies when
some variances vanish. Thus for any nonnegative $F$,
\begin{equation}\label{col:gauss-tilt}
 \mathbf E_{{\Sigma}}[e^{-{\varrho}\|\mathbf k\|^2}F(\mathbf k)]
  =Z\,\mathbf E_{{\widehat\Sigma}} F(\mathbf k),\qquad
 Z\coloneqq \det(I+{\varrho} {\Sigma})^{-1},\qquad {\widehat\Sigma}\coloneqq {\Sigma}(I+{\varrho} {\Sigma})^{-1}.
\end{equation}
{The determinant $Z$ gives the decay in $t,u$ in \eqref{col:gaussian-target}.
To sum the fourth moments over $i$, we use that the diagonal entries
of $\widehat\Sigma$ are small even when one of the cutoffs is small.
More precisely, we claim that with very high probability in $X_{\ne j}$,}
\begin{equation}\label{col:diag}
 \max_i {\Sigma}_{ii}\le N^{-1+{d_*/4}}{v_0^{-2}},\qquad
 \max_i {\widehat\Sigma}_{ii}\le N^{-1+{d_*/4}},\qquad Z\le{C(1+t)^{-1}(1+u)^{-1}}.
\end{equation}
We first estimate $Z$. Since $\widetilde T^{z_i}\mathbf q_{z_i}=\mathbf q_{z_i}$
by \eqref{col:form}, \eqref{col:cov-def} implies
$\Sigma\ge4t\mathbf q_{z_1}\mathbf q_{z_1}^*+4u\mathbf q_{z_2}\mathbf q_{z_2}^*$.
Thus by monotonicity of the determinant and $\det(I+AB)=\det(I+BA)$,
\begin{equation}\label{col:mass}
 Z^{-1}\ge(1+4\varrho t)(1+4\varrho u)
       -16\varrho^2tu|\mathbf q_{z_1}^*\mathbf q_{z_2}|^2
 \gtrsim (1+t)(1+u).
\end{equation}
For the last inequality we used $|\mathbf q_{z_1}^*\mathbf q_{z_2}|\le1/2$
from \eqref{joint:rectangleangle}, as detailed below for the first
$m$ left singular vectors.
\oldtext

{To estimate ${\Sigma}_{ii}$, {put $m\coloneqq\lfloor N^{12\delta_c}\rfloor$}. At each shift ${z}$ we split
the expansion \eqref{col:form} after the first $m$ left singular vectors,
counting $\mathbf q_{{z}}$ first. We write ${\Sigma}={\Sigma}_{\rm low}+{\Sigma}_{\rm tail}$, where
${\Sigma}_{\rm low}$ consists of the contributions of these vectors at the two shifts.
By \eqref{col:truncated}, each of their coefficients is at most $4{N^{8\delta_c}}/v^2${, where $v=v_i$ and $b=b_i$ at shift $z_i$}.
For $l\ge m$ we have $\tau_l\ge N\lambda_l^{{z}}\gtrsim l$ by interlacing
and \eqref{eq:one-local} with $\kappa<{12\delta_c}$. Since $b\le 2v$, the corresponding
coefficients in ${\Sigma}_{\rm tail}$ are bounded by}
\begin{equation}\label{col:weights}
 \frac{4{N^{8\delta_c}}}{v^2}\frac{(2v)^2}{\tau_l^2+(2v)^2}
 \lesssim {N^{8\delta_c}}/l^2 .
\end{equation}
{For $\tau_l/N\le c$, each squared coordinate of the corresponding left
singular vector is at most ${N^{-1+\delta_c}}$ by \eqref{low:delocalization},
with very high probability. This applies in particular to the first $m$
vectors by interlacing and the rigidity estimate after \eqref{eq:one-local}.
For $\tau_l/N>c$ the left-hand side of \eqref{col:weights} is of order at most ${N^{8\delta_c-2}}$.
At each shift the squared coordinates at a fixed index $i$ sum to one.
Using also that the norm of the sum of the two contributions to
${\Sigma}_{\rm tail}$ is bounded by the sum of their largest coefficients, we obtain}
\begin{equation}\label{col:matrix-split}
 (\Sigma_{\rm low})_{ii}\lesssim mN^{-1+9\delta_c}v_0^{-2},
 \qquad \|\Sigma_{\rm tail}\|\lesssim N^{8\delta_c}/m^2,
 \qquad (\Sigma_{\rm tail})_{ii}\lesssim N^{-1+9\delta_c}/m+N^{8\delta_c-2}.
\end{equation}
Since $m\le N^{12\delta_c}$ and $21\delta_c<d_*/4$, this proves the
bound on $\Sigma_{ii}$ in \eqref{col:diag}.
\oldtext

{We now estimate ${\widehat\Sigma}_{ii}$. The factor ${v_0^{-2}}$ in \eqref{col:matrix-split}
only occurs in ${\Sigma}_{\rm low}$. On its range we use ${\widehat\Sigma}\le{\varrho}^{-1}I$ from
\eqref{col:gauss-tilt}. We thus need a bound on the diagonal of the projection
onto the span of the first $m$ left singular vectors at both shifts.}

{Let $V_{{z}}$ be the matrix with these $m$ columns at ${z}$ and set
$V\coloneqq[V_{z_1}\ V_{z_2}]$. By \eqref{joint:rectangleangle} applied with exponents
{$12\delta_c<24\delta_c<d_*/2$ and $D\ge N^{d_*}$}, we have
$\|V_{z_1}^*V_{z_2}\|=\|P_{z_1}P_{z_2}\|\le1/2$ with very high probability.
The diagonal blocks of $V^*V$ are identity matrices, so $V^*V\ge I/2$.
{Thus by}
\eqref{low:delocalization}, the orthogonal projection $P$ satisfies}
\begin{equation}\label{col:low-projection}
 P\coloneqq V(V^*V)^{-1}V^*\le2VV^*,\qquad P_{ii}\lesssim m{N^{-1+\delta_c}}.
\end{equation}
{Set $Q\coloneqq I-P$, so that ${\Sigma}_{\rm low}Q=0$. We split
${\widehat\Sigma}_{ii}=\|{\widehat\Sigma}^{1/2}(P\mathbf e_i+Q\mathbf e_i)\|^2$ and use ${\widehat\Sigma}\le{\varrho}^{-1}I$
on $P\mathbf e_i$ and ${\widehat\Sigma}\le {\Sigma}$ on $Q\mathbf e_i$, both by \eqref{col:gauss-tilt}.
This gives}
\begin{equation}\label{col:split-projection}
 \widehat\Sigma_{ii}\le 2\varrho^{-1}P_{ii}+2\|\Sigma_{\rm tail}^{1/2}Q\mathbf e_i\|^2
 \le (2\varrho^{-1}+4\|\Sigma_{\rm tail}\|)P_{ii}+4(\Sigma_{\rm tail})_{ii}.
\end{equation}
For the second inequality we used $Q\mathbf e_i=\mathbf e_i-P\mathbf e_i$.
Substituting \eqref{col:matrix-split} and \eqref{col:low-projection}
\oldtext
proves the bound on ${\widehat\Sigma}_{ii}$ in \eqref{col:diag}.

Under $\mathbf E_{{\widehat\Sigma}}$ the $i$th coordinate has variance $r_i\coloneqq {\widehat\Sigma}_{ii}$,
so $\mathbf E_{{\widehat\Sigma}}|k_i|^p=\Gamma(1+p/2)r_i^{p/2}$. In particular
for a fixed subset $J\subset[q]$ in \eqref{col:frequency-weight},
putting $p=|J|$ and $M=\max_i r_i$, we have
\begin{equation}\label{col:tilted-moment}
 \sum_i\mathbf E_{\widehat\Sigma}|k_i|^{4-p}
       \prod_{l\in J}|\boldsymbol\omega_l(i)|
 \le C M^{(4-p)/2}\sum_i\prod_{l\in J}|\boldsymbol\omega_l(i)|.
\end{equation}
If $\|\boldsymbol\omega_l\|_\infty^2\le N^{-1+\delta_c}$ for all $l$,
then by \eqref{col:diag} the right-hand side of \eqref{col:tilted-moment}
is bounded by
\[
 C N (N^{-1+d_*/4})^{(4-p)/2}(N^{-1+\delta_c})^{p/2}
 \le C N^{-1+d_*/2}.
\]
For arbitrary unit vectors, the sum on the right-hand side of
\eqref{col:tilted-moment} is bounded by $N$ for $p=0$, by $\sqrt N$
for $p=1$, and by one for $p\ge2$ by Cauchy--Schwarz. Hence the
right-hand side of \eqref{col:tilted-moment} is at most
$C(NM^2+\sqrt N M^{3/2}+1)\le C'$.
Summing \eqref{col:tilted-moment} over $J$ and using
\eqref{col:gauss-tilt} and \eqref{col:mass} proves \eqref{col:gaussian-target}.
\oldtext

Finally, under $\mathbf E_{{\Sigma}}$ each nonzero coordinate satisfies
$\mathbf P_{{\Sigma}}(|k_i|>c_0)=e^{-c_0^2/{\Sigma}_{ii}}$. Since {$v_0=N^{-1/4-2\delta_h}$ and $d_*/4+4\delta_h<2\delta_t$},
a union bound using \eqref{col:diag} gives
\begin{equation}\label{col:frequency-tail}
 \mathbf P_{{\Sigma}}(\mathcal G^c)\le N\exp(-c_1N^{{1/2-2\delta_t}}).
\end{equation}
{To apply \eqref{col:frequency-tail}, it suffices to bound the second moment
of the derivative in \eqref{col:gaussian-error} by a polynomial in $N$.
Indeed, \eqref{col:char-mixture} gives
$\|D^p\psi_s(\ell)\|\lesssim(1+|\ell|)^4$ for $0\le p\le{4}$ and all
$\ell\in\mathbf C$. Since $|\phi_s|\le1$ and its first {four} derivatives are
bounded, the product rule in \eqref{col:product} gives}
{{
\begin{equation}\label{col:global-frequency}
 |D_{\boldsymbol\omega_1}\cdots D_{\boldsymbol\omega_q}\dot\Phi_s(\mathbf k)|
 \lesssim N^{{5}}(1+\|\mathbf k\|)^4,\qquad
 \mathbf E_{{\Sigma}}\|\mathbf k\|^8\lesssim (\operatorname{Tr} {\Sigma})^4\le [4N(t+u)]^4 .
\end{equation}}}
{In the second bound we used Gaussian moments and \eqref{col:cov-def}.
Since {$t,u\le N^{8\delta_c}/v_0^2$}, Cauchy--Schwarz together
with \eqref{col:frequency-tail} and \eqref{col:global-frequency} proves
\eqref{col:gaussian-error}.}
\end{proof}
\begin{proof}[Proof of Lemma~\ref{col:laplace-lemma}]
Let $\mathbf{k}_{z_1},\mathbf{k}_{z_2}$ be independent circular Gaussian vectors with covariances
$4t{\widetilde{T}^{z_1}},4u{\widetilde{T}^{z_2}}$. {By \eqref{col:single-frequency},}
\begin{equation}\label{col:aux-gauss}
 \exp(-t \mathbf{y}_{z_1}^*{\widetilde{T}^{z_1}} \mathbf{y}_{z_1}-u \mathbf{y}_{z_2}^*{\widetilde{T}^{z_2}} \mathbf{y}_{z_2})
 =\mathbf E_{\mathbf{k}_{z_1},\mathbf{k}_{z_2}}\exp\!\big(\mathrm{i} \Re (\mathbf{k}_{z_1}^*\mathbf{y}_{z_1}+\mathbf{k}_{z_2}^*\mathbf{y}_{z_2})\big).
\end{equation}
{Both shifts involve the same column $\boldsymbol\zeta$. Thus, setting
$\mathbf k\coloneqq \mathbf k_{z_1}+\mathbf k_{z_2}$ and recalling
$\mathbf y_{{z}}=\boldsymbol\zeta-\mathbf m_{{z}}$, we obtain from
\eqref{col:aux-gauss} and \eqref{col:form}}
\begin{equation}\label{col:gaussian-phase}
 \Psi=\mathbf E_{\mathbf k_{z_1},\mathbf k_{z_2}}\!
       \left[\mathcal A\,e^{\mathrm i\Re(\mathbf k^*\boldsymbol\zeta)}\right],\qquad
 \mathcal A\coloneqq\exp\!\left(-\frac{t w_1+u w_2}{N}
 -\mathrm i\Re(\mathbf k_{z_1}^*\mathbf m_{z_1}+\mathbf k_{z_2}^*\mathbf m_{z_2})\right).
\end{equation}
\oldtext
Here $w_i\coloneqq(1-\theta_i)v_i^2+\theta_i b_i^2$ for $i=1,2$.
\oldtext
{In particular, $|\mathcal A|\le1$ and $\mathcal A$ is independent of column $j$.
Applying $K_j$ to \eqref{col:gaussian-phase} replaces the exponential
inside the expectation by $\dot\Phi_s(\mathbf k)$, see \eqref{col:product}.
We may interchange $K_j$ and Gaussian integration since the derivatives in
\eqref{col:heat} are polynomially bounded in the entries and the Gaussian
vectors. As $\mathbf k$ has covariance ${\Sigma}$, we get
$|K_j {\Psi}|\le\mathbf E_{{\Sigma}}|\dot\Phi_s(\mathbf k)|$. On $\mathcal G$ we use
\eqref{col:phi} with $q=0$ and \eqref{col:gaussian-target}, and on
$\mathcal G^c$ we use \eqref{col:gaussian-error}. This gives {\eqref{col:fourier} for $S=\emptyset$}.}

{{To include the factor $|\mathbf h^*\mathbf y_{z_1}|^2$, set} $a\coloneqq\mathbf h^*\mathbf m_{z_1}$.
Differentiating $f(\mathbf k)\coloneqq e^{\mathrm i\Re(\mathbf k^*\boldsymbol\zeta)}$
in the directions $\mathbf h$ and $\mathrm i\mathbf h$ gives
$\mathrm i\Re(\mathbf h^*\boldsymbol\zeta)f$ and
$\mathrm i\Im(\mathbf h^*\boldsymbol\zeta)f$, respectively. Consequently,}
{{
\begin{equation}\label{col:frequency-insertion}
 |\mathbf h^*\mathbf y_{z_1}|^2 f
 =-\big[(D_{\mathbf h}-\mathrm i\Re a)^2
       +(D_{\mathrm i\mathbf h}-\mathrm i\Im a)^2\big]f .
\end{equation}}}
{Applying $K_j$ to \eqref{col:frequency-insertion} replaces $f$ on the
right-hand side by $\dot\Phi_s$.}
The same identity holds for $z_2$. To insert both factors, we apply
the two operators on the right-hand side of \eqref{col:frequency-insertion}
successively to $f$, keeping $\mathcal A$ fixed. Indeed, the first
factor $|\mathbf h_1^*\mathbf y_{z_1}|^2$ is independent of $\mathbf k$.
For any $S\subset\{1,2\}$ this gives
\begin{equation}\label{col:insertion-bound}
 \begin{aligned}
 \left|K_j\left(\Psi\prod_{i\in S}|\mathbf h_i^*\mathbf y_{z_i}|^2\right)\right|
 &\le C\prod_{i\in S}(1+|\mathbf h_i^*\mathbf m_{z_i}|^2)
  \max_{q,\boldsymbol\omega}
   \mathbf E_\Sigma|D_{\boldsymbol\omega_1}\cdots D_{\boldsymbol\omega_q}
                    \dot\Phi_s(\mathbf k)| ,
 \end{aligned}
\end{equation}
where $0\le q\le 2|S|\le4$, and each direction is $\mathbf h_i$
or $\mathrm i\mathbf h_i$ for some $i\in S$. Thus
$\Lambda_{\boldsymbol\omega}\le\Lambda_S$. On $\mathcal G$ we apply
\eqref{col:phi} and \eqref{col:gaussian-target} to the expectation
in \eqref{col:insertion-bound}. On $\mathcal G^c$ we apply
\eqref{col:gaussian-error} with exponent $A+3$, since the product
outside the expectation is at most $C N^2$. This proves \eqref{col:fourier}.
\oldtext
\end{proof}
\oldtext

\section[Covariance of the increments at separated shifts]{Covariance of the increments at separated shifts}\label{sec:bands}\label{meso:section}

In this section we prove Proposition~\ref{prop:middle}. Recall from
\eqref{eq:telescope} that $\mathcal B$ is the sum of the increments of
$U_\eta$ over the dyadic intervals in $[\eta_0,\eta_c]$. Expanding the
covariance of $\mathcal B(z_1)$ and $\mathcal B(z_2)$ thus leads to pairs of
increments $B^{(i)}=B_{v_i,b_i}$ as in \eqref{eq:band}, possibly over
different intervals. As before, we write $a_i=\min(v_i,1)$ for $i=1,2$ and
$D=N|z_1-z_2|^2$. We first prove \eqref{eq:varmiddle} by combining the
estimates of Sections~\ref{sec:flow} and~\ref{sec:column}. We then use
\eqref{eq:varmiddle} to bound the covariance of the derivatives of the
increments and sum over all pairs to obtain \eqref{eq:gradfar}.
\oldtext

{To see why we need the mixed derivative, recall the definition of $I_f$
in \eqref{eq:girko}. For a single increment $B$ and a real function
$f\in C_c^2(\mathbf C)$, integration by parts gives}
\begin{align}
 I_f(B)&=-\frac1{2\pi}\int \nabla f(z)\cdot\nabla B(z)\,\mathrm{d}^2 z,\label{band:ibp}\\
 (2\pi)^2\operatorname{Var}[I_f(B)]
 &=\sum_{i,j=1}^2\iint \partial_i f(z_1)\,\partial_j f(z_2)\,
    \operatorname{Cov}(\partial_i B(z_1),\partial_j B(z_2))\,
       \mathrm{d}^2 z_1\,\mathrm{d}^2 z_2.\label{band:boundary}
\end{align}
There are no boundary terms, since $f$ has compact support{.
To pass from \eqref{band:ibp} to \eqref{band:boundary} we also interchange
expectation and integration. This is justified by \eqref{band:log-trace} with $k=1$,
which gives $|\partial_e U_\eta|\le N/\eta$ for each $\eta>0$. Hence
$|\partial_e B|\le 2N^2/v$ deterministically.}

The same identity holds for $\mathcal B$ in place of $B$. For a pair of
increments, differentiating the covariance once in each variable introduces
a factor $N/(a_1a_2)$, up to $N^\xi$. This explains the importance of the
factor $a_1a_2$ in \eqref{eq:varmiddle}. Its cancellation leaves
$N/D=|z_1-z_2|^{-2}$ in the first term of \eqref{eq:gradfar}, independently
of the two intervals.

\subsection[Comparison with the original matrix]{Comparison with the original matrix}
In \eqref{flow:bound} we take $t\sim N^{-1/2+\delta_t}$ so that
$(Nt)^{-1}=\mathcal O(N^{-1/2-\delta_t})$. A comparison error of order
$t$ would already exceed the second term in \eqref{eq:varmiddle}.
If at least one of the $a_i$ is small, \eqref{col:compare} gives an
additional factor $a_1a_2$ in the error. In the complementary case we
use the covariance at two positive values of the interpolation parameter
to cancel the linear term in its Taylor expansion.

\begin{proof}[Proof of \eqref{eq:varmiddle}]
Suppose $D\ge N^{d_*}$. Along the path of entry laws in Lemma~\ref{col:path} put
\[
 \mathcal C(s)\coloneqq\operatorname{Cov}_s(B^{(1)}(z_1),B^{(2)}(z_2)).
\]
Since $Y_0=\chi$, we need to bound $\mathcal C(0)$. We first estimate
$\mathcal C(s)$ for the two choices
\begin{equation}\label{band:flowtime}
 s_0\coloneqq N^{-1/2+\delta_t},\qquad s\in\{s_0,2s_0\},\qquad t\coloneqq s/(1-s).
\end{equation}
\oldtext
Let $A_s$ {be an $N\times N$ matrix with} independent entries
{distributed as $N^{-1/2}\chi_s$, where $\chi_s$ is defined in \eqref{col:mixture}},
and let $X_{\mathrm{Gin}}$ be an independent Ginibre matrix.
{Set $c_t\coloneqq\sqrt{1+t}$ and run the evolution of Section~\ref{sec:flow}
from $X_0=A_s$. At time $t$ we have}
{\[
 X_t\stackrel{\mathrm d}=A_s+\sqrt t\,X_{\mathrm{Gin}},\qquad
 \frac{(X_t)_{ij}}{c_t}\stackrel{\mathrm d}=
 \frac{1}{\sqrt N}\frac{\chi_s+\sqrt t\,g}{\sqrt{1+t}}
 =\frac{Y_s}{\sqrt N},
\]}
{where $g$ is a standard complex Gaussian independent of $\chi_s$.
The last equality follows from \eqref{col:law}. Hence $\mathcal C(s)$ is
the covariance of the two increments for $X_t/c_t$.}

{To apply Lemma~\ref{flow:cov} we express these increments in terms of
those for $X_t$ defined in \eqref{flow:band-def}. Write $U_\eta^M$ for the
potential in \eqref{eq:potential} with $X$ replaced by $M$. The singular
values of $X_t/c_t-z$ are those of $X_t-c_tz$ divided by $c_t$. Thus}
{\[
 \begin{aligned}
 U_\eta^{X_t/c_t}(z)&=U_{c_t\eta}^{X_t}(c_tz)-N\log c_t,\\
 U_{b/N}^{X_t/c_t}(z)-U_{v/N}^{X_t/c_t}(z)
    &=U_{c_tb/N}^{X_t}(c_tz)-U_{c_tv/N}^{X_t}(c_tz).
 \end{aligned}
\]}
{The term $-N\log c_t$ cancels in each increment. We can therefore apply
Lemma~\ref{flow:cov} to $X_t$ at the shifts $c_tz_i$ and with the cutoffs
$c_tv_i/N,c_tb_i/N$, for $i=1,2$. The corresponding parameters are
$\widetilde D=(1+t)D$ and $\widetilde a_i=\min(1,c_tv_i)$.}
By \eqref{band:flowtime},
\begin{equation}\label{band:rescale}
 Nt\sim N^{1/2+\delta_t},\qquad \widetilde D\sim D,\qquad
 \widetilde D\ge N^{d_*},\qquad \widetilde a_i\sim a_i.
\end{equation}
\oldtext
The two rescaled shifts remain in a fixed compact subset of the bulk,
and the entry bounds for $A_s$ are uniform in $s$ {by Lemma~\ref{col:path}}.
Moreover, $v_0\le c_tv_i\le 2N^{\delta_c}$ and $c_tv_i\le c_tb_i\le 2c_tv_i$.
Thus \eqref{flow:bound} and \eqref{band:rescale} give
\begin{equation}\label{band:positive}
 |\mathcal C(s)|\le C_\xi N^{4\delta_c+\xi}a_1a_2
                    \big(D^{-1}+N^{-1/2-\delta_t}+N^{-7/10}\big),
 \qquad s\in\{s_0,2s_0\}.
\end{equation}
\oldtext

{We now compare $X_t/c_t$ with the original matrix $X$. Both increments
in this comparison are evaluated at the original shifts $z_1,z_2$ and cutoffs
{$v_i/N,b_i/N$.}}
Put $a=\min(a_1,a_2)$ and suppose first that $a<N^{-\delta_a}$.
Since $a_1a_2\le a$, integrating the estimate \eqref{col:compare} from
$0$ to $s_0$ gives
\[
 |\mathcal C(0)-\mathcal C(s_0)|
 \lesssim s_0N^{d_*}a_1^2a_2^2
 \le N^{-1/2+\delta_t-\delta_a+d_*}a_1a_2.
\]

Suppose now that $a\ge N^{-\delta_a}$. In this case we approximate
$\mathcal C(0)$ by $2\mathcal C(s_0)-\mathcal C(2s_0)$. The error depends
only on the second derivative of $\mathcal C$, since
\[
 \mathcal C(0)-2\mathcal C(s_0)+\mathcal C(2s_0)
 =\int_0^{s_0}\!\big(\mathcal C'(x+s_0)-\mathcal C'(x)\big)\,\mathrm{d}x
 =\int_0^{s_0}\!\int_0^{s_0}\mathcal C''(x+y)\,\mathrm{d}y\,\mathrm{d}x .
\]
Both $v_i$ are at least $N^{-\delta_a}$, so we apply \eqref{meso:derivatives}
with $u_i=v_i$ and $u_i'=b_i$. Reversing the signs of both increments
leaves the covariance unchanged. Thus
\begin{equation}\label{band:return}
 |\mathcal C(0)-2\mathcal C(s_0)+\mathcal C(2s_0)|
 \lesssim_\xi s_0^2N^\xi a^{-8}
 \le N^{-1+2\delta_t+10\delta_a+\xi}a_1a_2 .
\end{equation}
Indeed, $a_1a_2\ge a^2$ and $s_0^2a^{-10}\le N^{-1+2\delta_t+10\delta_a}$.
By \eqref{eq:scales} we have
$d_*+6\delta_h<\delta_a-\delta_t$ and
$2\delta_t+10\delta_a+6\delta_h<1/2$. Thus in either case the comparison
error is at most $C_\xi N^{-1/2-6\delta_h+\xi}a_1a_2$. Combining this
with \eqref{band:positive} and using $\delta_t=10\delta_h$ proves
\eqref{eq:varmiddle}.
\end{proof}
\oldtext

\subsection[Derivative bounds and interpolation]{Derivative bounds and interpolation}
{To deduce \eqref{eq:gradfar} from \eqref{eq:varmiddle}, we approximate
the mixed derivative by finite differences of the covariance in a
neighborhood of $(z_1,z_2)$. The error depends on higher derivatives of
the regularized potential. We explain first how the bounds on these
derivatives determine the size of the neighborhood.}

{Put $a_\eta\coloneqq\min(1,N\eta)$. By Lemma~\ref{meso:derivative}
below, the bound on the $k$th derivative of $U_\eta$ contains a factor
$(\sqrt N/a_\eta)^k$. Thus, for the increment $B_{v_i,b_i}$, we vary
$z_i$ on the scale $a_i/\sqrt N$, the smaller of the two scales at its
endpoints. In these coordinates the power of $N$ in the derivative
bound is independent of $k$. Lemma~\ref{meso:interpolate} then gives
the desired estimate, with the factor $N/(a_1a_2)$ arising when we
return to the original coordinates. We state the lemma also for the
difference between a covariance and a deterministic function, as
needed in Section~\ref{sec:upper}.}

{We identify $\mathbf C$ with $\mathbf R^2$ and write
$\partial_e U_\eta(z)=\left.\frac{\mathrm{d}}{\mathrm{d}t}U_\eta(z+te)\right|_{t=0}$
for $t$ real and $|e|=1$. The directions {$e=1$ and $e=\mathrm i$} give the two coordinate
derivatives $\partial_x,\partial_y$ used in \eqref{band:boundary}. They also give
$\partial_z=(\partial_x-\mathrm i\partial_y)/2$ and
$\partial_{\bar z}=(\partial_x+\mathrm i\partial_y)/2$.}

\begin{lemma}[Directional derivatives of the regularized potential]\label{meso:derivative}
For fixed $L>0$, $N^{-L}\le\eta\le N^L$, $k\in\mathbf N$, $p\ge1$ and
$\xi>0$, uniformly in deterministic bulk shifts and real unit directions $e$,
\begin{equation}\label{band:Unorms}
 \|\partial_e^k U_\eta(z)\|_p
 \le C_{k,p,\xi,L}N^{1+\xi}(\sqrt N/a_\eta)^k,\qquad
 \|U_\eta(z)\|_p\le C_{p,L}N(1+\log N).
\end{equation}
\end{lemma}

\begin{proof}
Let $e\in\mathbf C$, $|e|=1$, and differentiate $H^{z+te}$ in the
real parameter $t$. We write
\begin{equation}\label{band:res-notation}
 {V_e}\coloneqq\begin{pmatrix}0&-eI\\-\bar eI&0\end{pmatrix},\qquad
 A\coloneqq|H^z-\mathrm{i}\eta|^{-1/2},\qquad
 d_j\coloneqq\sqrt{(\lambda_j^z)^2+\eta^2}.
\end{equation}
{Since $H^{z+te}=H^z+tV_e$, differentiating the logarithm of the
determinant $k$ times leads to the trace of $(G^z(\mathrm i\eta)V_e)^k$.
Writing the absolute value of the resolvent as $A^2$ allows us to bound
this trace in terms of $\|AV_eA\|^k$, see
\eqref{band:log-shift}--\eqref{band:log-trace} below.
We first estimate $\|AV_eA\|$.}

{Let $\mathbf u_j,\mathbf v_j$ be the unit left and right singular vectors of
$X-z$ corresponding to $\lambda_j^z$.} In the eigenbasis
{$\mathbf w_j^\sigma\coloneqq 2^{-1/2}(\mathbf u_j,\sigma\mathbf v_j)$, $\sigma=\pm1$,}
of $H^z$, the matrix $A$ is diagonal with entries $d_j^{-1/2}$.

{Fix a sufficiently small $c>0$. Let $P$ be the orthogonal projection onto
the span of $\mathbf w_i^+,\mathbf w_i^-$ for $1\le i\le cN$, and put $P^\perp=I-P$.
We split the operator into four blocks. We use the Hilbert--Schmidt norm
on the block where both indices correspond to small singular values and
the operator norm on the other three. Thus}
{\[
 \|AV_eA\|\le\|PAV_eAP\|_{\mathrm{HS}}+
 \|PAV_eAP^\perp\|+\|P^\perp AV_eAP\|+\|P^\perp AV_eAP^\perp\|.
\]}
{In the first block the large factors $d_i^{-1/2}$ and $d_j^{-1/2}$
are accompanied by overlaps of left and right singular vectors. Indeed,
for $\sigma,\tau=\pm1$ we have}
{
\[
 (\mathbf w_i^\sigma)^*A{V_e}A\mathbf w_j^\tau
 =-\frac{\tau e\,\mathbf u_i^*\mathbf v_j+\sigma\bar e\,\mathbf v_i^*\mathbf u_j}
          {2\sqrt{d_i d_j}} .
\]}
For $i,j\le cN$, {we use the overlap bound stated after \eqref{eq:lap-pot},}
\begin{equation}\label{meso:overlap}
 {|{\mathbf u_i^*\mathbf v_j}|
 \le C\delta_{ij}\frac{i}{N}+\mathcal O_\prec(N^{-1/2}).}
\end{equation}
{For completeness, we compute the deterministic part of the overlap
in \cite[Theorem~2.2, (2.8c)]{CEHS} for the deformation $-zI$, see also
\cite[(3.7)--(3.10)]{EJ}. Recall $\rho^z$ and $m^z$ from
Section~\ref{sec:flow}. Let $\gamma_i$ be given by
$\int_0^{\gamma_i}\rho^z(x)\,\mathrm{d}x=i/(2N)$ and set
$m_i=m^z(\gamma_i+\mathrm i0)$. Applying
\cite[Theorem~2.7, (2.17)--(2.18), (2.24)]{CEHS} to
$\mathbf w_i^+,\mathbf w_j^+$ with the matrix
$\left(\begin{smallmatrix}0&2I\\0&0\end{smallmatrix}\right)$ gives}
{\[
 \mathbf u_i^*\mathbf v_j
 =-\delta_{ij}\bar z\,
 \frac{\Im\big[(|z|^2-(\gamma_i+m_i)^2)^{-1}\big]}{\Im m_i}
 +\mathcal O_\prec(N^{-1/2}).
\]}
{The function $E\mapsto (|z|^2-(E+m^z(E+\mathrm i0))^2)^{-1}$ equals one at
$E=0$, since $m^z(0)=\mathrm i\sqrt{1-|z|^2}$. By \eqref{flow:stieltjes} its derivative
is bounded near zero, and $\pi\rho^z(E)=\Im m^z(E+\mathrm i0)$ is bounded below there.
Thus $\gamma_i=\mathcal O(i/N)$ and the deterministic term is $\mathcal O(\gamma_i)$,
proving \eqref{meso:overlap}.}

{We next claim that the weights $d_i^{-1}$ satisfy}
\begin{equation}\label{band:rigid-sums}
 \sum_{i\le cN}d_i^{-1}\prec N/a_\eta,\qquad
 \max_{i\le cN}i/(Nd_i)\prec a_\eta^{-1}.
\end{equation}
{Indeed, fix any small $\kappa>0$. For $i<N^\kappa$ we use $d_i\ge\eta$,
while for $N^\kappa\le i\le cN$ the rigidity estimate \eqref{eq:one-local}
gives $d_i\gtrsim i/N$ with very high probability. Hence, on this event,
\[
 \sum_{i\le cN}d_i^{-1}\lesssim N^\kappa/\eta+N\log N,\qquad
 \max_{i\le cN}\frac{i}{Nd_i}\lesssim N^\kappa/(N\eta)+1.
\]
Since $\kappa$ can be arbitrarily small, this proves \eqref{band:rigid-sums}.}

{{We now estimate $\|PAV_eAP\|_{\mathrm{HS}}$.} For each pair $(i,j)$ there are four choices of signs.
By \eqref{meso:overlap}, the deterministic term contributes only to the
$2\times2$ blocks with $i=j$, where its entries are bounded by $Ci/(Nd_i)$.
For every $i,j$ the fluctuation in each entry is
$\mathcal O_\prec((Nd_i d_j)^{-1/2})$. Squaring and summing these bounds,
and using \eqref{band:rigid-sums}, we obtain}
\begin{equation}\label{band:block-hs}
 {\|PA{V_e}AP\|_{\mathrm{HS}}^2
 \le C\sum_{i\le cN}\left(\frac{i}{Nd_i}\right)^2+}
 \mathcal O_\prec(N^{-1})\bigg(\sum_{i\le cN}d_i^{-1}\bigg)^2
 {=\mathcal O_\prec(N/a_\eta^2).}
\end{equation}
{On the range of $P^\perp$ we have $i>cN$,
so \eqref{eq:one-local} gives $\|AP^\perp\|\prec1$.}
Since $\|{V_e}\|=1$ and $\|A\|\le\eta^{-1/2}$ on the full space,
{we have
\[
 \|PA{V_e}AP^\perp\|=\|P^\perp A{V_e}AP\|
 \le\|AP\|\|AP^\perp\|\prec\eta^{-1/2},\qquad
 \|P^\perp A{V_e}AP^\perp\|\le\|AP^\perp\|^2\prec1 .
\]
Using $\eta^{-1/2}\le\sqrt N/a_\eta$ and bounding the operator norm of
$PA{V_e}AP$ by its Hilbert--Schmidt norm in \eqref{band:block-hs} yields}
\begin{equation}\label{meso:operator}
 \|A{V_e}A\|\prec\sqrt N/a_\eta .
\end{equation}

We recover the derivatives of $U_\eta$ from the determinant of the
Hermitization. Write
$J\coloneqq(H^z-\mathrm{i}\eta)|H^z-\mathrm{i}\eta|^{-1}$.
Then $J$ is unitary, commutes with $A$, and
$H^{z+te}-\mathrm{i}\eta=A^{-1}(J+tA{V_e}A)A^{-1}$.
{Pairing the eigenvalues $\pm\lambda_j^z$ of $H^z$ and using
\eqref{eq:potential}, we get
\[
 \det(H^z-\mathrm i\eta)=(-1)^N\prod_{j=1}^N\big((\lambda_j^z)^2+\eta^2\big)
 =(-1)^N\exp(2U_\eta(z)).
\]
The ratio of the determinants at $z+te$ and $z$ is $\det(I+tJ^*A{V_e}A)$.
Taking the logarithm continuous from $t=0$ and differentiating at zero gives}
\begin{align}
 U_\eta(z+te)-U_\eta(z)
    &=\tfrac12\operatorname{Tr}\log(I+tJ^*A{V_e}A),\label{band:log-shift}\\
 |\partial_e^kU_\eta(z)|
    &\le N(k-1)!\|A{V_e}A\|^k .\label{band:log-trace}
\end{align}
{Indeed, the coefficient of $t^k$ on the right hand side of
\eqref{band:log-shift} is $(-1)^{k-1}\operatorname{Tr}[(J^*A{V_e}A)^k]/(2k)$.
Multiplying by $k!$ and using $|\operatorname{Tr}T|\le 2N\|T\|$ and
$\|J^*A{V_e}A\|=\|A{V_e}A\|$ gives \eqref{band:log-trace}.}

{By \eqref{meso:operator}, with very high probability
$\|A{V_e}A\|\le N^{\xi/k}\sqrt N/a_\eta$. On the exceptional event
we use $\|A{V_e}A\|\le\eta^{-1}\le N^L$ in \eqref{band:log-trace}.
Its contribution to any fixed moment is thus smaller than any power of $N^{-1}$.
This proves the first bound in \eqref{band:Unorms}. For the second, write
$U_\eta(z)=\sum_{j=1}^N\log d_j$. Since $N^{-L}\le d_j\le N^L+\|X-z\|$, we have
$|\log d_j|\le L\log N+\log(1+\|X-z\|)$. Since $|z|\le1$,
$\log(1+\|X-z\|)\le\log(2\sqrt N)+\|X\|_{\mathrm{HS}}/\sqrt N$.
The last term has bounded $L^p$ norm by \eqref{eq:entry}.}
\end{proof}

For $\eta_c\le\eta\le1$ we have $a_\eta=1$, so
\eqref{band:Unorms} gives the same scale $N^{-1/2}$ for every such $\eta$.
In Section~\ref{sec:upper} we need to vary the shifts on the larger
scale $\sqrt{\eta_c}$. For the centered potential we can in fact use
the scale $\sqrt\eta$. To see this we estimate the trace in
\eqref{band:log-shift} directly by the local law for products of
resolvents in \cite{Osman}.

\begin{lemma}[Directional derivatives above the upper cutoff]\label{upper:derivative}
Under the assumptions of Lemma~\ref{meso:derivative}, for $\eta_c\le\eta\le1$
and $k\ge1$ we have
\begin{equation}\label{upper:Unorms}
 \|(\partial_e^k U_\eta(z))^\circ\|_p
 \le C_{k,p,\xi} N^{1+\xi}\eta^{-k/2}.
\end{equation}
\end{lemma}

\begin{proof}
Write $G=G^z(\mathrm i\eta)$ and
$F=\left(\begin{smallmatrix}0&I\\0&0\end{smallmatrix}\right)$.
Since $G=AJ^*A$, cyclicity of the trace in the coefficient of $t^k$
in \eqref{band:log-shift} gives
\[
 \partial_e^k U_\eta(z)=
 \frac{(-1)^{k-1}(k-1)!}{2}\operatorname{Tr}\big[(GV_e)^k\big],
 \qquad V_e=-eF-\bar eF^*.
\]
We expand the power into products $GA_1\cdots GA_k$ with $A_j\in\{F,F^*\}$.
We apply \cite[Theorem~3.2, (3.26)]{Osman} with $m=a=k$ in the notation
of that theorem, sparsity parameter $q=\sqrt N$ and all spectral
parameters equal to $\mathrm i\eta$. The first two moments in
\eqref{eq:entry} and the bounds
$\mathbf E|x_{ij}|^r\le C_rN^{-r/2}=C_r/(Nq^{r-2})$ for $r>2$
verify \cite[Definition~1.1]{Osman}. Since $\eta\ge N^{-1+\delta_c}$,
the spectral parameters lie in the domain of \cite[(3.25)]{Osman}
with lower scale exponent $\delta_c/2$. The estimates are uniform for
deterministic shifts in a compact subset of the bulk, as the single
resolvent estimate \cite[(3.20)]{Osman} is uniform there and the
stability estimates in \cite[(3.96)--(3.97) and Appendix~C]{Osman}
use a fixed positive distance from the edge.

Thus each normalized trace $T=\langle GA_1\cdots GA_k\rangle$ differs
from a deterministic quantity by
\[
 \mathcal O_\prec\!\left(
      \big((N\eta)^{-1}+N^{-1/2}\big)\max\{1,\eta^{1-k/2}\}\right)
   =\mathcal O_\prec(\eta^{-k/2}).
\]
Let $T'$ be the same trace for an independent copy of $X$. Subtracting
$T'$ cancels the deterministic term, and the bound
$|T-T'|\le 2\eta^{-k}$ controls the contribution of the exceptional
event to any fixed moment. Conditioning on $X$ and applying Jensen's
inequality, we obtain
\[
 \|T^\circ\|_p=\|\mathbf E[T-T'\mid X]\|_p
 \le\|T-T'\|_p\le C_{k,p,\xi}N^\xi\eta^{-k/2}.
\]
Passing to the unnormalized trace and summing the $2^k$ terms of the
expansion proves \eqref{upper:Unorms}.
\end{proof}
\oldtext

\begin{lemma}[Differentiating a covariance estimate]\label{meso:interpolate}
\leavevmode{Consider two increments of the regularized potential \eqref{eq:potential},
\[
 P(z)\coloneqq U_{\eta'_1}(z)-U_{\eta_1}(z),\qquad
 Q(z)\coloneqq U_{\eta'_2}(z)-U_{\eta_2}(z),
 \qquad \eta_j,\eta'_j\in[N^{-L},N^L],\quad j=1,2,
\]}
where $L>0$ is fixed. {Recall that $a_\eta=\min(1,N\eta)$.}
Choose positive radii $r_1,r_2$ with
\[
 r_j\le\frac{\min(a_{\eta_j},a_{\eta'_j})}{\sqrt N},\qquad j=1,2.
\]
If both $\eta_j,\eta'_j$ lie in $[\eta_c,1]$, we may instead take
$r_j\le\sqrt{\min(\eta_j,\eta'_j)}$. We assume that the shifts below
remain in a fixed compact subset of the bulk.
\oldtext
{Fix $z_1,z_2$ and directions $e,e'\in\mathbf C$ with $|e|=|e'|=1$.
For $|s|\le r_1$, $|t|\le r_2$ write $w_1=z_1+se$ and $w_2=z_2+te'$.
Suppose that, throughout this rectangle, a smooth deterministic function
$K$ and a number $M>0$ satisfy}
\begin{equation}\label{band:transferass}
 {\big|\operatorname{Cov}(P(w_1),Q(w_2))-K(w_1,w_2)\big|\le M,}\qquad
 {\big|\partial_s^m\partial_t^n K(w_1,w_2)\big|}\le C_{m,n}N^{C_0}{r_1^{-m}r_2^{-n}}
\end{equation}
{for every fixed $m,n\ge0$. Assume $M\ge N^{-C_1}$, where $C_0,C_1$ are
independent of $m,n$ and $N$. Then at the center of the rectangle,
even if $z_1=z_2$, we have}
\begin{equation}\label{meso:transfer}
 {\big|\operatorname{Cov}(\partial_e P(z_1),\partial_{e'} Q(z_2))
 -\partial_e^{z_1}\partial_{e'}^{z_2}K(z_1,z_2)\big|}
 \le C_\xi N^\xi {(r_1r_2)^{-1}}M\qquad(\xi>0).
\end{equation}
\end{lemma}

\begin{proof}
{We rescale the rectangle in \eqref{band:transferass} to the square
$[-1,1]^2$. For $(x,y)$ in this square set}
\[
 F(x,y)\coloneqq\operatorname{Cov}\big(P(z_1+r_1xe),Q(z_2+r_2ye')\big)
                 -K(z_1+r_1xe,z_2+r_2ye').
\]
\oldtext
{Thus $\|F\|_\infty\le M$. By \eqref{eq:potential}, each increment is bounded by
$2LN\log N$. For $k\ge1$, \eqref{band:log-trace} and $\|A{V_e}A\|\le\eta^{-1}$
give $|\partial_e^k U_\eta|\le N(k-1)!\eta^{-k}$. These deterministic bounds
allow us to differentiate under the expectation in the definition of $F$.
In particular, $ {(r_1r_2)^{-1}}|\partial_x\partial_y F(0,0)|$ is the left hand side of
\eqref{meso:transfer}.}

{We next bound all derivatives of $F$ by the same power of $N$.
Each derivative in the rescaled coordinates contributes a factor $r_j$
which compensates for the corresponding factor in \eqref{band:Unorms}
or \eqref{upper:Unorms}. More precisely, for $j=1,2$,
$\eta\in\{\eta_j,\eta'_j\}$ and $k\ge1$, these estimates with $p=2$
and $\xi=1/2$ give}
\[
 r_j^k\|(\partial_e^k U_\eta(z))^\circ\|_2
 \le C_{k,L}N^{3/2}.
\]
\oldtext
The bound $C_LN^{3/2}$ for $k=0$ follows from the second estimate in
\eqref{band:Unorms}. Thus, by Cauchy--Schwarz, the covariance of
{$r_1^m\partial_e^m P$ and $r_2^n\partial_{e'}^n Q$} is bounded by $C_{m,n,L}N^3$.
For the kernel, the chain rule gives the factor {$r_1^m r_2^n$}, which cancels
{$r_1^{-m}r_2^{-n}$} in \eqref{band:transferass}. Hence
{\begin{equation}\label{band:rescaled-derivative}
 \|\partial_x^m\partial_y^nF\|_\infty\le C_{m,n}N^C,
\end{equation}}
{where we may take $C=\max(3,C_0)$ independently of $m,n$.}

{We recover the mixed derivative from the second derivatives along the two diagonals.}
Set $g_\pm(x)\coloneqq F(x,\pm x)$. {The chain rule gives
\[
 g_+''(0)-g_-''(0)=4\partial_x\partial_y F(0,0).
\]
{Fix} an integer $k\ge3$ and a step $\delta>0$
with $(k-1)\delta\le1$. We claim that {for every $g\in C^k([0,1])$,}}
\begin{equation}\label{band:finite-difference}
 |g''(0)|\le C_k\big(\delta^{-2}\|g\|_\infty+
                              \delta^{k-2}\|g^{(k)}\|_\infty\big).
\end{equation}
{Indeed, let $\ell_j$ be the Lagrange polynomial of degree at most $k-1$ that
equals one at $j$ and zero at the other nodes in $\{0,\ldots,k-1\}$.
Let $T$ be the Taylor polynomial of $g$ at zero through degree $k-1$.
Since $T$ has degree at most $k-1$, its values at the $k$ nodes $j\delta$ determine it exactly, so
\[
 T(x)=\sum_{j=0}^{k-1}T(j\delta)\ell_j(x/\delta),\qquad
 g''(0)=T''(0)=\delta^{-2}\sum_{j=0}^{k-1}\ell_j''(0)T(j\delta).
\]
Replacing $T(j\delta)$ by $g(j\delta)$ in the last sum costs at most
$C_k\delta^{k-2}\|g^{(k)}\|_\infty$ by Taylor's formula. This proves
\eqref{band:finite-difference}.}

{We now apply this estimate to $g_+$ and $g_-$ on $[0,1]$.} Choose $\delta=N^{-\xi/3}$ and $k$ so that $(k-2)\xi/3>C+C_1$.
Then the nodes lie in $[0,1]$ for large $N$, and
{by \eqref{band:rescaled-derivative} we have
$\|g_\pm^{(k)}\|_\infty\le C_k N^C$. Since $\|g_\pm\|_\infty\le M$,
\eqref{band:finite-difference} yields
\[
 |g_\pm''(0)|\le C_k\big(N^{2\xi/3}M+N^{C-(k-2)\xi/3}\big)
 \le C_\xi N^\xi M,
\]
where $N^{C-(k-2)\xi/3}\le N^{-C_1}\le M$.
Dividing $|g_+''(0)-g_-''(0)|$ by {$4r_1r_2$} now gives \eqref{meso:transfer}.}
\end{proof}

\subsection[Covariance of the gradients at separated shifts]{Covariance of the gradients at separated shifts}

\begin{proof}[Proof of \eqref{eq:gradfar}]
Let $|z_1-z_2|\ge r_d$, so $D\ge N^{2d_*}$.
We apply Lemma~\ref{meso:interpolate} with $P=B^{(1)}$, $Q=B^{(2)}$,
$K=0$ and $r_i=a_i/\sqrt N$. The two shifts remain separated throughout
the rectangle. Indeed, for $z'_1=z_1+se$, $z'_2=z_2+te'$ with $|s|\le r_1$
and $|t|\le r_2$, the triangle inequality gives
\begin{equation}\label{band:square}
 \big|\sqrt N|z_1'-z_2'|-\sqrt D\big|\le a_1+a_2\le2,\qquad
 N|z_1'-z_2'|^2\sim D,\qquad N|z_1'-z_2'|^2\ge N^{d_*}
\end{equation}
for large $N$. By \eqref{eq:varmiddle} we can thus take
\[
 M=C_\xi N^{\xi/3+4\delta_c}a_1a_2(D^{-1}+N^{-1/2-6\delta_h}).
\]
The lower bound on $M$ in Lemma~\ref{meso:interpolate} holds since
$a_i\ge v_0=N^{-1/4-2\delta_h}$ and hence
$M\gtrsim v_0^2 N^{-1/2-6\delta_h}=N^{-1-\delta_t}$.
Using \eqref{meso:transfer} with exponent $\xi/3$ and
$(r_1r_2)^{-1}a_1a_2=N$ gives
\begin{equation}\label{eq:gradcov}
 \big|\operatorname{Cov}(\partial_e B^{(1)}(z_1),\partial_{e'}B^{(2)}(z_2))\big|
 \le C_\xi N^{2\xi/3+4\delta_c}
       \big(|z_1-z_2|^{-2}+N^{1/2-6\delta_h}\big).
\end{equation}
Summing over the $\mathcal O(\log^2 N)$ pairs of intervals in
\eqref{eq:telescope} costs at most another factor $C_\xi N^{\xi/3}$.
This proves \eqref{eq:gradfar} and completes the proof of
Proposition~\ref{prop:middle}.
\end{proof}
\oldtext

\section[Contribution of the upper cutoff to the variance]{Contribution of the upper cutoff to the variance}\label{sec:upper}

In this section we prove Proposition~\ref{meso:endpoint}. For simplicity
we write $f\coloneqq q$ for the test function in the proposition.
We distinguish $f$ from the functions $f_h^\pm$ constructed in the
proof of Theorem~\ref{thm:main}. We use the decomposition
\oldtext
\begin{equation}\label{upper:split}
 U_{\eta_c}=U_1-Q,\qquad Q(z)\coloneqq U_1(z)-U_{\eta_c}(z),\qquad
 C_{Q}(z_1,z_2)\coloneqq\operatorname{Cov}(Q(z_1),Q(z_2)).
\end{equation}
Throughout this section the shifts belong to a fixed compact subset of
the bulk containing the {support of $f$} in its interior.
{We outline the proof. Integrating by parts as in
\eqref{band:ibp} reduces the estimate of $I_f(U_1)^\circ$ to a bound
on $(\nabla U_1)^\circ$, see \eqref{upper:one-deriv} below.
For $I_f(Q)$, integration by parts in both variables gives
\eqref{band:boundary}, which involves a mixed derivative of $C_Q$.}

{We first approximate $C_Q$ by an explicit kernel $K$, see
Lemma~\ref{upper:scalar-lemma}. We add a small Gaussian component to
the entries and integrate the covariance of two resolvent traces.
By \eqref{upper:comparison}, adding this component changes $C_Q$ by
at most $C_\xi N^{-1/2+\xi/2}$. We differentiate $K$ directly and
estimate the mixed derivative of $C_Q-K$ by finite differences.
Rescaling each shift by $\sqrt{\eta_c}$ compensates for the factor
$\eta^{-1/2}$ per derivative in \eqref{upper:Unorms} at both endpoints
$\eta_c$ and $1$. Returning to the original variables costs a factor
$\eta_c^{-1/2}$ per derivative. Thus the comparison error contributes at most}
{\[
 C_\xi N^{-1/2+\xi/2}\frac{N^{\xi/2}}{\eta_c}
     =C_\xi N^{1/2-\delta_c+\xi}
\]}
{to the mixed derivative. The factor $N^{\xi/2}$ comes from
the interpolation in Lemma~\ref{meso:interpolate}.}

{We now define the kernel $K$. For $0<\eta\le1$ let $b=b(z,\eta)>0$
be the solution of}
\begin{equation}\label{upper:dyson}
 1=b(b+\eta)+|z|^2\frac{b}{b+\eta}.
\end{equation}
{By \eqref{flow:dyson}, $m^z(\mathrm i\eta)=\mathrm i b$, see \cite[(3.30)--(3.31)]{CEK}.
The logarithmic term in $K$ is expressed in terms of the following
positive function. For $\ell\coloneqq |z_1-z_2|$ and
$b_j\coloneqq b(z_j,\eta_j)$, set}
\begin{equation}\label{upper:A}
 A(z_1,z_2;\eta_1,\eta_2)\coloneqq{\ell}^2+\eta_1(b_1+\eta_1)+\eta_2(b_2+\eta_2)
                      +\frac{\eta_1\eta_2}{b_1b_2}.
\end{equation}
{For a function $\varphi$ of $\eta_1,\eta_2$ we define the
differences of its boundary values by}
{
\begin{equation}\label{upper:differences}
 (\delta_1 {\varphi})(\eta_2)\coloneqq {\varphi}(1,\eta_2)-{\varphi}(\eta_c,\eta_2),\qquad
 (\delta_2 {\varphi})(\eta_1)\coloneqq {\varphi}(\eta_1,1)-{\varphi}(\eta_1,\eta_c).
\end{equation}}
{We use the same convention for functions of {a single variable $\eta_j$}, e.g.\
$\delta_j b_j^2=b(z_j,1)^2-b(z_j,\eta_c)^2$.} In derivatives of $A$, $\nabla$ acts on the four real
coordinates of $(z_1,z_2)$ with {$\eta_1$ and $\eta_2$} fixed.

\begin{lemma}[Covariance above the upper cutoff]\label{upper:scalar-lemma}
{Let $\kappa_4\coloneqq\mathbf E|\chi|^4-2$. With the notation of
\eqref{upper:A} and \eqref{upper:differences}, set}
\begin{equation}\label{upper:explicit-kernel}
 K(z_1,z_2)\coloneqq-\tfrac14\delta_1\delta_2\log A
       +\tfrac{\kappa_4}{4}(\delta_1 b_1^2)(\delta_2 b_2^2).
\end{equation}
Then for every $\xi>0$,
\begin{equation}\label{meso:scalar}
 |C_{Q}(z_1,z_2)-K(z_1,z_2)|
 \le C_\xi N^\xi\left(N^{-1/2}+\frac{1}{N({\ell}^2+\eta_c)}\right).
\end{equation}
Moreover, $|K|\lesssim
1+\log N$, and for each derivative of total order $k\ge1$ in the four
real coordinates of $(z_1,z_2)$,
\begin{equation}\label{upper:kernel-derivs}
 |\nabla^k K(z_1,z_2)|\le C_k\big(1+({\ell}^2+\eta_c)^{-k/2}\big).
\end{equation}
{The constants may depend on $\delta_c$ and the fixed compact subset
of the bulk.}
\end{lemma}

{For the mixed derivative of $K$ itself we only need
\eqref{upper:kernel-derivs} with $k=2$. The difficulty is that
\eqref{meso:scalar} controls $C_Q-K$ without derivatives.
Lemma~\ref{meso:interpolate} recovers its mixed derivative by finite
differences. To make the Taylor remainder in \eqref{band:finite-difference}
small for arbitrarily small $\xi$, we must be free to increase $k$.
Thus we need \eqref{upper:kernel-derivs} for every fixed $k$ to verify
\eqref{band:transferass}.}
\begin{proof}[{Proof of Lemma~\ref{upper:scalar-lemma}}]
\leavevmode{We first prove \eqref{meso:scalar}.
Take $s=N^{-1/2}$ in Lemma~\ref{col:path}. The entries of the comparison
matrix are independent copies of $N^{-1/2}Y_s$, where
$Y_s=\sqrt{1-s}\,\chi_s+\sqrt s\,g$, $\chi_s$ satisfies \eqref{eq:entry}
uniformly in $s$ and $g$ is an independent standard complex Gaussian.
Write $\mathbf E_s$ and $\operatorname{Cov}_s$ for expectation and covariance
under this law. Since $\eta_c\ge N^{-1}$, \eqref{meso:comparison} with
$y=\eta_c$ and $y'=1$ gives}
\begin{equation}\label{upper:comparison}
 |C_{Q}(z_1,z_2)-\operatorname{Cov}_s(Q(z_1),Q(z_2))|
       \le C_\xi N^{-1/2+\xi}.
\end{equation}
{Until the end of this proof write $Y^\circ=Y-\mathbf E_sY$.
By \eqref{eq:potential}, $\partial_\eta U_\eta(z)=NF_\eta^z$. Integrating from $\eta_c$ to $1$
and using \eqref{eq:herm} gives}
{\[
 Q(z)=N\int_{\eta_c}^1 F_\eta^z\,\mathrm{d}\eta
     =-\mathrm{i}N\int_{\eta_c}^1\langle G^z(\mathrm{i}\eta)\rangle\,\mathrm{d}\eta .
\]}
{Since $Q$ is real, taking the expectation of the product of the
two centered increments gives}
\begin{equation}\label{upper:bilinear}
 \operatorname{Cov}_s(Q(z_1),Q(z_2))
 =-N^2\int_{\eta_c}^1\int_{\eta_c}^1
        \mathbf E_s{\big[\langle G^{z_1}(\mathrm{i}\eta_1)\rangle^\circ
        \langle G^{z_2}(\mathrm{i}\eta_2)\rangle^\circ\big]}\,\mathrm{d}\eta_1\,\mathrm{d}\eta_2 .
\end{equation}
{The product on the right is bilinear, with no complex conjugation.
The minus sign comes from $(-\mathrm i)^2=-1$.} Fubini's theorem applies since
$\|G^z(\mathrm{i}\eta)\|\le\eta_c^{-1}$ throughout the integration range.

{We state the resolvent covariance estimate in the form needed
in \eqref{upper:bilinear}. Set $w_j=\mathrm i\eta_j$, $m_j=m^{z_j}(w_j)
=\mathrm i b_j$, $u_j=m_j/(w_j+m_j)=b_j/(b_j+\eta_j)$ and
$\kappa_{4,s}=\mathbf E|Y_s|^4-2$. Since $\Re w_j=\Im u_j=0$, the
parameter $\gamma$ in \cite[(3.36)]{CEK} equals $\ell^2+\eta_1+\eta_2$.
Using $\partial_{w_j}=-\mathrm i\partial_{\eta_j}$ on the imaginary
axis, we can write the coefficients in \cite[(3.35)]{CEK} as}
{
\begin{equation}\label{upper:trace-coefficients}
 \begin{aligned}
 \mathcal D&\coloneqq1+(u_1u_2|z_1||z_2|)^2-m_1^2m_2^2-2u_1u_2\Re(z_1\bar z_2),\\
 \mathcal V_{12}&\coloneqq-\tfrac12\partial_{w_1}\partial_{w_2}\log\mathcal D
       =\tfrac12\partial_{\eta_1}\partial_{\eta_2}\log\mathcal D,\\
 \mathcal U_j&\coloneqq-\tfrac1{\sqrt2}\partial_{w_j}m_j^2
       =-\tfrac{\mathrm{i}}{\sqrt2}\partial_{\eta_j}b_j^2,\qquad j=1,2 .
 \end{aligned}
\end{equation}}
{For every $\xi>0$, \cite[Proposition~7.1, (7.2)]{CEK}
multiplied by $-N^2$ gives, uniformly in the two bulk shifts and
$\eta_1,\eta_2\in[\eta_c,1]$,}
\begin{equation}\label{upper:point-error}
 \begin{aligned}
 &{\left|-N^2\mathbf E_s\big[\langle G^{z_1}(\mathrm{i}\eta_1)\rangle^\circ
        \langle G^{z_2}(\mathrm{i}\eta_2)\rangle^\circ\big]
  +\tfrac12\big(\mathcal V_{12}+\kappa_{4,s}\mathcal U_1\mathcal U_2\big)\right|}\\
 &\quad{{}\le{}}
 \frac{C_\xi N^\xi}{\eta_1\eta_2}
 \left(N^{-1/2}+
 \frac{1}{N(\min\{{\gamma},N^{-1/2}\}+\min\{\eta_1,\eta_2\})}\right).
 \end{aligned}
\end{equation}
{To check the Gaussian component assumption of
\cite[Proposition~4.2]{CEK} with exponent $1/2$, note that the
coefficient of $g$ in $Y_s$ is $\sqrt s=N^{-1/4}\ge N^{-1/2}$.
At $\Re w_j=0$ the limiting density of the Hermitization is
$\pi^{-1}\sqrt{1-|z_j|^2}$ by \eqref{flow:dyson}, hence bounded away
from zero on our compact set. Since $\eta_j\ge\eta_c=N^{-1+\delta_c}\ge N^{-1+\delta_c/2}$,
the estimate applies on the whole square, even for $z_1=z_2$.}

{We first integrate the error in \eqref{upper:point-error}.
For $\gamma\ge N^{-1/2}$ the last fraction is at most $N^{-1/2}$,
while for $\gamma<N^{-1/2}$ it is at most $[N(\ell^2+\eta_c)]^{-1}$.
Since the integral of $(\eta_1\eta_2)^{-1}$ over $[\eta_c,1]^2$
is $\log^2(1/\eta_c)$, we obtain the right-hand side of
\eqref{meso:scalar} by starting with a smaller exponent $\xi$.}

{To integrate the leading term, we first relate the expression
$\mathcal D$ in \eqref{upper:trace-coefficients} to $A$ in
\eqref{upper:A}. We claim that}
{\begin{equation}\label{upper:factor}
 {A(z_1,z_2;\eta_1,\eta_2)=\frac{\mathcal D}{u_1u_2}.}
\end{equation}}
Indeed, \eqref{upper:dyson} gives $m_j^2=-u_j+|z_j|^2u_j^2$ and
$1-|z_j|^2u_j=b_j(b_j+\eta_j)$. {Substituting for $m_j^2$ {in the expression for $\mathcal D$}
and dividing by $u_1u_2$ gives}
{\[
 \begin{aligned}
 \frac1{u_1u_2}-1+\sum_{j=1}^2 |z_j|^2u_j-2\Re(z_1\bar z_2)
 &={\ell}^2+\sum_{j=1}^2\eta_j\left(\frac1{b_j}-\frac{|z_j|^2}{b_j+\eta_j}\right)
   +\frac{\eta_1\eta_2}{b_1b_2}\\
 &=A(z_1,z_2;\eta_1,\eta_2),
 \end{aligned}
\]}
{where we used $u_j^{-1}=1+\eta_j/b_j$ in the first step and
\eqref{upper:dyson} in the second.}
{{Substituting \eqref{upper:factor} into \eqref{upper:trace-coefficients},} we find that
the leading term of the integrand in \eqref{upper:bilinear}, including the factor
$-N^2$, is}
{\begin{equation}\label{upper:primitive}
 {-\tfrac12\big(\mathcal V_{12}+\kappa_{4,s}\mathcal U_1\mathcal U_2\big)={}}\partial_{\eta_1}\partial_{\eta_2}\Big[
 -\tfrac14\log(u_1u_2 A)+\tfrac{\kappa_{4,s}}4 b_1^2b_2^2\Big] .
\end{equation}}
{Integrating the mixed derivative in \eqref{upper:primitive} over
$[\eta_c,1]^2$ amounts to applying $\delta_1\delta_2$ to the expression
in brackets, see \eqref{upper:differences}. Each $\log u_j$ depends on
only one of the variables $\eta_1,\eta_2$, so
$\delta_1\delta_2\log(u_1u_2)=0$. Moreover,
$\delta_1\delta_2(b_1^2b_2^2)=(\delta_1 b_1^2)(\delta_2 b_2^2)$.
The resulting expression is exactly \eqref{upper:explicit-kernel}
with $\kappa_{4,s}$ in place of $\kappa_4$.}
The mixture in {\eqref{col:mixture} and the derivative formula \eqref{col:mixture-k} give}
$|\kappa_{4,s}-\kappa_4|=\mathcal O(s)$, and \eqref{upper:dyson}
bounds $b_j$ uniformly. Replacing $\kappa_{4,s}$ by $\kappa_4$ thus
introduces an error of order ${s={}}N^{-1/2}$. Together with \eqref{upper:comparison} and
\eqref{upper:point-error} this proves \eqref{meso:scalar}.

For the derivative bounds{ in \eqref{upper:kernel-derivs}}, extend $b$ to $\eta=0$ by
$b(z,0)\coloneqq\sqrt{1-|z|^2}$. For $\eta>0$ the right-hand side of
\eqref{upper:dyson} increases from zero to infinity in $b$. Its
$b$-derivative is $2b+\eta+|z|^2\eta/(b+\eta)^2$, which is also
positive at the solution for $\eta=0$. The implicit function theorem
and compactness thus give $b\sim1$ and bounded spatial derivatives of
every fixed order for $0\le\eta\le1$. In particular,
\begin{equation}\label{upper:A-bounds}
 A\sim {{\gamma}},\qquad |\nabla A|\lesssim \sqrt {{\gamma}},\qquad
 |\nabla^k A|\lesssim_k1\quad(k\ge2).
\end{equation}
For the first derivative use $|\nabla{\ell}^2|\lesssim{\ell}$ and bound the
derivatives of the remaining terms in \eqref{upper:A} by
$C(\eta_1+\eta_2)$. {To differentiate the logarithm, consider a typical
term in the chain rule, with $j$ factors in the numerator, $i$ of them first derivatives.
By \eqref{upper:A-bounds},}
{\[
 \frac{|\nabla^{k_1}A|\cdots|\nabla^{k_j}A|}{A^j}
 \lesssim_k {{\gamma}}^{-j+i/2}\lesssim_k 1+{{\gamma}}^{-k/2},\qquad
 k_1+\cdots+k_j=k,\quad k_\ell\ge1 .
\]}
{The last inequality follows from $k\ge i+2(j-i)$.} This gives
$|\nabla^k\log A|\lesssim_k1+{{\gamma}}^{-k/2}$. At all four endpoints
${{\gamma}}\ge{\ell}^2+\eta_c$, and $|\log A|\lesssim 1+\log N$. The cumulant
term and its derivatives are bounded, proving \eqref{upper:kernel-derivs}.
\end{proof}

\begin{proof}[Proof of Proposition~\ref{meso:endpoint}]
\leavevmode
{We return to the original matrix $X$.}
{Put $m\coloneqq\mu_f(\mathbf C)$. By the assumptions of
Proposition~\ref{meso:endpoint}, $m\lesssim1$ and
$\mu_f(B(z,S))\lesssim S$ for $S\ge h$.}
{In view of \eqref{upper:split} and \eqref{band:boundary},
our first task is to bound the mixed derivative of $C_Q$ and
integrate it against $\mu_f(\mathrm{d}z_1)\mu_f(\mathrm{d}z_2)$.}

{To estimate the mixed derivative of $C_Q-K$ we apply
Lemma~\ref{meso:interpolate} with both increments equal to $Q$ and
$r_1=r_2=r=\sqrt{\eta_c}$. For $z_1,z_2\in\operatorname{supp}f$ the
disks of radius $r$ around the shifts remain in our compact set for
large $N$. The choice of $r$ is allowed since for both
$\eta\in\{\eta_c,1\}$, Lemma~\ref{upper:derivative} gives
$r^k\|(\partial_e^k U_\eta)^\circ\|_2\le
C_{k,\xi}N^{1+\xi}(\eta_c/\eta)^{k/2}\le C_{k,\xi}N^{1+\xi}$
for every fixed $k\ge1$ and unit direction $e$.
It remains to check the two bounds in \eqref{band:transferass}.}
{Write ${\ell}=|z_1-z_2|$. If $|z'_j-z_j|\le r$ for $j=1,2$, then
$\big||z'_1-z'_2|-{\ell}\big|\le 2r$. Since $r^2\le\eta_c$, it follows that}
{\[
 |z'_1-z'_2|^2+\eta_c\sim{\ell}^2+\eta_c .
\]}
{Thus \eqref{meso:scalar} with exponent $\xi/2$ gives the first bound
in \eqref{band:transferass} throughout the square with}
{\[
 M=C_\xi N^{\xi/2}\left(N^{-1/2}+\frac{1}{N({\ell}^2+\eta_c)}\right).
\]}
{In particular, $M\ge N^{-1/2}$ upon increasing $C_\xi$.
The second bound in \eqref{band:transferass} follows from $|K|\lesssim 1+\log N$
and \eqref{upper:kernel-derivs}, which gives $|\nabla^k K|\lesssim_k r^{-k}$
for every $k\ge1$. Applying \eqref{meso:transfer} with exponent $\xi/2$
to each pair of coordinate directions yields}
{\[
 |\nabla_{z_1}\nabla_{z_2}(C_Q-K)(z_1,z_2)|
 \le C_\xi N^{\xi/2}r^{-2}M
 \le C_\xi N^\xi\left({\frac{N^{-1/2}}{\eta_c}}+
                    \frac{1}{{\ell}^2+\eta_c}\right).
\]}
{Here we used $N\eta_c=N^{\delta_c}\ge1$ in the second term.}
{Adding the bound \eqref{upper:kernel-derivs} for $k=2$ gives}
\begin{equation}\label{upper:mixed}
 |\nabla_{z_1}\nabla_{z_2}C_{Q}(z_1,z_2)|
       \le C_\xi N^\xi\left({\frac{N^{-1/2}}{\eta_c}}+\frac{1}{{\ell}^2+\eta_c}\right).
\end{equation}

{We integrate \eqref{upper:mixed} against
$\mu_f(\mathrm{d}z_1)\mu_f(\mathrm{d}z_2)$, where $\mu_f(\mathrm{d}z)=|\nabla f(z)|\,\mathrm{d}^2z$
as in \eqref{eq:measures}.}
The integral of the first term in parentheses is
\[
 \frac{N^{-1/2}}{\eta_c}\,\mu_f(\mathbf C)^2\lesssim m^2N^{1/2-\delta_c}.
\]
\oldtext
For the second term fix $z_1$ and put
$R\coloneqq\sqrt{\eta_c}\ge h$. By {assumption,}
$\mu_f(B(z_1,S))\le {C} S$ for $S\ge R$.
{On the disk ${\ell}\le R$ the denominator
${\ell}^2+\eta_c$ is at least $R^2$, and on $2^jR<{\ell}\le2^{j+1}R$ it is at least $(2^jR)^2$.
Hence}
\begin{equation}\label{upper:annuli}
 \int\frac{\mu_f(\mathrm{d}z_2)}{|z_1-z_2|^2+\eta_c}
   \le \frac{{C} R}{R^2}
    +\sum_{j\ge0}\frac{{C} 2^{j+1}R}{(2^jR)^2}
   \le {C}\eta_c^{-1/2} .
\end{equation}
{Integrating \eqref{upper:annuli} with respect to $\mu_f(\mathrm{d}z_1)$
therefore gives an upper bound $Cm\eta_c^{-1/2}$. Applying
\eqref{band:boundary} with $Q$ in place of $B$ and combining the two
estimates, we obtain}
\begin{align}
 (2\pi)^2\operatorname{Var}[I_f(Q)]
 &=\sum_{i,j=1}^2\iint\partial_i f(z_1)\partial_j f(z_2)\,
   \partial_{(z_1)_i}\partial_{(z_2)_j}C_{Q}(z_1,z_2)\,
       \mathrm{d}^2z_1\,\mathrm{d}^2z_2\notag\\
 &\le {C_\xi N^\xi
 \big(m^2N^{1/2-\delta_c}+m\eta_c^{-1/2}\big)
 \le C_\xi m N^{1/2-\delta_c/2+\xi}.}\label{upper:Qvar}
\end{align}

{It remains to estimate $I_f(U_1)^\circ$. For $|e|=1$ the matrix
$V_e=\partial_eH^z$ in \eqref{band:res-notation} is deterministic
and has norm one. The averaged local law
\cite[Proposition~4.1, (4.1)]{CEK} at $\eta=1$ gives, uniformly in $z$,}
{\[
 \left|\langle G^z(\mathrm i)V_e\rangle
 -\frac{b(z,1)}{1+b(z,1)}\Re(z\bar e)\right|\prec N^{-1}.
\]}
{The second term is obtained by multiplying the matrix in
\cite[(3.30)--(3.31)]{CEK} by $V_e$ and taking the normalized trace. Since $\|G^z(\mathrm i)\|\le1$,
the exceptional event is negligible in $L^2$. Thus the centered
normalized trace has $L^2$ norm at most $C_\xi N^{-1+\xi}$.
Differentiating the logarithm of the determinant gives the trace
with prefactor $1/2$ instead of $1/(2N)$, so}
\begin{equation}\label{upper:one-deriv}
 \partial_eU_1(z)=\tfrac12\operatorname{Tr}(G^z(\mathrm{i}){V_e}),
 \qquad \big\|(\partial_eU_1(z))^\circ\big\|_2\le C_\xi N^\xi .
\end{equation}
{For any real $f\in C_c^2(\mathbf C)$
supported in the fixed compact subset of the bulk, integration by parts
and Minkowski's inequality now give, by \eqref{upper:one-deriv},}
\begin{equation}\label{upper:fixed}
 \big\|I_f(U_1)^\circ\big\|_2\le
 \frac1{2\pi}\int |\nabla f(z)|\,
       \big\|(\nabla U_1(z))^\circ\big\|_2\,\mathrm{d}^2z
       \le {C_\xi N^\xi\|\nabla f\|_1} .
\end{equation}
{Finally, by \eqref{upper:split} and the triangle inequality,}
{\[
 \|I_f(U_{\eta_c})^\circ\|_2
 \le \|I_f(U_1)^\circ\|_2+\operatorname{Var}[I_f(Q)]^{1/2}
 \le {C_\xi\sqrt m\,N^{1/4-\delta_c/4+\xi/2}},
\]}
{where we used \eqref{upper:fixed} with exponent $\xi/2${,
$\|\nabla f\|_1=m\lesssim\sqrt m$} and \eqref{upper:Qvar}.
Squaring proves \eqref{eq:varupper}.}
\end{proof}

\oldtext
\section[Comparison with the Ginibre ensemble for near pairs]{Comparison with the Ginibre ensemble for near pairs}\label{sec:local}

In this section we prove Proposition~\ref{prop:local}. Recall the functions
$g_i=\psi_i(f-f_0)$ from \eqref{eq:pieces}. For a near pair $i,j$ the supports
of $g_i$ and $g_j$ lie in a common disk of radius $\mathcal O(r_d)$. In units
of the typical eigenvalue spacing this radius is of order $N^{d_*}$.
{Since the supports may overlap, we need to compare the covariances even
when the two shifts coincide. We first show that adding a Gaussian
component changes the covariance by $o(1)$, uniformly in the near pair.
For the resulting matrix we then compute the first and mixed second
moments of the linear statistics using the one- and two-point correlation
functions. We prove the required estimates on these functions in Section~\ref{sec:nearMO}.}

{Let us explain the choice of the smoothing width in the first step.
By Girko's formula \eqref{eq:girko}, a uniform bound on the error in the
comparison of the covariances of the logarithmic potentials has to be
multiplied by $\|\Delta g_i\|_1\|\Delta g_j\|_1$. With the choice of $h$
in \eqref{eq:scales}, \eqref{eq:patch} only bounds this product by
$C(r_d/h)^2=CN^{1/2+2d_*+2\delta_h}$. We can reduce this bound by a
factor $\sqrt N$ by increasing $h$ to $h'=N^{1/4}h$. Indeed, this
change affects only the eigenvalues within distance $3h'$ of
$\partial\Omega$ in the common disk. The expected number of such
eigenvalues is small since $Nr_d h'=N^{d_*-\delta_h}\ll1$, see
\eqref{local:strip-count} below.}

\subsection[Smoothing near the boundary]{Smoothing near the boundary}\label{sec:local-width}
Fix a near pair $i,j$, allowing $i=j$. Let $B=B(z_*,C_1r_d)$ be a disk
containing the supports of $\psi_i,\psi_j$, with $C_1$ fixed independently
of the pair. We may choose $z_*=x_i$. For all sufficiently large $N$,
$B(z_*,2C_1r_d)$ lies in a fixed compact subset of $\mathbf D$. Put
\begin{equation}\label{local:width}
 h'\coloneqq N^{-1/2-\delta_h},\qquad
 \widetilde g_l\coloneqq\psi_l(\widetilde f-f_0),\quad l\in\{i,j\},
 \qquad
 \widetilde f\coloneqq
 \begin{cases}
 f_{h'}^\pm,& f=f_h^\pm,\\
 f_{h'}^+-f_{h'}^-,& f=p_h .
 \end{cases}
\end{equation}
{Thus $h\ll h'\ll N^{-1/2}$, while $f_0$ and the partition of unity
are unchanged. As in \eqref{eq:patch}, we have}
\begin{equation}\label{local:derivatives}
 \|\widetilde g_l\|_\infty\le 1,\qquad
 \|\nabla\widetilde g_l\|_1\lesssim r_d,\qquad
 \|\Delta\widetilde g_l\|_1\lesssim r_d/h'=N^{d_*+\delta_h}.
\end{equation}
Indeed, by \eqref{sm:area} and \eqref{sm:derivatives}, the derivatives of
$\widetilde f$ of orders one and two are bounded by $C/h'$ and $C/(h')^2$,
respectively, on a set of area at most $Cr_d h'$ in $B$, and vanish elsewhere
in $B$. {The derivatives of order $k=1,2$ of $\psi_l$ and $f_0$ are
bounded by $C_k r_d^{-k}$. Applying the product rule and using
$|B|\lesssim r_d^2$ gives \eqref{local:derivatives}.}

\begin{lemma}[Effect of increasing the width]\label{local:width-lemma}
Let $M$ be the number of eigenvalues in $B$. For any fixed $p\ge1$ and
$\xi>0$ we have
\begin{equation}\label{local:disk-count}
 \|M\|_p\le C_{p,\xi} N^{2d_*+\xi}.
\end{equation}
Moreover, uniformly in near pairs $i,j$,
\begin{equation}\label{local:width-cov}
 \operatorname{Cov}\big(\mathcal L_N(g_i),\mathcal L_N(g_j)\big)
 =
 \operatorname{Cov}\big(\mathcal L_N(\widetilde g_i),\mathcal L_N(\widetilde g_j)\big)+o(1).
\end{equation}
Both estimates hold uniformly along the path of entry laws in
Lemma~\ref{col:path}.
\end{lemma}

\begin{proof}
{We first control the number of eigenvalues in the entire disk.}
Choose a smooth function $q$ which equals one on $B$, vanishes outside
$B(z_*,2C_1r_d)$, takes values in $[0,1]$ and satisfies
$\|D^kq\|_\infty\le C_k r_d^{-k}$ for $k=1,2$. Then $M\le\mathcal L_N(q)$,
$\|q\|_1\lesssim r_d^2$ and $\|\Delta q\|_1\lesssim1$. By \eqref{eq:mean},
\[
  \mathbf E\mathcal L_N(q)\lesssim_\xi N^\xi(Nr_d^2+N^{-1})
       \lesssim_\xi N^{2d_*+\xi}.
\]
To estimate the centered statistic we write
\[
  \mathcal L_N(q)^\circ=I_q(U_0-U_1)^\circ+I_q(U_1)^\circ .
\]
By \eqref{eq:center} and Minkowski's inequality the first term has
$L^p$ norm at most $C_{p,\xi}N^\xi\|\Delta q\|_1$. For the second,
\eqref{eq:lap-pot} at $\eta=1$ gives $0\le\Delta U_1\le 2N$, since
$b_l\le1$ there and the two systems of singular vectors are orthonormal
bases. Hence
\[
  0\le I_q(U_1)=\frac{1}{2\pi}\int_{\mathbf C}q(z)\Delta U_1(z)\,\mathrm{d}^2z
     \lesssim Nr_d^2=N^{2d_*}.
\]
{Since $M\le\mathcal L_N(q)$, adding the bounds for the mean and
the centered statistic proves \eqref{local:disk-count}.}

{We next restrict attention to the strip where $f$ and $\widetilde f$
may differ. Let $M'$ count the eigenvalues in $B\cap\mathcal T_{4h'}$,
with $\mathcal T_{4h'}$ as in \eqref{eq:envelopes}. Outside this strip
in $B$ we have $f_h^\pm=f_{h'}^\pm=\bm 1_\Omega$ and $p_h=p_{h'}=0$.
Hence for $l=i,j$,}
\begin{equation}\label{local:stat-change}
 |\mathcal L_N(g_l)-\mathcal L_N(\widetilde g_l)|\le 2M',
 \qquad |\mathcal L_N(g_l)|+|\mathcal L_N(\widetilde g_l)|\le 2M .
\end{equation}
To bound $\mathbf E M'$ apply \eqref{eq:mean} to the smooth majorant
\[
 q'(z)\coloneqq q(z)\big(\bm 1_{\mathcal T_{6h'}}*\omega_{h'}\big)(z)
 \ge \bm 1_{B\cap\mathcal T_{4h'}}(z).
\]
Its support has area $\mathcal O(r_d h')$ by \eqref{sm:area} and
$\|\Delta q'\|_\infty\lesssim(h')^{-2}$ by the product rule. Consequently
\begin{equation}\label{local:strip-count}
 \mathbf E M'\lesssim_\xi N^\xi\big(Nr_d h'+N^{-1}r_d/h'\big)
     \lesssim_\xi N^{d_*-\delta_h+\xi}.
\end{equation}
{To estimate the difference of the two covariances, replace one
statistic at a time in the expectation of the product and in the product
of the expectations. By \eqref{local:stat-change} the total error is at
most $4\mathbf E[MM']+4\mathbf E M\,\mathbf E M'$. Since $0\le M'\le M$,
Cauchy--Schwarz and \eqref{local:disk-count}, \eqref{local:strip-count}
give}
\[
 \mathbf E[MM']
 \le (\mathbf E M')^{1/2}\big(\mathbf E[M^2 M']\big)^{1/2}
 \le (\mathbf E M')^{1/2}(\mathbf E M^3)^{1/2}
 \lesssim_\xi N^{(7d_*-\delta_h)/2+2\xi}.
\]
{Moreover, $\mathbf E M\,\mathbf E M'\lesssim_\xi N^{3d_*-\delta_h+2\xi}$.
As $d_*\ll\delta_h$, both bounds are $o(1)$ for $\xi<d_*$. This proves
\eqref{local:width-cov}. The estimates are uniform along the
interpolation by Lemma~\ref{col:path}, since the entry laws satisfy
\eqref{eq:entry} uniformly.}
\end{proof}

\subsection[Effect of the Gaussian component on the covariance]{Effect of the Gaussian component on the covariance}\label{sec:local-gauss}
Recall that $\operatorname{Cov}_s$ denotes covariance for a matrix with
independent entries distributed as $Y_s/\sqrt N$, where
$Y_s=\sqrt{1-s}\,\chi_s+\sqrt s\,g$ is the random variable in
Lemma~\ref{col:path}. In this subsection we choose
\begin{equation}\label{local:time}
 t\coloneqq N^{-2\delta_t},\qquad s_*\coloneqq\frac{t}{1+t}.
\end{equation}
{The time $t$ is much longer than the time $N^{-1/2+\delta_t}$
used for separated shifts in \eqref{flow:scales}. This allows us to
estimate the correlation functions in Section~\ref{sec:nearMO}. We now
show that, with the increased smoothing width $h'$, the first derivative
bound in \eqref{meso:derivatives} suffices to compare the covariances
over the entire interval $[0,s_*]$.}

\begin{lemma}[Comparison after adding Gaussian noise]\label{local:add-gauss}
For $s_*$ from \eqref{local:time}, uniformly in near pairs $i,j$,
\begin{equation}\label{local:gaussian-cov}
 \operatorname{Cov}_0\big(\mathcal L_N(g_i),\mathcal L_N(g_j)\big)
 =
 \operatorname{Cov}_{s_*}\big(\mathcal L_N(g_i),\mathcal L_N(g_j)\big)+o(1).
\end{equation}
\end{lemma}

\begin{proof}
By Lemma~\ref{local:width-lemma} it suffices to prove
\eqref{local:gaussian-cov} for $\widetilde g_i,\widetilde g_j$.
{To apply Lemma~\ref{meso:compare} we first regularize the logarithm.
The lower cutoff $v/N$ has to be small enough to make
$v\|\Delta\widetilde g_l\|_1$ small, but large enough to control the
factor $v^{-4}$ in \eqref{meso:derivatives}. We take}
\[
 v\coloneqq N^{-2\delta_h},\qquad P(z)\coloneqq U_{v/N}(z)-U_1(z).
\]
By \eqref{eq:girko} and \eqref{eq:regimes} we have
\[
 \mathcal L_N(\widetilde g_l)-I_{\widetilde g_l}(P)
       =I_{\widetilde g_l}(U_1)-I_{\widetilde g_l}(\mathcal R_v).
\]
{We estimate the two terms on the right uniformly in $0\le s\le s_*$,
taking expectations and $L^2$ norms under the law at $s$.
The first term, after centering, is bounded in $L^2$ by
$C_\xi N^\xi\|\nabla\widetilde g_l\|_1$ by \eqref{upper:fixed}.
For the second, \eqref{eq:logmoment} gives
$\|\mathcal R_v(z)\|_2\lesssim_\xi N^\xi v$ since $v^2\ge N^{-1}$.
Hence Minkowski's inequality and \eqref{local:derivatives} give}
\begin{align}
 \big\|\big(\mathcal L_N(\widetilde g_l)-I_{\widetilde g_l}(P)\big)^\circ\big\|_2
 &\lesssim_\xi N^\xi
     \big(\|\nabla\widetilde g_l\|_1+v\|\Delta\widetilde g_l\|_1\big)
 \lesssim_\xi N^\xi(r_d+vN^{d_*+\delta_h}).
 \label{local:regularization}
\end{align}
By \eqref{local:disk-count}, $\|\mathcal L_N(\widetilde g_l)\|_2
\lesssim_\xi N^{2d_*+\xi}$. The same bound holds for
$\|I_{\widetilde g_l}(P)^\circ\|_2$ by \eqref{local:regularization}.
It follows by Cauchy--Schwarz that replacing the two statistics by
$I_{\widetilde g_i}(P)$ and $I_{\widetilde g_j}(P)$ changes their covariance
by at most
\[
 C_\xi N^{2\xi}\big(N^{-1/2+3d_*}+N^{-\delta_h+3d_*}\big)=o(1)
\]
for sufficiently small $\xi>0$, uniformly in $s$.

{It remains to compare the covariances of the regularized statistics.
Since $v\ge N^{-\delta_a}$, we may apply \eqref{meso:derivatives} with
$u_1=u_2=v$ and $u_1'=u_2'=N$. This gives}
\[
 \big|\partial_s\operatorname{Cov}_s(P(z_1),P(z_2))\big|
       \lesssim_\xi N^\xi v^{-4}
\]
for all $z_1,z_2\in B$, including $z_1=z_2$. Integrate first in $s$
from $0$ to $s_*$, then against
$(2\pi)^{-2}\Delta\widetilde g_i(z_1)\Delta\widetilde g_j(z_2)\,
 \mathrm{d}^2z_1\,\mathrm{d}^2z_2$. By \eqref{eq:girko} and
\eqref{local:derivatives} this gives
\[
 \big|\operatorname{Cov}_{s_*}(I_{\widetilde g_i}(P),I_{\widetilde g_j}(P))
       -\operatorname{Cov}_0(I_{\widetilde g_i}(P),I_{\widetilde g_j}(P))\big|
 \lesssim_\xi N^\xi t v^{-4}
      \|\Delta\widetilde g_i\|_1\|\Delta\widetilde g_j\|_1
 \lesssim_\xi N^{-10\delta_h+2d_*+\xi}=o(1).
\]
{In the last step we used $s_*\le t=N^{-20\delta_h}$ and
$v^{-4}=N^{8\delta_h}$. The bound $|P(z)|\le N\log(N/v)$ justifies
interchanging the spatial integrals and the expectations. Combining
this comparison with \eqref{local:regularization} at $s=0,s_*$ and
then applying \eqref{local:width-cov} gives \eqref{local:gaussian-cov}.}
\end{proof}

\subsection[Correlation functions in the bulk]{Correlation functions in the bulk}\label{sec:local-density}
By the choice of $s_*$ in \eqref{local:time}, the matrix at the end of
the comparison in \eqref{local:gaussian-cov} has the same distribution as
\begin{equation}\label{local:matrix}
 Y\coloneqq\frac{A+\sqrt t\,G}{\sqrt{1+t}},
\end{equation}
where the entries of $A$ are independent copies of $\chi_{s_*}/\sqrt N$
and $G$ is an independent complex Ginibre matrix with entry variance $1/N$.
{To compare the covariances for $Y$ and $G$, we first condition on
$A$. The expectation of a single linear statistic is determined by the
one-point function. In the product of two statistics the terms with
equal indices involve the same function, while the terms with distinct
indices involve the two-point function.}

More precisely, for $k=1,2$ let $\rho_{Y|A}^{(k)}$ be the density
with respect to planar Lebesgue measure in each coordinate given by
\begin{equation}\label{local:factorial}
 \mathbf E\left[\left.
   \sum_{l_1,\ldots,l_k}^{*}
   q(\sigma_{l_1}(Y),\ldots,\sigma_{l_k}(Y))\,\right|\, A\right]
 =
 \int_{\mathbf C^k}q(w_1,\ldots,w_k)\rho_{Y|A}^{(k)}(w_1,\ldots,w_k)
       \prod_{a=1}^k\mathrm{d}^2w_a
\end{equation}
for bounded measurable $q$ of compact support. Here $\sigma_l(Y)$ are
the eigenvalues of $Y$ and the star denotes summation over ordered
tuples of distinct indices in $\{1,\ldots,N\}$. We use the continuous
versions of these densities, given by the partial Schur decomposition
in Section~\ref{sec:nearMO}.

{Under suitable assumptions on the initial matrix, convergence of
the rescaled correlation functions on fixed compact sets was proved
in \cite[Theorem~2.1]{MO}. Here the disk $B$ has area of order
$Nr_d^2=N^{2d_*}$ in the rescaled coordinates. Thus the error in the
two-point function has to remain small after integration over a set
of volume of order $N^{4d_*}$. In Section~\ref{sec:nearMO} we prove
the following estimate, which suffices since $d_*\ll\delta_h$.}

\begin{lemma}[{Conditional correlation functions in the bulk}]\label{lem:nearMO}
Let $A$ be an $N\times N$ matrix with independent entries distributed as
$\chi/\sqrt N$, where $\chi$ satisfies \eqref{eq:entry}. Let $G$ be an
independent complex Ginibre matrix with entry variance $1/N$. Recall $d_*$ from \eqref{eq:scales}. For fixed
$C_0\ge1$ put
\[
 t=N^{-2\delta_t},\qquad R=C_0 N^{2d_*},\qquad
 Y=(A+\sqrt t\,G)/\sqrt{1+t}.
\]
Fix a compact subset $K$ of $\mathbf D$. With very high probability in
$A$, uniformly for $z\in K$ and $|u_1|,|u_2|\le R$, we have
\begin{align}
 N^{-1}\rho_{Y|A}^{(1)}(z+u_1/\sqrt N)
 &=\pi^{-1}+\mathcal O(N^{-6\delta_h}),\label{eq:nearMOone}\\
 N^{-2}\rho_{Y|A}^{(2)}(z+u_1/\sqrt N,z+u_2/\sqrt N)
 &=\pi^{-2}\big(1-e^{-|u_1-u_2|^2}\big)+\mathcal O(N^{-6\delta_h}).
 \label{eq:nearMOtwo}
\end{align}
The errors are absolute, also when $u_1=u_2$. The constants may depend
on $K,C_0$ and the bounds in \eqref{eq:entry}.
\end{lemma}

{For the complex Ginibre ensemble we can compute the same two
correlation functions explicitly. We also use the resulting kernel
formula to prove the variance bound needed in \eqref{eq:ginpatch}.}

\begin{lemma}[Ginibre statistics in the bulk]\label{local:ginibre}
Let $\rho_{\mathrm{Gin}}^{(k)}$ be the correlation functions of $G$
defined as in \eqref{local:factorial}, without conditioning. They satisfy
\eqref{eq:nearMOone} and \eqref{eq:nearMOtwo} with errors
$\mathcal O(e^{-cN})$ for some $c>0$ depending on $K$.
For every real $q\in C_c^1(\mathbf C)$ supported in $K$,
\begin{equation}\label{local:gin-bound}
 \operatorname{Var}_{\mathrm{Gin}}\big[\mathcal L_N(q)\big]
 \lesssim_K \sqrt N\,\|q\|_\infty\|\nabla q\|_1
             +e^{-cN}\|q\|_\infty^2 .
\end{equation}
\end{lemma}

\begin{proof}
With respect to planar Lebesgue measure the complex Ginibre kernel is
\begin{equation}\label{local:gin-kernel}
 K_N(x,y)=\frac{N}{\pi}e^{-N(|x|^2+|y|^2)/2}
        \sum_{l=0}^{N-1}\frac{(Nx\bar y)^l}{l!}.
\end{equation}
{We briefly recall the derivation of the correlation functions.} By the
complex Schur decomposition the joint eigenvalue density is proportional
to $e^{-N\sum_l|x_l|^2}\prod_{a<b}|x_a-x_b|^2$. Expanding the Vandermonde
determinant and using
\[
 \int_{\mathbf C} x^a\bar x^b e^{-N|x|^2}\,\mathrm{d}^2x
       =\bm 1_{a=b}\,\frac{\pi a!}{N^{a+1}}
\]
gives the joint density $(N!)^{-1}\det(K_N(x_a,x_b))_{a,b=1}^N$.
Indeed $K_N$ is the kernel of the orthogonal projection onto the span
of $x^l e^{-N|x|^2/2}$, $0\le l<N$. {In particular,}
\[
 \int_{\mathbf C}K_N(x,y)K_N(y,w)\,\mathrm{d}^2y=K_N(x,w),
 \qquad
 \int_{\mathbf C}K_N(y,y)\,\mathrm{d}^2y=N .
\]
Integrating the last variable in $\det(K_N(x_a,x_b))_{a,b=1}^k$ thus
gives $(N-k+1)\det(K_N(x_a,x_b))_{a,b=1}^{k-1}$. Indeed, in the
permutation expansion the terms fixing $k$ give a factor $N$.
In all other terms the first identity removes $k$ from its cycle,
changing the sign. For each permutation of the remaining indices there
are $k-1$ ways to insert $k$ into a cycle. Iterating and recalling the
normalization in \eqref{local:factorial}, we obtain
\oldtext
\begin{equation}\label{local:gin-densities}
 \rho_{\mathrm{Gin}}^{(1)}(x)=K_N(x,x),\qquad
 \rho_{\mathrm{Gin}}^{(2)}(x,y)=K_N(x,x)K_N(y,y)-|K_N(x,y)|^2 .
\end{equation}

Choose $r_0<r_1<1$ with $K\subset r_0\mathbf D$. For $|x|,|y|\le r_1$,
extending the sum in \eqref{local:gin-kernel} to infinity gives
\begin{equation}\label{local:gin-exp}
 |K_N(x,y)|=\frac{N}{\pi}e^{-N|x-y|^2/2}+\mathcal O(Ne^{-cN}).
\end{equation}
In fact, by $2|xy|\le |x|^2+|y|^2$, the omitted terms in absolute
value are bounded by $N/\pi$ times the probability that a Poisson random
variable of mean $N|xy|\le Nr_1^2$ is at least $N$. The exponential
Markov inequality bounds this probability by
$\exp\{N[r_1^2(e^s-1)-s]\}$, which decays exponentially for small
fixed $s>0$. For $z\in K$ and $|u_l|\le R$,
$|z+u_l/\sqrt N|\le r_1$ for large $N$. The first assertion now follows
from \eqref{local:gin-densities} and \eqref{local:gin-exp}.

{To compute the variance, we subtract the square of the mean from
the second moment. By \eqref{local:gin-densities} this cancels the term
containing $K_N(x,x)K_N(y,y)$. Using the projection identity
$\int_{\mathbf C}|K_N(x,y)|^2\,\mathrm{d}^2y=K_N(x,x)$ in the remaining
one-point integral and symmetrizing in $x,y$, we get}
\begin{equation}\label{local:gin-projection}
 \operatorname{Var}_{\mathrm{Gin}}\big[\mathcal L_N(q)\big]
 =\frac12\iint_{\mathbf C^2}|q(x)-q(y)|^2|K_N(x,y)|^2\,
                   \mathrm{d}^2x\,\mathrm{d}^2y .
\end{equation}
{Since $q$ is supported in $r_0\mathbf D$, the integrand vanishes
unless $|x|\le r_0$ or $|y|\le r_0$. By symmetry it therefore suffices
to control the part outside the range of \eqref{local:gin-exp} for
$|x|\le r_0$ and $|y|>r_1$.}
For $|x|\le r_0$, the integral of $(N/\pi)^2e^{-N|x-y|^2}$ over
$|y|\le r_1$ equals $N/\pi+\mathcal O(Ne^{-N(r_1-r_0)^2})$.
Subtracting the integral of $|K_N(x,y)|^2$ over this disk from
$K_N(x,x)$ and using \eqref{local:gin-exp}, we get
\[
 \sup_{|x|\le r_0}\int_{|y|>r_1}|K_N(x,y)|^2\,\mathrm{d}^2y
 \lesssim e^{-c'N}
\]
for some $c'>0$. Thus in \eqref{local:gin-projection} we may use the
Gaussian approximation \eqref{local:gin-exp} inside the disk and bound
the contribution from its complement by $C e^{-c'N}\|q\|_\infty^2$,
decreasing $c'$ if necessary. {To estimate the remaining integral,
we bound one factor $|q(x+u)-q(x)|$ by $2\|q\|_\infty$ and integrate
the derivative along the segment from $x$ to $x+u$ in the other.
This gives}
\[
 \int_{\mathbf C}|q(x+u)-q(x)|^2\,\mathrm{d}^2x
 \le 2\|q\|_\infty |u|\int_0^1\int_{\mathbf C}
                |\nabla q(x+su)|\,\mathrm{d}^2x\,\mathrm{d}s
 =2\|q\|_\infty |u|\|\nabla q\|_1 .
\]
Taking $u=y-x$ and using $N^2\int_{\mathbf C}|u|e^{-N|u|^2}\,
\mathrm{d}^2u\lesssim\sqrt N$ proves \eqref{local:gin-bound}.
\end{proof}

\begin{remark}[The constant in \eqref{eq:ginibre-variance}]\label{local:constant}
\normalfont
We can also read off the constant in \cite[Theorem~2.11]{LMO} from
\eqref{local:gin-projection}. For $q=\bm 1_\Omega$ set
$J(u)\coloneqq\int_{\mathbf C}|q(x+u)-q(x)|^2\,\mathrm{d}^2x$.
{Thus $J(u)$ is the area of the symmetric difference of $\Omega$ and $\Omega-u$.}
The projection identity and the Gaussian approximation above hold for this
$q$ as well, since neither uses derivatives of $q$. Taking $y=x+w/\sqrt N$ gives
\begin{equation}\label{local:sharp-Gin}
 \frac{\operatorname{Var}_{\mathrm{Gin}}[\mathcal N_\Omega]}{\sqrt N}
 =\frac{1}{2\pi^2}\int_{\mathbf C}e^{-|w|^2}\sqrt N\,J(w/\sqrt N)\,\mathrm{d}^2w
    +\mathcal O(e^{-cN}).
\end{equation}
Let $n_z$ denote the outward unit normal at $z\in\partial\Omega$ and
$\mathrm{d}s$ arclength. For small $u$, only points $x=z+r n_z$ with
$|r|\le |u|$ can change membership in $\Omega$ under translation by $u$.
The signed distance $d$ to the boundary, positive outside $\Omega$, is
$C^2$ in a neighborhood of the boundary. In these coordinates
\[
 d(x)=r,\qquad d(x+u)=r+u\cdot n_z+\mathcal O(|u|^2),\qquad
 \mathrm{d}^2x=(1+\mathcal O(|r|))\,\mathrm{d}r\,\mathrm{d}s(z).
\]
{For fixed $z$, the signs of $r$ and $r+u\cdot n_z$ differ on
an interval of length $|u\cdot n_z|$. Replacing $r+u\cdot n_z$
by $d(x+u)$ can affect its sign only if $|r+u\cdot n_z|\le C|u|^2$.
Integrating first in $r$ and then along $\partial\Omega$ we obtain}
\[
 J(u)=\int_{\partial\Omega}|u\cdot n_z|\,\mathrm{d}s(z)+\mathcal O(|u|^2).
\]
Increasing the constant extends this estimate to all $u$, since $J(u)\le2|\Omega|$.
Substituting in \eqref{local:sharp-Gin} and using rotation invariance gives
\[
 \lim_{N\to\infty}\frac{\operatorname{Var}_{\mathrm{Gin}}[\mathcal N_\Omega]}{\sqrt N}
 =\frac{|\partial\Omega|}{2\pi^2}\int_{\mathbf R^2}e^{-|w|^2}|w_1|\,\mathrm{d}^2w
 =\frac{|\partial\Omega|}{2\pi^{3/2}} .
\]
{More precisely, the error in $\sqrt N\,J(w/\sqrt N)$ is bounded
by $C_\Omega |w|^2/\sqrt N$. Integrating against the Gaussian weight in
\eqref{local:sharp-Gin} thus gives an error of size $\mathcal O_\Omega(1)$
in the unscaled variance, as used in Section~\ref{sec:mainproof}.}
\end{remark}

\subsection[Comparison of the first and second moments]{Comparison of the first and second moments}
\begin{proof}[Proof of Proposition~\ref{prop:local}]
The variance bound \eqref{eq:ginpatch} follows from \eqref{local:gin-bound}
with $q=g_i$, since $\|g_i\|_\infty\le1$ and
$\|\nabla g_i\|_1\lesssim r_d$ by \eqref{eq:patch}.

By Lemma~\ref{local:add-gauss}, to prove \eqref{eq:local} it remains
to compare the statistics of $Y$ from \eqref{local:matrix} with those
of $G$. The entries of $A$ in \eqref{local:matrix} satisfy the hypotheses
of Lemma~\ref{lem:nearMO} by Lemma~\ref{col:path}. Choose a fixed compact
bulk set $K$ containing all the centers $z_*$ and supports under
consideration. For $w\in B$, the rescaled coordinate
$u=\sqrt N(w-z_*)$ satisfies $|u|\le C_1N^{d_*}\le R$.
Thus Lemmas~\ref{lem:nearMO} and~\ref{local:ginibre} give, with very high
probability in $A$,
\begin{equation}\label{local:density-difference}
 \sup_{w_1,\ldots,w_k\in B}
 \big|\rho_{Y|A}^{(k)}(w_1,\ldots,w_k)-
          \rho_{\mathrm{Gin}}^{(k)}(w_1,\ldots,w_k)\big|
 \lesssim N^{k-6\delta_h},\qquad k=1,2 .
\end{equation}

{We first compare the conditional moments given $A$ with the
corresponding Ginibre moments, and only subtract the product of the
means after averaging over $A$. This accounts for the dependence of
both conditional means on the same matrix $A$. Write $\mathcal L_N^Y(q)$
for the statistic of $Y$. Separating equal and distinct indices in
the product and using \eqref{local:factorial}, we obtain}
\[
 \mathbf E\big[\mathcal L_N^Y(g_i)\mathcal L_N^Y(g_j)\mid A\big]
 =\int_B g_i(x)g_j(x)\rho_{Y|A}^{(1)}(x)\,\mathrm{d}^2x
 +\iint_{B^2}g_i(x)g_j(y)\rho_{Y|A}^{(2)}(x,y)
              \,\mathrm{d}^2x\,\mathrm{d}^2y .
\]
The analogous identity for $G$ holds with the Ginibre densities.
Since $|B|\lesssim r_d^2$ and $Nr_d^2=N^{2d_*}$, on the event in
\eqref{local:density-difference} the two second moments differ by at most
\[
 C N^{-6\delta_h}(Nr_d^2+N^2r_d^4)\lesssim N^{-6\delta_h+4d_*}.
\]
By the same argument with $k=1$ the individual first moments differ by
at most $C N^{-6\delta_h+2d_*}$. {On the exceptional event
we use $|\mathcal L_N^Y(g_l)|\le N$ and the analogous bound for $G$.
Since this event has probability $\mathcal O_L(N^{-L})$ for every
fixed $L>0$, its contribution to either moment is at most
$\mathcal O_L(N^{2-L})$. The bounds on the differences of the moments
therefore hold after taking the expectation over $A$.}

{Each Ginibre mean is $\mathcal O(N^{2d_*})$, since
$K_N(x,x)\le N/\pi$ by \eqref{local:gin-kernel} and $N|B|\lesssim N^{2d_*}$.
The same bound now holds for $Y$. Hence the products of the means
differ by at most $CN^{-6\delta_h+4d_*}$, as do the second moments.
Subtracting, we conclude that the two covariances differ by
$\mathcal O(N^{-6\delta_h+4d_*})=o(1)$ uniformly in the near pair.
Together with \eqref{local:gaussian-cov} this proves \eqref{eq:local}.}
\end{proof}

\oldtext
\section[Bulk correlation functions after a Gaussian perturbation]{Bulk correlation functions after a Gaussian perturbation}\label{sec:nearMO}

In this section we prove Lemma~\ref{lem:nearMO}. {Recall that
in Proposition~\ref{prop:local} we integrate the first two correlation
functions over disks of radius of order $r_d$. Since $r_d\sqrt N=N^{d_*}$,
we need estimates uniform in the distance between the two points, from
zero up to a growing multiple of the typical eigenvalue spacing.}

{We condition on $A$ and use the partial Schur decomposition
of $A+\sqrt t G$. This gives one integral over the unit sphere for
each prescribed eigenvalue and an expectation of a product of
characteristic polynomials of the remaining matrix. We compute the
sphere integrals by conditioning suitable Gaussian vectors on their
lengths. The expectation of the characteristic polynomials reduces to
an integral over matrices of size $k$, where $k=1,2$ is the number of
prescribed eigenvalues. For $k=2$ this integral determines the dependence
of the two-point function on the distance between the points.}

We recall the notation
\[
 t=N^{-2\delta_t},\qquad R=C_0 N^{2d_*},\qquad
 Y=\frac{A+\sqrt t G}{\sqrt{1+t}},
\]
where $G$ is a complex Ginibre matrix independent of $A$.
We first compute the conditional correlation functions of $A+\sqrt t G$, given $A$,
at the points
\begin{equation}\label{near:points}
 w_j\coloneqq z+\frac{u_j}{\sqrt N},\qquad |u_j|\le R,\qquad
 j=1,\ldots,k,\qquad k\in\{1,2\}.
\end{equation}
The shift $z$ belongs to a fixed compact subset of $\mathbf D$. We will return to
the normalization of $Y$ at the end of the proof.

We adapt the proof of \cite[Theorem~2.1]{MO} to obtain an error estimate
uniform in \eqref{near:points}. The equation numbers in our references
to~\cite{MO} refer to \texttt{arXiv:2310.11429v5}.
{We explain the main modification needed to allow $R$ to grow with $N$.
At each step of the Schur decomposition a regularized determinant at
$w_j$ appears in the denominator of \eqref{eq:nearMOschur}. We extract
a regularized determinant at the same $w_j$ from the matrix integral,
see \eqref{near:factor}. When we expand the logarithms of the determinants
around $z$, individual linear terms can be of order $\sqrt N R$.
They cancel exactly when all the singular values of the integration
variable equal $\eta$, defined in \eqref{near:saddle}. In the region
contributing to the integral, their difference is bounded by
$C\sqrt t R\log N=o(1)$, see \eqref{near:linear}. For $k=2$, the
quadratic terms give the factor}
\[
 \exp\big(-\alpha |u_1-u_2|^2|U_{12}|^2\big),
\]
{where $\alpha=1+\mathcal O(t)$ and $U$ is Haar distributed on
$\mathrm U(2)$. This factor is bounded by one uniformly in $u_1,u_2$.}

\subsection[Choice of the regularization parameter]{Choice of the regularization parameter}

For $\zeta\in\mathbf C$ and $\eta>0$ set
\begin{equation}\label{near:inverse}
 A_\zeta\coloneqq A-\zeta I,\qquad
 T_\zeta(\eta)\coloneqq(A_\zeta^* A_\zeta+\eta^2 I)^{-1},\qquad
 \widetilde T_\zeta(\eta)\coloneqq(A_\zeta A_\zeta^*+\eta^2 I)^{-1}.
\end{equation}
We use the notation $\langle B\rangle_N\coloneqq N^{-1}\operatorname{Tr}B$
also when $B$ has dimension smaller than $N$.
Following \cite[(5.10)]{MO}, we choose $\eta$ as the solution of
\begin{equation}\label{near:saddle}
 \langle T_z(\eta)\rangle_N=\frac1t .
\end{equation}
To see the role of this choice, consider the function
\[
 x\longmapsto -\frac{x}{t}+\frac1N\log\det(A_z^* A_z+xI),\qquad x>0.
\]
It is strictly concave and by \eqref{near:saddle} its maximum is at
$x=\eta^2$. The second derivative there is $-\langle T_z(\eta)^2\rangle_N$.
{In the integral over complex $k\times k$ matrices in \eqref{near:dual-integral} this function
is multiplied by $N$ in the exponent. Thus we expect the squared
singular values of the integration variable to concentrate around
$\eta^2$ on the scale $(N\langle T_z(\eta)^2\rangle_N)^{-1/2}$.
We verify this in Lemma~\ref{near:restrict}. The same choice of $\eta$
ensures that the Gaussian vectors used to compute the sphere integrals
have expected squared norm close to one. We first estimate $\eta$ and
the traces needed in both calculations.}

\begin{lemma}[Estimates at the maximum]\label{near:law}
With very high probability, uniformly in $z$ in a fixed compact subset of
$\mathbf D$, \eqref{near:saddle} has a unique positive solution $\eta=\eta(z,t)$.
With $T\coloneqq T_z(\eta)$ and $\widetilde T\coloneqq\widetilde T_z(\eta)$,
we have on the same event
\begin{equation}\label{eq:nearMOdata}
 \begin{aligned}
 &\eta\sim t,\qquad \gamma\coloneqq\langle T^2\rangle_N\sim t^{-3},
 \qquad \alpha\coloneqq\eta^2\langle T\widetilde T\rangle_N=1+\mathcal O(t),\\
 &\big|\eta\langle T^2 A_z^*\rangle_N\big|\lesssim 1,\qquad \|A\|\lesssim 1 .
 \end{aligned}
\end{equation}
\end{lemma}

\begin{proof}
The operator norm bound follows from \cite[Theorem~2.10]{BEKYY}.
To prove the other estimates we first take $\eta$ deterministic.
The resolvent of the Hermitization of $A-z$ at $\mathrm i\eta$ is
\begin{equation}\label{near:herm}
 \mathcal G_z(\eta)\coloneqq
 \begin{pmatrix}-\mathrm i\eta I&A_z\\A_z^*&-\mathrm i\eta I\end{pmatrix}^{-1}
 =\begin{pmatrix}
  \mathrm i\eta\widetilde T_z(\eta)&A_z T_z(\eta)\\
  T_z(\eta)A_z^*&\mathrm i\eta T_z(\eta)
 \end{pmatrix}.
\end{equation}
Let $b=b(z,\eta)>0$ be the solution of
\[
 1=b^2+\eta b+|z|^2\frac{b}{b+\eta},\qquad
 u=u(z,\eta)\coloneqq\frac{b}{b+\eta}.
\]
Applying the averaged local law \cite[Proposition~4.1, (4.1)]{CEK}
to the traces of the two lower blocks of \eqref{near:herm}, we get
\begin{equation}\label{near:single}
 \eta\langle T_z(\eta)\rangle_N=b+\mathcal O(N^{-9/10}),\qquad
 \langle T_z(\eta)A_z^*\rangle_N=-\bar z u+\mathcal O(N^{-9/10})
\end{equation}
with very high probability, see also \cite[(8.1)--(8.4)]{MO}.
The estimates hold uniformly for $ct/2\le\eta\le 2Ct$ and $z$ in a
{slightly enlarged compact set, for any fixed $0<c<C$. Indeed, at
each point the error is $\mathcal O_\prec(1/(N\eta))$, with
$(N\eta)^{-1}\lesssim N^{-1+2\delta_t}$. Since $\delta_t$ is sufficiently
small, a union bound over a grid of mesh $N^{-3}$ gives the stated
error on the grid. The bound $C\eta^{-2}$ on the first derivatives
of $\mathcal G_z(\eta)$ in $\eta,\Re z,\Im z$ then suffices to pass
to all points.}
The derivatives of $b$ and $u$ of every fixed order are bounded down to
$\eta=0$ by the implicit function theorem, since $b(z,0)=\sqrt{1-|z|^2}$.
In particular $u=1+\mathcal O(\eta)$ and $\partial_{\bar z}u=\mathcal O(\eta)$.
For $c$ small and $C$ large, \eqref{near:single} gives
\[
 \langle T_z(ct)\rangle_N>1/t>\langle T_z(Ct)\rangle_N .
\]
This proves existence and uniqueness in \eqref{near:saddle} by strict
monotonicity.

{To estimate $\alpha$ and $\gamma$ we also need the first derivatives
of the traces in \eqref{near:single}. We first differentiate with
$z$ and $\eta$ independent. For $ct\le\eta\le Ct$, let $e$ denote either
error in \eqref{near:single}, and let $q$ denote $\Re z,\Im z$ or $\eta$.
Since $\|\partial_q^2\mathcal G_z(\eta)\|\lesssim t^{-3}$, a finite
difference of step $r=N^{-2/5}$ gives}
\[
 |\partial_q e(q)|\le \frac{|e(q+r)-e(q)|}{r}+Crt^{-3}
 \lesssim N^{-3/10}.
\]
{Writing $T=T_z(\eta)$ and $\widetilde T=\widetilde T_z(\eta)$,
we use $A_z T A_z^*=I-\eta^2\widetilde T$ to obtain}
we find
\begin{align*}
 \partial_{\bar z}\langle T A_z^*\rangle_N
 &=\langle T A_z T A_z^*\rangle_N-\langle T\rangle_N
 =-\eta^2\langle T\widetilde T\rangle_N,\\
 \partial_z\big(\eta\langle T\rangle_N\big)
 &=\eta\langle T^2 A_z^*\rangle_N,\qquad
 \partial_\eta\big(\eta\langle T\rangle_N\big)
 =\langle T\rangle_N-2\eta^2\langle T^2\rangle_N .
\end{align*}
{We now set $\eta=\eta(z,t)$. In the first identity
$\partial_{\bar z}(-\bar z u)=-1+\mathcal O(t)$, which yields
$\alpha=1+\mathcal O(t)$. The other two left-hand sides are bounded
since the derivatives of $b$ are bounded. Hence
$|\eta\langle T^2 A_z^*\rangle_N|\lesssim 1$ and, by \eqref{near:saddle},
$2\eta^2\gamma=1/t+\mathcal O(1)$.}
\end{proof}

For the rest of the section we fix $A$ on the event in
Lemma~\ref{near:law}. All estimates will be uniform on this event.
We keep $\eta$ fixed at the solution of \eqref{near:saddle}, also when
we change the shift or compress $A$ to a subspace.

\subsection{The partial Schur decomposition}

{We use the partial Schur decomposition of \cite[(5.2)--(5.5)]{MO}
to prescribe the eigenvalues $w_1,\ldots,w_k$ successively. At each
step we integrate over the direction of an eigenvector and compress
the matrix to its orthogonal complement. More precisely, starting
from $A^{(0)}=A$, at step $j$ we choose}
a unit vector $\mathbf v_j\in\mathbf C^{m_j}$, where $m_j=N-j+1$, and take
$A^{(j)}$ to be the compression of $A^{(j-1)}$ to $\mathbf v_j^\perp$,
in an orthonormal basis of this subspace.
For $j=0,\ldots,k$ let $A_\zeta^{(j)}\coloneqq A^{(j)}-\zeta I$,
and define $T_\zeta^{(j)},\widetilde T_\zeta^{(j)}$ as in
\eqref{near:inverse} with $A$ replaced by $A^{(j)}$. We omit the argument
$\eta$ and write
\begin{equation}\label{near:det}
 D_j(\zeta)\coloneqq\det\big((A_\zeta^{(j)})^*A_\zeta^{(j)}+\eta^2 I\big),
 \qquad J_j\coloneqq\frac{D_j(z)}{D_{j-1}(z)}\quad (1\le j\le k).
\end{equation}

{We will use the estimates of Lemma~\ref{near:law} with $A$ replaced
by $A^{(j)}$ and the shift $z$ replaced by one of the $w_i$. We first
bound the errors due to these two changes uniformly in the choice of
the vectors. For $0\le j\le k$ and $|\zeta-z|\le R/\sqrt N$, we have}
\begin{align}
 \left|\langle T_\zeta^{(j)}\rangle_N-1/t\right|
 &\lesssim\frac{R}{\sqrt N\,t}+\frac{1+R^2}{Nt^4},
 \label{eq:nearMOmean}\\
 \left|\langle (T_\zeta^{(j)})^2\rangle_N-\gamma\right|
 &\lesssim\frac{R}{\sqrt N\,t^6}+\frac1{Nt^4}.
 \label{eq:nearMOvar}
\end{align}
Indeed, for the uncompressed matrix we Taylor expand $\langle T_\zeta\rangle_N$
at $\zeta=z$. In the proof of Lemma~\ref{near:law} we saw that its gradient
at $z$ is $\mathcal O(1/t)$ and its second derivatives are
$\mathcal O(t^{-4})$ by \eqref{near:herm}. This gives \eqref{eq:nearMOmean}
for $j=0$. For \eqref{eq:nearMOvar} use the resolvent identity and
$\|A\|\lesssim 1$ to get
$\|T_\zeta-T\|\lesssim R/(\sqrt N\,t^4)$ and hence
$\|T_\zeta^2-T^2\|\lesssim R/(\sqrt N\,t^6)$. The same norm bounds
hold for $\widetilde T_\zeta$ and for any of the
compressions.

At fixed $\zeta$, extending $A_\zeta^{(j)}$ by zero on the orthogonal
complement gives $P A_\zeta P$ for an orthogonal projection $P$ of
corank $j$. Since $\operatorname{rank}(P A_\zeta P-A_\zeta)\le 2j$,
the resolvent identity implies that the compression changes
$T_\zeta$ by a matrix of bounded rank and norm $\mathcal O(t^{-2})$.
Here we include the removal of the complementary block $\eta^{-2}(I-P)$.
The same applies to $\widetilde T_\zeta$. Thus the changes in the two
normalized traces in \eqref{eq:nearMOmean} and \eqref{eq:nearMOvar}
are at most $C/(Nt^2)$ and $C/(Nt^4)$, respectively.

{We next describe the integrals in the Schur decomposition.
In a basis with first vector $\mathbf v_j$ the first column of the
perturbed matrix at step $j$ has to equal $w_j$ times the first coordinate
vector. We use the Gaussian density of this column to define, for
fixed $\mathbf v_1,\ldots,\mathbf v_{j-1}$, the probability measure
$\nu_j$ on the unit sphere of $\mathbf C^{m_j}$ given by}
\begin{equation}\label{near:nu}
 \mathrm d\nu_j(\mathbf v)
 =\frac{1}{K_j}\exp\left(-\frac Nt\|A_{w_j}^{(j-1)}\mathbf v\|^2\right)
 \mathrm dS(\mathbf v),
\end{equation}
where $\mathrm dS$ is surface area and $K_j$ is the normalizing constant.
Write $\mathbf E_\nu$ for expectation over the successive choices
$\mathbf v_1,\ldots,\mathbf v_k$. Let $\mathbf g_j$ be a centered circular
complex Gaussian vector with covariance $(t/N)T_{w_j}^{(j-1)}$, and $p_j$
the density of $\|\mathbf g_j\|^2$, conditionally on the preceding choices.
Finally, with $G^{(k)}$ an independent $(N-k)\times(N-k)$ complex Gaussian
matrix with i.i.d.\ circular entries of variance $1/N$, put
\begin{equation}\label{near:char}
 \mathcal F_k(\boldsymbol w)\coloneqq\mathbf E_{G^{(k)}}
 \prod_{j=1}^k\left|\det(A^{(k)}+\sqrt t G^{(k)}-w_j)\right|^2,\qquad
 \Delta(\boldsymbol w)\coloneqq\prod_{i<j}(w_i-w_j),
\end{equation}
where $\boldsymbol w=(w_1,\ldots,w_k)$. In particular $\Delta(w_1)=1$.

{The Jacobian of the partial Schur decomposition gives the squared
Vandermonde determinant of the prescribed eigenvalues and the squared
moduli of the characteristic polynomials in \eqref{near:char}. More
precisely, by \cite[(4.19), (5.4)--(5.7)]{MO} we have}
\begin{equation}\label{eq:nearMOschur}
 \rho_{A+\sqrt t G\mid A}^{(k)}(\boldsymbol w)
 =|\Delta(\boldsymbol w)|^2\,\mathbf E_\nu
 \left[\mathcal F_k(\boldsymbol w)\prod_{j=1}^k
 \frac{e^{N\eta^2/t}p_j(1)}{\pi D_{j-1}(w_j)}\right].
\end{equation}
To check the prefactors, at the $j$-th Schur step the Gaussian density
of the first column contributes $(N/(\pi t))^{m_j}$ and the phase of
the unit vector gives a factor $1/(2\pi)$. Thus the factor from this
step in \cite[(4.19)]{MO}, after normalizing as in \eqref{near:nu}, is
$(N/(\pi t))^{m_j}K_j/(2\pi)$. On the other hand, integrating the density
of $\mathbf g_j$ over the unit sphere gives
\[
 p_j(1)=\tfrac12\left(\frac{N}{\pi t}\right)^{m_j}
 D_{j-1}(w_j)e^{-N\eta^2/t}K_j ,
\]
where $1/2$ comes from changing variables from radius to squared radius.
This proves \eqref{eq:nearMOschur}. The formula gives a continuous version
of the density, also at coinciding points, by the original integral over
the spheres and the Gaussian expectation in \eqref{near:char}.

\subsection[Asymptotics of the sphere integrals]{Asymptotics of the sphere integrals}

{We now evaluate the two contributions of the unit vectors to
\eqref{eq:nearMOschur}. The first one is the density $p_j(1)$.
Before compression and at shift $z$ the mean of the squared norm
of the Gaussian vector is $t\langle T\rangle_N=1$. We will see that
changing the shift to $w_j$ and removing $j-1$ directions changes
this mean by $o(1)$ times the standard deviation. A local central
limit estimate then gives $p_j(1)$ and allows us to condition
$\mathbf g_j$ to have norm close to one.}

{The second contribution comes from the determinants. In
Section~\ref{near:dual} we will extract $\prod_{i=1}^k D_k(w_i)$ from
$\mathcal F_k(\boldsymbol w)$. Dividing by the denominators in
\eqref{eq:nearMOschur} and grouping the ratios by the step at which
a direction is removed gives}
\begin{equation}\label{near:product}
 \prod_{i=1}^k\frac{D_k(w_i)}{D_{i-1}(w_i)}
 =\prod_{j=1}^k\prod_{i=1}^j\frac{D_j(w_i)}{D_{j-1}(w_i)} .
\end{equation}
Replacing $w_i$ by $z$ on the right gives $\prod_j J_j^j$. We include
the estimate for this replacement in the following lemma.

\begin{lemma}[The effect of removing one direction]\label{near:sphere}
Uniformly in $\mathbf v_1,\ldots,\mathbf v_{j-1}$, for $1\le j\le k$,
\begin{equation}\label{eq:nearMOsphere}
 p_j(1)=\frac{\sqrt N}{\sqrt{2\pi}\,t\sqrt\gamma}
 \big(1+\mathcal O(N^{-8\delta_h})\big),\qquad
 \mathbf E_{\nu_j} J_j^j=(t^2\gamma\alpha)^j
 \big(1+\mathcal O(N^{-8\delta_h})\big).
\end{equation}
Here $\mathbf E_{\nu_j}$ averages only over $\mathbf v_j$ with the
preceding vectors fixed. Moreover, uniformly also in $\mathbf v_j$,
\begin{equation}\label{near:ratio}
 \frac{D_j(\zeta)}{D_{j-1}(\zeta)}
 =J_j\big(1+\mathcal O(N^{-2/5})\big),\qquad |\zeta-z|\le R/\sqrt N.
\end{equation}
\end{lemma}

\begin{proof}
{We start with the first estimate in \eqref{eq:nearMOsphere}.}
Let $a_1,\ldots,a_{m_j}$ be the eigenvalues of $(t/N)T_{w_j}^{(j-1)}$.
Then $\|\mathbf g_j\|^2$ has the law of $\sum_l a_l E_l$, with $E_l$
independent exponentials of mean one. Its mean $\mu$ and standard
deviation $s$ satisfy
\begin{align*}
 \mu&=t\langle T_{w_j}^{(j-1)}\rangle_N,\qquad
 s^2=\frac{t^2}N\big\langle(T_{w_j}^{(j-1)})^2\big\rangle_N
 =\frac{t^2\gamma}N\big(1+\mathcal O(N^{-2/5})\big),\\
 \frac{|1-\mu|}{s}&\lesssim R\sqrt t+N^{-2/5},\qquad
 b_*\coloneqq\max_l\frac{a_l}{s}\lesssim(Nt)^{-1/2},
\end{align*}
by \eqref{eq:nearMOmean}--\eqref{eq:nearMOvar} and
$\|T_{w_j}^{(j-1)}\|\le\eta^{-2}$. In particular $s\sim(Nt)^{-1/2}$.

{Since we need the density at a single point, we use Fourier inversion.
With $b_l=a_l/s$, the characteristic function of
$(\|\mathbf g_j\|^2-\mu)/s$ is}
\[
 \phi(x)=\prod_l \frac{e^{-\mathrm i x b_l}}{1-\mathrm i x b_l},
 \qquad \sum_l b_l^2=1 .
\]
Put $L\coloneqq\log N$. For $|x|\le L$, Taylor expansion of the logarithm
gives $\log\phi(x)=-x^2/2+\mathcal O(b_*|x|^3)$ since
$\sum_l b_l^3\le b_*$. Concavity of $r\mapsto\log(1+rx^2)$ gives
\[
 \sum_l\log(1+b_l^2 x^2)\ge
 \sum_l\frac{b_l^2}{b_*^2}\log(1+b_*^2 x^2)
 =\frac1{b_*^2}\log(1+b_*^2 x^2).
\]
Thus $|\phi(x)|\le (1+b_*^2 x^2)^{-1/(2b_*^2)}$. Up to $|x|=1/b_*$
this is bounded by $e^{-x^2/4}$. Beyond this point use
$1+b_*^2 x^2\ge 2b_*|x|$ to integrate the tail. We obtain
$\int_{|x|>L}|\phi(x)|\,\mathrm dx\lesssim e^{-cL^2}$. {On $[-L,L]$
the integrated error in replacing $\phi(x)$ by $e^{-x^2/2}$ is at
most $Cb_*L^4$ by the expansion above.} Fourier inversion
therefore gives, uniformly in $y\in\mathbf R$,
\begin{equation}\label{near:density}
 s p_j(\mu+s y)=\frac1{\sqrt{2\pi}}e^{-y^2/2}
             +\mathcal O\left(\frac{L^4}{\sqrt{Nt}}\right).
\end{equation}
Inserting $y=(1-\mu)/s$ proves the first estimate in
\eqref{eq:nearMOsphere}, since $R^2t\lesssim N^{-18\delta_h}$.

{For the second estimate in \eqref{eq:nearMOsphere} we express $J_j$
in terms of three quadratic forms. Write $B=A_z^{(j-1)}$,
$T'=T_z^{(j-1)}$ and $\widetilde T'=\widetilde T_z^{(j-1)}$.}
The complementary minor identity, as in the discussion after
\cite[(5.21)]{MO}, gives
\begin{equation}\label{near:minor}
 J_j=\eta^2(\mathbf v_j^* T'\mathbf v_j)
              (\mathbf v_j^*\widetilde T'\mathbf v_j)
       +|\mathbf v_j^*T' B^*\mathbf v_j|^2 .
\end{equation}
Indeed, after moving $\mathbf v_j$ to the first coordinate in each
block, the Hermitization of $A_z^{(j)}$ is obtained by deleting these
two coordinates from the Hermitization of $B$. The absolute value of
the determinant of the corresponding $2\times2$ submatrix of the
inverse in \eqref{near:herm}, with $A_z$ replaced by $B$, gives
\eqref{near:minor}. In particular $J_j\le\eta^{-2}$.

{The law $\nu_j$ is the conditional law of the direction of
$\mathbf g_j$ at squared norm one. We use this observation to show
that, for $F\in\{T',\widetilde T',T'B^*\}$ and any fixed $D>0$,
with probability at least $1-C_D N^{-D}$ under $\nu_j$,}
\begin{equation}\label{near:forms}
 \mathbf v_j^*F\mathbf v_j
 =t\big\langle T_{w_j}^{(j-1)}F\big\rangle_N+\mathcal O(N^{-1/4}).
\end{equation}
First consider the quadratic form in $\mathbf g_j$ in place of
$\mathbf v_j$. Its expectation is the first term on the right-hand
side of \eqref{near:forms}. Let $\Sigma=(t/N)T_{w_j}^{(j-1)}$. After
diagonalizing the Hermitian real and imaginary parts of
$\Sigma^{1/2}F\Sigma^{1/2}$ separately, each centered part of the
quadratic form has the law of $\sum_l d_l(E_l-1)$, with real coefficients
satisfying
\[
 \max_l |d_l|\le\|\Sigma\|\|F\|\lesssim\frac1{Nt^3},\qquad
 \sum_l d_l^2\lesssim\frac1{Nt^6}.
\]
For $|r|\max_l |d_l|\le1/2$ we have
\[
 \log\mathbf E\exp\left(r\sum_l d_l(E_l-1)\right)
 =\sum_l\big(-rd_l-\log(1-rd_l)\big)\le 2r^2\sum_l d_l^2 .
\]
{For $r=\pm N^{1/2}$ the right-hand side is at most
$Ct^{-6}=o(N^{1/4})$ by \eqref{eq:scales}. Hence the exponential
Markov inequality bounds the probability of a deviation of size
$N^{-1/4}$ for each part by $2e^{-cN^{1/4}}$.}

{To pass to $\nu_j$, we first condition on
$\big|\|\mathbf g_j\|^2-1\big|\le N^{-3}$. By \eqref{near:density}
this event has probability at least $cN^{-3}$, so the conditional
probability of a deviation is still smaller than any inverse power
of $N$. Normalizing $\mathbf g_j$ on this event changes the quadratic
form by at most $CN^{-3}t^{-2}$. At squared radius $y$ the density of}
the direction with respect to surface area is proportional to
$\exp(-Ny\|A_{w_j}^{(j-1)}\mathbf v\|^2/t)$. For $|y-1|\le N^{-3}$,
the ratio of this density to that in \eqref{near:nu} is
$1+\mathcal O(N^{-2}/t)$, uniformly in $\mathbf v$, since
{$\|A_{w_j}^{(j-1)}\|\lesssim 1$. The same comparison holds after
averaging over $y$ in this interval, which proves \eqref{near:forms}.}

The three means in \eqref{near:forms} are
\begin{align*}
 t\big\langle T_{w_j}^{(j-1)} T'\big\rangle_N
 &= t\gamma+\mathcal O(N^{-2/5}),\qquad
 t\big\langle T_{w_j}^{(j-1)}\widetilde T'\big\rangle_N
 =\frac{t\alpha}{\eta^2}+\mathcal O(N^{-2/5}),\\
 t\big\langle T_{w_j}^{(j-1)} T' B^*\big\rangle_N
 &= t\langle T^2 A_z^*\rangle_N+\mathcal O(N^{-2/5})=\mathcal O(1).
\end{align*}
Indeed, by the estimates following \eqref{eq:nearMOvar}, replacing
$T_{w_j}^{(j-1)}$ by $T'$ gives an error of order at most
$R N^{-1/2}t^{-5}$ in each expression, and removing the compression
gives an error of order at most $1/(Nt^3)$. Inserting these estimates
into \eqref{near:minor} gives
\[
 J_j=t^2\gamma\alpha\big(1+\mathcal O(t+N^{-1/4})\big)
\]
on the event in \eqref{near:forms}. Here the last term of
\eqref{near:minor} is bounded while $t^2\gamma\alpha\sim t^{-1}$.
On the exceptional event we use $J_j\le\eta^{-2}$. Raising to the power
$j$ and integrating proves the second estimate of \eqref{eq:nearMOsphere}.

{It remains to justify the replacement of $w_i$ by $z$ in
\eqref{near:product}. We differentiate the logarithm of the ratio
in \eqref{near:ratio} so that the two traces differ only by the
removal of one direction. For fixed $\mathbf v_1,\ldots,\mathbf v_j$
we claim that}
\[
 \left|\nabla_\zeta\log\frac{D_j(\zeta)}{D_{j-1}(\zeta)}\right|
 \lesssim t^{-1}.
\]
To see this, embed the smaller shifted matrix in the larger space with
a zero block on the removed direction. In the absolute value of the
Hermitized determinant this gives an additional factor $\eta^2$,
independent of $\zeta$. Let $\mathcal G_1,\mathcal G_2$ be the two
Hermitized resolvents at $\mathrm i\eta$ and let $V_1,V_2$ be the
corresponding derivatives of the Hermitizations in a real unit direction.
The derivative of the logarithm of the ratio is, up to sign,
\[
 \operatorname{Tr}\big((\mathcal G_1-\mathcal G_2)V_1\big)
       +\operatorname{Tr}\big(\mathcal G_2(V_1-V_2)\big).
\]
Both differences have bounded rank, $\|V_i\|\le1$ and
$\|\mathcal G_i\|\le1/\eta$. Thus the change in the logarithm from
$z$ to $\zeta$ is $\mathcal O(R/(\sqrt N\,t))$. Exponentiation gives
\eqref{near:ratio}.
\end{proof}

\subsection[Products of characteristic polynomials]{Products of characteristic polynomials}\label{near:dual}

We turn to the expectation $\mathcal F_k(\boldsymbol w)$ in \eqref{near:char}.
The Gaussian integral in its definition has $(N-k)^2$ complex variables.
The duality formula in \cite[Lemma~6.1]{MO} expresses the same quantity
as an integral over $k\times k$ complex matrices. Thus in our case only
one or four complex integration variables remain.

Let $W=\operatorname{diag}(w_1,\ldots,w_k)$. For $X\in\mathbf C^{k\times k}$
write
\[
 M(X)=
 \begin{pmatrix}
  -\mathrm i X\otimes I&I_k\otimes A^{(k)}-W\otimes I\\
  I_k\otimes (A^{(k)})^*-\overline W\otimes I&-\mathrm i X^*\otimes I
 \end{pmatrix},
\]
where $I$ in the tensor products denotes the identity of size $N-k$.
We apply the Gaussian integration in the proof of \cite[Lemma~6.1]{MO}
directly to the expectation in \eqref{near:char}. With $\mathrm dX$ denoting
the product of planar Lebesgue measures, we obtain
\begin{equation}\label{near:dual-integral}
 \mathcal F_k(\boldsymbol w)=
 \left(\frac{N}{\pi t}\right)^{k^2}
 \int_{\mathbf C^{k\times k}} e^{-\frac Nt\operatorname{Tr} XX^*}
                  \det\big(\mathrm i M(X)\big)\,\mathrm dX .
\end{equation}
To check the normalization, keep $A^{(k)}$ fixed. The calculation in
\cite[(6.1)--(6.3)]{MO} gives \eqref{near:dual-integral} up to a constant
independent of the shifts. The coefficient of $\prod_{j=1}^k|w_j|^{2(N-k)}$
in \eqref{near:char} is one. In $\det(\mathrm i M(X))$ it is also one,
as is seen by taking the terms containing the shifts in both off-diagonal
blocks. The prefactor in \eqref{near:dual-integral} now follows from
\[
 \int_{\mathbf C^{k\times k}} e^{-\frac Nt\operatorname{Tr}XX^*}\,\mathrm dX
    =\left(\frac{\pi t}{N}\right)^{k^2}.
\]
The identity extends from distinct shifts to all shifts by continuity.

{If all $w_i=z$, then at $XX^*=\eta^2 I_k$ the integrand in
\eqref{near:dual-integral} equals $e^{-kN\eta^2/t}D_k(z)^k$.
For general $w_i$ we normalize the integrand by its value at $X=\eta I_k$,
namely}
\begin{equation}\label{near:factor}
 \mathcal D\coloneqq e^{-kN\eta^2/t}\prod_{i=1}^k D_k(w_i).
\end{equation}
{Since each determinant is evaluated at the corresponding $w_i$,
the ratios in \eqref{near:product} appear when we return to
\eqref{eq:nearMOschur}. We now show that, with this normalization,
only matrices $X$ for which $XX^*$ is close to $\eta^2 I_k$ contribute
to leading order, uniformly in the $w_i$.}

Write $X=P^{1/2}U$ with $P=XX^*$ and $U$ unitary. Let $\mathrm dU$
denote Haar probability measure and $\mathrm dP$ Lebesgue measure in
the real diagonal entries and the complex entries above the diagonal.
In these variables
\begin{equation}\label{near:polar}
 \mathrm dX=c_k\,\mathrm dP\,\mathrm dU,\qquad
 c_1=\pi,\qquad c_2=\pi^3 .
\end{equation}
Indeed, for square complex matrices the Jacobian is constant, see
the polar decomposition in the proof of \cite[Lemma~3.4]{MO}.
To compute the constant we integrate $e^{-\operatorname{Tr}XX^*}$.
For $k=2$ the integral over $X$ is $\pi^4$, while the integral of
$e^{-\operatorname{Tr}P}$ over $P>0$ is
$\int_0^\infty\int_0^\infty e^{-x-y}\pi xy\,\mathrm dx\,\mathrm dy=\pi$,
since the allowed values of $P_{12}$ form a disk of area $\pi P_{11}P_{22}$.

\begin{lemma}[Restriction of the integral]\label{near:restrict}
Let $L=\log N$ and
\begin{equation}\label{near:region}
 \mathcal P\coloneqq\left\{P>0:\ \|P-\eta^2 I_k\|\le\frac{2L}{\sqrt{N\gamma}}\right\}.
\end{equation}
For every fixed $D>0$, uniformly in the vectors of the partial Schur decomposition,
\[
 \frac1{\mathcal D}\int_{XX^*\notin\mathcal P}
 e^{-\frac Nt\operatorname{Tr}XX^*}\big|\det(\mathrm i M(X))\big|\,\mathrm dX
 \lesssim_D N^{-D}.
\]
\end{lemma}

\begin{proof}
{Following \cite[(6.10)--(6.12)]{MO}, we first show that the
contribution is negligible if any diagonal entry of $P=XX^*$ or
$Q\coloneqq X^*X$ differs from $\eta^2$ by more than $L/\sqrt{N\gamma}$.
Put $\mathcal A=\operatorname{diag}(A_{w_1}^{(k)},\ldots,A_{w_k}^{(k)})$.}
By Fischer's determinant inequality applied to $M(X)M(X)^*$,
\[
 |\det(\mathrm i M(X))|^2\le
 \det(P\otimes I+\mathcal A\mathcal A^*)\,
 \det(Q\otimes I+\mathcal A^*\mathcal A).
\]
We apply the same inequality to the $k$ diagonal blocks of each
matrix on the right. Since $A_{w_j}^{(k)}$ and $(A_{w_j}^{(k)})^*$
have the same singular values, we get
\begin{equation}\label{near:fischer}
 \frac{e^{-\frac Nt\operatorname{Tr}P}|\det(\mathrm i M(X))|}{\mathcal D}
 \le\prod_{j=1}^k F_j(P_{jj}-\eta^2)F_j(Q_{jj}-\eta^2),\qquad
 F_j(x)\coloneqq\left[e^{-Nx/t}\det(I+xT_{w_j}^{(k)})\right]^{1/2}.
\end{equation}
For $x>-\eta^2$ we use $\log(1+y)\le y-c y^2/(1+|y|)$ for $y>-1$,
$\|T_{w_j}^{(k)}\|\le\eta^{-2}$ and \eqref{eq:nearMOvar} to obtain
\[
 F_j(x)\le
 \exp\left\{ C N |x|\,\big|\langle T_{w_j}^{(k)}\rangle_N-1/t\big|
       -\frac{cN\gamma x^2}{1+|x|/\eta^2}\right\}.
\]
By \eqref{eq:nearMOmean},
\[
 \frac{N}{\sqrt{N\gamma}}
 \big|\langle T_{w_j}^{(k)}\rangle_N-1/t\big|
 \lesssim R\sqrt t+N^{-2/5}=o(1).
\]
Thus for $|x|\le\eta^2$ we can absorb the linear term in the exponent
into the quadratic term up to an additive constant. For $x\ge\eta^2$
we use $\gamma\eta^2\sim 1/t$. In particular
\begin{equation}\label{near:Fbound}
 F_j(x)\lesssim
 \begin{cases}
  e^{-cN\gamma x^2},&-\eta^2\le x\le\eta^2,\\
  e^{-cNx/t},&x>\eta^2.
 \end{cases}
\end{equation}
The value at $x=-\eta^2$ follows by continuity.

If any diagonal entry of $P$ or $Q$ differs from $\eta^2$ by more
than $L/\sqrt{N\gamma}$, the corresponding factor in
\eqref{near:fischer} is $\mathcal O(e^{-cL^2})$, since
$\eta^2\sqrt{N\gamma}\sim\sqrt{Nt}\gg L$. {We retain half of this
exponential decay and integrate the remaining bound using
\eqref{near:polar}. Indeed the factors involving $Q$ are bounded.
For $k=2$, integration in $P_{12}$ costs at most $\pi P_{11}P_{22}$
by positivity of $P$, and the decay in \eqref{near:Fbound} makes
the integrals over the diagonal entries of $P$ uniformly bounded.}

{This proves the claim for $k=1$. For $k=2$ we may now assume that
all diagonal entries of $P$ and $Q$ are within $L/\sqrt{N\gamma}$ of
$\eta^2$. To control $P_{12}$ we return to the first application of
Fischer's inequality and evaluate the determinant
$\det(P\otimes I+\mathcal A\mathcal A^*)$ by the Schur complement
formula. Put}
\[
 \Theta_j\coloneqq\left(P_{jj}I+A_{w_j}^{(k)}(A_{w_j}^{(k)})^*\right)^{-1}
 \qquad (j=1,2).
\]
{Then the right-hand side of \eqref{near:fischer} can be multiplied
by the factor}
\[
 \det(I-|P_{12}|^2\Theta_1\Theta_2)^{1/2}
 \le \exp\left(-\tfrac12|P_{12}|^2\operatorname{Tr}(\Theta_1\Theta_2)\right).
\]
Indeed, $|P_{12}|^2\Theta_1\Theta_2$ is similar to
$|P_{12}|^2\Theta_1^{1/2}\Theta_2\Theta_1^{1/2}$ which lies between
zero and $I$ by positivity of the block matrix. By the resolvent identity
\[
 \|\Theta_j-\widetilde T_z^{(k)}\|
 \lesssim t^{-4}\big(|P_{jj}-\eta^2|+|w_j-z|\big)
 \lesssim\frac{L+R}{\sqrt N\,t^4}.
\]
The two matrices $\widetilde T_z^{(k)}$ and $T_z^{(k)}$ have the same
eigenvalues. Thus \eqref{eq:nearMOvar} and the compression bound give
\[
 \langle\Theta_1\Theta_2\rangle_N
 =\gamma+\mathcal O\left(\frac{L+R}{\sqrt N\,t^6}+\frac1{Nt^4}\right)
 \ge c\gamma .
\]
Hence $|P_{12}|>L/\sqrt{N\gamma}$ gives a contribution of order at
most $e^{-cL^2}$ on this bounded region. When every entry of $P-\eta^2I_k$
is at most $L/\sqrt{N\gamma}$ in absolute value, its norm is at most
$kL/\sqrt{N\gamma}$. This proves the lemma.
\end{proof}

\subsection[Expansion in the spectral parameters]{Expansion in the spectral parameters}

{By Lemma~\ref{near:restrict} it suffices to expand the integrand
in \eqref{near:dual-integral} for $P\in\mathcal P$. We measure the
deviation of $P$ from $\eta^2 I_k$ in units of $(N\gamma)^{-1/2}$.
More precisely, for $X=P^{1/2}U$ set}
\[
 S\coloneqq\sqrt{N\gamma}\,(P-\eta^2 I_k),\qquad
 Z\coloneqq\operatorname{diag}(u_1,\ldots,u_k).
\]
The following lemma separates the integral over the Hermitian matrix $S$
from the integral over the unitary matrix $U$.

\begin{lemma}[Expansion near the maximum]\label{near:expand}
Uniformly for $P\in\mathcal P$, $U$ unitary, the shifts in \eqref{near:points}
and the unit vectors in \eqref{near:nu}, we have
\begin{equation}\label{eq:nearMOdual}
 \frac{e^{-\frac Nt\operatorname{Tr}P}\det(\mathrm i M(X))}{\mathcal D}
 =
 \exp\left\{-\tfrac12\operatorname{Tr} S^2
       +\alpha\left(\operatorname{Tr}(ZU\overline Z U^*)
                         -\sum_j |u_j|^2\right)\right\}
 \big(1+\mathcal O(N^{-8\delta_h})\big).
\end{equation}
The expression in parentheses in the exponent is zero for $k=1$ and
equals $-|u_1-u_2|^2|U_{12}|^2$ for $k=2$.
\end{lemma}

\begin{proof}
Write $X=U_1\operatorname{diag}(s_1,\ldots,s_k)U_2^*$ for a singular value
decomposition, so that $U=U_1U_2^*$. Put
\[
 B=A_z^{(k)},\qquad T'=T_z^{(k)},\qquad
 \widetilde T'=\widetilde T_z^{(k)},\qquad
 Z_1=U_1^* Z U_1,\qquad Z_2=U_2^*\overline Z U_2 .
\]
As in \cite[(6.19)]{MO}, multiply $M(X)$ on the left by
$\operatorname{diag}(U_1^*,U_2^*)\otimes I$ and on the right by
$\operatorname{diag}(U_2,U_1)\otimes I$. The two unitary determinants
cancel. The resulting matrix is
\begin{equation}\label{near:blocks}
 \mathcal M_0-\frac1{\sqrt N}\mathcal Z,\qquad
 \mathcal M_0\coloneqq
 \begin{pmatrix}
  -\mathrm i\operatorname{diag}(s_a)\otimes I&I_k\otimes B\\
  I_k\otimes B^*&-\mathrm i\operatorname{diag}(s_a)\otimes I
 \end{pmatrix},
 \qquad
 \mathcal Z\coloneqq\begin{pmatrix}
 0&Z_1\otimes I\\Z_2\otimes I&0
 \end{pmatrix}.
\end{equation}

{We first set $u_1=\dots=u_k=0$. After reordering the coordinates,
$\mathcal M_0$ is a direct sum of $k$ Hermitizations of $B$ at
$\mathrm i s_a$. Thus $\det(\mathrm i\mathcal M_0)
=\prod_a\det(B^*B+s_a^2 I)$. Writing $x_a=s_a^2-\eta^2$, we obtain}
\[
 \log\frac{e^{-\frac Nt\operatorname{Tr}P}\det(\mathrm i\mathcal M_0)}
 {e^{-kN\eta^2/t}D_k(z)^k}
 =\sum_{a=1}^k\left(-\frac{Nx_a}{t}
                +\operatorname{Tr}\log(I+x_a T')\right).
\]
By \eqref{near:saddle} and the compression argument after
\eqref{eq:nearMOvar},
\[
 \langle T'\rangle_N=\frac1t+\mathcal O\left(\frac1{Nt^2}\right),
 \qquad \langle (T')^2\rangle_N=\gamma+\mathcal O\left(\frac1{Nt^4}\right).
\]
Since $|x_a|\le 2L/\sqrt{N\gamma}$, we have
$\|x_a T'\|\lesssim L/\sqrt{Nt}=o(1)$. Expanding the logarithm gives
\begin{equation}\label{near:radial}
 \begin{aligned}
 \sum_{a=1}^k\left(-\frac{N x_a}{t}+\operatorname{Tr}\log(I+x_aT')\right)
 &=-\frac{N\gamma}{2}\sum_a x_a^2+
 \mathcal O\left(\max_a\left(\frac{|x_a|}{t^2}
                   +\frac{x_a^2}{t^4}+\frac{N|x_a|^3}{t^6}\right)\right)\\
 &=-\tfrac12\operatorname{Tr}S^2+\mathcal O(N^{-2/5}),
 \end{aligned}
\end{equation}
where the error in the first line is at most $CL^3/\sqrt{Nt^3}$.

{We next allow arbitrary $u_j$ as in \eqref{near:points}.
To recover the left-hand side of \eqref{eq:nearMOdual} we multiply
the exponential of \eqref{near:radial} by}
\begin{equation}\label{near:subtract}
 \frac{\det(\mathrm i M(X))}{\det(\mathrm i\mathcal M_0)}
 \left(\prod_{j=1}^k\frac{D_k(w_j)}{D_k(z)}\right)^{-1}.
\end{equation}
The first factor in \eqref{near:subtract} is
$\det(I-\mathcal R\mathcal Z/\sqrt N)$, with
{$\mathcal R\coloneqq\mathcal M_0^{-1}$. The product in parentheses
in \eqref{near:subtract} is the same determinant evaluated at
$s_a=\eta$ and $U_1=U_2=I_k$. Thus we can compute the logarithm of
\eqref{near:subtract} by subtracting the two expansions term by term.}
By \eqref{near:region}, $s_a\sim t$. Hence
$\|\mathcal R\mathcal Z/\sqrt N\|\lesssim R/(\sqrt N\,t)=o(1)$ and
the convergent matrix logarithm series gives
\begin{equation}\label{near:series}
 \operatorname{Tr}\log\left(I-\frac{\mathcal R\mathcal Z}{\sqrt N}\right)
 =-\frac1{\sqrt N}\operatorname{Tr}(\mathcal R\mathcal Z)
 -\frac1{2N}\operatorname{Tr}\big((\mathcal R\mathcal Z)^2\big)
 +\mathcal O\left(\frac{R^3}{\sqrt N\,t^3}\right).
\end{equation}
Here we used that the dimension is at most $4N$ to estimate the sum of
all terms of degree at least three. The same estimate applies to the
logarithm of the product in \eqref{near:subtract}.

{We first show that the linear terms cancel up to an error of order
$\sqrt t R L$. For this purpose set}
\[
 f(s)\coloneqq\left\langle(B^*B+s^2 I)^{-1}B^*\right\rangle_N .
\]
Using \eqref{near:herm} for each of the $k$ blocks of $\mathcal R$ gives
\[
 \frac1N\operatorname{Tr}(\mathcal R\mathcal Z)
 =\sum_a\big((Z_1)_{aa}f(s_a)+(Z_2)_{aa}\overline{f(s_a)}\big).
\]
When all $s_a=\eta$, this expression is independent of $U_1,U_2$,
since $\operatorname{Tr}Z_1=\operatorname{Tr}Z$ and
$\operatorname{Tr}Z_2=\operatorname{Tr}\overline Z$.
Thus the only contribution to the linear term in the logarithm of
\eqref{near:subtract} comes from $f(s_a)-f(\eta)$ and its conjugate.
At $s=\eta$ we have
\[
 f'(\eta)=-2\eta\langle (T')^2 B^*\rangle_N=\mathcal O(1)
\]
by \eqref{eq:nearMOdata} and the compression bound. Moreover
$|f''(s)|\lesssim t^{-3}$ for $s\sim t$ by \eqref{near:herm}.
{Since $|s_a-\eta|\le |x_a|/\eta\lesssim L\sqrt{t/N}$, the variation
of $f'$ between $s_a$ and $\eta$ is at most $CL/\sqrt{Nt^5}=o(1)$.
Consequently the absolute value of the remaining linear term is bounded by}
\begin{equation}\label{near:linear}
 C\sqrt N R\max_a|f(s_a)-f(\eta)|\lesssim\sqrt t R L .
\end{equation}

{For the quadratic term in \eqref{near:series} we may replace all
$s_a$ by $\eta$ with an error of order at most $R^2 Lt^{-3}N^{-1/2}$.}
Indeed, writing $\mathcal R_\eta$ for the inverse with this replacement,
the resolvent identity gives
\[
 \|\mathcal R-\mathcal R_\eta\|
 \lesssim t^{-2}\max_a|s_a-\eta|,\qquad
 \|\mathcal R\|+\|\mathcal R_\eta\|\lesssim t^{-1}.
\]
Using \eqref{near:herm} once more and multiplying the blocks, we obtain
\begin{align*}
 -\frac1{2N}\operatorname{Tr}\big((\mathcal R_\eta\mathcal Z)^2\big)
 &=-\tfrac12\langle (T'B^*)^2\rangle_N\operatorname{Tr} Z_1^2
   -\tfrac12\langle (BT')^2\rangle_N\operatorname{Tr} Z_2^2
   +\eta^2\langle T'\widetilde T'\rangle_N\operatorname{Tr}(Z_1 Z_2).
\end{align*}
{Since $\operatorname{Tr}Z_1^2=\operatorname{Tr}Z^2$ and
$\operatorname{Tr}Z_2^2=\operatorname{Tr}\overline Z^2$, the first
two terms cancel upon subtracting the expansion with $U_1=U_2=I_k$.
The mixed term gives}
\[
 \eta^2\langle T'\widetilde T'\rangle_N
 \left(\operatorname{Tr}(Z_1 Z_2)-\sum_j |u_j|^2\right)
 =\alpha\left(\operatorname{Tr}(ZU\overline Z U^*)-\sum_j |u_j|^2\right)
 +\mathcal O\left(\frac{R^2}{Nt^4}\right),
\]
{where we used $U=U_1U_2^*$ and the compression estimate following
\eqref{eq:nearMOvar}. Combining this identity with
\eqref{near:radial}--\eqref{near:linear}, the total error in the
exponent is at most $C\sqrt t R L$. By \eqref{eq:scales} this is
$\mathcal O(N^{-8\delta_h})$, since $\sqrt t R L=C_0 N^{-10\delta_h+2d_*}\log N$.
Exponentiating proves \eqref{eq:nearMOdual}.}
Finally,
\[
 \operatorname{Tr}(ZU\overline Z U^*)=\sum_{i,j} u_i\bar u_j |U_{ij}|^2.
\]
For $k=2$ use $|U_{12}|^2=|U_{21}|^2=1-|U_{11}|^2=1-|U_{22}|^2$
to obtain the last claim. For $k=1$ it is immediate.
\end{proof}

\subsection[Asymptotics of the one- and two-point functions]{Asymptotics of the one- and two-point functions}

\begin{proof}[Proof of Lemma~\ref{lem:nearMO}]
{We first compute $\mathcal F_k(\boldsymbol w)/\mathcal D$.
By Lemma~\ref{near:restrict} we may restrict the integral in
\eqref{near:dual-integral} to $P\in\mathcal P$, where
\eqref{eq:nearMOdual} separates the $P$ and $U$ integrals in
\eqref{near:polar}. The change of variables to $S$ gives}
$\mathrm dP=(N\gamma)^{-k^2/2}\mathrm dS$ since the space of Hermitian
matrices has real dimension $k^2$. The set \eqref{near:region}
corresponds to the full ball $\|S\|\le 2L$ for large $N$, as
$\eta^2\sqrt{N\gamma}\sim\sqrt{Nt}\gg L$. Extending the Gaussian integral
to all Hermitian $S$ gives an error $\mathcal O(e^{-cL^2})$.
For its value we have
\[
 b_k\coloneqq\int e^{-\frac12\operatorname{Tr} S^2}\,\mathrm dS,\qquad
 b_1=\sqrt{2\pi},\quad b_2=2\pi^2.
\]
For $k=2$ the complex entry $S_{12}$ has weight $e^{-|S_{12}|^2}$ and
contributes a factor $\pi$. The remaining integral over $U$ is
\[
 \mathcal I_k\coloneqq\int
 \exp\left\{\alpha\left(\operatorname{Tr}(ZU\overline Z U^*)-\sum_j |u_j|^2\right)\right\}
 \,\mathrm dU,\qquad
 \mathcal I_1=1,\quad \mathcal I_2=\int_0^1e^{-\alpha d x}\,\mathrm dx,\quad
 d=|u_1-u_2|^2 .
\]
Indeed, for $k=2$ a row of $U$ is distributed as a standard complex
Gaussian vector normalized to have norm one. Hence $|U_{12}|^2$ has the
law of $E_1/(E_1+E_2)$ for two independent mean-one exponentials, which is
uniform on $[0,1]$.

Since $\mathcal I_k\le1$, Lemmas~\ref{near:restrict} and~\ref{near:expand}
inserted into \eqref{near:dual-integral} give
\begin{equation}\label{near:integrated}
 \frac{\mathcal F_k(\boldsymbol w)}{\mathcal D}
 =\left(\frac{N}{\pi t}\right)^{k^2}
 \frac{c_k b_k}{(N\gamma)^{k^2/2}}
 \big(\mathcal I_k+\mathcal O(N^{-8\delta_h})\big).
\end{equation}
Here the error in Lemma~\ref{near:restrict} remains negligible after
multiplication by $(N\gamma)^{k^2/2}$.

{We now substitute \eqref{near:integrated} into \eqref{eq:nearMOschur}
and take the expectation over the unit vectors. The exponential in
$\mathcal D$ cancels the product of the $k$ factors $e^{N\eta^2/t}$.
For the remaining determinants we use \eqref{near:product} and
\eqref{near:ratio} to obtain}
\[
 \prod_{i=1}^k\frac{D_k(w_i)}{D_{i-1}(w_i)}
 =\left(\prod_{j=1}^k J_j^j\right)\big(1+\mathcal O(N^{-2/5})\big).
\]
{By the first estimate in \eqref{eq:nearMOsphere}, we may replace
each $p_j(1)$ by $\sqrt N/(\sqrt{2\pi}\,t\sqrt\gamma)$ with a uniform
relative error of order $N^{-8\delta_h}$. Since the factors $J_j$
are positive, this error remains of the same relative order after
averaging. To evaluate the expectation of the product we first
condition on $\mathbf v_1,\ldots,\mathbf v_{k-1}$. Only $J_k$
depends on $\mathbf v_k$. Applying the second estimate in
\eqref{eq:nearMOsphere} successively for $j=k,\ldots,1$ yields}
\[
 \mathbf E_\nu\prod_{j=1}^k J_j^j
 =(t^2\gamma\alpha)^{k(k+1)/2}\big(1+\mathcal O(N^{-8\delta_h})\big).
\]
{Using $c_k b_k=\pi^{k^2}(2\pi)^{k/2}$ for $k=1,2$, we obtain}
\begin{align*}
 \frac1{N^k}\rho_{A+\sqrt t G\mid A}^{(k)}(\boldsymbol w)
 &=
 \frac{|\Delta(\boldsymbol w)|^2}{N^k}
 \left(\frac{\sqrt N}{\pi\sqrt{2\pi}\,t\sqrt\gamma}\right)^k
 (t^2\gamma\alpha)^{k(k+1)/2}
 \left(\frac{N}{\pi t}\right)^{k^2}
 \frac{c_k b_k}{(N\gamma)^{k^2/2}}
 \big(\mathcal I_k+\mathcal O(N^{-8\delta_h})\big)\\
 &=\frac{|\Delta(\boldsymbol w)|^2}{\pi^k}
 N^{k(k-1)/2}\alpha^{k(k+1)/2}
 \big(\mathcal I_k+\mathcal O(N^{-8\delta_h})\big).
\end{align*}
For $k=1$ this gives $\alpha/\pi+\mathcal O(N^{-8\delta_h})$.
For $k=2$ we have $N|\Delta(\boldsymbol w)|^2=d$, so the last line equals
\[
 \frac{\alpha^3 d}{\pi^2}\int_0^1 e^{-\alpha d x}\,\mathrm dx
       +\mathcal O(R^2 N^{-8\delta_h})
 =\frac{\alpha^2}{\pi^2}(1-e^{-\alpha d})+\mathcal O(R^2N^{-8\delta_h}).
\]

{It remains to pass from $A+\sqrt t G$ to $Y$. By
\eqref{local:factorial} the change of variables contributes a
factor $(1+t)^k$ and replaces $z,u_j$ by $\sqrt{1+t}\,z,\sqrt{1+t}\,u_j$,
respectively. The estimates above apply on a slightly larger compact
set with $2R$ in place of $R$. In particular the two leading terms
become $(1+t)\alpha/\pi$ and
$((1+t)\alpha/\pi)^2(1-e^{-(1+t)\alpha d})$, where $\alpha$ is now
evaluated at $\sqrt{1+t}\,z$. By \eqref{eq:nearMOdata},
$(1+t)\alpha=1+\mathcal O(t)$. Replacing this coefficient by one
costs $\mathcal O(t)$ uniformly in $d$, since
$\sup_{d\ge0}d e^{-d/2}<\infty$. Finally, \eqref{eq:scales} gives
$2\delta_t>6\delta_h$ and $4d_*<2\delta_h$, so that}
\[
 t+R^2N^{-8\delta_h}
 = N^{-2\delta_t}+C_0^2N^{4d_*-8\delta_h}
 \lesssim N^{-6\delta_h}.
\]
This proves \eqref{eq:nearMOone} and \eqref{eq:nearMOtwo}.
\end{proof}

\end{document}